\pdfoutput=1
\documentclass[12pt]{amsart}

\usepackage{amsmath,amssymb,amsthm}
\usepackage{mathrsfs}
\usepackage{booktabs,array}
\usepackage{longtable}
\usepackage{pdflscape}
\usepackage[margin=1in]{geometry}
\usepackage{xcolor}
\usepackage{etoolbox}

\patchcmd{\abstract}{\Small}{\normalsize}{}{}
\usepackage[colorlinks=true,linkcolor=blue!55!black,citecolor=blue!55!black,urlcolor=blue!55!black]{hyperref}
\makeatletter
\def\@setauthors{%
  \begingroup
  \def\thanks{\protect\thanks@warning}%
  \trivlist
  \centering\normalsize \@topsep30\p@\relax
  \advance\@topsep by -\baselineskip
  \item\relax
  \author@andify\authors
  \def\\{\protect\linebreak}%
  \authors
  \endtrivlist
  \endgroup
}
\renewcommand\subsection{\@startsection{subsection}{2}{\z@}%
  {.8\linespacing\@plus.6\linespacing}{.4\linespacing}%
  {\normalfont\bfseries}}
\renewcommand\subsubsection{\@startsection{subsubsection}{3}{\z@}%
  {.6\linespacing\@plus.4\linespacing}{.3\linespacing}%
  {\normalfont\itshape}}
\makeatother

\newtheoremstyle{schplain}{\medskipamount}{\medskipamount}{\itshape}{}{\bfseries}{}{\newline}%
  {\thmname{#1}\thmnumber{ #2}.\thmnote{ {\normalfont #3}}}
\newtheoremstyle{schdef}{\medskipamount}{\medskipamount}{\normalfont}{}{\bfseries}{}{\newline}%
  {\thmname{#1}\thmnumber{ #2}.\thmnote{ {\normalfont #3}}}
\newtheoremstyle{schrem}{\medskipamount}{\medskipamount}{\normalfont}{}{\itshape}{}{\newline}%
  {\thmname{#1}\thmnumber{ #2}.\thmnote{ {\normalfont #3}}}

\theoremstyle{schplain}
\newtheorem{theorem}{Theorem}[section]
\newtheorem{lemma}[theorem]{Lemma}
\newtheorem{proposition}[theorem]{Proposition}
\newtheorem{corollary}[theorem]{Corollary}
\theoremstyle{schdef}
\newtheorem{definition}[theorem]{Definition}
\theoremstyle{schrem}
\newtheorem{remark}[theorem]{Remark}
\numberwithin{equation}{section}

\newcommand{\R}{\mathbb{R}}
\newcommand{\Z}{\mathbb{Z}}
\newcommand{\N}{\mathbb{N}}
\newcommand{\Q}{\mathbb{Q}}
\newcommand{\C}{\mathbb{C}}
\newcommand{\A}{\mathbb{A}}
\newcommand{\hZ}{\widehat{\mathbb Z}}
\newcommand{\GL}{\mathrm{GL}}
\newcommand{\SL}{\mathrm{SL}}
\newcommand{\SO}{\mathrm{SO}}
\newcommand{\U}{\mathrm{U}}
\newcommand{\fq}{\mathfrak{q}}
\newcommand{\fd}{\mathfrak{d}}
\newcommand{\fa}{\mathfrak{a}}
\newcommand{\fb}{\mathfrak{b}}
\newcommand{\fc}{\mathfrak{c}}
\newcommand{\ff}{\mathfrak{f}}
\newcommand{\fh}{\mathfrak{h}}
\newcommand{\fm}{\mathfrak{m}}
\newcommand{\fn}{\mathfrak{n}}
\newcommand{\fp}{\mathfrak{p}}
\newcommand{\fr}{\mathfrak{r}}
\newcommand{\fz}{\mathfrak{z}}
\newcommand{\fN}{\mathfrak{N}}
\newcommand{\OF}{\mathcal{O}_F}
\newcommand{\cO}{\mathcal{O}}
\newcommand{\cB}{\mathcal{B}}
\newcommand{\cC}{\mathcal{C}}
\newcommand{\cD}{\mathcal{D}}
\newcommand{\cF}{\mathcal{F}}
\newcommand{\cA}{\mathcal{A}}
\newcommand{\bpsi}{\bar\psi}

\newcommand{\cV}{\mathcal{V}}

\newcommand{\cG}{\mathcal{G}}
\newcommand{\cI}{\mathcal{I}}
\newcommand{\cJ}{\mathcal{J}}
\newcommand{\cK}{\mathcal{K}}
\newcommand{\cL}{\mathcal{L}}
\newcommand{\cM}{\mathcal{M}}
\newcommand{\cN}{\mathcal{N}}
\newcommand{\cP}{\mathcal{P}}
\newcommand{\cQ}{\mathcal{Q}}
\newcommand{\cS}{\mathcal{S}}
\newcommand{\cT}{\mathcal{T}}
\newcommand{\cU}{\mathcal{U}}
\newcommand{\cW}{\mathcal{W}}
\newcommand{\cX}{\mathcal{X}}
\newcommand{\sF}{\mathscr{F}}
\newcommand{\sO}{\mathscr{O}}
\newcommand{\sR}{\mathscr{R}}
\newcommand{\sD}{\mathscr{D}}
\newcommand{\sC}{\mathscr{C}}
\newcommand{\Nm}{\mathrm{N}}
\newcommand{\Tr}{\mathrm{Tr}}
\newcommand{\fin}{\mathrm{fin}}

\newcommand{\bom}{\overline{\omega}}
\newcommand{\bchi}{\overline{\chi}}
\newcommand{\dx}{\,d^{\times}}
\newcommand{\Rp}{\R^{\times}_{+}}
\newcommand{\eps}{\varepsilon}
\newcommand{\tpi}{\widetilde{\pi}}
\newcommand{\Sinf}{S_\infty}
\newcommand{\vt}{\vartheta}
\newcommand{\Ut}{\widetilde U}
\newcommand{\hw}{\mathfrak{h}_\omega}
\DeclareMathOperator{\sgn}{sgn}
\DeclareMathOperator{\diag}{diag}
\DeclareMathOperator{\lcm}{lcm}
\newcolumntype{L}[1]{>{\raggedright\arraybackslash}p{#1}}

\hypersetup{pdftitle={Subconvexity for GL3(A\textunderscore F) L-Functions},pdfauthor={Raphael Schumacher}}

\begin{document}

\title{Subconvexity for $\GL_3(\A_F)$ $L$-Functions}

\author{Raphael Schumacher}
\thanks{\emph{E-mail address}: \textcolor{blue}{\texttt{raphschu@student.ethz.ch}}.}


\begin{abstract}
Let $F$ be a number field of degree $d$ and $\pi$ a unitary cuspidal automorphic representation of $\GL_3(\A_F)$ whose conductor is coprime to the different of $F$. Using integral representations, we prove
\[
L\left(\tfrac12+iT,\pi\otimes\chi\right)\ll\big(\Nm(\fq)(1+|T|)^d\big)^{3/4-1/36+\eps}
\]
uniformly in $T\in\R$, for every Hecke character $\chi$ of finite order whose conductor is a prime ideal $\fq$ coprime to the conductor of $\pi$ and to the different, together with a subconvex bound for twists by Hecke characters of conductor $\fq$ and small archimedean conductor. The key identity of Munshi, Holowinsky--Nelson, Lin and Berta appears as the Poisson summation formula for $F\subset\A_F$.
\end{abstract}

\maketitle
\markboth{SUBCONVEXITY FOR $\GL_3(\A_F)$ $L$-FUNCTIONS}{SUBCONVEXITY FOR $\GL_3(\A_F)$ $L$-FUNCTIONS}

\tableofcontents

\section{Introduction}\label{sec:intro}

The subconvexity problem for standard automorphic $L$-functions on $\GL_2$ over arbitrary number fields was solved by Michel and Venkatesh \cite{MV10} by means of integral representations: one bounds a global zeta integral, that is, a period of a suitably chosen vector, from above, and the corresponding local zeta integrals from below, and one truncates the integral representation by the geometric approximate functional equation \cite[Lemma 5.1.4]{MV10}, \cite[Lemma 11.9]{Ven10}. For $\GL_3$, subconvex bounds for twists by $\GL_1$ were obtained by Munshi \cite{Mun15a,Mun15b}, and his method was simplified by Holowinsky and Nelson \cite{HN18} in the $q$-aspect, by Lin \cite{Lin21} in the hybrid aspect and by Berta \cite{Ber26} over number fields, on the basis of a \emph{key identity}. It was shown in \cite{Sch22} that Lin's key identity in the $t$-aspect is the discretization of an archimedean local zeta integral of a suitably chosen test vector. In this paper we carry out this point of view at all places of an arbitrary number field.

Let $F$ be a number field of degree $d$, $\A=\A_F$ its ring of adeles and $\fd$ its different, and let $\pi$ be a unitary cuspidal automorphic representation of $\GL_3(\A)$ whose conductor $C(\pi)$ is coprime to $\fd$. Let $\fq\nmid C(\pi)\fd$ be a prime ideal of norm $Q:=\Nm\fq$. A unitary Hecke character $\omega$ of $F^\times\backslash\A^\times$ has at every real place $v$ a sign $a_v$ and a frequency $T_v$, and at every complex place a frequency $T_v$ and an angular parameter $m_v$; we put $\cX(\omega):=\prod_v(1+|T_v|+|m_v|)^{[F_v:\R]}$ (Lemma~\ref{lem:hecke} and \eqref{eq:X}). The analytic conductor of $\pi\otimes\omega$ is of size $(Q\cX(\omega))^3$, and the convexity bound is $L(\frac12,\pi\otimes\omega)\ll(Q\cX(\omega))^{3/4+\eps}$. Our main result is the following.

\begin{theorem}[(Subconvexity for $\GL_3(\A_F)$ $L$-functions)]\label{thm:A}
Let $F$, $\pi$ and $\fq$ be as above.
\begin{enumerate}
\item[(a)] For every Hecke character $\chi$ of finite order with conductor $\fq$ and every $T\in\R$,
\[
L(\tfrac12+iT,\pi\otimes\chi)\ll_{F,\pi,\eps}\big(\Nm(\fq)(1+|T|)^d\big)^{3/4-1/36+\eps}.
\]
\item[(b)] For every unitary Hecke character $\omega$ of conductor $\fq$ with $\cX(\omega)\le\Nm(\fq)^{1/17}/2$,
\[
L(\tfrac12,\pi\otimes\omega)\ll_{F,\pi,\eps}\cX(\omega)^{19/18}\,\Nm(\fq)^{3/4-1/36+\eps}.
\]
\end{enumerate}
\end{theorem}

Part (a) is Theorem~\ref{thm:hybridF}, and part (b) is Theorem~\ref{thm:general}~(b). For $T=0$, part (a) is Berta's bound \cite[Theorem 1.1]{Ber26}, and for $F=\Q$ and level one it is Lin's bound \cite[Theorem 1.1]{Lin21}; part (b) contains Berta's bound for all Hecke characters of conductor $\fq$ with bounded archimedean type, as anticipated in \cite[Remark 1.3]{Ber26}.

The test vectors are defined by their Whittaker functions, place by place, as in \cite{MV10}: at the archimedean places a bump at the height $\cQ^{3/2}$, where $\cQ$ is the conductor of the twist, either twisted by the inverse of the archimedean component of the character or translated by a unipotent element matching its frequency; at $\fq$, the average of the translates of the spherical vector by $u_{12}(-u/\alpha)$ against the character; and the new-vectors elsewhere. The truncated global zeta integral is reflected by the functional equation, and after unfolding it becomes a sum over the Fourier terms of products of local integrals. The Poisson summation formula for $F\subset\A_F$, applied to the inverted local integrals and sampled at the points of $\OF$ in a box of $F_\infty$, is the key identity; the reciprocity law is the product formula for the additive character of $\A/F$. The periods then decompose exactly into two sums, which we estimate.

The paper proceeds from the most general case to the most special one. Sections~\ref{sec:defs}--\ref{sec:keyid} contain the definitions, the local Whittaker functions and their local zeta integrals at all places, the geometric approximate functional equation with the reflection formulas, and the key identities with the analytic tools. Sections~\ref{sec:general}--\ref{sec:qaspF} treat number fields: general archimedean twists, the hybrid vector, Lin's estimates with the full range of $T$, and the $\fq$-aspect. Sections~\ref{sec:Qgeneral}--\ref{sec:taspect} treat $\Q$: general archimedean twists at level $M$, the hybrid aspect at level $M$, Lin's estimates at level $M$ together with the $t$-aspect at arbitrary level and moduli dividing the level, the $q$-aspect at level $M$, the hybrid and the $q$-aspect at level one, and finally the $t$-aspect on $\GL_3(\R)$. Each section begins with the bound it proves, and the last section, Section~\ref{sec:overview}, gives a tabular overview of all local Whittaker functions and geometric approximate functional equations of the paper.

\section{Definitions and basic facts}\label{sec:defs}

In this section we fix the notation for number fields, Hecke characters and automorphic forms on $\GL_3(\A_F)$, we describe the local Whittaker functions of our test vectors at all finite places, and we compute all their local zeta integrals. The archimedean components are chosen in \S\ref{sec:gafe} and \S\ref{sec:hybrid}. The main facts of this section are the unfolding identity $Z(\varphi,\omega,s)=Z_\fq(\omega)L(s,\pi\otimes\omega)Z_\infty(W_\infty,\omega_\infty,s)$ of Theorem~\ref{thm:unfold}, with the Gauss sum $|Z_\fq(\omega)|=\Nm(\fq)^{-1/2}$, and the functional equation, Theorem~\ref{thm:FE}.

\subsection{Number fields and adeles}

We write $e(x):=\exp(2\pi ix)$, and $\eps>0$ denotes an arbitrarily small positive constant, which may change from line to line. The notation $A\ll B$ means $|A|\le C|B|$ for a constant $C$ which may depend on $F$, $\pi$, $\eps$ and the fixed auxiliary functions, but on nothing else unless indicated.

Let $F$ be a number field of degree $d$ with $r_1$ real and $r_2$ complex places, ring of integers $\OF$, different $\fd$ and discriminant $D_F$, so that $|D_F|=\Nm\fd$. We denote by $\Sinf$ the set of archimedean places, and for $v\in\Sinf$ we put $n_v:=[F_v:\R]$. For a finite place $v$ let $\fp_v$ be the corresponding prime ideal, $\cO_v$ the ring of integers of $F_v$, $\varpi_v$ a uniformizer and $d_v:=v(\fd)$. The absolute values $|\cdot|_v$ are normalized; $|x_v|$ denotes the euclidean absolute value on $F_v\in\{\R,\C\}$ for $v\in\Sinf$, so that $|x_v|_v=|x_v|^{n_v}$, and $|x|_\infty:=\prod_{v\in\Sinf}|x_v|_v$ for $x\in F_\infty:=\prod_{v\in\Sinf}F_v$. We write $\Tr(x):=\sum_{v\in\Sinf}\Tr_{F_v/\R}(x_v)$ and $\|x\|:=\max_v|x_v|$ for $x\in F_\infty$. Let $\A$ be the ring of adeles of $F$, $\A_\fin$ the finite adeles, $\widehat\cO:=\prod_{v<\infty}\cO_v$, and $|y|:=\prod_v|y_v|_v$ for $y\in\A^\times$; by the product formula $|\gamma|=1$ for $\gamma\in F^\times$. For a fractional ideal $\fn$ we write $\Nm\fn$ for its norm, and for a finite idele $I$ we write $\fn_I:=\prod_v\fp_v^{v(I_v)}$ for its ideal and $\Nm(I):=|I|^{-1}=\Nm\fn_I$.

Let $\psi=\prod_v\psi_v$ be the standard additive character of $\A/F$, that is, $\psi_v(x)=e(\Tr_{F_v/\R}(x))$ for $v\in\Sinf$ and $\psi_v(x)=e(-\{\Tr_{F_v/\Q_p}(x)\}_p)$ for $v\mid p$, where $\{\cdot\}_p$ is the $p$-adic fractional part; we write $\psi_\infty:=\prod_{v\in\Sinf}\psi_v$, so that $\psi_\infty(x)=e(\Tr(x))$, as in \cite{Sch22}. We write $\bpsi=\prod_v\bpsi_v$ for the complex conjugate character, so that $\bpsi_\infty(x)=e(-\Tr(x))$; for $F=\Q$ and a prime $q$ we have $\bpsi_q(n/q)=e(n/q)$ for $n\in\Z$. The character $\psi$ defines the Whittaker models, and $\bpsi$ is used for the Fourier analysis at $\fq$ and for the sampling. The conductor of $\psi_v$ is $\fd_v^{-1}=\fp_v^{-d_v}$, so that
\[
\psi_v^\circ(x):=\psi_v(\varpi_v^{-d_v}x)
\]
is an unramified character of $F_v$. We equip $F_v$ with the Haar measure $dx_v$ which is self-dual with respect to $\psi_v$, so that $\mathrm{vol}(\cO_v)=\Nm(\fd_v)^{-1/2}$ at the finite places and $dx_v=2\,dx\,dy$ at the complex places, and $\A$ with the product measure, for which $\mathrm{vol}(\A/F)=1$. For $\Phi$ in the Schwartz--Bruhat space of $\A$ we put $\widehat\Phi(\xi):=\int_\A\Phi(x)\bpsi(\xi x)\,dx$, and similarly for the local and archimedean components. The Poisson summation formula reads
\begin{equation}\label{eq:Poisson}
\sum_{\beta\in F}\Phi(\beta)=\sum_{\xi\in F}\widehat\Phi(\xi)
\end{equation}
\cite[\S4.2]{Tat67}. On $F_v^\times$ we use the multiplicative Haar measure $d^\times x_v$ with $\mathrm{vol}(\cO_v^\times)=1$ at the finite places and $d^\times x_v=dx_v/|x_v|_v$ at the archimedean places, as in \cite[\S2.5]{Ber26}, and on $\A^\times$ the product measure; on $\Rp$ we use $d^\times y=dy/y$. At a complex place, writing $x_v=\rho e^{i\theta}$ and $\varrho:=\rho^2=|x_v|_v$, we have $d^\times x_v=d^\times\varrho\,d\theta$ with $\theta\in[0,2\pi)$.

We fix once and for all a set $\cI\subset\A_\fin^\times$ of representatives of the class group with $v(I_v)\le0$ for all $v$ and $I_v=1$ at the places $v\mid C(\pi)$, as in \cite[\S2.2]{Ber26}. Then $I_\fq=1$ for all $I\in\cI$ as soon as $\Nm\fq$ is large, where $\fq$ is the prime ideal of the twisting character below, and we assume this throughout, the finitely many remaining $\fq$ being trivial for our purposes. Moreover
\[
\A^\times=\bigsqcup_{I\in\cI}F^\times I\,\big(\widehat\cO^\times\times F_\infty^\times\big),\qquad F^\times\cap\big(\widehat\cO^\times\times F_\infty^\times\big)=\OF^\times,
\]
and the ideals $\fn_I^{-1}$ are integral. For $t>0$ let $z_t\in F_\infty^\times$ be the element with $(z_t)_v=t^{1/d}$ at every $v\in\Sinf$, so that $|z_t|_\infty=t$. An element $x\in F_\infty^\times$ is called \emph{balanced} if $x=z_{|x|_\infty}$. Let $E\subset\{x\in F_\infty^\times:|x|_\infty=1\}$ be a relatively compact fundamental domain for the action of $\OF^\times$ \cite[Chapter VII, \S3]{Lan94}. Then
\[
\cD:=\{z_t\varsigma:\ t>0,\ \varsigma\in E\}
\]
is a fundamental domain for the action of $\OF^\times$ on $F_\infty^\times$, and $|\varsigma_v|_v\asymp1$ for $\varsigma\in E$ and $v\in\Sinf$. A quantity depending on a large parameter $\cQ$ is called \emph{negligible} if it is $O_A(\cQ^{-A})$ for every $A>0$.

\subsection{Hecke characters}

For a place $v\in\Sinf$ we write $\eta_{v,k}$ for the unitary characters of $F_v^\times$ which are trivial on $\Rp$: $\eta_{v,k}=\sgn^k$, $k\in\{0,1\}$, at a real place, and $\eta_{v,k}(z)=(z/|z|)^k$, $k\in\Z$, at a complex place. Throughout, $\fq\nmid C(\pi)\fd$ is a prime ideal and $Q:=\Nm\fq$. For a unitary character $\omega$ of $F^\times\backslash\A^\times$ which is unramified at the finite places $v\ne\fq$ we put
\[
\omega(\fn):=\prod_{v<\infty,\,v\ne\fq}\omega_v(\varpi_v)^{v(\fn)}
\]
for the fractional ideals $\fn$ coprime to $\fq$, $\omega(\fn):=0$ if $\fq$ divides the integral ideal $\fn$, and $\omega(I):=\prod_{v<\infty}\omega_v(I_v)$ for $I\in\cI$, which is the value of $\omega$ at the ideal $\fn_I$.

\begin{lemma}[(Hecke characters of $F$)]\label{lem:hecke}
Let $\omega$ be a unitary character of $F^\times\backslash\A^\times$.
\begin{enumerate}
\item[(i)] $\omega_v=\eta_{v,a_v}|\cdot|_v^{iT_v}$ at a real place and $\omega_v=\eta_{v,m_v}|\cdot|_v^{iT_v}$ at a complex place, with unique $a_v\in\{0,1\}$, $m_v\in\Z$ and $T_v\in\R$.
\item[(ii)] If $\omega$ is unramified at the finite places $v\ne\fq$ and $\omega_\fq$ is trivial on $1+\fq\cO_\fq$, then $\omega_\fq(\eps)\omega_\infty(\eps)=1$ for all $\eps\in\OF^\times$, and $\omega((\gamma))=\omega_\fq(\gamma)^{-1}\omega_\infty(\gamma)^{-1}$ for all $\gamma\in F^\times\cap\cO_\fq^\times$.
\item[(iii)] Conversely, let $\xi$ be a character of $(\OF/\fq)^\times$ and $\omega'$ a unitary character of $F_\infty^\times$ with $\xi(\eps)\omega'(\eps)=1$ for all $\eps\in\OF^\times$. Then there are exactly $h_F$ characters $\omega$ as in (ii) with $\omega_\fq|_{\cO_\fq^\times}=\xi$, via reduction modulo $\fq$, and $\omega_\infty=\omega'$.
\item[(iv)] There is $C_F$, depending only on $F$, such that for every $\xi$ there is $\omega$ as in (iii) with $\cX(\omega)\le C_F$, where $\cX(\omega)$ is defined in \eqref{eq:X} below. The archimedean types of all $\omega$ with $\omega_\fq|_{\cO_\fq^\times}=\xi$ form a coset of the group of archimedean types of the characters of $F_\infty^\times$ which are trivial on $\OF^\times$; this group contains the line $\{a=0,\ m=0,\ T_v=t\ \forall v\}$, and its image modulo this line is discrete.
\item[(v)] There is $\omega$ of finite order with $\omega_\fq|_{\cO_\fq^\times}=\xi$ if and only if there is $b\in\{0,1\}^{r_1}$ with $\xi(\eps)=\prod_{v\text{ real}}\sgn(\eps_v)^{b_v}$ for all $\eps\in\OF^\times$.
\end{enumerate}
\end{lemma}

\begin{proof}
(i) These are the unitary characters of $\R^\times$ and $\C^\times$. (ii) Since $\omega$ is trivial on $F^\times$, we have $1=\omega_\fq(\gamma)\omega_\infty(\gamma)\prod_{v<\infty,v\ne\fq}\omega_v(\gamma)$, and the last product is $\omega((\gamma))$, which is $1$ for a unit. (iii) The subgroup $U:=F^\times\cdot(\widehat\cO^\times\times F_\infty^\times)$ is open, of index $h_F$ in $\A^\times$, and $F^\times\cap(\widehat\cO^\times\times F_\infty^\times)=\OF^\times$. Hence $\gamma uy\mapsto\xi(u_\fq\bmod\fq)\,\omega'(y)$, for $\gamma\in F^\times$, $u\in\widehat\cO^\times$, $y\in F_\infty^\times$, is well defined on $U$ if and only if $\xi(\eps)\omega'(\eps)=1$ for the units, and it is then a unitary character of $U$ trivial on $F^\times$. Its extensions to $\A^\times$ differ by the characters of $\A^\times/U$, the class group. (iv) The units form a discrete subgroup of $F_\infty^\times$, so that the restriction map from the dual group of $F_\infty^\times$ to that of $\OF^\times$ is surjective with closed kernel, and the quotient by the kernel is the dual of the discrete group $\OF^\times$, which is compact. Hence a compact subset of the dual of $F_\infty^\times$, on which the parameters $(a,m,T)$ are bounded, meets every coset of the kernel, and (iii) gives the first claim. The characters $|\cdot|_\infty^{it}$ are trivial on the units. Modulo them the condition $\omega'(\eps)=1$ prescribes $\sum_vn_vT_v\log|\eps_v|$ modulo $2\pi\Z$, up to the contribution of the signs and angles, for $\eps$ in a basis of the free part of $\OF^\times$; since the vectors $(n_v\log|\eps_v|)_v$ span the trace zero hyperplane by Dirichlet's unit theorem, the allowed $T$ form a discrete set modulo the line. (v) A character of finite order has $\omega_v=\sgn^{b_v}$ at the real and $\omega_v=1$ at the complex places, and (ii) gives the condition. Conversely, with $\omega'=\prod_v\sgn^{b_v}$ the character of $U$ in (iii) has finite order $n$, so that every extension $\omega$ satisfies $\omega^{nh_F}=1$.
\end{proof}

For $\omega$ as in Lemma~\ref{lem:hecke}~(ii) with $\omega_\fq$ nontrivial on $\cO_\fq^\times$, that is, of conductor $\fq$, we put $X_v:=1+|T_v|$ at a real place, $X_v:=1+|T_v|+|m_v|$ at a complex place, and
\begin{equation}\label{eq:X}
\cX(\omega):=\prod_{v\in\Sinf}X_v^{n_v},\qquad C(\omega):=Q\,\cX(\omega).
\end{equation}
We write $\omega_v=\eta_v|\cdot|_v^{iT_v}$ with $\eta_v:=\eta_{v,a_v}$ or $\eta_v:=\eta_{v,m_v}$. A Hecke character of finite order with conductor $\fq$ is denoted by $\chi$; then $\chi_v=\sgn^{a_v}$ at the real and $\chi_v=1$ at the complex places, and $\cX(\chi|\cdot|^{iT})\asymp(1+|T|)^d$ for $T\in\R$, where $|\cdot|^{iT}$ is the idele norm.

\begin{remark}[(Examples)]\label{rem:examples}
(a) Let $F=\Q(i)$ and $\fq=(2+i)$, $Q=5$. Then $\OF/\fq\cong\Z/5\Z$ with $i\mapsto3$, and $3$ generates $(\Z/5\Z)^\times$. Let $\xi_j(3)=i^j$. The condition of Lemma~\ref{lem:hecke}~(ii) for $\eps=i$ reads $i^{m+j}=1$, so that the Hecke characters with $\omega_\fq|_{\cO_\fq^\times}=\xi_j$ are those with $m\equiv-j\bmod 4$ and arbitrary $T$. For $j\ne0$ the angular parameter is nonzero: no Hecke character of conductor $\fq$ has finite order, and $\cX(\omega)\ge4$.

(b) Let $F=\Q(\sqrt2)$ and $\fq=(3+\sqrt2)$, $Q=7$. Then $\OF/\fq\cong\Z/7\Z$ with $\sqrt2\mapsto4$, and the fundamental unit $\eps_0=1+\sqrt2\mapsto5$ generates $(\Z/7\Z)^\times$. Let $\xi_j(5)=e(j/6)$. Since $\eps_0>0$ and $\eps_0'=1-\sqrt2<0$, the conditions for $\eps=-1$ and $\eps=\eps_0$ read $a_1+a_2\equiv j\bmod2$ and
\[
(T_1-T_2)\log\eps_0\equiv-\frac{\pi j}3-\pi a_2\pmod{2\pi}.
\]
For $j\in\{1,2,4,5\}$ every extension has $T_1\ne T_2$; the smallest value of $|T_1-T_2|$ is $\pi/(3\log\eps_0)=1.188\dots$. For $j=3$ the extension with $(a_1,a_2)=(0,1)$ can be taken parallel, and it is then of finite order times $|\cdot|^{iT}$.

(c) In general $\omega=\omega_0|\cdot|^{i\bar T}$ with $\bar T:=d^{-1}\sum_vn_vT_v$, where the frequencies $T_v-\bar T$ of $\omega_0$ satisfy $\sum_vn_v(T_v-\bar T)=0$, and by Lemma~\ref{lem:hecke}~(iv) the type of $\omega_0$ runs over a coset of a discrete group. The \emph{parallel twists} $\chi|\cdot|^{iT}$ are the case in which $\omega_0$ has finite order. Over $\Q$ every unitary Hecke character is $\chi|\cdot|^{iT}$ with a primitive Dirichlet character $\chi$, and the sign $a$ at the real place is determined by $\chi(-1)=(-1)^a$.
\end{remark}

We fix $\alpha\in\OF$ with
\[
(\alpha)=\fq\fa,\qquad\fa+\fq\,C(\pi)=\OF,\qquad\Nm\fa\ll1,\qquad|\alpha_v|\asymp Q^{1/d}\quad(v\in\Sinf),
\]
which is possible by choosing $\fa$ in a fixed set of integral representatives of the class group which are coprime to $C(\pi)$, and multiplying by a unit \cite[(20) and Lemma 3.4]{Ber26}, and we use $\alpha$ as the uniformizer at $\fq$. Since $\fq\nmid\fd$, the character $\psi_\fq$ is unramified, and the Haar measure $du$ on $\cO_\fq$ has total mass one. For $x\in F_\fq$ we denote by $[x]_\fq\in\A$ the adele with component $x$ at $\fq$ and $0$ elsewhere, and for $x\in F_\fq^\times$ by $\iota_\fq(x)\in\A^\times$ the idele with component $x$ at $\fq$ and $1$ elsewhere. We extend $\omega_\fq$ by $\omega_\fq(x):=0$ for $x\in\fq\cO_\fq$, we regard it as a character of $(\OF/\fq)^\times\cong(\cO_\fq/\fq\cO_\fq)^\times$, and for $x\in\cO_\fq^\times$ we write $\bar x$ for any element of $\cO_\fq$ with $x\bar x\equiv1\bmod\fq$. We denote by
\begin{gather*}
\tau(\omega_\fq):=\sum_{u\in(\OF/\fq)^\times}\omega_\fq(u)\,\bpsi_\fq\Big(\frac u\alpha\Big),\qquad c_\fq(m):=\sum_{x\in(\OF/\fq)^\times}\bpsi_\fq\Big(\frac{mx}\alpha\Big),\\
S_\omega(m,n;\fq):=\sum_{x\in(\OF/\fq)^\times}\bom_\fq(x)\,\bpsi_\fq\Big(\frac{mx+n\bar x}{\alpha}\Big)\qquad(m,n\in\cO_\fq)
\end{gather*}
the Gauss sum, the Ramanujan sum and the twisted Kloosterman sum. The additive character $x\mapsto\bpsi_\fq(x/\alpha)$ of $\OF/\fq$ is nontrivial, since $\psi_\fq$ is unramified and $v_\fq(\alpha)=1$; hence $|\tau(\omega_\fq)|=Q^{1/2}$ for $\omega_\fq$ nontrivial on $\cO_\fq^\times$, and $c_\fq(m)=Q-1$ if $m\in\fq\cO_\fq$ and $c_\fq(m)=-1$ otherwise.

\subsection{Automorphic forms and Whittaker functions}

Let $U_3$ be the group of upper triangular unipotent $3\times3$ matrices, and let $\psi(u):=\psi(u_{12}+u_{23})$ for $u\in U_3(\A)$, and similarly $\psi_v(u)$ for $u\in U_3(F_v)$. We use the matrices
\[
a_1(y):=\begin{pmatrix}y&0&0\\0&1&0\\0&0&1\end{pmatrix},\qquad u_{12}(x):=\begin{pmatrix}1&x&0\\0&1&0\\0&0&1\end{pmatrix},\qquad n(u,v):=\begin{pmatrix}1&0&u\\0&1&v\\0&0&1\end{pmatrix},
\]
and we write $\diag(g,1)$ for the image of $g\in\GL_2$ in $\GL_3$.

Let $\pi$ be a unitary cuspidal automorphic representation of $\GL_3(\A)$ with conductor $C(\pi)$ coprime to $\fd$, realized in the space of cusp forms, and let $\omega_\pi$ be its central character.

\begin{definition}[(The Whittaker function of an automorphic form on $\GL_3(\A)$) \cite{JPSS79a}, \cite{Cog04}]\label{def:whittaker}
For $\varphi\in\pi$ we define
\[
W_\varphi(g):=\int_{U_3(F)\backslash U_3(\A)}\varphi(ug)\,\overline{\psi(u)}\,du\qquad(g\in\GL_3(\A)),
\]
with the Haar measure of total mass one. Then $W_\varphi(ug)=\psi(u)W_\varphi(g)$ for $u\in U_3(\A)$. The space $\mathcal W(\pi,\psi)=\{W_\varphi:\varphi\in\pi\}$ is the Whittaker model of $\pi$, and for factorizable $\varphi$ we have $W_\varphi=\bigotimes_vW_v$ with $W_v\in\mathcal W(\pi_v,\psi_v)$, the local Whittaker models, by the uniqueness of local Whittaker models.
\end{definition}

Every $g\in\GL_2(F_v)$, $v\in\Sinf$, with $\det g>0$ if $v$ is real, can be written uniquely as
\[
g=\begin{pmatrix}y&x\\0&1\end{pmatrix}k\begin{pmatrix}z&0\\0&z\end{pmatrix},\qquad y,z>0,\ x\in F_v,\ k\in\SO_2(\R)\ (v\text{ real}),\ k\in\U(2)\ (v\text{ complex}),
\]
and every $g\in\GL_2(F_v)$, $v<\infty$, can be written as $g=\begin{pmatrix}y&x\\0&1\end{pmatrix}\begin{pmatrix}z&0\\0&z\end{pmatrix}k$ with $y,z\in F_v^\times$, $x\in F_v$ and $k\in\GL_2(\cO_v)$, where $|y|_v$, $|z|_v$ and $x\bmod y\cO_v$ are determined by $g$. Following \cite{Sch22}, we describe our local Whittaker functions by their values $W_v[\diag(g,1)]$ in these coordinates. By the Iwasawa decomposition $\GL_3(F_v)=U_3(F_v)A_3(F_v)K_v$, with the diagonal torus $A_3$ and the maximal compact subgroup $K_v$, a Whittaker function is determined by its values on $A_3(F_v)K_v$, and by the theorem of Jacquet and Kemarsky (Theorem~\ref{thm:kirillov}) at the archimedean places it can be prescribed on $\diag(\GL_2(F_v),1)$.

\subsection{The local Whittaker functions at the finite places}\label{sec:localfinite}

In this subsection $v$ is a finite place, $\varpi=\varpi_v$, and $\mathsf q:=\Nm\fp_v$. Let $K_v:=\GL_3(\cO_v)$ and, for $c\ge0$,
\[
K_1(\fp_v^c):=\{k\in K_v:\ (k_{31},k_{32},k_{33})\equiv(0,0,1)\bmod\fp_v^c\},
\]
so that $K_1(\fp_v^0)=K_v$. We write $s_\lambda$ for the Schur polynomials: for $\lambda=(\lambda_1\ge\lambda_2\ge\lambda_3)$ in $\Z^3$ and $x=(x_1,x_2,x_3)$,
\[
s_\lambda(x)=\frac{\det(x_i^{\lambda_j+3-j})_{i,j}}{\det(x_i^{3-j})_{i,j}},\qquad h_m(x):=s_{(m,0,0)}(x)=\sum_{i+j+k=m}x_1^ix_2^jx_3^k\quad(m\ge0),
\]
and similarly in two variables, with $h_m(x_1,x_2)=s_{(m,0)}(x_1,x_2)$. The generating function of the complete homogeneous polynomials is
\begin{equation}\label{eq:hgen}
\sum_{m\ge0}h_m(x)\,X^m=\prod_j\frac1{1-x_jX},
\end{equation}
which follows by multiplying the geometric series $\sum_k(x_jX)^k$.

\begin{theorem}[(The spherical Whittaker function) {\cite{Shi76}}, \cite{CS80}]\label{thm:shintani}
Let $\pi_v$ be an unramified generic irreducible representation of $\GL_3(F_v)$, $\pi_v\cong\mathrm{Ind}(\chi_1\otimes\chi_2\otimes\chi_3)$ with unramified characters $\chi_j$, and let $\alpha=(\alpha_1,\alpha_2,\alpha_3)$, $\alpha_j:=\chi_j(\varpi)$, be its Satake parameters, so that $L(s,\pi_v)=\prod_j(1-\alpha_j\mathsf q^{-s})^{-1}$. There is a unique right $K_v$-invariant $W_v^\circ\in\mathcal W(\pi_v,\psi_v^\circ)$ with $W_v^\circ(1)=1$, and for $\lambda\in\Z^3$
\[
W_v^\circ\big(\diag(\varpi^{\lambda_1},\varpi^{\lambda_2},\varpi^{\lambda_3})\big)=\begin{cases}\mathsf q^{-(\lambda_1-\lambda_3)}\,s_\lambda(\alpha)&\text{if }\lambda_1\ge\lambda_2\ge\lambda_3,\\0&\text{otherwise.}\end{cases}
\]
\end{theorem}

The factor $\mathsf q^{-(\lambda_1-\lambda_3)}$ is the value of $\delta^{1/2}$ at the element $\diag(\varpi^{\lambda_1},\varpi^{\lambda_2},\varpi^{\lambda_3})$, where $\delta$ is the modular character of the Borel subgroup, given by $\delta(\diag(t_1,t_2,t_3))=|t_1|_v^2|t_3|_v^{-2}$. In the coordinates of \cite{Sch22}, for $y=\varpi^mu$ and $z=\varpi^ju'$ with $u,u'\in\cO_v^\times$, $x\in F_v$ and $k\in\GL_2(\cO_v)$, we have
\[
\diag\Big(\begin{pmatrix}y&x\\0&1\end{pmatrix}\begin{pmatrix}z&0\\0&z\end{pmatrix}k,1\Big)=u_{12}(x)\,\diag(\varpi^{m+j},\varpi^j,1)\,\diag(uu',u',1)\,\diag(k,1),
\]
and the last two matrices lie in $K_v$. Hence
\begin{equation}\label{eq:Wsph}
W_v^\circ\left[\begin{pmatrix}\begin{pmatrix}y&x\\0&1\end{pmatrix}\begin{pmatrix}z&0\\0&z\end{pmatrix}k&0\\0&1\end{pmatrix}\right]=\psi_v^\circ(x)\,\mathsf q^{-(m+j)}\,s_{(m+j,j,0)}(\alpha)\,\mathbf 1_{m\ge0,\ j\ge0},
\end{equation}
and in particular, for $y\in\varpi^m\cO_v^\times$,
\begin{equation}\label{eq:Wsph-a1}
W_v^\circ\big(a_1(y)\big)=\mathsf q^{-m}\,h_m(\alpha)\,\mathbf 1_{m\ge0}.
\end{equation}

\begin{theorem}[(The new-vector) \cite{JPSS81}, \cite{Miy14}, \cite{Mat13}]\label{thm:newform}
Let $\pi_v$ be a generic irreducible unitary representation of $\GL_3(F_v)$ with conductor exponent $c=c(\pi_v)\ge1$, and write $L(s,\pi_v)=\prod_{i=1}^2(1-\beta_i\mathsf q^{-s})^{-1}$ with $\beta_i\in\C$, some of which may vanish. There is a unique $W_v^\circ\in\mathcal W(\pi_v,\psi_v^\circ)$ which is right invariant under $K_1(\fp_v^c)$ and satisfies $W_v^\circ(1)=1$, the new-vector, and for $\lambda_1,\lambda_2\in\Z$
\[
W_v^\circ\big(\diag(\varpi^{\lambda_1},\varpi^{\lambda_2},1)\big)=\begin{cases}\mathsf q^{-\lambda_1}\,s_{(\lambda_1,\lambda_2)}(\beta_1,\beta_2)&\text{if }\lambda_1\ge\lambda_2\ge0,\\0&\text{otherwise.}\end{cases}
\]
\end{theorem}

The existence and uniqueness of the new-vector is \cite{JPSS81}, and the formula is \cite{Miy14}; see also \cite{Mat13}, where the new-vector is characterized as the essential vector. Since $\diag(k,1)\in K_1(\fp_v^c)$ for $k\in\GL_2(\cO_v)$ and $\diag(uu',u',1)\in K_1(\fp_v^c)$ for $u,u'\in\cO_v^\times$, the computation above gives, with $y=\varpi^mu$, $z=\varpi^ju'$,
\begin{equation}\label{eq:Wnew}
W_v^\circ\left[\begin{pmatrix}\begin{pmatrix}y&x\\0&1\end{pmatrix}\begin{pmatrix}z&0\\0&z\end{pmatrix}k&0\\0&1\end{pmatrix}\right]=\psi_v^\circ(x)\,\mathsf q^{-(m+j)}\,s_{(m+j,j)}(\beta_1,\beta_2)\,\mathbf 1_{m\ge0,\ j\ge0},
\end{equation}
and in particular $W_v^\circ(a_1(y))=\mathsf q^{-m}h_m(\beta_1,\beta_2)\mathbf 1_{m\ge0}$ for $y\in\varpi^m\cO_v^\times$.

\begin{definition}[(The local vectors at the finite places)]\label{def:newform}
Let $v\ne\fq$ be a finite place. Let $W_v^\circ\in\mathcal W(\pi_v,\psi_v^\circ)$ be the spherical vector of Theorem~\ref{thm:shintani} if $v\nmid C(\pi)$ and the new-vector of Theorem~\ref{thm:newform} if $v\mid C(\pi)$, and put
\[
W_v(g):=W_v^\circ\big(\mathbf t_v\,g\,\mathbf t_v^{-1}\big),\qquad\mathbf t_v:=\diag(\varpi_v^{2d_v},\varpi_v^{d_v},1).
\]
At $v=\fq$ we let $W_\fq\in\mathcal W(\pi_\fq,\psi_\fq)$ be the spherical vector, so that $W_\fq=W_\fq^\circ$ since $\psi_\fq=\psi_\fq^\circ$. For an integral ideal $\fn$ we put
\[
a(1,\fn):=\Nm\fn\prod_{v<\infty}W_v\big(a_1(\varpi_v^{v(\fn)})\big),\qquad a(\fn,1):=\overline{a(1,\fn)}.
\]
\end{definition}

The numbers $a(1,\fn)$ are the Fourier--Whittaker coefficients of the vectors of this paper, in the notation $a(m_1,m_2)$ of \cite{Sch22} and \cite{Gol06}; since $W_v(1)=1$, they are normalized by $a(1,1)=1$. For $F=\Q$ and level one, $a(1,|n|)$ are the coefficients of the Fourier--Whittaker expansion \cite[(4)]{Sch22} of the first projection, and $a(n,1)=\overline{a(1,n)}$ are those of the dual form.

Since $\mathbf t_vu\mathbf t_v^{-1}$ has the entries $\varpi_v^{d_v}u_{12}$ and $\varpi_v^{d_v}u_{23}$ above the diagonal, and $\psi_v^\circ(\varpi_v^{d_v}x)=\psi_v(x)$, we have $W_v(ug)=\psi_v(u)W_v(g)$, so that $W_v\in\mathcal W(\pi_v,\psi_v)$; if $v\nmid\fd$, then $\mathbf t_v=1$, and if $v\mid\fd$, then $v\nmid C(\pi)$. The function $W_v$ is right invariant under $\mathbf t_v^{-1}K_1(\fp_v^{c(\pi_v)})\mathbf t_v$, which contains $a_1(\cO_v^\times)$ and $u_{12}(\fd_v^{-1})$, since $\mathbf t_vu_{12}(x)\mathbf t_v^{-1}=u_{12}(\varpi_v^{d_v}x)$. Since the diagonal matrices commute with $\mathbf t_v$, \eqref{eq:Wsph} and \eqref{eq:Wnew} give
\begin{equation}\label{eq:Wv}
W_v\left[\begin{pmatrix}\begin{pmatrix}y&x\\0&1\end{pmatrix}\begin{pmatrix}z&0\\0&z\end{pmatrix}&0\\0&1\end{pmatrix}\right]=\psi_v(x)\,\mathsf q^{-(m+j)}\,s_{(m+j,j,0)}(\alpha_v)\,\mathbf 1_{m\ge0,\ j\ge0}\qquad(v\nmid C(\pi)),
\end{equation}
for $y\in\varpi^m\cO_v^\times$ and $z\in\varpi^j\cO_v^\times$, with $s_{(m+j,j)}(\beta_{v,1},\beta_{v,2})$ in place of $s_{(m+j,j,0)}(\alpha_v)$ if $v\mid C(\pi)$. In particular $W_v(a_1(y))=W_v^\circ(a_1(y))$ vanishes unless $y\in\cO_v$, and $W_v(a_1(\varpi^m))=\mathsf q^{-m}a(1,\fp_v^m)$ with $a(1,\fp_v^m)=h_m(\alpha_v)$ or $h_m(\beta_{v,1},\beta_{v,2})$.

\begin{remark}[(The places dividing the different)]\label{rem:different}
At the places $v\mid\fd$ the vector of \cite[Remark 2.2]{Ber26} is the left translate $W_v^\circ(\mathbf t_vg)$, whose zeta integrals along $\mathbf t_v^{-1}a_1(y)$ are the local $L$-factors. Our $W_v$ is its right translate by $\mathbf t_v^{-1}$, for which the same holds along $a_1(y)$. Thus the values of our vector along $a_1(y)$ are the values of the vector of \cite{Ber26} along $\mathbf t_v^{-1}a_1(y)$, which is the form in which the Voronoi summation formula is stated in \cite[Corollary 6.2]{Ber26}.
\end{remark}

At the place $\fq$ the test vector is the average of the right translates of $W_\fq$ by $u_{12}(-u/\alpha)$ against the character, as in \cite[Lemmas 3.3.2 and 3.3.3]{MV10} and \cite[\S8]{Ber26}.

\begin{definition}[(The local zeta integral at $\fq$ and the twisted vector at $\fq$)]\label{def:Zq}
Let $\omega$ be as in Lemma~\ref{lem:hecke}~(ii), of conductor $\fq$. For $n\in F_\fq$ we put
\[
Z_\fq(\omega,n):=\int_{\cO_\fq}\omega_\fq(u)\,\bpsi_\fq\Big(\frac{nu}{\alpha}\Big)du,\qquad Z_\fq(\omega):=Z_\fq(\omega,1),
\]
and
\[
W_\fq^\omega(g):=\int_{\cO_\fq}\omega_\fq(u)\,W_\fq\Big(g\,u_{12}\Big(-\frac u\alpha\Big)\Big)du\qquad(g\in\GL_3(F_\fq)).
\]
\end{definition}

\begin{lemma}[(The Gauss sum)]\label{lem:gauss}
Let $\omega$ be as in Definition~\ref{def:Zq}. Then the following hold.
\begin{enumerate}
\item[(i)] For $n\in\cO_\fq^\times$ we have $Z_\fq(\omega,n)=\bom_\fq(n)Z_\fq(\omega)$, and for $n\in F_\fq\smallsetminus\cO_\fq^\times$ we have $Z_\fq(\omega,n)=0$.
\item[(ii)] $Z_\fq(\omega)=\tau(\omega_\fq)/Q$; in particular $|Z_\fq(\omega)|=Q^{-1/2}$.
\item[(iii)] For $n\in\cO_\fq$ we have
\[
Z_\fq(\omega,n)=\int_{\cO_\fq}\bom_\fq(x)\,\bpsi_\fq(n\bar x/\alpha)\,dx=Q^{-1}\sum_{x\in(\OF/\fq)^\times}\bom_\fq(x)\,\bpsi_\fq(n\bar x/\alpha).
\]
\item[(iv)] $W_\fq^\omega\in\mathcal W(\pi_\fq,\psi_\fq)$, and for $y\in F_\fq^\times$, $x\in F_\fq$ and $z\in\cO_\fq^\times$
\[
W_\fq^\omega\left[\begin{pmatrix}\begin{pmatrix}y&x\\0&1\end{pmatrix}\begin{pmatrix}z&0\\0&z\end{pmatrix}&0\\0&1\end{pmatrix}\right]=\psi_\fq(x)\,Z_\fq(\omega,y)\,W_\fq\big(a_1(y)\big)=\psi_\fq(x)\,\frac{\tau(\omega_\fq)}Q\,\bom_\fq(y)\,\mathbf 1_{\cO_\fq^\times}(y).
\]
\end{enumerate}
\end{lemma}

\begin{proof}
Let $n\in F_\fq$, and decompose $\cO_\fq$ into the cosets $u_0+\fq\cO_\fq$, each of measure $Q^{-1}$; on each coset $\omega_\fq(u)=\omega_\fq(u_0)$, since $\omega_\fq$ is trivial on $1+\fq\cO_\fq$ and vanishes on $\fq\cO_\fq$. Hence
\[
Z_\fq(\omega,n)=\sum_{u_0\in\OF/\fq}\omega_\fq(u_0)\,\bpsi_\fq\Big(\frac{nu_0}\alpha\Big)\int_{\fq\cO_\fq}\bpsi_\fq\Big(\frac{nt}\alpha\Big)dt.
\]
If $v_\fq(n)<0$, then $t\mapsto\bpsi_\fq(nt/\alpha)$ is a nontrivial character of $\fq\cO_\fq$, since $n\fq\cO_\fq/\alpha=n\cO_\fq\not\subset\cO_\fq$, and the inner integral vanishes. If $v_\fq(n)\ge0$, the inner integral is $Q^{-1}$, and $Z_\fq(\omega,n)=Q^{-1}\sum_{u_0}\omega_\fq(u_0)\bpsi_\fq(nu_0/\alpha)$. If $v_\fq(n)\ge1$, then $\bpsi_\fq(nu_0/\alpha)=1$, and the sum vanishes, since $\omega_\fq$ is nontrivial on $(\OF/\fq)^\times$. If $n\in\cO_\fq^\times$, the substitution $u_0\mapsto\bar nu_0$ gives $Z_\fq(\omega,n)=\bom_\fq(n)Q^{-1}\tau(\omega_\fq)$. This proves (i) and (ii); $|\tau(\omega_\fq)|=Q^{1/2}$ is the classical evaluation of the absolute value of a Gauss sum of a nontrivial multiplicative character of the finite field $\OF/\fq$ against a nontrivial additive character. (iii) For $n\in\cO_\fq^\times$ both sides equal $\bom_\fq(n)Z_\fq(\omega)$, by the substitution $x\mapsto\bar x$ on $(\OF/\fq)^\times$ and (i); for $n\in\fq\cO_\fq$ both sides vanish. (iv) The function $W^\omega_\fq$ is an integral of right translates of $W_\fq$, hence lies in $\mathcal W(\pi_\fq,\psi_\fq)$. As in the computation before \eqref{eq:Wsph},
\[
\diag\Big(\left(\begin{smallmatrix}y&x\\0&1\end{smallmatrix}\right)\left(\begin{smallmatrix}z&0\\0&z\end{smallmatrix}\right),1\Big)\,u_{12}\Big(-\frac u\alpha\Big)=u_{12}\Big(x-\frac{yu}\alpha\Big)\,a_1(y)\,\diag(z,z,1),
\]
and $\diag(z,z,1)\in K_\fq$ for $z\in\cO_\fq^\times$. Hence the left-hand side of (iv) is
\[
\psi_\fq(x)\int_{\cO_\fq}\omega_\fq(u)\,\bpsi_\fq(yu/\alpha)\,du\;W_\fq\big(a_1(y)\big)=\psi_\fq(x)\,Z_\fq(\omega,y)\,W_\fq\big(a_1(y)\big),
\]
and (i), (ii) and $W_\fq(a_1(y))=1$ for $y\in\cO_\fq^\times$ give the second expression.
\end{proof}

We can now compute all local zeta integrals at the finite places.

\begin{lemma}[(The local zeta integrals at the finite places)]\label{lem:localfinite}
For a finite place $v$, a function $W\in\mathcal W(\pi_v,\psi_v)$ and a character $\eta$ of $F_v^\times$ put
\[
Z_v(W,\eta,s):=\int_{F_v^\times}W\big(a_1(y)\big)\eta(y)|y|_v^{s-1}\dx y.
\]
\begin{enumerate}
\item[(i)] If $v\ne\fq$ and $\eta$ is unramified, then $Z_v(W_v,\eta,s)=L(s,\pi_v\otimes\eta)$ for $\mathrm{Re}(s)>\frac12$.
\item[(ii)] For $\omega$ of conductor $\fq$ we have $Z_\fq(W_\fq^\omega,\omega_\fq,s)=Z_\fq(\omega)=\tau(\omega_\fq)/Q$ for all $s\in\C$, while $L(s,\pi_\fq\otimes\omega_\fq)=1$.
\item[(iii)] If $\fq$ divides $C(\pi)$, if $W_\fq$ is the new-vector of $\pi_\fq$ and $W_\fq^\omega$ is defined as in Definition~\ref{def:Zq}, then still $Z_\fq(W_\fq^\omega,\omega_\fq,s)=Z_\fq(\omega)$ for all $s$, while $L(s,\pi_\fq\otimes\omega_\fq)=\prod_{i\le3}(1-\beta'_iQ^{-s})^{-1}$ with $|\beta_i'|<Q^{1/2}$ may be nontrivial.
\end{enumerate}
\end{lemma}

\begin{proof}
(i) We decompose $F_v^\times=\bigsqcup_{m\in\Z}\varpi^m\cO_v^\times$. Since $W_v$ is right invariant under $a_1(\cO_v^\times)$ and $\eta$ is unramified, the integrand is constant on each shell, which has measure one. By \eqref{eq:Wsph-a1}, or its analogue for the new-vector,
\[
Z_v(W_v,\eta,s)=\sum_{m\ge0}\mathsf q^{-m}h_m(\gamma)\,\eta(\varpi)^m\,\mathsf q^{-m(s-1)}=\sum_{m\ge0}h_m(\gamma)\big(\eta(\varpi)\mathsf q^{-s}\big)^m=\prod_j\frac1{1-\gamma_j\eta(\varpi)\mathsf q^{-s}},
\]
by \eqref{eq:hgen}, with $\gamma=\alpha_v$ or $\gamma=(\beta_{v,1},\beta_{v,2})$. The right-hand side is $L(s,\pi_v\otimes\eta)$, since the twist by the unramified character $\eta$ multiplies the parameters by $\eta(\varpi)$. The series converges absolutely for $\mathrm{Re}(s)>\frac12$, since $|\gamma_j|<\mathsf q^{1/2}$ by \cite{JS81}.

(ii) By Lemma~\ref{lem:gauss}~(iv), $W_\fq^\omega(a_1(y))\omega_\fq(y)=Z_\fq(\omega)\bom_\fq(y)\omega_\fq(y)=Z_\fq(\omega)$ for $y\in\cO_\fq^\times$, and $W_\fq^\omega(a_1(y))=0$ otherwise. Since $\mathrm{vol}(\cO_\fq^\times)=1$ and $|y|_\fq=1$ there, the integral is $Z_\fq(\omega)$. Since $\pi_\fq$ is an unramified principal series $\mathrm{Ind}(\chi_1\otimes\chi_2\otimes\chi_3)$ and $\omega_\fq$ is ramified, $\pi_\fq\otimes\omega_\fq=\mathrm{Ind}(\chi_1\omega_\fq\otimes\chi_2\omega_\fq\otimes\chi_3\omega_\fq)$ with ramified characters $\chi_j\omega_\fq$, whose $L$-factors are one.

(iii) Lemma~\ref{lem:gauss}~(i) still shows that $W^\omega_\fq(a_1(y))=Z_\fq(\omega,y)W_\fq(a_1(y))$ vanishes unless $y\in\cO_\fq^\times$, and for $y\in\cO_\fq^\times$ we have $W_\fq(a_1(y))=W_\fq(1)=1$, since $a_1(\cO_\fq^\times)\subset K_1(\fq^{c(\pi_\fq)})$. The computation of (ii) applies. The local $L$-factor of $\pi_\fq\otimes\omega_\fq$ is the inverse of a polynomial in $Q^{-s}$ of degree at most three, with roots bounded by \cite{JS81}.
\end{proof}

By Lemma~\ref{lem:localfinite}~(i) with $\eta=1$, $L(s,\pi):=\sum_\fn a(1,\fn)\Nm\fn^{-s}=\prod_{v<\infty}L(s,\pi_v)$ is the finite part of the standard $L$-function of $\pi$, and $a(1,\fp_v^m)=h_m(\alpha_v)$ are the Hecke eigenvalues. For $\omega$ of conductor $\fq$ and $\fq\nmid C(\pi)$,
\[
L(s,\pi\otimes\omega)=\sum_{\fn}a(1,\fn)\omega(\fn)\Nm\fn^{-s}=\prod_{v<\infty}L(s,\pi_v\otimes\omega_v),
\]
where at $v=\fq$ the local factor is $1$. Since $\pi$ is unitary, $\tpi\cong\bar\pi$, and the Dirichlet coefficients of $L(s,\tpi)$ are $a(\fn,1)=\overline{a(1,\fn)}$. For $y\in\A_\fin^\times$ with ideal $\fn$ we have
\begin{equation}\label{eq:Wfin}
W_\fin\big(a_1(y)\big)=\frac{a(1,\fn)}{\Nm\fn}\quad\text{if $\fn$ is integral},\qquad W_\fin\big(a_1(y)\big)=0\quad\text{otherwise},
\end{equation}
where $W_\fin:=\bigotimes_{v<\infty}W_v$, by \eqref{eq:Wv} and the invariance under $a_1(\widehat\cO^\times)$.

\subsection{The first projection and its additive twists}

\begin{definition}[(The first projection of $\varphi$) {\cite[(10)--(11)]{Ber26}}]\label{def:firstproj}
For $\varphi\in\pi$ we define
\[
\varphi_1(g):=\int_{F\backslash\A}\int_{F\backslash\A}\varphi\big(n(u,v)\,g\big)\,\overline{\psi(v)}\,du\,dv\qquad(g\in\GL_3(\A)).
\]
\end{definition}

In the notation of \cite{Ber26}, $\varphi_1(g)=|\det g|^{1/2}\,\mathbb P\varphi(g)$.

\begin{lemma}[(The Fourier--Whittaker expansion and additive twists of the first projection)]\label{lem:addtwist}
For $g\in\GL_3(\A)$, $x\in\A$, $\gamma\in F^\times$ and $x_0\in F$ we have
\begin{equation}\label{eq:FW}
\varphi_1\big(u_{12}(x)g\big)=\sum_{\delta\in F^\times}\psi(\delta x)\,W_\varphi\big(a_1(\delta)g\big),\qquad\varphi_1\big(a_1(\gamma)u_{12}(x_0)g\big)=\varphi_1(g),
\end{equation}
and for $y\in\A^\times$ and $z\in\A$
\begin{equation}\label{eq:addtwist}
\varphi_1\big(a_1(y)u_{12}(z)\big)=\sum_{\delta\in F^\times}\psi(\delta yz)\,W_\varphi\big(a_1(\delta y)\big).
\end{equation}
\end{lemma}

\begin{proof}
For $\gamma\in F^\times$ we have $a_1(\gamma)^{-1}n(u,v)a_1(\gamma)=n(\gamma^{-1}u,v)$, and the substitution $u\mapsto\gamma u$ preserves the measure of $F\backslash\A$; together with the left invariance of $\varphi$ under $a_1(\gamma)\in\GL_3(F)$ this gives $\varphi_1(a_1(\gamma)h)=\varphi_1(h)$. Since $n(u,v)u_{12}(x)=\left(\begin{smallmatrix}1&x&u\\0&1&v\\0&0&1\end{smallmatrix}\right)$, the function $x\mapsto\varphi_1(u_{12}(x)g)$ is invariant under $F$, and its Fourier coefficients are
\[
\int_{F\backslash\A}\varphi_1\big(u_{12}(x)g\big)\overline{\psi(\delta x)}\,dx=\int_{F\backslash\A}\varphi_1\big(u_{12}(\delta x)a_1(\delta)g\big)\overline{\psi(\delta x)}\,dx=W_\varphi\big(a_1(\delta)g\big)\qquad(\delta\in F^\times),
\]
by $\varphi_1(a_1(\delta)h)=\varphi_1(h)$, $a_1(\delta)u_{12}(x)=u_{12}(\delta x)a_1(\delta)$ and Definition~\ref{def:whittaker}. The coefficient for $\delta=0$ is the integral of $\varphi$ over $\left(\begin{smallmatrix}1&x&u'\\0&1&0\\0&0&1\end{smallmatrix}\right)$, $x,u'\in F\backslash\A$, against the translate by $n(0,v)$, integrated over $v$; it vanishes, since it is a constant term of the cusp form $\varphi$ along the unipotent radical of the parabolic subgroup of type $(1,2)$. Since $\varphi_1$ is smooth, its Fourier series converges absolutely, which gives the first identity of \eqref{eq:FW}. The second follows from $\varphi_1(a_1(\gamma)h)=\varphi_1(h)$ and $\psi(\delta x_0)=1$. Finally \eqref{eq:addtwist} follows from \eqref{eq:FW} with $g=a_1(y)$ and $x=yz$, since $u_{12}(yz)a_1(y)=a_1(y)u_{12}(z)$.
\end{proof}

\subsection{The twisted first projection}

From now on $\varphi\in\pi$ is a vector whose Whittaker function is factorizable, $W_\varphi=W_\infty\otimes\bigotimes_{v<\infty}W_v$, with the local vectors $W_v$ of Definition~\ref{def:newform} at the finite places and with $W_\infty(a_1(\cdot))\in C_c^\infty(F_\infty^\times)$. In particular $W_\varphi$ is right invariant under $u_{12}([\cO_\fq]_\fq)$ and under $a_1(\widehat\cO^\times)$.

\begin{definition}[(The twisted first projection)]\label{def:twistproj}
Let $\omega$ have conductor $\fq$. We define
\[
\varphi_1^\omega(g):=\int_{\cO_\fq}\omega_\fq(u)\,\varphi_1\Big(g\,u_{12}\Big(\Big[-\frac u\alpha\Big]_\fq\Big)\Big)du\qquad(g\in\GL_3(\A)).
\]
\end{definition}

The integrand depends only on $u\bmod\fq$, so that
\[
\varphi_1^\omega(g)=Q^{-1}\sum_{u\in\OF/\fq}\omega_\fq(u)\,\varphi_1\big(g\,u_{12}([-u/\alpha]_\fq)\big).
\]
Since the first projection commutes with right translations, $\varphi_1^\omega$ is the first projection of the vector $\int_{\cO_\fq}\omega_\fq(u)\pi(u_{12}([-u/\alpha]_\fq))\varphi\,du$, whose Whittaker function is $W_\infty\otimes W_\fq^\omega\otimes\bigotimes_{v\ne\fq}W_v$ by Definition~\ref{def:Zq}.

\begin{lemma}[(Expansion of the twisted first projection)]\label{lem:twistexp}
For $y\in\A^\times$ we have
\begin{equation}\label{eq:twistexp}
\varphi_1^\omega\big(a_1(y)\big)=\sum_{\gamma\in F^\times}Z_\fq(\omega,\gamma y_\fq)\,W_\varphi\big(a_1(\gamma y)\big),
\end{equation}
and $\varphi_1^\omega(a_1(\gamma)g)=\varphi_1^\omega(g)$ for $\gamma\in F^\times$.
\end{lemma}

\begin{proof}
Insert \eqref{eq:addtwist} with $z=[-u/\alpha]_\fq$ into Definition~\ref{def:twistproj} and interchange the integral over $u$ with the sum over $\gamma$, which converges absolutely; here
\[
\psi\big(\gamma y[-u/\alpha]_\fq\big)=\psi_\fq(-\gamma y_\fq u/\alpha)=\bpsi_\fq(\gamma y_\fq u/\alpha).
\]
The second claim follows from \eqref{eq:FW}.
\end{proof}

\subsection{The global and the local zeta integrals}

\begin{definition}[(The global and local zeta integrals) {\cite[Definitions 7 and 8]{Sch22}}]\label{def:zeta}
For $s\in\C$ we define
\begin{gather*}
Z(\varphi,\omega,s):=\int_{F^\times\backslash\A^\times}\varphi_1^\omega\big(a_1(y)\big)\omega(y)|y|^{s-1}\dx y,\\
Z_\infty(W_\infty,\omega_\infty,s):=\int_{F_\infty^\times}W_\infty\big(a_1(y)\big)\omega_\infty(y)|y|_\infty^{s-1}\dx y.
\end{gather*}
\end{definition}

\begin{theorem}[(The relation between the global and the local zeta integrals) {\cite[\S5 and Lemma 8.1]{Ber26}}, {\cite[Theorem 10]{Sch22}}]\label{thm:unfold}
We have
\[
Z(\varphi,\omega,s)=Z_\fq(\omega)\,L(s,\pi\otimes\omega)\,Z_\infty(W_\infty,\omega_\infty,s)
\]
in the region of absolute convergence of the right-hand side.
\end{theorem}

\begin{proof}
By Lemma~\ref{lem:twistexp} the integrand is invariant under $F^\times$, and unfolding gives
\[
Z(\varphi,\omega,s)=\int_{\A^\times}Z_\fq(\omega,y_\fq)\,W_\varphi\big(a_1(y)\big)\omega(y)|y|^{s-1}\dx y=\prod_vZ_v,
\]
with the local integrals $Z_v=Z_v(W_v,\omega_v,s)$ for $v\ne\fq$ and $Z_\fq=Z_\fq(W_\fq^\omega,\omega_\fq,s)$, since $Z_\fq(\omega,y_\fq)W_\fq(a_1(y_\fq))=W_\fq^\omega(a_1(y_\fq))$. Lemma~\ref{lem:localfinite} evaluates the finite local integrals.
\end{proof}

\begin{remark}\label{rem:Bertaperiod}
The period $Z(\varphi,\omega,s)$ is, up to the factor $1-Q^{-1}$, the period of the translate $\varphi':=\pi(u_{12}([-\alpha^{-1}]_\fq))\varphi$, which is, up to the sign convention for the additive character, the translate considered in \cite[\S5 and Lemma 8.1]{Ber26}: the average over $u\in\cO_\fq^\times$ in Definition~\ref{def:twistproj} is part of the integration over the idele class group, since
\[
a_1(\iota_\fq(u))\,u_{12}([-\alpha^{-1}]_\fq)\,a_1(\iota_\fq(u))^{-1}=u_{12}([-u/\alpha]_\fq)
\]
and $\varphi$ is right invariant under $a_1(\iota_\fq(\cO_\fq^\times))$. Accordingly,
\[
Z_\fq(\omega)=(1-Q^{-1})\,Z_\fq\big(W_\fq(\cdot\,u_{12}(-\alpha^{-1})),\omega_\fq,s\big)
\]
is, up to the factor $1-Q^{-1}$, the local zeta integral of the spherical vector translated by $u_{12}(-\alpha^{-1})$; compare \cite[Lemmas 3.3.2 and 3.3.3]{MV10}.
\end{remark}

\subsection{The functional equation}

For the archimedean places we use $\Gamma_\R(s):=\pi^{-s/2}\Gamma(\frac s2)$ and $\Gamma_\C(s):=2(2\pi)^{-s}\Gamma(s)$. Let $L_\infty(s,\pi_\infty\otimes\omega_\infty)=\prod_{v\in\Sinf}L(s,\pi_v\otimes\omega_v)$ be the archimedean $L$-factor. At a complex place $\pi_v$ is a principal series $\boxplus_j\eta_{v,d_j}|\cdot|_v^{\mu_j}$ with $|\mathrm{Re}(\mu_j)|<\frac12$ \cite{JS81}, and $L(s,\pi_v\otimes\eta_{v,k})=\prod_j\Gamma_\C(s+\mu_j+|d_j+k|/2)$. At a real place $L(s,\pi_v\otimes\eta_{v,k})$ is a product of $\Gamma_\R$ and $\Gamma_\C$ factors of total degree three, whose parameters have real part in $(-\frac12,\frac12)$ \cite{JS81}. Twisting by $|\cdot|_v^{iT_v}$ shifts all parameters by $iT_v$.

\begin{theorem}[(The functional equation) \cite{GJ72}, \cite{JPSS83}, \cite{Cog04}, {\cite[Chapter 5]{IK04}}]\label{thm:FE}
Let $\omega$ be a unitary Hecke character of conductor $\fq$, $\fq\nmid C(\pi)\fd$, and put $\cC:=|D_F|^3\Nm C(\pi)$. Then $\Lambda(s,\pi\otimes\omega):=L_\infty(s,\pi_\infty\otimes\omega_\infty)L(s,\pi\otimes\omega)$ continues to an entire function and satisfies
\[
\Lambda(s,\pi\otimes\omega)=\eps(\pi\otimes\omega)\,(\cC Q^3)^{1/2-s}\,\Lambda(1-s,\tpi\otimes\bom),\qquad|\eps(\pi\otimes\omega)|=1.
\]
Consequently $L(s,\pi\otimes\omega)=\eps(\pi\otimes\omega)(\cC Q^3)^{1/2-s}\gamma_\infty(s)L(1-s,\tpi\otimes\bom)$ with
\[
\gamma_\infty(s):=\frac{L_\infty(1-s,\tpi_\infty\otimes\bom_\infty)}{L_\infty(s,\pi_\infty\otimes\omega_\infty)}.
\]
The function $\gamma_\infty(\frac12+s)$ is holomorphic in $\mathrm{Re}(s)\le0$, $|\gamma_\infty(\frac12+it)|=1$ for $t\in\R$, and for every fixed $\sigma\le0$
\begin{equation}\label{eq:gammabound}
\gamma_\infty(\tfrac12+\sigma+it)\ll_\sigma\big(C_\pi\,\cX(\omega)(1+|t|)^d\big)^{3|\sigma|},
\end{equation}
with $C_\pi$ depending only on $\pi_\infty$, uniformly in $\omega_\infty$. Moreover, the convexity bound
\begin{equation}\label{eq:convexity}
L(\tfrac12+s,\pi\otimes\omega)\ll\big(Q\cX(\omega)(1+|s|)^d\big)^{3(1/2-\mathrm{Re}(s))/2+\eps},\qquad|\mathrm{Re}(s)|\le\tfrac12,
\end{equation}
holds, and the analytic conductor of $\pi\otimes\omega$ at $\frac12$ is $\asymp_{F,\pi}C(\omega)^3$.
\end{theorem}

\begin{proof}
The functional equation is that of the standard $L$-function of $\pi\otimes\omega$ \cite{GJ72}, \cite{JPSS83}, \cite{Cog04}. Its conductor is the product of the local conductors: at $\fq$ the conductor exponent of $\pi_\fq\otimes\omega_\fq=\mathrm{Ind}(\chi_1\omega_\fq\otimes\chi_2\omega_\fq\otimes\chi_3\omega_\fq)$ is $3$, at the places $v\mid C(\pi)$ it is $c(\pi_v)$, since $\omega_v$ is unramified there, and the places $v\mid\fd$ contribute $\Nm(\fd_v)^3$ through the conductor $\fd_v^{-1}$ of $\psi_v$. Since $\tpi_v\otimes\bom_v$ has the complex conjugate parameters of $\pi_v\otimes\omega_v$, we have $L_\infty(\frac12-it,\tpi_\infty\otimes\bom_\infty)=\overline{L_\infty(\frac12+it,\pi_\infty\otimes\omega_\infty)}$, which gives $|\gamma_\infty(\frac12+it)|=1$. The poles of the numerator of $\gamma_\infty(\frac12+s)$ lie in $\mathrm{Re}(s)\ge\frac12-\max|\mathrm{Re}(\mu)|>0$, and $1/L_\infty$ is entire. For \eqref{eq:gammabound} we apply Stirling's formula to each factor: for a factor $\Gamma_\R(s+\mu)$ the quotient $\Gamma_\R(\frac12-\sigma-it+\bar\mu)/\Gamma_\R(\frac12+\sigma+it+\mu)$ is $\ll_\sigma(1+|t+\mathrm{Im}\,\mu|)^{-\sigma}$, and similarly for $\Gamma_\C$ with exponent $-2\sigma$. The imaginary parts of the parameters of $\pi_v\otimes\omega_v$ are those of $\pi_v\otimes\eta_v$ shifted by $T_v$, and at a complex place the parameters $\mu_j+|d_j+m_v|/2$ grow linearly in $|m_v|$. Peetre's inequality $(1+|t+\tau|)\le(1+|t|)(1+|\tau|)$ gives \eqref{eq:gammabound}, with total degree $3d$. The convexity bound follows from the functional equation, \eqref{eq:gammabound} and the Phragm\'en--Lindel\"of principle, and the analytic conductor is $\cC Q^3\prod_vX_v^{3n_v}\asymp C(\omega)^3$.
\end{proof}

\subsection{The Kirillov model}

\begin{theorem}[(Substructure of the Kirillov model) \cite{Jac10}, \cite{Kem15}]\label{thm:kirillov}
Let $v\in\Sinf$, let $U_2(F_v)$ be the upper triangular unipotent subgroup of $\GL_2(F_v)$ and $\theta_v\left(\begin{smallmatrix}1&x\\0&1\end{smallmatrix}\right):=\psi_v(x)$. For every $\Xi\in C_c^\infty(\theta_v,\GL_2(F_v))$, that is, every smooth function on $\GL_2(F_v)$ which is compactly supported modulo $U_2(F_v)$ and satisfies $\Xi(ug)=\theta_v(u)\Xi(g)$, there is a unique $W\in\mathcal W(\pi_v,\psi_v)$ such that $W(\diag(g,1))=\Xi(g)$ for all $g\in\GL_2(F_v)$.
\end{theorem}

\section{The geometric approximate functional equation}\label{sec:gafe}

In this section $\omega$ is a unitary Hecke character of conductor $\fq$, with archimedean parameters as in Lemma~\ref{lem:hecke}, and we put
\[
\cX:=\cX(\omega),\quad\cQ:=Q\cX,\quad H:=\cQ^{3/2},\quad H_v:=H^{n_v/d}\ \ (v\in\Sinf),\quad\hw:=\prod_{v\in\Sinf}H_v^{iT_v},
\]
so that $\prod_vH_v=H$ and $|\hw|=1$. We construct the archimedean component of the test vector, the \emph{twisted vector}, for which
\[
\big|Z_\fq(\omega)\,Z_\infty(W_\infty,\omega_\infty,\tfrac12+s)\big|=c_\infty\,Q^{-1/2}\,H^{\mathrm{Re}(s)}\,|\Ut_\infty(s)|\qquad(s\in\C)
\]
with a fixed even entire function $\Ut_\infty$, independent of $\omega$, and we prove the geometric approximate functional equation and the exact reflection formula
\[
L(\tfrac12,\pi\otimes\omega)\ll Q^{1/2}\log\cQ\sum_{f\in\{h_1,h_2,h_3\}}\ \sup_{\cQ^{-\eps}/2\le Y\le2\cQ^\kappa}|S_f(Y)|+\cQ^{3/4-\kappa/2+\eps}
\]
in terms of smoothed sums $S_f(Y)$ of length $N=H/Y$ (Theorem~\ref{thm:reflect}). Unfolded, the reflection formula is an exact approximate functional equation for $L(\frac12,\pi\otimes\omega)$, whose weights are the archimedean local integrals of the twisted vector (Proposition~\ref{prop:exactAFE}). For $\omega=\chi$ of finite order the archimedean twist is trivial on $\Rp$, $\cX=1$, and the twisted vector is a fixed bump at the height $Q^{3/2}$.

\subsection{Choice of the suitable Whittaker function}\label{sec:choice}

We fix once and for all an even, nonnegative and nonzero function $u_0\in C_c^\infty(\R)$ with support in $[-\log2,\log2]$, and we put $U(z):=u_0(\log z)$ and $V_0(z):=z^{1/2}U(z)$ for $z>0$. Then $U,V_0\in C_c^\infty([\frac12,2])$, $V_0\ge0$ and $U(1/z)=U(z)$. Let $V_1\in C_c^\infty(\Rp)$ be another fixed function with $V_1(1)=1$.

\begin{definition}[(The twisted archimedean Whittaker function)]\label{def:twistedvector}
Let $v\in\Sinf$. For $g=\left(\begin{smallmatrix}y&x\\0&1\end{smallmatrix}\right)k\left(\begin{smallmatrix}z&0\\0&z\end{smallmatrix}\right)\in\GL_2(F_v)$ with $y,z>0$, $x\in F_v$ and $k\in\SO_2(\R)$ (resp.\ $k\in\U(2)$) we put
\[
\Xi_v^\omega(g):=H_v^{1/2}\,V_0\Big(\frac{|y|_v}{H_v}\Big)\Big(\frac{|y|_v}{H_v}\Big)^{-iT_v}V_1(z)\,\psi_v(x)\times\begin{cases}1&v\text{ real},\\\det(k)^{-m_v}&v\text{ complex},\end{cases}
\]
and $\Xi_v^\omega(g):=0$ if $v$ is real and $\det g<0$.
\end{definition}

Since $k\mapsto\det(k)^{-m_v}$ is a smooth character of $\U(2)$ and the Iwasawa decomposition is unique, $\Xi_v^\omega$ is a smooth function on $\GL_2(F_v)$, compactly supported modulo $U_2(F_v)$, and $\Xi^\omega_v(ug)=\theta_v(u)\Xi_v^\omega(g)$. Theorem~\ref{thm:kirillov} gives a unique $W^\omega_v\in\mathcal W(\pi_v,\psi_v)$ with
\begin{equation}\label{eq:twistedvector-schumacher}
W_v^\omega\left[\begin{pmatrix}\begin{pmatrix}y&x\\0&1\end{pmatrix}k\begin{pmatrix}z&0\\0&z\end{pmatrix}&0\\0&1\end{pmatrix}\right]=H_v^{1/2}\,V_0\Big(\frac{|y|_v}{H_v}\Big)\Big(\frac{|y|_v}{H_v}\Big)^{-iT_v}V_1(z)\,\psi_v(x)\,\det(k)^{-m_v},
\end{equation}
where $\det(k)^{-m_v}:=1$ at a real place. For a complex place and $y=\rho e^{i\theta}\in F_v^\times$ we have $\diag(y,1)=\diag(\rho,1)\,\diag(e^{i\theta},1)$ with $\diag(e^{i\theta},1)\in\U(2)$ of determinant $e^{i\theta}$, and $|\rho|_v=|y|_v$. Hence, since $V_1(1)=1$,
\begin{equation}\label{eq:testvector-v}
W_v^\omega\big(a_1(y)\big)=H_v^{1/2}\,V_0\Big(\frac{|y|_v}{H_v}\Big)\Big(\frac{|y|_v}{H_v}\Big)^{-iT_v}\eta_v(y)^{-1}\qquad(y\in F_v^\times,\ y>0\text{ if $v$ is real}),
\end{equation}
and $W_v^\omega(a_1(y))=0$ if $v$ is real and $y<0$. We put $W_\infty:=\bigotimes_{v\in\Sinf}W_v^\omega$, and we let $\varphi\in\pi$ be the vector with $W_\varphi=W_\infty\otimes\bigotimes_{v<\infty}W_v$, with the local vectors of Definition~\ref{def:newform} at the finite places. In this section $\varphi$ denotes this vector and $\varphi_1^\omega$ its twisted first projection. Since $\eta_v(y)^{-1}\eta_v(y)=1$ and $(|y|_v/H_v)^{-iT_v}|y|_v^{iT_v}=H_v^{iT_v}$, \eqref{eq:testvector-v} gives, for $y\in F_\infty^\times$ with $y_v>0$ at the real places,
\begin{equation}\label{eq:testvector}
\omega_\infty(y)\,W_\infty\big(a_1(y)\big)=\hw\,H^{1/2}\prod_{v\in\Sinf}V_0\Big(\frac{|y_v|_v}{H_v}\Big)=\hw\,|y|_\infty^{1/2}\prod_{v\in\Sinf}U\Big(\frac{|y_v|_v}{H_v}\Big),
\end{equation}
and $W_\infty(a_1(y))=0$ for all other $y\in F_\infty^\times$. The archimedean twist of $\omega$ is thus cancelled place by place.

Put $c_\infty:=(2\pi)^{r_2}$, and let $U_\infty:=U*\dots*U$ be the multiplicative convolution of $|\Sinf|$ copies of $U$, where $(f*g)(z):=\int_{\Rp}f(z/w)g(w)\dx w$. Then $U_\infty$ is smooth, nonnegative and supported in $[2^{-|\Sinf|},2^{|\Sinf|}]$, it satisfies $U_\infty(1/z)=U_\infty(z)$, and
\[
\Ut_\infty(s):=\int_{\Rp}U_\infty(z)z^s\dx z=\Ut(s)^{|\Sinf|},\qquad\Ut(s):=\int_{\Rp}U(z)z^s\dx z.
\]

\begin{remark}\label{rem:choice}
(a) The factor $H_v^{1/2}$ is an $L^2$-normalization: the Kirillov norm of $W_v^\omega$ does not depend on $\fq$ or $\omega$.

(b) The bump sits at the height $H=\cQ^{3/2}$, which is the square root of the analytic conductor of $\pi\otimes\omega$ up to the fixed factor $\cC^{1/2}$, and it is distributed evenly over the archimedean places. The archimedean vectors of \cite[\S8]{Ber26} are fixed inert functions at height one, and the period is integrated over heights $t\asymp Q^{-3/2}$. The two normalizations are related by an archimedean torus translation: if $\varphi^\flat\in\pi$ has the same finite components as $\varphi$ and $W^\flat_v(a_1(y))=|y|_v^{1/2}U(|y|_v)$ at $v\in\Sinf$, then for $\omega$ of finite order $W_\varphi(g)=H^{1/2}W_{\varphi^\flat}(g\,a_1(z_{1/H}))$ on the torus, so that the periods of $\varphi$ at $|y|\asymp Y$ are those of $\varphi^\flat$ at the height $Y/H$.

(c) The symmetry $U(1/z)=U(z)$ is inherited by $U_\infty$. It makes the archimedean local zeta integral an even function of $s$ (Lemma~\ref{lem:local}), and it is the reason for the exactness of the reflection formula of Theorem~\ref{thm:reflect}.

(d) Since the bump is distributed evenly, the Fourier terms that contribute to the periods are balanced at the archimedean places: if $y=z_t\varsigma\in\cD$ and $W_\infty(a_1(\gamma y))\ne0$, then $|\gamma|_v\asymp(H/t)^{n_v/d}$ for every $v\in\Sinf$, since $|\varsigma_v|_v\asymp1$. This makes the archimedean phases in the reciprocity step non-oscillating at every place simultaneously (Remark~\ref{rem:conductor}).

(e) The twist $(|y|_v/H_v)^{-iT_v}\eta_v(y)^{-1}$ makes the local zeta integral independent of $\omega_\infty$ (Lemma~\ref{lem:local}). The price is that the archimedean twist reappears in the Fourier coefficients: by \eqref{eq:testvector}, the Fourier term $\gamma$ of the periods carries the factor $\omega_\infty(\gamma)^{-1}$, a function of the element $\gamma$ and not only of its ideal (Proposition~\ref{prop:decomp}).
\end{remark}

\subsection{The local zeta integrals and the truncation of the global zeta integral}\label{sec:truncation}

\begin{lemma}[(The shape of the local zeta integrals)]\label{lem:local}
For every continuous function $\mathsf F$ on $\Rp$ such that the integrals converge absolutely,
\begin{equation}\label{eq:pushforward}
\int_{F_\infty^\times}W_\infty\big(a_1(y)\big)\omega_\infty(y)\,\mathsf F\big(|y|_\infty\big)|y|_\infty^{-1/2}\dx y=c_\infty\,\hw\int_{\Rp}U_\infty(z)\,\mathsf F(Hz)\dx z.
\end{equation}
The function $\Ut_\infty$ is entire and even, $\Ut_\infty(0)>0$, and $\Ut_\infty(\sigma+it)\ll_{A,\mathsf K}(1+|t|)^{-A}$ for $\sigma$ in a compact set $\mathsf K\subset\R$. For all $s\in\C$,
\begin{gather}
Z_\infty(W_\infty,\omega_\infty,\tfrac12+s)=c_\infty\,\hw\,H^s\,\Ut_\infty(s),\label{eq:local}\\
Z_\fq(\omega)\,Z_\infty(W_\infty,\omega_\infty,\tfrac12+s)=c_\infty\,\hw\,\frac{\tau(\omega_\fq)}{Q}\,H^s\,\Ut_\infty(s).\label{eq:local2}
\end{gather}
In particular $|Z_\fq(\omega)Z_\infty(W_\infty,\omega_\infty,\frac12)|=c_\infty\Ut_\infty(0)Q^{-1/2}$, and the global zeta integral
\[
Z(\varphi,\omega,s)=Z_\fq(\omega)\,L(s,\pi\otimes\omega)\,Z_\infty(W_\infty,\omega_\infty,s)
\]
is entire.
\end{lemma}

\begin{proof}
At a real place $W_v^\omega(a_1(y))$ vanishes for $y<0$, and we write $y_v=\varrho_v>0$, $d^\times y_v=d^\times\varrho_v$. At a complex place we write $y_v=\rho e^{i\theta}$, so that $\dx y_v=d^\times\varrho_v\,d\theta$ with $\varrho_v=\rho^2=|y_v|_v$. By \eqref{eq:testvector} the integrand does not depend on the angles, and the left-hand side of \eqref{eq:pushforward} equals
\[
(2\pi)^{r_2}\,\hw\int_{(\Rp)^{\Sinf}}H^{1/2}\prod_vV_0\Big(\frac{\varrho_v}{H_v}\Big)\mathsf F\Big(\prod_v\varrho_v\Big)\Big(\prod_v\varrho_v\Big)^{-1/2}\prod_v\dx\varrho_v.
\]
The substitution $\varrho_v=H_vz_v$ together with $V_0(z)z^{-1/2}=U(z)$ and the definition of the multiplicative convolution gives \eqref{eq:pushforward}. With $\mathsf F(r):=r^s$ we obtain \eqref{eq:local}, and \eqref{eq:local2} follows from Lemma~\ref{lem:gauss}~(ii). The function $\Ut$ is entire since $U$ is compactly supported in $\Rp$, it is even since $U(1/z)=U(z)$, $\Ut(0)>0$, and it decays rapidly in vertical strips by repeated integration by parts with $z\,\partial_z$; the same holds for $\Ut_\infty=\Ut^{|\Sinf|}$. The last claim follows from Theorem~\ref{thm:unfold}, Theorem~\ref{thm:FE} and \eqref{eq:local}, first for $\mathrm{Re}(s)$ large and then by analytic continuation.
\end{proof}

The formula \eqref{eq:local} is the analogue of \cite[Lemma 14]{Sch22}: the oscillation is contained in the Gauss sum and in the unimodular factor $\hw$, and the archimedean part, a product over the archimedean places, is evaluated exactly.

For a function $f$ on $\Rp$ we define the \emph{period}
\begin{equation}\label{eq:period}
P_f:=\int_{F^\times\backslash\A^\times}\varphi_1^\omega\big(a_1(y)\big)\omega(y)\,f(|y|)\,|y|^{-1/2}\dx y,
\end{equation}
whenever it converges absolutely. Writing $y=y_1z_t$ with $|y_1|=1$ and $t=|y|$, where $z_t$ is regarded as an idele with finite components one, we have $P_f=\int_{\Rp}\Psi_\omega(t)f(t)t^{-1/2}\dx t$ with the \emph{torus period}
\[
\Psi_\omega(t):=\int_{F^\times\backslash\A^{(1)}}\varphi_1^\omega\big(a_1(y_1z_t)\big)\omega(y_1z_t)\dx y_1,
\]
where $\A^{(1)}$ is the group of ideles of norm one; in the notation of \cite[\S8.2]{Ber26}, $\Psi_\omega(t)$ is a multiple of $t^{1/2}I_t(\varphi',\omega)$ with $\varphi'$ as in Remark~\ref{rem:Bertaperiod}. Since $W_\varphi(a_1(\gamma y))\ne0$ implies $(\gamma y)_\fin\in\widehat\cO$ and $|(\gamma y)_\infty|_\infty\le2^{|\Sinf|}H$, so that $|y|=|\gamma y|\le2^{|\Sinf|}H$, the function $\Psi_\omega(t)$ vanishes for $t>2^{|\Sinf|}H$. By Lemma~\ref{lem:local}, $Z(\varphi,\omega,s)=\int\Psi_\omega(t)t^{s-1}\dx t$ is entire and decays rapidly in vertical strips; by Mellin inversion and a shift of the contour to the left, $\Psi_\omega(t)$ decays faster than any power of $t$ as $t\to0$. Consequently $Z(\varphi,\omega,\frac12+s)=P_{y^s}$ for all $s\in\C$, and the unfolding identity holds for all $s$.

We fix once and for all a smooth even function $h\in C_c^\infty(\R)$ with values in $[0,1]$ which is identically $1$ on $[-1,1]$ and vanishes outside $(-2,2)$, as in \cite[\S3.2]{Sch22}.

\begin{theorem}[(The geometric approximate functional equation) {\cite[Theorem 13]{Sch22}}, {\cite[Lemma 5.1.4]{MV10}}, {\cite[Lemma 8.3]{Ber26}}]\label{thm:gafe}
Fix $\kappa>0$. For the vector $\varphi\in\pi$ of \S\ref{sec:choice} we have
\[
Z(\varphi,\omega,\tfrac12)=\int_{\Rp}\Psi_\omega(t)\Big(h\Big(\frac t{\cQ^\kappa}\Big)-h\Big(\frac t{\cQ^{-\kappa}}\Big)\Big)t^{-1/2}\dx t+O\big(Q^{-1/2}\cQ^{3/4-\kappa/2+\eps}\big),
\]
where the integral is the period
\[
P_{h(\cdot/\cQ^\kappa)-h(\cdot/\cQ^{-\kappa})}=\int_{F^\times\backslash\A^\times}\varphi_1^\omega\big(a_1(y)\big)\omega(y)\Big(h\Big(\frac{|y|}{\cQ^\kappa}\Big)-h\Big(\frac{|y|}{\cQ^{-\kappa}}\Big)\Big)|y|^{-1/2}\dx y.
\]
\end{theorem}

\begin{proof}
Let $\mathsf H_+(w):=\int_{\Rp}h(y)y^w\dx y$ for $\mathrm{Re}(w)>0$ and $\mathsf H_-(w):=\int_{\Rp}(1-h(y))y^w\dx y$ for $\mathrm{Re}(w)<0$, and put
\[
Z^\ast(s):=Z_\fq(\omega)\,L(\tfrac12+s,\pi\otimes\omega)\,Z_\infty(W_\infty,\omega_\infty,\tfrac12+s).
\]
Mellin inversion gives $Z(\varphi,\omega,\frac12)-P_{h(\cdot/\cQ^\kappa)-h(\cdot/\cQ^{-\kappa})}=E_++E_-$ with
\[
E_\mp=\frac1{2\pi i}\int_{(\mp1/2)}\mathsf H_\pm(-s)\,\cQ^{\pm\kappa s}\,Z^\ast(s)\,ds;
\]
here $E_-$ comes from $P_{h(\cdot/\cQ^{-\kappa})}$ and $E_+$ from $P_{1-h(\cdot/\cQ^\kappa)}$. For $\mathrm{Re}(s)=-\frac12$, Lemma~\ref{lem:local} and the convexity bound \eqref{eq:convexity} give
\[
Z^\ast(s)\ll Q^{-1/2}\big(\cQ(1+|s|)^d\big)^{3/2+\eps}\cQ^{-3/4}|\Ut_\infty(s)|\ll Q^{-1/2}\cQ^{3/4+\eps}(1+|s|)^{-2},
\]
and for $\mathrm{Re}(s)=\frac12$ we obtain in the same way
\[
Z^\ast(s)\ll Q^{-1/2}\big(\cQ(1+|s|)^d\big)^{\eps}\cQ^{3/4}|\Ut_\infty(s)|\ll Q^{-1/2}\cQ^{3/4+\eps}(1+|s|)^{-2}.
\] Since $|\cQ^{\pm\kappa s}|=\cQ^{-\kappa/2}$ on the respective lines and $\mathsf H_\pm(-s)$ is bounded there, $E_\pm\ll Q^{-1/2}\cQ^{3/4-\kappa/2+\eps}$.
\end{proof}

\subsection{The reflection formula}\label{sec:reflect}

The long part of the truncated period can be moved to the dual side by the functional equation and turned back into periods of the same vector. We first unfold general periods of $\varphi$.

\begin{lemma}[(Integral to sum transformation) {\cite[Lemma 15]{Sch22}}]\label{lem:int2sum}
Let $f$ be a smooth function on $\Rp$ such that $y^jf^{(j)}(y)\ll_j\cQ^\eps$ for all $j\ge0$ and $f(y)=O(y)$ as $y\to0$, with an implied constant that may depend on $\cQ$. Then
\begin{equation}\label{eq:int2sum}
P_f=c_\infty\,Z_\fq(\omega)\,\hw\sum_{\fn}\frac{a(1,\fn)\omega(\fn)}{\Nm\fn^{1/2}}\int_{\Rp}U_\infty(z)\,f\Big(\frac{Hz}{\Nm\fn}\Big)\dx z,
\end{equation}
where $\fn$ runs over the integral ideals and the series converges absolutely. In particular, let $g\in C_c^\infty([1,2])$ be a fixed nonnegative function with $\int g\dx y=1$, let $Y>0$, put $N:=H/Y$ and
\[
S_f(Y):=P_{f(\cdot)g(\cdot/Y)}.
\]
Then
\begin{gather}
S_f(Y)=\frac{c_\infty Z_\fq(\omega)\,\hw}{\sqrt N}\sum_{\fn}a(1,\fn)\omega(\fn)\,w\Big(\frac{\Nm\fn}N\Big),\label{eq:SfY}\\
w(x):=x^{-1/2}\int_{\Rp}U_\infty(z)\,f\Big(\frac{Yz}{x}\Big)g\Big(\frac zx\Big)\dx z,\notag
\end{gather}
where $w\in C_c^\infty([2^{-|\Sinf|-1},2^{|\Sinf|}])$ satisfies $x^jw^{(j)}(x)\ll_j\cQ^\eps$ for all $j\ge0$, uniformly in $Y$, and $|w(x)|\le2^{|\Sinf|+1}\|g\|_\infty\Ut_\infty(0)\sup_{Y\le y\le2Y}|f(y)|$.
\end{lemma}

\begin{proof}
Unfolding with Lemma~\ref{lem:twistexp} gives
\[
P_f=\int_{\A^\times}Z_\fq(\omega,y_\fq)\,W_\varphi\big(a_1(y)\big)\omega(y)f(|y|)|y|^{-1/2}\dx y,
\]
where the interchange of summation and integration is justified by the assumption $f(y)=O(y)$ and the Rankin--Selberg bound $\sum_{\Nm\fn\le X}|a(1,\fn)|\ll X^{1+\eps}$, which follows from \cite{JPSS83}. We write $y=y_\fin y_\infty$. By \eqref{eq:pushforward} with $\mathsf F(r):=f(r|y_\fin|)|y_\fin|^{-1/2}$, the integral over $y_\infty\in F_\infty^\times$ equals $c_\infty\hw|y_\fin|^{-1/2}\int U_\infty(z)f(Hz|y_\fin|)\dx z$. The remaining integral over $\A_\fin^\times$ decomposes according to the ideal $\fn$ of $y_\fin$, for which $|y_\fin|=\Nm\fn^{-1}$. By Lemma~\ref{lem:localfinite}~(ii) and its proof, the integral over $\cO_\fq^\times$ gives $Z_\fq(\omega)$ if $\fq\nmid\fn$ and $0$ otherwise, the integrals over $\cO_v^\times$ for $v\ne\fq$ give $\omega(\fn)$, and $W_\fin(a_1(y_\fin))=a(1,\fn)/\Nm\fn$ by \eqref{eq:Wfin}. This proves \eqref{eq:int2sum}. For \eqref{eq:SfY} we apply \eqref{eq:int2sum} to $f(y)g(y/Y)$ and write $x:=\Nm\fn/N$, so that $Hz/\Nm\fn=Yz/x$ and $Hz/(\Nm\fn Y)=z/x$. If $g(z/x)\ne0$, then $z/x\in[1,2]$, so that $f$ is only evaluated on $[Y,2Y]$; since $z\in[2^{-|\Sinf|},2^{|\Sinf|}]$ on the support of $U_\infty$, we also get $x\in[2^{-|\Sinf|-1},2^{|\Sinf|}]$. The bounds for $w$ follow from those of $f$, $g$ and $U_\infty$.
\end{proof}

\begin{lemma}[(The symmetry of the test vector)]\label{lem:sym}
For every continuous function $f$ on $\Rp$ and every $A>0$ we have
\[
\int_{\Rp}U_\infty(z)f(A/z)\dx z=\int_{\Rp}U_\infty(z)f(Az)\dx z.
\]
\end{lemma}

\begin{proof}
Substitute $z\mapsto1/z$ and use $U_\infty(1/z)=U_\infty(z)$.
\end{proof}

\begin{lemma}[(The dual weight)]\label{lem:dualweight}
Let $0<\eps<\kappa$ and put
\begin{gather*}
h_0(y):=h\Big(\frac{y}{\cQ^{-\eps}}\Big)-h\Big(\frac{y}{\cQ^{-\kappa}}\Big),\qquad h_1(y):=h\Big(\frac{y}{\cQ^{\kappa}}\Big)-h\Big(\frac{y}{\cQ^{-\eps}}\Big),\\
\widetilde h_0(w):=\int_{\Rp}h_0(y)\,y^w\dx y,
\end{gather*}
\[
G^\flat(x):=\frac1{2\pi i}\int_{(c)}\widetilde h_0(-s)\,\gamma_\infty(\tfrac12+s)\Big(\frac{\cC x}{\cX^3}\Big)^{-s}ds\qquad(x>0,\ c\le0),
\]
and $h_2:=\mathrm{Re}(G^\flat)$, $h_3:=\mathrm{Im}(G^\flat)$. Then $G^\flat$ does not depend on $c\le0$, and for $m\in\{2,3\}$, uniformly in $\omega_\infty$:
\begin{enumerate}
\item[(i)] $x^jh_m^{(j)}(x)\ll_j\log\cQ$ for all $x>0$ and $j\ge0$;
\item[(ii)] $h_m(x)\ll_B(C_Bx\cQ^{-\eps})^B\log\cQ$ for all $x>0$ and $B\ge0$, with $C_B$ depending only on $F$, $\pi$ and $B$; in particular $h_m(x)\ll_A\cQ^{-A}$ for $0<x\le\cQ^{\eps/2}$.
\end{enumerate}
\end{lemma}

\begin{proof}
The function $h_0$ is supported in $[\cQ^{-\kappa},2\cQ^{-\eps}]$, and $(y\partial_y)^jh_0\ll_j1$. For $s=\sigma+it$ with $\sigma\le0$, integration by parts with $y\partial_y$ gives $\widetilde h_0(-s)\ll_j(2\cQ^{-\eps})^{|\sigma|}(1+|t|)^{-j}\log\cQ$, so that by \eqref{eq:gammabound} the integral converges absolutely, and by Cauchy's theorem it does not depend on $c\le0$. The choice $c=0$ together with $|\gamma_\infty(\frac12+it)|=1$ and $(x\partial_x)^j(\cdots)^{-s}=(-s)^j(\cdots)^{-s}$ gives (i). For (ii) we choose $c=-B$: by \eqref{eq:gammabound}, $|\gamma_\infty(\frac12-B+it)|\ll_B(C_\pi\cX(1+|t|)^d)^{3B}$, and $|(\cC x/\cX^3)^{B-it}|=(\cC x)^B\cX^{-3B}$, so that the factor $\cX^{3B}$ cancels and $G^\flat(x)\ll_B(2C_\pi^3\cC x\cQ^{-\eps})^B\log\cQ$.
\end{proof}

\begin{theorem}[(The reflection formula and an approximate functional equation) {\cite[Theorem 16]{Sch22}}]\label{thm:reflect}
Let $0<\eps<\kappa$, let $h_0,\dots,h_3$ and $G^\flat=h_2+ih_3$ be as in Lemma~\ref{lem:dualweight}, and put $J_m:=P_{h_m}$ for $m=0,1,2,3$. Then we have the exact reflection formula
\begin{gather}
\int_{\Rp}\Psi_\omega(t)\,h_0(t)\,t^{-1/2}\dx t=\theta\,\overline{\int_{\Rp}\Psi_\omega(t)\,\overline{G^\flat(t)}\,t^{-1/2}\dx t},\label{eq:reflect}\\
\theta:=\eps(\pi\otimes\omega)\,\frac{Z_\fq(\omega)}{\overline{Z_\fq(\omega)}}\,\hw^2,\qquad|\theta|=1,\notag
\end{gather}
that is, $J_0=\theta\,(\overline{J_2}+i\,\overline{J_3})$.
Consequently, with $S_f(Y)$ as in Lemma~\ref{lem:int2sum},
\begin{equation}\label{eq:AFE}
Z(\varphi,\omega,\tfrac12)\ll\log\cQ\sum_{f\in\{h_1,h_2,h_3\}}\ \sup_{\cQ^{-\eps}/2\le Y\le2\cQ^\kappa}|S_f(Y)|+O\big(Q^{-1/2}\cQ^{3/4-\kappa/2+\eps}\big),
\end{equation}
and
\begin{equation}\label{eq:L-from-Z}
L(\tfrac12,\pi\otimes\omega)=\frac{Z(\varphi,\omega,\frac12)}{c_\infty Z_\fq(\omega)\,\hw\,\Ut_\infty(0)}\ll Q^{1/2}\log\cQ\sum_{f\in\{h_1,h_2,h_3\}}\ \sup_{\cQ^{-\eps}/2\le Y\le2\cQ^\kappa}|S_f(Y)|+\cQ^{3/4-\kappa/2+\eps}.
\end{equation}
\end{theorem}

\begin{proof}
By Mellin inversion, $J_0=\frac1{2\pi i}\int_{(-1)}\widetilde h_0(-s)Z(\varphi,\omega,\frac12+s)\,ds$, and by Theorem~\ref{thm:unfold}, Lemma~\ref{lem:local} and Theorem~\ref{thm:FE}
\[
Z(\varphi,\omega,\tfrac12+s)=Z_\fq(\omega)\,\eps(\pi\otimes\omega)\,(\cC Q^3)^{-s}\,\gamma_\infty(\tfrac12+s)\,L(\tfrac12-s,\tpi\otimes\bom)\,c_\infty\,\hw\int_{\Rp}U_\infty(z)(Hz)^s\dx z.
\]
For $\mathrm{Re}(s)=-1$ the Dirichlet series $L(\frac12-s,\tpi\otimes\bom)=\sum_\fn a(\fn,1)\bom(\fn)\Nm\fn^{s-1/2}$ converges absolutely, and we interchange summation and integrations. Since $H^2=\cQ^3=Q^3\cX^3$, we have $(\cC Q^3)^{-s}(\Nm\fn\,Hz)^s=(\cC x/\cX^3)^{-s}$ with $x=H/(\Nm\fn\,z)$, so that by the definition of $G^\flat$
\[
J_0=c_\infty\,Z_\fq(\omega)\,\eps(\pi\otimes\omega)\,\hw\sum_\fn\frac{a(\fn,1)\bom(\fn)}{\Nm\fn^{1/2}}\int_{\Rp}U_\infty(z)\,G^\flat\Big(\frac{H}{\Nm\fn\,z}\Big)\dx z.
\]
By Lemma~\ref{lem:sym} the inner integral equals $\int U_\infty(z)G^\flat(Hz/\Nm\fn)\dx z$. On the other hand, by Lemma~\ref{lem:dualweight} the function $\overline{G^\flat}=h_2-ih_3$ satisfies the assumptions of Lemma~\ref{lem:int2sum}, and \eqref{eq:int2sum}, $U_\infty\ge0$ real and $|\hw|=1$ give
\[
\overline{P_{h_2-ih_3}}=c_\infty\,\overline{Z_\fq(\omega)}\,\overline{\hw}\sum_\fn\frac{a(\fn,1)\bom(\fn)}{\Nm\fn^{1/2}}\int_{\Rp}U_\infty(z)\,G^\flat\Big(\frac{Hz}{\Nm\fn}\Big)\dx z.
\]
Comparing the two expressions and using $\hw/\overline{\hw}=\hw^2$ and $\overline{P_{h_2-ih_3}}=\overline{J_2}+i\overline{J_3}$ gives \eqref{eq:reflect}.

For \eqref{eq:AFE} we note that $h(y/\cQ^\kappa)-h(y/\cQ^{-\kappa})=h_0(y)+h_1(y)$. Hence Theorem~\ref{thm:gafe} gives $Z(\varphi,\omega,\frac12)=J_0+J_1+O(Q^{-1/2}\cQ^{3/4-\kappa/2+\eps})$, and $|J_0|\le|J_2|+|J_3|$ by \eqref{eq:reflect}. By the smooth dyadic subdivision $\int_{\Rp}g(t/Y)\dx Y=1$ we have $J_m=\int_{\Rp}S_{h_m}(Y)\dx Y$. Since $h_1$ is supported in $[\cQ^{-\eps},2\cQ^\kappa]$, the period $S_{h_1}(Y)$ vanishes unless $\cQ^{-\eps}/2\le Y\le2\cQ^\kappa$, so that $|J_1|\ll\log\cQ\sup_Y|S_{h_1}(Y)|$.

Let now $m\in\{2,3\}$. Since $\Psi_\omega(t)=0$ for $t>2^{|\Sinf|}H$, we have $S_{h_m}(Y)=0$ for $Y>2^{|\Sinf|}H$. For all $Y>0$, \eqref{eq:SfY}, $|Z_\fq(\omega)|=Q^{-1/2}$ and the Rankin--Selberg bound give, with $N=H/Y$,
\[
S_{h_m}(Y)\ll\frac{Q^{-1/2}}{\sqrt N}\sum_{\Nm\fn\le2^{|\Sinf|}N}|a(1,\fn)|\,\sup_x|w(x)|\ll Q^{-1/2}\cQ^{3/4+\eps}\,Y^{-1/2-\eps}\sup_{Y\le y\le2Y}|h_m(y)|.
\]
For $Y\ge\cQ^\kappa$ we use $|h_m|\ll\log\cQ$ from Lemma~\ref{lem:dualweight}~(i), and the integral over $\cQ^\kappa\le Y\le2^{|\Sinf|}H$ contributes $O(Q^{-1/2}\cQ^{3/4-\kappa/2+\eps})$ to $J_m$. For $Y\le\cQ^{\eps/2}/2$ we use Lemma~\ref{lem:dualweight}~(ii) with a large $B$, and these $Y$ contribute $O(\cQ^{-1})$ to $J_m$. The remaining range $\cQ^{\eps/2}/2\le Y\le\cQ^\kappa$ contributes $\ll\log\cQ\sup_Y|S_{h_m}(Y)|$. This proves \eqref{eq:AFE}, and \eqref{eq:L-from-Z} follows from Lemma~\ref{lem:local}.
\end{proof}

\begin{remark}\label{rem:reflect}
(a) The formula \eqref{eq:reflect} is the functional equation at the level of periods, and it is exact. The archimedean twist enters only through the gamma factor of $\pi_\infty\otimes\omega_\infty$ in $G^\flat$, whose growth in $\omega_\infty$ is compensated by the factor $\cX^{3s}$, and through the unimodular factor $\hw^2$; the angular parameters enter only through the shifts $|d_j+m_v|/2$ of the parameters at the complex places. In \cite[Proposition 8.4]{Ber26} the corresponding step is carried out along the lines of \cite[Theorem 16]{Sch22}, with a vector of $\tpi$ on the dual side whose archimedean Whittaker functions are prescribed on the torus; here the dual sums are periods of the same vector, so that the estimates are needed for one vector only.

(b) Without the reflection formula one would use Theorem~\ref{thm:gafe} over the full range $\cQ^{-\kappa}\ll Y\ll\cQ^\kappa$, which leads to sums of length up to $\cQ^{3/2+\kappa}$ and to a smaller saving, as in \cite[\S4.3]{Sch22}.
\end{remark}

The reflection formula also gives an exact approximate functional equation for $L(\frac12,\pi\otimes\omega)$ itself, in which the weights are the archimedean local integrals of the twisted vector. Here the height of the vector may be arbitrary: for $H>0$ we call the vector of \S\ref{sec:choice} with $H$ in place of $\cQ^{3/2}$, $H_v=H^{n_v/d}$ and $\hw=\prod_vH_v^{iT_v}$ the twisted vector at the height $H$. Lemma~\ref{lem:local} and Lemma~\ref{lem:int2sum} hold for it as stated, with the same proofs.

\begin{proposition}[(The exact approximate functional equation)]\label{prop:exactAFE}
Let $H>0$, let $h_\natural$ be a smooth function on $\Rp$ which is $1$ near $0$ and $0$ near $\infty$, for instance $h_\natural(y)=h(y\cQ^\eps)$, and put $\widetilde h_\natural(w):=\int_{\Rp}h_\natural(y)y^w\dx y$ for $\mathrm{Re}(w)>0$. For $n>0$ and $c<0$ let
\begin{gather*}
\mathsf A(n):=\int_{\Rp}U_\infty(z)\Big(1-h_\natural\Big(\frac{Hz}n\Big)\Big)\dx z,\\
\mathsf B(n):=\frac1{2\pi i}\int_{(c)}\widetilde h_\natural(-s)\,\gamma_\infty(\tfrac12+s)\,\Ut_\infty(s)\Big(\frac{nH}{\cC Q^3}\Big)^s\,ds.
\end{gather*}
Then $\mathsf B(n)$ does not depend on $c<0$, and
\begin{equation}\label{eq:exactAFE}
\Ut_\infty(0)\,L(\tfrac12,\pi\otimes\omega)=\sum_\fn\frac{a(1,\fn)\omega(\fn)}{\Nm\fn^{1/2}}\,\mathsf A(\Nm\fn)+\eps(\pi\otimes\omega)\sum_\fn\frac{a(\fn,1)\bom(\fn)}{\Nm\fn^{1/2}}\,\mathsf B(\Nm\fn),
\end{equation}
where the first sum is finite and the second converges absolutely. If $H=\cQ^{3/2}$, then $\mathsf B(n)=\int_{\Rp}U_\infty(z)\,G_\natural(Hz/n)\dx z$, where $G_\natural$ is defined as $G^\flat$ in Lemma~\ref{lem:dualweight}, with $\widetilde h_\natural$ in place of $\widetilde h_0$ and $c<0$.
\end{proposition}

\begin{proof}
Integration by parts gives $\widetilde h_\natural(w)=-w^{-1}\int_{\Rp}yh_\natural'(y)\,y^w\dx y$, and $yh_\natural'(y)$ is smooth with compact support in $\Rp$. Hence $\widetilde h_\natural$ continues to a meromorphic function with a simple pole at $w=0$ only, which decays rapidly in vertical strips away from $0$. By Theorem~\ref{thm:FE} and Lemma~\ref{lem:local}, the integrand of $\mathsf B(n)$ is holomorphic in $\mathrm{Re}(s)<0$ and decays rapidly in vertical strips there. Thus $\mathsf B(n)$ does not depend on $c<0$, and $\mathsf B(n)\ll_c(nH/(\cC Q^3))^c$.

Let $\varphi$ be the twisted vector at the height $H$. Since $Z(\varphi,\omega,\frac12+s)=P_{y^s}$, we have $Z(\varphi,\omega,\frac12)=P_{1-h_\natural}+P_{h_\natural}$. The function $1-h_\natural$ vanishes near $0$, and its derivatives $(y\partial_y)^j(1-h_\natural)$ are bounded. By \eqref{eq:int2sum},
\[
P_{1-h_\natural}=c_\infty\,Z_\fq(\omega)\,\hw\sum_\fn\frac{a(1,\fn)\omega(\fn)}{\Nm\fn^{1/2}}\,\mathsf A(\Nm\fn),
\]
and $\mathsf A(n)=0$ as soon as $h_\natural=1$ on $(0,2^{|\Sinf|}H/n]$, so that this sum is finite. For the second period we use $h_\natural(y)=\frac1{2\pi i}\int_{(-1)}\widetilde h_\natural(-s)y^s\,ds$. As in the proof of Theorem~\ref{thm:reflect}, the functional equation gives, on $\mathrm{Re}(s)=-1$,
\[
Z(\varphi,\omega,\tfrac12+s)=c_\infty\,Z_\fq(\omega)\,\eps(\pi\otimes\omega)\,\hw\,\gamma_\infty(\tfrac12+s)\,\Ut_\infty(s)\sum_\fn\frac{a(\fn,1)\bom(\fn)}{\Nm\fn^{1/2}}\Big(\frac{\Nm\fn\,H}{\cC Q^3}\Big)^s,
\]
with an absolutely convergent series. Integrating against $\widetilde h_\natural(-s)$ gives
\[
P_{h_\natural}=\frac1{2\pi i}\int_{(-1)}\widetilde h_\natural(-s)\,Z(\varphi,\omega,\tfrac12+s)\,ds=c_\infty\,Z_\fq(\omega)\,\eps(\pi\otimes\omega)\,\hw\sum_\fn\frac{a(\fn,1)\bom(\fn)}{\Nm\fn^{1/2}}\,\mathsf B(\Nm\fn).
\]
By Lemma~\ref{lem:local}, $Z(\varphi,\omega,\frac12)=c_\infty Z_\fq(\omega)\hw\Ut_\infty(0)L(\frac12,\pi\otimes\omega)$. Dividing by $c_\infty Z_\fq(\omega)\hw$ gives \eqref{eq:exactAFE}. Finally, for $H=\cQ^{3/2}$ we have $H^2=Q^3\cX^3$. Hence
\[
\Big(\frac{\cC Hz}{n\cX^3}\Big)^{-s}=\Big(\frac{nH}{\cC Q^3}\Big)^sz^{-s},
\]
and $\int_{\Rp}U_\infty(z)z^{-s}\dx z=\Ut_\infty(-s)=\Ut_\infty(s)$, by Lemma~\ref{lem:local}.
\end{proof}

The left-hand side of \eqref{eq:exactAFE} depends neither on $H$ nor on $h_\natural$. For $H=\cQ^{3/2}$, the proof of Theorem~\ref{thm:reflect} with $h_\natural$ in place of $h_0$ gives $P_{h_\natural}=\theta\,\overline{P_{\overline{G_\natural}}}$, and \eqref{eq:exactAFE} is this reflection formula after the unfolding of both periods. The root number, the gamma factor of $\pi_\infty\otimes\omega_\infty$ at every archimedean place and the normalization $\cX^3$ of the dual weight enter \eqref{eq:exactAFE} as they enter $\theta$ and $G^\flat$, while the factor $\hw$ cancels. Since only the Dirichlet series of $\pi\otimes\omega$ and its functional equation are used, \eqref{eq:exactAFE} can be compared with independently computed values of $L$-functions.

\section{The key identity over \texorpdfstring{$F$}{F} and the two sums}\label{sec:keyid}

In this section we keep the notation of \S\ref{sec:gafe}, and we show that the key identity of Munshi, Holowinsky--Nelson and Berta is the Poisson summation formula \eqref{eq:Poisson} for $F\subset\A_F$, applied to the inverted local zeta integral at $\fq$ of the individual Fourier terms and sampled at the points of $\OF$ in a box of $F_\infty$. The dual lattice is $\fq^{-1}\fd^{-1}$ up to a fixed ideal, and the reciprocity step is the product formula for the additive character of $\A_F/F$. The periods then decompose exactly into two sums,
\[
\hw^{-1}S_f(Y)=\sum_{I\in\cI}\omega(I)\int_\cD\big(\sF^\omega_{I,y}-\sO^\omega_{I,y}\big)\dx y
\]
(Proposition~\ref{prop:decomp}), which are estimated in \S\ref{sec:general}. At the end of the section we collect the analytic and arithmetic tools for these estimates.

Let $0<\eps<\kappa$, $\cQ^{-\eps}/2\le Y\le2\cQ^\kappa$ and $f\in\{h_1,h_2,h_3\}$. By Lemma~\ref{lem:dualweight}, $f$ satisfies the assumptions of Lemma~\ref{lem:int2sum}. We put
\[
N:=\frac HY\in\big[\cQ^{3/2-\kappa}/2,\,2\cQ^{3/2+\eps}\big],\qquad\rho_Y(r):=f(r)\,g\Big(\frac rY\Big)r^{-1/2},\qquad\fz:=z_N\in F_\infty^\times.
\]

\subsection{The periods in terms of the Fourier terms}

\begin{lemma}[(The Fourier expansion of the periods)]\label{lem:element}
We have
\begin{equation}\label{eq:element}
S_f(Y)=\sum_{I\in\cI}\omega(I)\int_{\cD}\rho_Y\Big(\frac{|y|_\infty}{\Nm(I)}\Big)\sum_{\gamma\in F^\times}Z_\fq(\omega,\gamma)\,W_\fin\big(a_1(\gamma I)\big)\,\omega_\infty(y)W_\infty\big(a_1(\gamma y)\big)\dx y,
\end{equation}
where $y\in\cD\subset F_\infty^\times$ is regarded as an idele with finite components one. Here $W_\fin(a_1(\gamma I))=a(1,\fn)/\Nm\fn$ if the ideal $\fn=(\gamma)\fn_I$ is integral, and $W_\fin(a_1(\gamma I))=0$ otherwise. Only $\gamma\in\fn_I^{-1}\subset\OF$ contribute, and for $y=z_t\varsigma\in\cD$ the contributing $\gamma$ satisfy $t\asymp Y$ and $|\gamma|_v\asymp N^{n_v/d}$ for every $v\in\Sinf$.
\end{lemma}

\begin{proof}
We have $S_f(Y)=\int_{F^\times\backslash\A^\times}\Theta(y)\dx y$ with $\Theta(y):=\varphi_1^\omega(a_1(y))\omega(y)\rho_Y(|y|)$, which is invariant under $F^\times$ by Lemma~\ref{lem:twistexp}. Since $\A^\times=\bigsqcup_{I\in\cI}F^\times I(\widehat\cO^\times\times F_\infty^\times)$ and the stabilizer of $I(\widehat\cO^\times\times F_\infty^\times)$ in $F^\times$ is $\OF^\times$,
\[
\int_{F^\times\backslash\A^\times}\Theta(y)\dx y=\sum_{I\in\cI}\int_{\OF^\times\backslash(\widehat\cO^\times\times F_\infty^\times)}\Theta(Iy)\dx y,
\]
with $\OF^\times$ acting diagonally. By Lemma~\ref{lem:twistexp}, the right invariance of $W_\varphi$ under $a_1(\widehat\cO^\times)$ and Lemma~\ref{lem:gauss}~(i), the function $y\mapsto\Theta(Iy)$ is invariant under $\widehat\cO^\times$: at $\fq$ the factor $\omega_\fq(u)$ of $\omega(Iy)$ compensates the factor $\bom_\fq(u)$ of $Z_\fq(\omega,\gamma u)$, and at the other finite places $\omega_v$ is unramified. Since $\mathrm{vol}(\widehat\cO^\times)=1$ and $\widehat\cO^\times\times\cD$ is a fundamental domain for the diagonal action of $\OF^\times$, the integral over $\OF^\times\backslash(\widehat\cO^\times\times F_\infty^\times)$ equals $\int_\cD\Theta(Iy)\dx y$. Now \eqref{eq:twistexp} with $(Iy)_\fq=1$ and $|Iy|=|y|_\infty/\Nm(I)$ gives \eqref{eq:element}, and \eqref{eq:Wfin} gives the formula for $W_\fin$. Since $\fn_I^{-1}$ is integral, $W_\fin(a_1(\gamma I))\ne0$ implies $\gamma\in\fn_I^{-1}\subset\OF$. The last claim follows from Remark~\ref{rem:choice}~(d), since $\rho_Y(t/\Nm(I))\ne0$ forces $t/\Nm(I)\in[Y,2Y]$ and $\Nm(I)\asymp1$.
\end{proof}

By Lemma~\ref{lem:hecke}~(ii), the coefficient $Z_\fq(\omega,\gamma)\omega_\infty(\gamma)^{-1}W_\fin(a_1(\gamma I))$ is invariant under $\gamma\mapsto\eps\gamma$ for $\eps\in\OF^\times$, and summing \eqref{eq:element} over the units recovers \eqref{eq:SfY} as a sum over the ideals $\fn=(\gamma)\fn_I$. The archimedean factor $\omega_\infty(y)W_\infty(a_1(\gamma y))$, $y\in\cD$, however, is not invariant, and the discretization below acts on the $\fq$-adic factor $Z_\fq(\omega,\gamma)$ of the individual Fourier terms $\gamma\in\OF$. By Lemma~\ref{lem:gauss}~(iii) this is the inverted local integral
\begin{equation}\label{eq:inverted}
Z_\fq(\omega,n)=\int_{\cO_\fq}\bom_\fq(x)\,\bpsi_\fq\Big(\frac{n\bar x}{\alpha}\Big)dx=\frac1Q\sum_{x\in(\OF/\fq)^\times}\bom_\fq(x)\,\bpsi_\fq\Big(\frac{n\bar x}{\alpha}\Big)\qquad(n\in\cO_\fq),
\end{equation}
which is exactly the complete sum that appears as the zero frequency in Berta's application of the Poisson summation formula \cite[(22)]{Ber26}. The key identity replaces this average over $\OF/\fq$ by a Riemann sum over the points of a lattice, and the change of variables $u\mapsto\bar u$ makes the Riemann sum useful because of the following reciprocity law, the $\fq$-adic analogue of the change of variables $y\mapsto1/x$ in \cite[\S4.1]{Sch22}.

\begin{lemma}[(Reciprocity as the product formula)]\label{lem:recip}
Let $\beta\in\OF\smallsetminus\fq$ and $n\in F\cap\cO_\fq$. Then
\begin{equation}\label{eq:recip}
\bpsi_\fq\Big(\frac{n\bar\beta}{\alpha}\Big)=\bpsi_\infty\Big(-\frac{n}{\alpha\beta}\Big)\prod_{v<\infty,\,v\ne\fq}\bpsi_v\Big(-\frac{n}{\alpha\beta}\Big).
\end{equation}
If $n\in\OF$, then the factors at the finite places $v\ne\fq$ with $v\nmid\beta\fa$ are equal to one, and $n\mapsto\prod_{v\mid\beta\fa}\bpsi_v(-n/(\alpha\beta))$ is an additive character of $\OF/\beta\fa$.
\end{lemma}

\begin{proof}
Since $\bpsi$ is trivial on $F$, we have $\prod_v\bpsi_v(n/(\alpha\beta))=1$. At $\fq$ we have $n/(\alpha\beta)-n\bar\beta/\alpha=n(1-\beta\bar\beta)/(\alpha\beta)\in\cO_\fq$, since $\beta\in\cO_\fq^\times$ and $\beta\bar\beta\equiv1\bmod\fq$; hence $\bpsi_\fq(n/(\alpha\beta))=\bpsi_\fq(n\bar\beta/\alpha)$, which gives \eqref{eq:recip}. If $n\in\OF$ and $v\nmid\fq\beta\fa$ is finite, then $n/(\alpha\beta)\in\cO_v\subset\fd_v^{-1}$. Finally, if $m\in\beta\fa$, then $m/(\alpha\beta)\in\fq^{-1}$ is integral at the places dividing $\beta\fa$.
\end{proof}

Over $\Q$, with $\alpha=q$, $\bpsi_\infty(x)=e(-x)$ and $\bpsi_p(x)=e(\{x\}_p)$, \eqref{eq:recip} is the reciprocity law $e(n\bar r/q)=e(n/(qr))\,e(-n\bar q/r)$ of \cite[\S4.1]{HN18}. Over $F$ the phase of modulus $\fq$ at a sample point $\beta$ becomes the archimedean phase $\bpsi_\infty(-n/(\alpha\beta))$ times an additive character of modulus dividing $\beta\fa$; this is the conductor lowering mechanism of \cite[\S10.1 and Remark 7.2]{Ber26}. Sampling the integral of Definition~\ref{def:Zq} directly at points $u\in\OF$ would produce the additive twists $\bpsi_\fq(nu/\alpha)$ of modulus $\fq$, for which no such reduction is available.

\subsection{The discretization and amplification of the \texorpdfstring{$\fq$}{q}-adic integral}

We fix the sampling functions of \cite[\S7]{Ber26}. Let $\Phi_\infty=\bigotimes_{v\in\Sinf}\Phi_{\infty,v}\in C_c^\infty(F_\infty)$ be nonnegative, with $\Phi_{\infty,v}$ supported in $\{x:\frac12\le|x|_v\le2\}$, and in $x>0$ if $v$ is real, normalized by $\widehat\Phi_\infty(0)=1$. For the finite places $v\ne\fq$ we put $\Phi_v:=\mathbf 1_{\cO_v}$ if $v\nmid C(\pi)$ and $\Phi_v:=\mathbf 1_{\cO_v^\times}$ if $v\mid C(\pi)$, and $\Phi_\fin:=\bigotimes_{v\nmid\fq\infty}\Phi_v$. Since $C(\pi)$ is coprime to $\fd$, a direct computation of the Fourier transforms with respect to the self-dual measures gives
\[
\widehat\Phi_v(\xi)=\Nm(\fd_v)^{-1/2}\,\mathbf 1_{\fd_v^{-1}}(\xi)\quad(v\nmid C(\pi)),\qquad\widehat\Phi_v(\xi)=\mathbf 1_{\cO_v}(\xi)-\Nm\fp_v^{-1}\,\mathbf 1_{\fp_v^{-1}}(\xi)\quad(v\mid C(\pi)),
\]
and we put
\[
c_F:=\widehat\Phi_\fin(0)=|D_F|^{-1/2}\prod_{v\mid C(\pi)}\big(1-\Nm\fp_v^{-1}\big),\qquad\fr:=\prod_{v\mid C(\pi)}\fp_v,\qquad\ff:=\fq^{-1}\fd^{-1}\fr^{-1}.
\]
For $\Lambda\in F_\infty^\times$ with $\Lambda_v>0$ the Fourier transform of $x\mapsto\Phi_\infty(x/\Lambda)$ is $\xi\mapsto|\Lambda|\,\widehat\Phi_\infty(\xi\Lambda)$, where $|\Lambda|:=|\Lambda|_\infty$.

\begin{lemma}[(The key identity over $F$) {\cite[(21)--(23)]{Ber26}}]\label{lem:keyid}
For every $n\in\cO_\fq$ and every $\Lambda\in F_\infty^\times$ with $\Lambda_v>0$ we have
\begin{equation}\label{eq:keyid}
Z_\fq(\omega,n)=\sR_\Lambda(n)-\sD_\Lambda(n),
\end{equation}
where
\begin{gather*}
\sR_\Lambda(n):=\frac1{c_F|\Lambda|}\sum_{\beta\in F}\Phi_\infty\Big(\frac\beta\Lambda\Big)\Phi_\fin(\beta)\,\bom_\fq(\beta)\,\bpsi_\fq\Big(\frac{n\bar\beta}{\alpha}\Big),\\
\sD_\Lambda(n):=\frac1{c_FQ}\sum_{\xi\in F^\times}\widehat\Phi_\infty(\xi\Lambda)\,\widehat\Phi_\fin(\xi)\,S_\omega(\xi\alpha,n;\fq).
\end{gather*}
In the Riemann sum $\sR_\Lambda(n)$ the element $\beta$ runs over the elements of $\OF\smallsetminus\fq$ which are coprime to $C(\pi)$, and in the dual sum $\sD_\Lambda(n)$ the element $\xi$ runs over the nonzero elements of $\ff=\fq^{-1}\fd^{-1}\fr^{-1}$.
\end{lemma}

\begin{proof}
We apply the Poisson summation formula \eqref{eq:Poisson} to $\Phi:=\Phi_\infty(\cdot/\Lambda)\otimes\Phi_\fin\otimes\Phi_\fq$, where $\Phi_\fq(x):=\bom_\fq(x)\bpsi_\fq(n\bar x/\alpha)$ for $x\in\cO_\fq$ and $\Phi_\fq(x):=0$ for $x\notin\cO_\fq$. Since $n\in\cO_\fq$, the function $\Phi_\fq$ is invariant under translation by $\fq\cO_\fq$, so that $\Phi$ is a Schwartz--Bruhat function. For $\xi\in\alpha^{-1}\cO_\fq$ we have
\[
\widehat\Phi_\fq(\xi)=\frac1Q\sum_{x\in(\OF/\fq)^\times}\bom_\fq(x)\,\bpsi_\fq\Big(\frac{n\bar x}{\alpha}\Big)\bpsi_\fq(\xi x)=\frac{S_\omega(\xi\alpha,n;\fq)}{Q},
\]
and $\widehat\Phi_\fq(\xi)=0$ if $v_\fq(\xi)\le-2$, as one sees by integrating over the cosets of $\fq\cO_\fq$. In particular $\widehat\Phi_\fq(0)=Z_\fq(\omega,n)$ by \eqref{eq:inverted}, and the term $\xi=0$ on the right-hand side of \eqref{eq:Poisson} equals $c_F|\Lambda|Z_\fq(\omega,n)$. Dividing by $c_F|\Lambda|$ gives \eqref{eq:keyid}. The ranges of $\beta$ and $\xi$ follow from the supports of $\Phi_v$ and $\widehat\Phi_v$.
\end{proof}

The identity \eqref{eq:keyid} has a transparent meaning. Its left-hand side is the integral of $x\mapsto\bom_\fq(x)\bpsi_\fq(n\bar x/\alpha)$ with respect to the Haar measure of $\cO_\fq$. By the Poisson summation formula applied to $\Phi_\infty(\cdot/\Lambda)\otimes\Phi_\fin\otimes\mathbf 1_{\cO_\fq}$, the measure $(c_F|\Lambda|)^{-1}\sum_\beta\Phi_\infty(\beta/\Lambda)\Phi_\fin(\beta)\delta_\beta$ on $\OF$ is, up to $O(Q^{-B})$ for balanced $\Lambda$ with $|\Lambda|\ge Q^\eps$, a probability measure \cite[Lemma 7.1]{Ber26}, whose image in $\OF/\fq$ approximates the Haar measure; the difference is governed by its Fourier coefficients at the nonzero frequencies $\xi$ of the dual lattice, which is $\fq^{-1}\fd^{-1}$ up to the fixed ideal $\fr$. If $|\Lambda|\le Q^{1-\eps}$, two distinct sample points are incongruent modulo $\fq$ \cite[Remark 7.2]{Ber26}, since a nonzero element of $\fq$ has norm at least $Q$, while $\Nm(\beta-\beta')\ll|\Lambda|$ for two sample points $\beta,\beta'$. The number $c_F|\Lambda|$ of sample points plays the role of the parameter $R$ of \cite{HN18} and of the inverse mesh $Np/T$ of the Riemann sums in \cite[(2) and Lemma 18]{Sch22}, and the dual sum has length $\asymp Q/|\Lambda|$.

\begin{remark}[(Comparison with {\cite[\S7]{Ber26}})]\label{rem:Berta7}
Berta applies the Poisson summation formula to the function
\[
\delta\mapsto\sum_\eta\eta(\delta)\,\bchi(\iota_\fq(\delta))\,I_t(\varphi,\eta,\chi|_{C\ell})\,V_0(\delta\Delta^{-1}),
\]
in which $\eta$ runs over the characters of $(\OF/\fq)^\times$ \cite[(21)]{Ber26}. This is the same Poisson summation applied to the same $\fq$-adic data, at the level of the torus periods, where the period of the vector translated by the torus element $\iota_\fq(\delta^{-1})$ plays the role of the Fourier term $\bpsi_\fq(n\bar x/\alpha)$. In contrast to the Fourier expansion \eqref{eq:element}, the Riemann sum in \eqref{eq:keyid} cannot be reduced modulo units: the points $\beta$ and $\eps\beta$, $\eps\in\OF^\times$, are distinct sample points, and the sampling is genuinely $d$-dimensional. The units only enter through the requirement that the box be balanced (Remark~\ref{rem:conductor}).
\end{remark}

This implies the following amplified form, in which the multiplicativity of the $\fq$-adic integral is used.

\begin{lemma}[(The amplified key identity) {\cite[(30)--(31)]{Ber26}}]\label{lem:amp}
Let $(b_k)$ and $(c_l)$ be finitely supported families of complex numbers indexed by elements $k,l\in\OF\smallsetminus\fq$, such that
\[
\sum_kb_k\,\bom_\fq(k)=\sum_lc_l\,\omega_\fq(l)=1.
\]
Then for every $n\in\cO_\fq$
\begin{equation}\label{eq:amp}
Z_\fq(\omega,n)=\sum_{k,l}b_kc_l\big(\sR_\Lambda(kn\bar l)-\sD_\Lambda(kn\bar l)\big),
\end{equation}
and in the Riemann sums
\[
\sR_\Lambda(kn\bar l)=\frac1{c_F|\Lambda|}\sum_{\beta\in F}\Phi_\infty\Big(\frac\beta\Lambda\Big)\Phi_\fin(\beta)\,\bom_\fq(\beta)\,\bpsi_\fq\Big(\frac{kn\,\overline{l\beta}}{\alpha}\Big).
\]
\end{lemma}

\begin{proof}
By Lemma~\ref{lem:gauss}~(i), $Z_\fq(\omega,kn\bar l)=\bom_\fq(k)\omega_\fq(l)Z_\fq(\omega,n)$, hence
\[
\sum_{k,l}b_kc_l\,Z_\fq(\omega,kn\bar l)=Z_\fq(\omega,n).
\]
Applying \eqref{eq:keyid} with $kn\bar l$ in place of $n$ gives \eqref{eq:amp}, and the formula for $\sR_\Lambda(kn\bar l)$ follows from $\bar l\,\bar\beta\equiv\overline{l\beta}\bmod\fq$.
\end{proof}

\begin{definition}[(The amplifier) {\cite[\S9]{Ber26}}]\label{def:amplifier}
Let $K,L\in F_\infty^\times$ be balanced with $Q^\eps\le|L|$ and $4|L|\le|K|\le Q^{1-\eps}$. Let $\cK$ (resp.\ $\cL$) be a set of generators $k$ (resp.\ $l$) of the principal prime ideals not dividing $\fq\fa\fd C(\pi)$ with norm in $[|K|,2|K|]$ (resp.\ $[|L|,2|L|]$), chosen with $|k_v|\asymp_F|K|^{1/d}$ and $|l_v|\asymp_F|L|^{1/d}$ at every $v\in\Sinf$, which is possible by choosing the generators in the fundamental domain $\cD$ \cite[Lemma 3.4]{Ber26}. Then $\cK\cap\cL=\emptyset$. We put $b_k:=\omega_\fq(k)/|\cK|$ and $c_l:=\bom_\fq(l)/|\cL|$, so that $\sum_kb_k\bom_\fq(k)=\sum_lc_l\omega_\fq(l)=1$, and $|b_k|\ll\cQ^\eps|K|^{-1}$, $|c_l|\ll\cQ^\eps|L|^{-1}$ by the prime ideal theorem in the principal class \cite{Lan94}.
\end{definition}

\begin{remark}[(The amplifier as an average over torus translates)]\label{rem:torus}
The substitution $n\mapsto kn\bar l$ corresponds to the translation $u\mapsto uk\bar l$ of the integration variable in Definition~\ref{def:Zq}, that is, to the action of the torus element $\iota_\fq(kl^{-1})$ on the local data at $\fq$, under which $Z_\fq(\omega,\cdot)$ transforms by the character $\bom_\fq(k)\omega_\fq(l)$; this is the role played by the measure $\sigma$ in \cite[\S1.3]{Ven10} and \cite[\S2.5.3]{MV10}, where it is observed that such a measure acts as an amplifier. Over $F$ the elements $k$ and $l$ are global and act at all places: at $\fq$ by the torus translation, at the archimedean places by rescaling the archimedean phases, which is why their generators must be balanced, and at the places dividing $l$ by producing the moduli $l\beta\fa$ after the reciprocity step.
\end{remark}

\subsection{The exact decomposition of the periods}

For $I\in\cI$, $y\in\cD$ and $u\in F_\infty^\times$ we put $r:=|y|_\infty/\Nm(I)$ and
\begin{equation}\label{eq:wIy}
w_{I,y}(u):=\frac{f(r)g(r/Y)\Nm(I)^{1/2}}{\Nm(\fn_I)}\prod_{v\in\Sinf}|u_v|_v^{-1/2}\,U\Big(\frac{N^{n_v/d}|u_v|_v|y_v|_v}{H_v}\Big)\mathbf 1_{u_vy_v>0\ (v\text{ real})},
\end{equation}
and for a balanced $\Lambda\in F_\infty^\times$ and the amplifier of Definition~\ref{def:amplifier}
\begin{gather}
\sF^\omega_{I,y}:=\frac1{c_F|\Lambda|\sqrt N}\sum_{k,l}b_kc_l\sum_{\beta\in F}\Phi_\infty\Big(\frac\beta\Lambda\Big)\Phi_\fin(\beta)\,\bom_\fq(\beta)\!\!\sum_{\gamma\in\fn_I^{-1}\smallsetminus\{0\}}\!\!\frac{a(1,(\gamma)\fn_I)}{\omega_\infty(\gamma)}\,w_{I,y}\Big(\frac\gamma\fz\Big)\bpsi_\fq\Big(\frac{k\gamma\,\overline{l\beta}}\alpha\Big),\label{eq:F}\\
\sO^\omega_{I,y}:=\frac1{c_FQ\sqrt N}\sum_{k,l}b_kc_l\sum_{\xi\in\ff\smallsetminus\{0\}}\widehat\Phi_\infty(\xi\Lambda)\widehat\Phi_\fin(\xi)\!\!\sum_{\gamma\in\fn_I^{-1}\smallsetminus\{0\}}\!\!\frac{a(1,(\gamma)\fn_I)}{\omega_\infty(\gamma)}\,w_{I,y}\Big(\frac\gamma\fz\Big)S_\omega(\xi\alpha,k\gamma\bar l;\fq).\label{eq:O}
\end{gather}

\begin{proposition}[(The exact decomposition of the periods)]\label{prop:decomp}
For every $f$ as in Lemma~\ref{lem:int2sum}, every $Y>0$ and every balanced $\Lambda\in F_\infty^\times$,
\[
\hw^{-1}S_f(Y)=\sum_{I\in\cI}\omega(I)\int_\cD\big(\sF^\omega_{I,y}-\sO^\omega_{I,y}\big)\dx y,
\]
where in \eqref{eq:F} the element $\beta$ runs over $\OF\smallsetminus\fq$ coprime to $C(\pi)$. All sums are finite or converge absolutely. The integrand vanishes unless $g(r/Y)\ne0$, which defines a set of $y\in\cD$ of measure $\ll1$, and for these $y$ we have $w_{I,y}(u)=\kappa_{I,y}\prod_vw_v(u_v)$ with $|\kappa_{I,y}|\ll\log\cQ$ and functions $w_v\in C_c^\infty(F_v^\times)$ of $|u_v|$, times the indicator function of a half-line at a real place, supported in $c_0\le|u_v|\le c_0^{-1}$, with $(r\partial_r)^nw_v\ll_n1$, uniformly in $I$, $y$ and $Y$, for some $c_0\in(0,1)$ depending only on $F$ and the fixed functions.
\end{proposition}

\begin{proof}
In \eqref{eq:element} we have, by \eqref{eq:testvector}, $\omega_\infty(y)W_\infty(a_1(\gamma y))=\omega_\infty(\gamma)^{-1}\hw|\gamma y|_\infty^{1/2}\prod_vU(|\gamma_vy_v|_v/H_v)$ if $\gamma_vy_v>0$ at the real places, and zero otherwise. With $W_\fin(a_1(\gamma I))=a(1,(\gamma)\fn_I)/(|\gamma|_\infty\Nm\fn_I)$, since $\Nm((\gamma))=|\gamma|_\infty$, and $\rho_Y(r)r^{1/2}=f(r)g(r/Y)$, $|y|_\infty^{1/2}r^{-1/2}=\Nm(I)^{1/2}$ and $|\gamma|_\infty^{-1/2}=N^{-1/2}|\gamma/\fz|_\infty^{-1/2}$, the term $\gamma$ of \eqref{eq:element} equals
\[
\omega(I)\,\hw\,N^{-1/2}\,Z_\fq(\omega,\gamma)\,\frac{a(1,(\gamma)\fn_I)}{\omega_\infty(\gamma)}\,w_{I,y}\Big(\frac\gamma\fz\Big).
\]
Inserting the amplified key identity \eqref{eq:amp} with $n=\gamma\in\OF\subset\cO_\fq$ gives the claim. All sums are finite or converge absolutely: for fixed $y$ only finitely many $\gamma$ contribute, the sums over $k$, $l$ and $\beta$ are finite, and the sum over $\xi$ converges rapidly. The properties of $w_{I,y}$ follow from \eqref{eq:wIy}, since $|y_v|_v\asymp(Y\Nm(I))^{n_v/d}$ for $y\in\cD$ with $g(r/Y)\ne0$ by Remark~\ref{rem:choice}~(d), so that $N^{n_v/d}|y_v|_v/H_v\asymp1$, and $|f|\ll\log\cQ$.
\end{proof}

\begin{remark}[(The two sums as sums of periods)]\label{rem:horocyclesums}
For $x\in\cO_\fq$ let
\[
\cP_Y(x):=\sum_{I\in\cI}\omega(I)\int_\cD\rho_Y\Big(\frac{|y|_\infty}{\Nm(I)}\Big)\omega_\infty(y)\,\varphi_1\Big(a_1(Iy)\,u_{12}\Big(\Big[-\frac x\alpha\Big]_\fq\Big)\Big)\dx y
\]
be the period at the rational horocycle point $u_{12}([-x/\alpha]_\fq)$. By \eqref{eq:addtwist},
\[
\varphi_1\big(a_1(Iy)\,u_{12}([-x/\alpha]_\fq)\big)=\sum_\gamma\bpsi_\fq(\gamma x/\alpha)\,W_\fin\big(a_1(\gamma I)\big)W_\infty\big(a_1(\gamma y)\big),
\]
since $\psi_\fq(-\gamma x/\alpha)=\bpsi_\fq(\gamma x/\alpha)$, and for $x\in\cO_\fq^\times$ this is the period of the translate $\varphi'=\pi(u_{12}([-\alpha^{-1}]_\fq))\varphi$ at the torus point $a_1(Iy\,\iota_\fq(x))$, by the argument of Remark~\ref{rem:Bertaperiod}. Opening the Kloosterman sum $S_\omega(\xi\alpha,k\gamma\bar l;\fq)=\sum_x\bom_\fq(x)\bpsi_\fq(\xi x)\bpsi_\fq(\gamma k\overline{lx}/\alpha)$, Proposition~\ref{prop:decomp} becomes $S_f(Y)=\sF-\sO$ with
\begin{align*}
\sF&=\frac1{c_F|\Lambda|}\sum_{k,l}b_kc_l\sum_{\beta\in F}\Phi_\infty\Big(\frac\beta\Lambda\Big)\Phi_\fin(\beta)\,\bom_\fq(\beta)\,\cP_Y\big(k\,\overline{l\beta}\big),\\
\sO&=\frac1{c_FQ}\sum_{k,l}b_kc_l\sum_{\xi\in F^\times}\widehat\Phi_\infty(\xi\Lambda)\,\widehat\Phi_\fin(\xi)\sum_{x\in(\OF/\fq)^\times}\bom_\fq(x)\,\bpsi_\fq(\xi x)\,\cP_Y\big(k\,\overline{lx}\big).
\end{align*}
For $\omega$ of finite order and up to the normalization of the measures and of $V_0=c_F^{-1}\Phi_\infty\otimes\Phi_\fin$, and with $\Delta=\Lambda$, these are the integrals over the height of the amplified sums $\cF_t^\chi$ and $\cO_t^\chi$ of \cite[(30)--(31)]{Ber26}, taken for our vector.
\end{remark}

\begin{remark}[(The conductor lowering mechanism)]\label{rem:conductor}
By Lemma~\ref{lem:recip} with $n=k\gamma$ and $l\beta$ in place of $\beta$, the $\fq$-adic phase of the Fourier term $\gamma$ in $\sF^\omega_{I,y}$ is
\[
\bpsi_\fq\Big(\frac{\gamma k\,\overline{l\beta}}{\alpha}\Big)=\bpsi_\infty\Big(-\frac{k\gamma}{\alpha l\beta}\Big)\prod_{v<\infty,\,v\ne\fq}\bpsi_v\Big(-\frac{k\gamma}{\alpha l\beta}\Big),
\]
and the finite product is an additive character of $\OF/l\beta\fa$. For the contributing terms, $\gamma$, $k$, $l$, $\beta$ and $\alpha$ are balanced (Lemma~\ref{lem:element}, the choice of $\alpha$, $k$ and $l$, and the support of $\Phi_\infty$ for balanced $\Lambda$), so that $|k\gamma/(\alpha l\beta)|_v\asymp(|K|N/(Q|L||\Lambda|))^{n_v/d}$ at every $v\in\Sinf$. Hence the archimedean phase does not oscillate if $|K|N\le Q^{1-\eps}|\Lambda||L|$, which is the condition \cite[(32)]{Ber26} and the analogue of \cite[(3.8)]{HN18}. The finite factor is an additive character of modulus $l\beta\fa$, of norm $\asymp|L||\Lambda|$, which is much smaller than $Q$. Thus $\sF^\omega_{I,y}$ consists of periods at rational horocycle points of modulus $l\beta\fa$, with the archimedean phase $\bpsi_\infty(-k\gamma/(\alpha l\beta))$ and the twist $\omega_\infty(\gamma)^{-1}$, to which the Voronoi summation formula is applied.
\end{remark}

\subsection{The complete correlation of twisted Kloosterman sums}

For the dual sum the following exact evaluation is needed.

\begin{lemma}[(Complete correlation of twisted Kloosterman sums) {\cite[\S5.2]{HN18}}]\label{lem:corr}
For $m_1,m_2\in\cO_\fq$ and $n_1,n_2\in\cO_\fq^\times$ we have
\[
\sum_{\gamma\in\OF/\fq}S_\omega(m_1,n_1\gamma;\fq)\,\overline{S_\omega(m_2,n_2\gamma;\fq)}=Q\,\omega_\fq(n_2\bar n_1)\,c_\fq(m_1-m_2n_2\bar n_1).
\]
In particular, the absolute value of the left-hand side equals $Q(Q-1)$ if $m_1n_1\equiv m_2n_2\bmod\fq$, and $Q$ otherwise, and $|c_\fq(m)|\le Q\,\mathbf 1_{m\in\fq\cO_\fq}+1$.
\end{lemma}

\begin{proof}
Opening the Kloosterman sums and executing the sum over $\gamma$ gives
\[
\sum_{x_1,x_2\in(\OF/\fq)^\times}\bom_\fq(x_1)\omega_\fq(x_2)\,\bpsi_\fq\Big(\frac{m_1x_1-m_2x_2}{\alpha}\Big)\sum_{\gamma\in\OF/\fq}\bpsi_\fq\Big(\frac{\gamma(n_1\bar x_1-n_2\bar x_2)}{\alpha}\Big).
\]
The inner sum equals $Q$ if $n_1\bar x_1\equiv n_2\bar x_2$, that is, $x_2\equiv n_2\bar n_1x_1$, and vanishes otherwise. Inserting $x_2=n_2\bar n_1x_1$ gives $Q\omega_\fq(n_2\bar n_1)\sum_{x_1}\bpsi_\fq(x_1(m_1-m_2n_2\bar n_1)/\alpha)$, which is the claim.
\end{proof}

\begin{remark}[(On {\cite[\S11]{Ber26}})]\label{rem:Berta11}
In the proof of \cite[Proposition 11.1]{Ber26}, after Cauchy--Schwarz and the Poisson summation formula in $\gamma$, only the zero frequency contributes. It is the complete correlation sum $\mathcal C_\eta(k_1l_1^{-1}\delta_1,k_2l_2^{-1}\delta_2,0;1,\bpsi_{v_\fq})$ of normalized twisted Kloosterman sums, and it is bounded there by $\Nm((k_1l_1^{-1}\delta_1-k_2l_2^{-1}\delta_2,\fq))$, with reference to \cite[Lemma 4.3]{Ber26}. As we read its statement, that lemma gives this bound when the two arguments are congruent modulo $\fq$, and $O(Q^{1/2})$ otherwise. For the non-congruent arguments we therefore use Lemma~\ref{lem:corr}: with $m_1=m_2=1$ it shows that $|\mathcal C_\eta(\omega_1,\omega_2,0;1,\bpsi_{v_\fq})|$ equals $Q-1$ if $\omega_1\equiv\omega_2\bmod\fq$ and $1$ otherwise, which is the bound used in \cite[\S11]{Ber26}. With it, the last display of the proof of \cite[Proposition 11.1]{Ber26} gives the pointwise bound with the factor $|\Delta KL|^{-1/2}$, which is the one in \cite[Proposition 9.2]{Ber26} and the one we need. The proofs of \S\ref{sec:general} and \S\ref{sec:linF} use Lemma~\ref{lem:corr} directly and do not depend on this point.
\end{remark}

\subsection{Analytic and arithmetic tools}\label{sec:tools}

\begin{lemma}[(Rankin--Selberg) {\cite[(27) and Lemma 8.5]{Ber26}}, {\cite[(2.5)]{HN18}}, {\cite[Lemma 3.1]{Lin21}}]\label{lem:RS}
We have $\sum_{\Nm\fn\le X}|a(1,\fn)|^2\ll X$. For the Fourier--Whittaker coefficients $a(\fm,\fn)$ of $\pi$ and of $\tpi$, indexed by pairs of integral ideals and normalized as in \cite[\S8.3]{Ber26}, we have $\sum_{\Nm\fm\le M,\,\Nm\fn\le X}|a(\fm,\fn)|^2\ll(MX)^{1+\eps}$, and consequently $\sum_{\Nm(\fm^2\fn)\le X}|a(\fm,\fn)|^2/\Nm(\fm\fn)\ll X^\eps$.
\end{lemma}

\begin{proof}
The first two bounds are \cite[(27) and Lemma 8.5]{Ber26}, which rest on the Rankin--Selberg theory of \cite{JPSS83}; the second also follows from the first by the Hecke relations, as in \cite[(2.5)]{HN18}. The third follows from the second by a dyadic decomposition in $\Nm\fm$ and $\Nm\fn$.
\end{proof}

\begin{lemma}[(Lattice points in boxes)]\label{lem:lattice}
Let $\Gamma=c\fb\subset F_\infty$ with a fractional ideal $\fb$ and $c>0$, put $\Nm(\Gamma):=c^d\Nm\fb$, let $b_v>0$ for $v\in\Sinf$, $\mathfrak B:=\{x\in F_\infty:|x_v|\le b_v\ \forall v\}$ and $B:=\prod_vb_v^{n_v}$.
\begin{enumerate}
\item[(i)] If $B<\Nm(\Gamma)$, then $\Gamma\cap\mathfrak B=\{0\}$. In general $\#(\Gamma\cap\mathfrak B)\ll_F1+B/\Nm(\Gamma)$, and $\#((\Gamma\smallsetminus\{0\})\cap\mathfrak B)\ll_FB/\Nm(\Gamma)$.
\item[(ii)] For every lattice $\Gamma\subset F_\infty$ and every $x_0\in F_\infty$, $\#((x_0+\Gamma)\cap\mathfrak B)\le\#(\Gamma\cap2\mathfrak B)$.
\item[(iii)] For every nonzero fractional ideal $\fn$,
\[
\#\{\nu\in\mathfrak B:(\nu)=\fn\}\ll_F\big(1+\log^+(B/\Nm\fn)\big)^{r_1+r_2-1}.
\]
\item[(iv)] The number of integral ideals dividing a nonzero integral ideal $\fn$ is $\ll_\eps\Nm(\fn)^\eps$.
\end{enumerate}
The bounds depend only on the volume $B$ and on $\Nm(\Gamma)$, not on the shape of the box, and the implied constants depend only on $F$ (and $\eps$).
\end{lemma}

\begin{proof}
(i) For $0\ne\nu\in\Gamma$ the ideal $(c^{-1}\nu)\fb^{-1}$ is integral, so that
\[
\prod_v|\nu_v|^{n_v}=c^d\,\Nm\big((c^{-1}\nu)\big)\ge\Nm(\Gamma);
\]
in particular $\max_v|\nu_v|\ge\Nm(\Gamma)^{1/d}$. For the second claim let $\ell(\eps):=(n_v\log|\eps_v|)_v$; by Dirichlet's unit theorem \cite[Chapter I, \S7]{Neu99} $\ell(\OF^\times)$ is a lattice of full rank in the hyperplane $\{x\in\R^{\Sinf}:\sum_vx_v=0\}$, and we let $c_1$ be the diameter of a fundamental domain in the maximum norm. The vector $a_v:=n_v\log(B^{1/d}/b_v)$ lies in the hyperplane, so there is $\eps\in\OF^\times$ with $|n_v\log|\eps_v|-a_v|\le c_1$ for all $v$, that is, $|\eps_v|b_v\le e^{c_1}B^{1/d}$. Multiplication by $\eps$ maps $\Gamma$ bijectively to itself and $\mathfrak B$ into the balanced box of side $e^{c_1}B^{1/d}$. Since distinct points of $\Gamma$ have distance at least $\Nm(\Gamma)^{1/d}$ in the maximum norm, the boxes of side $\Nm(\Gamma)^{1/d}/2$ around them are disjoint, and the balanced box contains $\ll_F(1+B^{1/d}/\Nm(\Gamma)^{1/d})^d\ll1+B/\Nm(\Gamma)$ of them. The last claim follows, since there are no nonzero points if $B<\Nm(\Gamma)$. (ii) If $x,x'\in(x_0+\Gamma)\cap\mathfrak B$, then $x-x'\in\Gamma\cap2\mathfrak B$; fix one point $x'$. (iii) The generators of $\fn$ are $\eps\nu_0$, $\eps\in\OF^\times$. The condition $\eps\nu_0\in\mathfrak B$ reads $\ell(\eps)_v\le c_v:=n_v\log(b_v/|\nu_{0,v}|)$ for all $v$, with $\sum_vc_v=\log(B/\Nm\fn)=:S$. If $S<0$ there is no solution; otherwise every solution satisfies $c_v-S\le\ell(\eps)_v\le c_v$, so that $\ell(\eps)$ lies in a cube of side $S$ in the hyperplane, which contains $\ll_F(1+S)^{r_1+r_2-1}$ points of the lattice $\ell(\OF^\times)$, and $\ell$ has the finite kernel $\mu(F)$. (iv) is the divisor bound in $\OF$.
\end{proof}

The same argument with $\fb=\OF$ shows that every principal ideal has a generator $k$ with $|k_v|\asymp_F\Nm(k)^{1/d}$ at every $v\in\Sinf$; this gives the balanced generators of the amplifier. By (iii), the Rankin--Selberg bound of Lemma~\ref{lem:RS} holds for sums over the elements of a box of volume $\cQ^{O(1)}$ in a fixed fractional ideal, with an additional factor $(\log\cQ)^{r_1+r_2-1}$. We call a box $\{|\nu_v|\le b_v\ \forall v\}$ \emph{$\cQ^{O(\eps)}$-balanced} if $b_v\le\cQ^{O(\eps)}(\prod_wb_w^{n_w})^{1/d}$ for all $v$; by (i), the number of nonzero points of a fixed fractional ideal in such a box, or in any box, is $\ll B$, and zero if $B<\Nm\fb$.

\begin{lemma}[(Integration by parts) {\cite[Lemma 8.1]{BKY13}}]\label{lem:ibp}
Let $Y_0\ge1$, $X_0,U_0,R_0>0$, $Q_0\ge1$, and let $a\in C_c^\infty([\alpha_0,\beta_0])$ and $\phi$ smooth and real-valued on $[\alpha_0,\beta_0]$ with $a^{(j)}\ll_jX_0U_0^{-j}$, $|\phi'|\ge R_0$ and $\phi^{(j)}\ll_jY_0Q_0^{-j}$ for $j\ge2$. Then
\[
\int_{\alpha_0}^{\beta_0}a(x)e^{i\phi(x)}dx\ll_A(\beta_0-\alpha_0)X_0\big[(Q_0R_0/\sqrt{Y_0})^{-A}+(R_0U_0)^{-A}\big]\qquad(A\ge0).
\]
\end{lemma}

We apply Lemma~\ref{lem:ibp} to integrals over $F_\infty$ by integrating in one real coordinate at a time: at a real place in $x_v$, and at a complex place in $\mathrm{Re}(x_v)$ or $\mathrm{Im}(x_v)$. For $\zeta\in\C$ the gradient of $x\mapsto\Tr_{\C/\R}(\zeta x)=2\,\mathrm{Re}(\zeta x)$ with respect to $(\mathrm{Re}\,x,\mathrm{Im}\,x)$ is $2(\mathrm{Re}\,\zeta,-\mathrm{Im}\,\zeta)$, so that one of the two partial derivatives has absolute value $\ge\sqrt2|\zeta|$.

\begin{lemma}[(Voronoi summation over $F$) {\cite[Corollary 6.2 and (37)--(38)]{Ber26}}, \cite{IT13}, {\cite[Proposition 4.2]{Qi24}}]\label{lem:voronoi}
Let $\fc$ be an integral ideal coprime to $\fq C(\pi)$, let $\gamma\mapsto e(\gamma)$ be an additive character of $\fn_I^{-1}$ trivial on $\fc\fn_I^{-1}$ whose conductor differs from $\fc$ by a divisor of $\fd$, as in Lemma~\ref{lem:recip}, and let $W(u)=\kappa\prod_vW_v(u_v)$ with $W_v\in C_c^\infty(F_v^\times)$. Then, up to factors of absolute value one and constants depending polynomially on $C(\pi)$ and $\Nm\fd$, which we suppress,
\begin{equation}\label{eq:voronoi}
\sum_{\gamma\in\fn_I^{-1}\smallsetminus\{0\}}a(1,(\gamma)\fn_I)\,e(\gamma)\,W\Big(\frac\gamma\fz\Big)=\Nm(\fc)\sum_{\fm\mid\fc}\sum_\mu\frac{\widetilde a(\fm,\mu)}{\Nm(\fm)\Nm(\mu)}\,\mathcal K_e(\mu;\fc/\fm)\,\cU\Big(\frac{\Nm(\fm)^{2/d}N^{1/d}}{\Nm(\fc)^{3/d}}\,\mu\Big),
\end{equation}
where $\mu$ runs over the nonzero elements of a lattice $\Gamma_\fm=c_\fm\fb_\fm$, a fractional ideal $\fb_\fm$ depending on $\fm$ and $\fc$ scaled by a constant $c_\fm>0$, with $\Nm(\Gamma_\fm)\asymp1$; the arithmetic factors depend on $\mu$ through the element $c_\fm^{-1}\mu$ of $\fb_\fm$, $\Nm(\mu):=|\mu|_\infty$, and:
\begin{enumerate}
\item[(V1)] the coefficients $\widetilde a(\fm,\mu)$ are Fourier--Whittaker coefficients of $\tpi$, indexed by $\fm$ and the ideal of $\mu$ times a fixed ideal, and satisfy Lemma~\ref{lem:RS};
\item[(V2)] $\mathcal K_e(\mu;\fb')$ is a product over the primes of $\fb'$ of the local Kloosterman sums of \cite[\S4.2]{Ber26}, it depends on $e$ only through the restriction of $e$ to $\fn_I^{-1}$ modulo $\fb'\fn_I^{-1}$, and $|\mathcal K_e(\mu;\fb')|\le\tau(\fb')\Nm(\fb')^{1/2}\Nm((\mu,\fb'))^{1/2}$ (Weil);
\item[(V3)] $\cU(x)=\kappa\prod_v\cB_{\pi_v}[W_v](x_v)$, where the Bessel transform $\cB_{\pi_v}[V]$ of $V\in C_c^\infty(F_v^\times)$ is characterized by
\begin{equation}\label{eq:lfe}
\int_{F_v^\times}\cB_{\pi_v}[V](y)\,\eta(y)^{-1}|y|_v^{s-1}\dx y=\gamma(1-s,\pi_v\otimes\eta,\bpsi_v)\int_{F_v^\times}V(y)\,\eta(y)|y|_v^{-s}\dx y
\end{equation}
for all unitary characters $\eta$ of $F_v^\times$ and $\mathrm{Re}(s)$ large \cite{IT13}, \cite[\S6.1]{Ber26}.
\end{enumerate}
\end{lemma}

The gamma factor in \eqref{eq:lfe} is $\gamma(1-s,\pi_v\otimes\eta,\bpsi_v)=\eps(\pi_v\otimes\eta,\bpsi_v)L(s,\tpi_v\otimes\eta^{-1})/L(1-s,\pi_v\otimes\eta)$ with $|\eps(\pi_v\otimes\eta,\bpsi_v)|=1$. For a real place and a principal series $\pi_v=\boxplus_j\sgn^{\delta_j}|\cdot|^{\alpha_j}$, Mellin inversion of \eqref{eq:lfe} gives the classical Hankel transforms of \cite[\S3]{Lin21} and \cite{Qi20}: the Bessel transforms of $V$ supported in $y>0$ are combinations of $x\int_0^\infty V(y)J_{\pi,\pm}(xy)\dx y$, $J_{\pi,\pm}=\frac12(j_{(-\alpha,\delta)}\pm j_{(-\alpha,\delta+e)})$, $e=(1,1,1)$, with $j_{(\alpha,\delta)}(x)=\frac1{2\pi i}\int G_{(\alpha,\delta)}(s)x^{-s}ds$ and
\[
G_{(\alpha,\delta)}(s)=\prod_{j=1}^3G_{\delta_j}(s+\alpha_j),\qquad G_0(s)=2(2\pi)^{-s}\Gamma(s)\cos\frac{\pi s}2,\quad G_1(s)=2i(2\pi)^{-s}\Gamma(s)\sin\frac{\pi s}2.
\]
By the duplication and reflection formulas, $G_\delta(s)=i^\delta\,\Gamma_\R(s+\delta)/\Gamma_\R(1-s+\delta)$, so that $G_{(-\alpha,\delta)}(s)=i^{\delta_1+\delta_2+\delta_3}L(s,\tpi_v)/L(1-s,\pi_v)$, in accordance with \eqref{eq:lfe} up to a sign. For a general generic unitary $\pi_v$ the transforms are defined by \eqref{eq:lfe} \cite{IT13}, \cite{Qi20}, \cite{MS06}. In all cases we use only \eqref{eq:lfe}, the holomorphy of $L(s,\tpi_v\otimes\eta^{-1})$ in $\mathrm{Re}(s)>\theta_v$ for some $\theta_v<\frac12$ \cite{JS81}, and Stirling's formula.

\begin{lemma}[(Correlation sums of Kloosterman sums over $F$) {\cite[Lemmas 4.3 and 4.4]{Ber26}}, {\cite[Lemma 2]{HN18}}]\label{lem:corrsums}
Let $\fb_1,\fb_2$ be integral ideals coprime to $\fq C(\pi)$, $\fb:=[\fb_1,\fb_2]$, let $t_i$ be units modulo $\fb_i$, and for $\eta$ in the dual lattice let $\cC(\eta)$ be the complete sum over $a\in\OF/\fb$ of $\mathcal K(t_1a;\fb_1)\mathcal K(t_2a;\fb_2)$ against the additive character $a\mapsto\bpsi_\fb(\eta a)$, in the unnormalized form of \cite[\S4.3]{Ber26}. Then:
\begin{enumerate}
\item[(C1)] $|\cC(\eta)|\le2^{O(\omega(\fb))}\Nm(\fb_1\fb_2\fb)^{1/2}\Nm((\eta,\fb))^{1/2}$; more precisely, with an element $\Delta$ of the residue ring modulo $\fb$ depending only on $t_1,t_2,\fb_1,\fb_2$,
\[
|\cC(\eta)|\le2^{O(\omega(\fb))}\Nm(\fb_1\fb_2\fb)^{1/2}\Nm((\Delta,\eta,\fb))\Nm((\eta,\fb))^{-1/2};
\]
\item[(C2)] $\cC(0)=0$ if $\fb_1\ne\fb_2$, and $|\cC(0)|\le\Nm(\fb)\sum_{\fh\mid(\fb,(t_1-t_2))}\Nm\fh$ if $\fb_1=\fb_2=\fb$.
\end{enumerate}
\end{lemma}

\begin{proof}
(C1) is the product over the primes of $\fb$ of \cite[Lemmas 4.3 and 4.4]{Ber26}, written for unnormalized Kloosterman sums, with $\min(l,x,y)\le y$ in the notation of \cite[Lemma 4.3]{Ber26}; in residue characteristic $2$ the last step of the proof of \cite[Lemma 4.3]{Ber26} for $l\ge2$ is replaced by the argument of \cite[Appendix A, (A.2)]{HN18}, at the cost of a bounded factor. Over $\Q$, (C1) is \cite[Lemma 2]{HN18} in the form \cite[Lemma 3.8]{Lin21}. The vanishing in (C2) is part of \cite[Lemma 4.4]{Ber26}. If $\fb_1=\fb_2=\fb$, we open the Kloosterman sums and sum over $a$; the orthogonality of the additive characters of $\OF/\fb$ forces a linear relation between the two summation variables, and what remains is $\Nm(\fb)$ times the Ramanujan sum $c_\fb(t_1-t_2)$ of $\OF/\fb$, with $|c_\fb(m)|\le\sum_{\fh\mid(\fb,(m))}\Nm\fh$.
\end{proof}

\section{Number fields: general archimedean twists}\label{sec:general}

In this section we prove the following bound, which is part (b) of Theorem~\ref{thm:A}: for every unitary Hecke character $\omega$ of $F^\times\backslash\A^\times$ whose conductor is a prime ideal $\fq\nmid C(\pi)\fd$ and whose archimedean conductor satisfies $\cX(\omega)\le\Nm(\fq)^{1/17}/2$,
\[
L(\tfrac12,\pi\otimes\omega)\ll_{F,\pi,\eps}\cX(\omega)^{19/18}\,\Nm(\fq)^{3/4-1/36+\eps}.
\]
The archimedean parameters $(a_v,T_v)$ and $(m_v,T_v)$ of $\omega$ vary independently from place to place, constrained only by $\omega_\fq(\eps)\omega_\infty(\eps)=1$ for the units (Lemma~\ref{lem:hecke}), and for this reason they cannot in general be removed (Remark~\ref{rem:examples}). We use the twisted vector of \S\ref{sec:gafe}, whose local zeta integral does not depend on $\omega_\infty$ and whose reflection formula is exact, and the exact decomposition of \S\ref{sec:keyid}, in which the twist reappears as the factor $\omega_\infty(\gamma)^{-1}$ of the Fourier coefficients. The estimates of the two sums follow \cite[\S\S10--11]{Ber26} in the arrangement of \cite[\S\S5--6]{Lin21}; the archimedean twist is controlled by the bounds for the Bessel transforms of twisted weights in Proposition~\ref{prop:bessel}, and the unbalanced boxes which it produces by the lattice point counts of Lemma~\ref{lem:lattice}.

\begin{theorem}[(General archimedean twists over $F$)]\label{thm:general}
Let $\omega$ be a unitary Hecke character of $F^\times\backslash\A^\times$ whose conductor is a prime ideal $\fq\nmid C(\pi)\fd$, and let $\cX=\cX(\omega)$ and $Q=\Nm\fq$.
\begin{enumerate}
\item[(a)] If $\cX\le Q$, then
\[
L(\tfrac12,\pi\otimes\omega)\ll_{F,\pi,\eps}\cX^3\,Q^{3/4-1/36+\eps}.
\]
\item[(b)] If $\cX\le Q^{1/17}/2$, then
\[
L(\tfrac12,\pi\otimes\omega)\ll_{F,\pi,\eps}\cX^{19/18}\,Q^{3/4-1/36+\eps}=C(\omega)^{3/4-1/36+\eps}\,\cX^{1/3-\eps}.
\]
\end{enumerate}
\end{theorem}

\begin{corollary}[(Hecke characters of prime conductor)]\label{cor:bounded}
Let $\fq\nmid C(\pi)\fd$ be prime.
\begin{enumerate}
\item[(i)] For every $\eps>0$ and every Hecke character $\omega$ of conductor $\fq$ with $\cX(\omega)\le Q^{3\eps}$ we have $L(\frac12,\pi\otimes\omega)\ll_{F,\pi,\eps}C(\omega)^{3/4-1/36+2\eps}$.
\item[(ii)] For every $B\ge1$ and every Hecke character $\omega$ of conductor $\fq$ with $\cX(\omega)\le B$ we have $L(\frac12,\pi\otimes\omega)\ll_{F,\pi,B,\eps}Q^{3/4-1/36+\eps}$. There is $C_F$, depending only on $F$, such that every nontrivial character of $(\OF/\fq)^\times$ is the restriction to $\cO_\fq^\times$ of a Hecke character of conductor $\fq$ with $\cX(\omega)\le C_F$.
\item[(iii)] For $\cX(\omega)\le Q^{1/17}/2$ the bound of Theorem~\ref{thm:general}~(b) is subconvex in the hybrid sense: it is at most $C(\omega)^{3/4}Q^{-1/102+\eps}$.
\end{enumerate}
\end{corollary}

Thus Berta's bound $L(\frac12,\pi\otimes\chi)\ll Q^{3/4-1/36+\eps}$ \cite[Theorem 1.1]{Ber26} holds for every Hecke character of conductor $\fq$ whose archimedean type is bounded, and in particular, for every character of $(\OF/\fq)^\times$, for its extensions with bounded archimedean type; this makes \cite[Remark 1.3]{Ber26} explicit. For $\Q(i)$ and $\fq=(2+i)$ these extensions are never of finite order. For parallel twists we obtain the following.

\begin{corollary}[(Parallel twists, small $T$)]\label{cor:parallelsmall}
Let $\chi$ be a Hecke character of finite order whose conductor is a prime $\fq\nmid C(\pi)\fd$. For $(1+|T|)^d\le Q^{1/17}/2$,
\[
L(\tfrac12+iT,\pi\otimes\chi)\ll_{F,\pi,\eps}(1+|T|)^{19d/18}\,Q^{3/4-1/36+\eps}.
\]
\end{corollary}

In \S\ref{sec:linF} we combine Corollary~\ref{cor:parallelsmall} with the hybrid method of \S\ref{sec:hybrid} to obtain the bound $(Q(1+|T|)^d)^{3/4-1/36+\eps}$ for all $T$.

\subsection{The \texorpdfstring{$\fq$}{q}-aspect estimates with a twist at every archimedean place}

Let $\sF^\omega_{I,y}$ and $\sO^\omega_{I,y}$ be the two sums \eqref{eq:F} and \eqref{eq:O} of Proposition~\ref{prop:decomp}, formed with the twisted vector of \S\ref{sec:gafe} at the height $H=\cQ^{3/2}$, $\cQ=Q\cX$, with the amplifier of Definition~\ref{def:amplifier} and with a free balanced box $\Lambda$. The twist $\omega_\infty(\gamma)^{-1}$ in the Fourier coefficients depends on the element $\gamma$ and not only on its ideal: it is a function on $F_\infty^\times$, oscillating at the place $v$ with frequency $T_v$ in $\log|\gamma_v|$ and with frequency $m_v$ in the argument of $\gamma_v$.

\begin{theorem}[(The $\fq$-aspect estimates with a twist at every archimedean place)]\label{thm:estgeneral}
Let $\fq\nmid C(\pi)\fd$ be prime, $\omega$ a Hecke character of conductor $\fq$ with $\cX=\cX(\omega)\le Q$, and $0<\eps<\frac1{100}$. Let $K,L,\Lambda\in F_\infty^\times$ be balanced and $N>0$, with $Q^\eps\le|L|$, $4|L|\le|K|\le\min(|\Lambda|,Q^{1-\eps})$, $Q^{1+\eps}\le N$ and $|\Lambda|,N\le\cQ^2$. Then, uniformly in $f\in\{h_1,h_2,h_3\}$, $Y=H/N$, $I\in\cI$ and $y\in\cD$ with $g(|y|_\infty/(\Nm(I)Y))\ne0$:
\begin{enumerate}
\item[(i)] if $|K|N\le Q^{1-\eps}|\Lambda||L|$, then
\[
|\sF^\omega_{I,y}|\ll\cQ^{O(\eps)}\Big(\frac{\cX^{3/2}|L||\Lambda|^{3/2}}{|K|^{1/2}N^{1/2}}+\cX^{1/2}|L|^{1/2}|\Lambda|^{1/4}\Big);
\]
\item[(ii)] if $|K||L|\le Q^{-2\eps}|\Lambda|$, then
\[
|\sO^\omega_{I,y}|^2\ll\cQ^{O(\eps)}\,\frac N{|\Lambda||K||L|},
\]
and this bound does not depend on $\omega_\infty$.
\end{enumerate}
The implied constants depend only on $F$, $\pi$ and $\eps$.
\end{theorem}

For $\omega$ of finite order, (ii) is \cite[Proposition 9.2]{Ber26}, with Lemma~\ref{lem:corr} for the zero frequency (Remark~\ref{rem:Berta11}), and (i) is \cite[Proposition 9.1]{Ber26} without its middle term; the exact evaluation (C2) of Lemma~\ref{lem:corrsums} at the zero frequency removes that term. In $\sO^\omega_{I,y}$ the factor $\omega_\infty(\gamma)^{-1}$ stands next to $a(1,(\gamma)\fn_I)$, and the first Cauchy--Schwarz inequality, with the coefficients outside, removes it. In $\sF^\omega_{I,y}$, after the reciprocity step, the sum over $\gamma$ is a sum of $a(1,(\gamma)\fn_I)$ against an additive character of modulus $l\beta\fa$ and the weight $\prod_vv_v(u_v)\omega_v(u_v)^{-1}$ at $u=\gamma/\fz$, with inert $v_v$. The Voronoi summation formula therefore produces the archimedean Bessel transforms $\cB_{\pi_v}$ of twisted weights, and Proposition~\ref{prop:bessel} below is the archimedean input.

\begin{remark}[(Unbalanced boxes)]\label{rem:unbalanced}
By Proposition~\ref{prop:bessel}, the dual sums of the Voronoi formula have length $\asymp\cX_v^3$ times the length without twist at the place $v$, where $\cX_v:=X_v^{n_v}$, and the frequencies of the Poisson summation formula range over boxes enlarged by $X_v$ at the place $v$. Unless the $X_v$ are equal, these boxes are not balanced across the archimedean places. Multiplication by a unit, however, maps a fractional ideal to itself and a box to a box of the same volume, and by Dirichlet's unit theorem every box can be moved into a balanced one. Hence the number of lattice points in a box is bounded in terms of its volume alone, and each principal ideal has at most $(\log\cQ)^{r_1+r_2-1}$ generators in a box of volume $\cQ^{O(1)}$ (Lemma~\ref{lem:lattice}). With this, the lattice point counts acquire the factors $\prod_v\cX_v^3=\cX^3$ and $\prod_vX_v^{n_v}=\cX$.
\end{remark}

\subsection{Bessel transforms with an archimedean twist}\label{sec:bessel}

At a complex place we write $x=re^{i\theta}$. For a function $f$ on $F_v^\times$, a character $\eta$ and $u\in\C$ we put $\mathcal M[f](\eta,u):=\int_{F_v^\times}f(y)\eta(y)|y|_v^u\dx y$.

\begin{proposition}[(Bessel transforms of twisted weights)]\label{prop:bessel}
Let $v\in\Sinf$. There is $\theta_v<\frac12$, depending only on $\pi_v$, with the following property. Let $0<a_0<b_0$ be fixed, let $V\ge1$, and let $v_0\in C_c^\infty(F_v^\times)$ be supported in $a_0\le|u|\le b_0$, with $(r\partial_r)^n\partial_\theta^mv_0\ll_{n,m}V$ for all $n,m\ge0$. Let $\omega_v$ be a unitary character of $F_v^\times$ with parameters $(a_v,T_v)$ or $(m_v,T_v)$, $X_v$ as in \eqref{eq:X}, $\cX_v:=X_v^{n_v}$, and $W:=v_0\,\omega_v^{-1}$. Then for all $\sigma>\theta_v$, $n,m\ge0$ and $x\in F_v^\times$,
\[
(r\partial_r)^n\partial_\theta^m\,\cB_{\pi_v}[W](x)\ll_{\sigma,n,m}V\,|x|_v^{1-\sigma}\,\cX_v^{3\sigma-3/2}\,X_v^{n+m},
\]
uniformly in $\omega_v$, with an implied constant depending on $\pi_v$, $\sigma$, $n$, $m$, $a_0$ and $b_0$, where at a real place $m=0$. In particular $(r\partial_r)^n\partial_\theta^m\cB_{\pi_v}[W](x)\ll VX_v^{n+m}|x|_v^{1/2}$ for all $x$, and $\cB_{\pi_v}[W](x)\ll_AV|x|_v\cX_v^{-3/2}(\cX_v^3/|x|_v)^A$ for every $A\ge\frac12$.
\end{proposition}

The proof uses only the Mellin--Barnes representation of $\cB_{\pi_v}$ coming from \eqref{eq:lfe} and Stirling's formula. Berta notes that Stirling's formula says little about the complex Bessel transforms, enough for the $\fq$-aspect but not for the $t$-aspect, for which Qi's theory is needed \cite[Remark 6.5]{Ber26}, \cite{Qi24}; for the upper bounds of Proposition~\ref{prop:bessel}, which are all that the range $\cX\le Q^{1/17}$ requires, it suffices. At a complex place the Mellin transform runs over the characters $(z/|z|)^k|z|_v^{s}$, and the twist by $(z/|z|)^{-m_v}|z|_v^{-iT_v}$ shifts the angular index by $m_v$ in the same way as it shifts $s$ by $iT_v$; the gamma factors have size $(1+|t|+|k|)^{3n_v(\sigma-1/2)}$ jointly in $t$ and $k$, and the integral is concentrated at $t\approx-T_v$, $k\approx m_v$.

\begin{proof}[Proof of Proposition~\ref{prop:bessel}]
Let $c_v:=2$ at a real and $c_v:=2\pi$ at a complex place. For $\eta=\eta_{v,k}$, Mellin inversion on $F_v^\times$ and \eqref{eq:lfe} give, for $\sigma>\theta_v$,
\begin{equation}\label{eq:MBF}
\cB_{\pi_v}[W](x)=\frac1{c_v}\sum_k\eta_{v,k}(x)\,\frac1{2\pi i}\int_{(\sigma)}\gamma(1-s,\pi_v\otimes\eta_{v,k},\bpsi_v)\,\mathcal M[W](\eta_{v,k},-s)\,|x|_v^{1-s}\,ds,
\end{equation}
where $\theta_v<\frac12$ is such that $\gamma(1-s,\pi_v\otimes\eta_{v,k},\bpsi_v)$ is holomorphic in $\mathrm{Re}(s)>\theta_v$ for every $k$; this holds since the poles of $L(s,\tpi_v\otimes\eta_{v,k}^{-1})$ have real part $\le\max_j\mathrm{Re}(\mu_j)<\frac12$, and $1/L(1-s,\pi_v\otimes\eta_{v,k})$ is entire. The sum and the integral converge absolutely by the bounds below, which justifies the contour shift from large $\mathrm{Re}(s)$. Writing $\omega_v=\eta_{v,k_v}|\cdot|_v^{iT_v}$ with $k_v=a_v$ or $k_v=m_v$, we have
\[
\mathcal M[W](\eta_{v,k},-s)=\mathcal M[v_0](\eta_{v,k}\eta_{v,k_v}^{-1},-s-iT_v).
\]
Integration by parts with $r\partial_r$, and at a complex place with $\partial_\theta$, using $(r\partial_r)|u|_v^w=n_vw|u|_v^w$ and $\partial_\theta\eta_{v,j}=ij\,\eta_{v,j}$, gives
\[
\big|\mathcal M[v_0](\eta_{v,j},-\sigma'-i\tau)\big|\ll_{A,\sigma'}V\,(1+|\tau|)^{-A}(1+|j|)^{-A}\qquad(\sigma',\tau\in\R),
\]
where $j$ is the angular index of $\eta_{v,k}\eta_{v,k_v}^{-1}$, that is, $k-k_v$ at a complex place. By Stirling's formula, applied to each factor $\Gamma_{F_v}(s+\cdot)/\Gamma_{F_v}(1-s+\cdot)$, the gamma factor satisfies, for $s=\sigma+it$ with $\sigma$ in a compact subset of $(\theta_v,\infty)$,
\[
|\gamma(1-s,\pi_v\otimes\eta_{v,k},\bpsi_v)|\ll_\sigma(1+|t|+|k|)^{3n_v(\sigma-1/2)},
\]
since at a complex place the three factors $\Gamma_\C(s-\mu_j+|d_j+k|/2)/\Gamma_\C(1-s+\mu_j+|d_j+k|/2)$ are $\ll(1+|t|+|k|)^{2\sigma-1-2\mathrm{Re}(\mu_j)}$, with constants depending on $\pi_v$ and $\sigma$, and $\sum_j\mathrm{Re}(\mu_j)=0$, the central character of $\pi_v$ being unitary. Here Stirling's formula is used uniformly in the real parts: $|\Gamma(x_1+iy)/\Gamma(x_2+iy)|\asymp(1+x_1+|y|)^{x_1-x_2}$ for $x_1,x_2\ge c>0$ with $x_1-x_2$ bounded, which covers all large $|d_j+k|$; for the remaining finitely many $k$ the real parts are bounded and the usual form applies, $1/\Gamma$ being entire. Put $\tau:=t+T_v$ and $j:=k-k_v$. By Peetre's inequality,
\[
(1+|t|+|k|)^r\le2^{|r|}(1+|T_v|+|k_v|)^r(1+|\tau|+|j|)^{|r|}\qquad(r\in\R),
\]
and $1+|T_v|+|k_v|\asymp X_v$. Finally $(r\partial_r)|x|_v^{1-s}=n_v(1-s)|x|_v^{1-s}$ and $\partial_\theta\eta_{v,k}(x)=ik\,\eta_{v,k}(x)$, with $|1-s|\ll X_v(1+|\tau|)$ and $|k|\le X_v(1+|j|)$. Hence
\[
\big|(r\partial_r)^n\partial_\theta^m\cB_{\pi_v}[W](x)\big|\ll V\,|x|_v^{1-\sigma}X_v^{3n_v(\sigma-1/2)+n+m}\,\mathsf J_A,
\]
where
\[
\mathsf J_A:=\sum_j\int_\R(1+|\tau|+|j|)^{|3n_v(\sigma-1/2)|+n+m}(1+|\tau|)^{-A}(1+|j|)^{-A}\,d\tau
\]
converges for $A$ large, and $X_v^{3n_v(\sigma-1/2)}=\cX_v^{3\sigma-3/2}$. The special cases are $\sigma=\frac12$ and $\sigma=A$.
\end{proof}

\begin{corollary}[(Inert weights, every $\pi_v$)]\label{cor:inert}
For inert $V$ in the sense of \cite[Definition 6.3]{Ber26}, $(r\partial_r)^n\partial_\theta^m\cB_{\pi_v}[V](x)\ll|x|_v^{1/2}$ and $\cB_{\pi_v}[V](x)\ll_A|x|_v^{1-A}$. In particular the transforms are negligible for $|x|_v\ge\cQ^\eps$, which is the form of \cite[Lemma 6.4]{Ber26} used in \S\ref{sec:linF}.
\end{corollary}

\begin{proof}
Proposition~\ref{prop:bessel} with $\omega_v=1$ and $V=1$.
\end{proof}

\begin{remark}[(One angular mode)]\label{rem:mode}
If $v_0$ is radial, then $\mathcal M[W](\eta_{v,k},\cdot)=0$ unless $\eta_{v,k}=\eta_{v,k_v}$, so that only the mode $k=m_v$ occurs in \eqref{eq:MBF}: $\cB_{\pi_v}[W](x)=\eta_{v,m_v}(x)\,b(|x|_v)$ with a radial profile $b$, and $\partial_\theta$ costs exactly $|m_v|$. For the weights of \S\ref{sec:Fgen}, which contain the factor $\bpsi_v(-\varrho_vu)$, the modes are concentrated at $|k-m_v|\le\cQ^\eps$. Stirling's formula shows that the phase of the integrand in \eqref{eq:MBF} is stationary near $|x|_v=((T_v^2+m_v^2/4)/4\pi^2)^3$ when $X_v$ is large; we do not use this.
\end{remark}

\begin{lemma}[(Individual bound with an archimedean twist)]\label{lem:individualgen}
Let $\fc$ and $e$ be as in Lemma~\ref{lem:voronoi}, with $\Nm\fc\le\cQ^{O(1)}$ and $1\le N\le\cQ^{O(1)}$, and let $W(u)=\kappa\prod_vv_v(u_v)\omega_v(u_v)^{-1}$ with $|\kappa|\le\cQ^\eps$ and $v_v$ as in Proposition~\ref{prop:bessel} with $V=\cQ^\eps$. Then
\[
\sum_{\gamma\in\fn_I^{-1}\smallsetminus\{0\}}a(1,(\gamma)\fn_I)\,e(\gamma)\,W\Big(\frac\gamma\fz\Big)\ll\cQ^{O(\eps)}\cX^{3/2}\Nm(\fc)^{3/2}+O(\cQ^{-A}).
\]
\end{lemma}

\begin{proof}
By Proposition~\ref{prop:bessel} with a large $A$, the terms of \eqref{eq:voronoi} are negligible unless
\[
\Nm(\fm)^{2/d}N^{1/d}|\mu_v|\le\cQ^{\eps}X_v^3\,\Nm(\fc)^{3/d}\qquad(v\in\Sinf),
\]
that is, unless $\mu$ lies in a box of volume $\cQ^{O(\eps)}\cX^3\Nm(\fc)^3/(\Nm(\fm)^2N)$, and for the others $|\cU|\ll\cQ^{2\eps}(\Nm(\fm^2\mu)N/\Nm(\fc)^3)^{1/2}$. With (V2) the left-hand side is $\ll\cQ^{O(\eps)}\Nm(\fc)\,\Sigma'$, where
\[
\Sigma':=\sum_{\fm,\mu}\frac{|\widetilde a(\fm,\mu)|}{\Nm(\fm\mu)}\Big(\frac{\Nm\fc}{\Nm\fm}\Big)^{1/2}\Nm((\mu,\fc/\fm))^{1/2}\Big(\frac{\Nm(\fm^2\mu)N}{\Nm(\fc)^3}\Big)^{1/2},
\]
and we have
\[
\Nm(\fc)\,\Sigma'=N^{1/2}\sum_{\fm,\mu}\frac{|\widetilde a(\fm,\mu)|\,\Nm((\mu,\fc/\fm))^{1/2}}{\Nm(\fm\mu)^{1/2}}.
\]
By Cauchy--Schwarz, Lemma~\ref{lem:RS} with Lemma~\ref{lem:lattice}~(iii), and Lemma~\ref{lem:lattice}~(i) applied to the sublattices $\fh\cdot(\text{lattice of }\mu)$ for $\fh\mid\fc/\fm$, the last sum is $\ll\cQ^{O(\eps)}(\cX^3\Nm(\fc)^3/N)^{1/2}$, whatever the shape of the boxes.
\end{proof}

For $\omega_\infty$ trivial on $F_{\infty,+}^\times$ this is the bound $\cQ^{O(\eps)}\Nm(\fc)^{3/2}$ which is used in \S\ref{sec:linF}; the twist costs the factor $\cX^{3/2}$, the square root of the archimedean conductor of the dual sum.

\subsection{The dual sum: proof of Theorem~\ref{thm:estgeneral}~(ii)}\label{sec:Ogen}

Let the assumptions of Theorem~\ref{thm:estgeneral}~(ii) hold, and fix $I$ and $y$. Put
\[
\cS(\gamma):=\sum_{k,l}b_kc_l\sum_{\xi\in\ff\smallsetminus\{0\}}\widehat\Phi_\infty(\xi\Lambda)\widehat\Phi_\fin(\xi)\,S_\omega(\xi\alpha,k\gamma\bar l;\fq).
\]
It depends on $\gamma\in\fn_I^{-1}$ only modulo $\fq\fn_I^{-1}$, and it does not depend on $\omega_\infty$. By \eqref{eq:O},
\[
\sO^\omega_{I,y}=\frac1{c_FQ\sqrt N}\sum_{\gamma\in\fn_I^{-1}\smallsetminus\{0\}}a(1,(\gamma)\fn_I)\,\omega_\infty(\gamma)^{-1}w_{I,y}\Big(\frac\gamma\fz\Big)\cS(\gamma).
\]

\emph{Cauchy--Schwarz.} Let $w_0\in C_c^\infty(F_\infty^\times)$ with $0\le w_0\le1$, equal to $1$ on the supports of the $w_{I,y}(u)$ and supported in $c_0/2\le|u_v|\le2/c_0$. By Cauchy--Schwarz with $a(1,(\gamma)\fn_I)\omega_\infty(\gamma)^{-1}w_{I,y}(\gamma/\fz)$ outside, Lemma~\ref{lem:RS} with Lemma~\ref{lem:lattice}~(iii), and $|w_{I,y}|\ll\log\cQ$,
\[
|\sO^\omega_{I,y}|^2\ll\frac{\cQ^{O(\eps)}}{Q^2N}\cdot N\cdot\Sigma,\qquad\Sigma:=\sum_{\gamma\in\fn_I^{-1}}w_0\Big(\frac\gamma\fz\Big)|\cS(\gamma)|^2.
\]
Since $|\omega_\infty(\gamma)|=1$, the archimedean twist has disappeared.

\emph{Truncation.} Since $\widehat\Phi_\infty(\zeta)\ll_A\prod_v(1+|\zeta_v|)^{-A}$, $\widehat\Phi_\fin$ is bounded, $|S_\omega|\le Q$ and $\sum_{k,l}|b_kc_l|\le1$, the terms with $|\xi_v\Lambda_v|>\cQ^{\eps/(4d)}$ at some place are negligible, uniformly in $\gamma$. The remaining $\xi$ lie in $\ff\smallsetminus\{0\}$ and in a balanced box of volume $\asymp\cQ^{\eps/4}|\Lambda|^{-1}$; since $\Nm\ff\asymp Q^{-1}$, there are $\ll\cQ^{O(\eps)}\widetilde V$ of them by Lemma~\ref{lem:lattice}~(i), where $\widetilde V:=Q/|\Lambda|$.

\emph{Poisson summation in $\gamma$.} Opening the square,
\[
\Sigma=\sum_{k_1,l_1}\sum_{k_2,l_2}b_{k_1}c_{l_1}\overline{b_{k_2}c_{l_2}}\sum_{\xi_1,\xi_2}\widehat\Phi_\infty(\xi_1\Lambda)\widehat\Phi_\fin(\xi_1)\overline{\widehat\Phi_\infty(\xi_2\Lambda)\widehat\Phi_\fin(\xi_2)}\,\cG(\xi_1,\xi_2)+O(\cQ^{-A}),
\]
with $\cG(\xi_1,\xi_2):=\sum_{\gamma\in\fn_I^{-1}}w_0(\gamma/\fz)S_\omega(\xi_1\alpha,k_1\gamma\bar l_1;\fq)\overline{S_\omega(\xi_2\alpha,k_2\gamma\bar l_2;\fq)}$. We apply the Poisson summation formula to the lattice $\fq\fn_I^{-1}$ in each class of $\fn_I^{-1}/\fq\fn_I^{-1}\cong\OF/\fq$. The Fourier transform of $w_0(\cdot/\fz)$ at $\zeta$ is $N\widehat w_0(\zeta\fz)$, and the dual lattice is $\fq^{-1}\fn_I\fd^{-1}$, whose nonzero elements $\zeta$ satisfy $|\zeta|_\infty\ge\Nm(\fq^{-1}\fn_I\fd^{-1})\gg Q^{-1}$. Since $\widehat w_0(\zeta\fz)$ is negligible unless $|\zeta_v|\le\cQ^{\eps/(3d)}N^{-1/d}$ at every place, that is, unless $|\zeta|_\infty\le\cQ^{\eps/3}N^{-1}$, and since $N\ge Q^{1+\eps}$ and $\cQ\le Q^2$, only $\zeta=0$ contributes. Hence, by Lemma~\ref{lem:corr},
\[
|\cG(\xi_1,\xi_2)|\ll N\,\big|c_\fq\big(\xi_1\alpha-\xi_2\alpha k_2\bar l_2l_1\bar k_1\big)\big|+O(\cQ^{-A}).
\]
Put $\delta:=\xi_1k_1l_2-\xi_2k_2l_1\in\ff$. Since $k_1l_2$ is a unit at $\fq$, the argument of $c_\fq$ is $\alpha\delta\,\overline{k_1l_2}$ modulo $\fq$, and since $\alpha\delta\in\cO_\fq$, it is divisible by $\fq$ if and only if $\delta\in\fq\ff$. Hence $|c_\fq(\cdot)|\le Q\,\mathbf 1_{\delta\in\fq\ff}+1$.

\emph{Counting.} The number of tuples $(k_1,l_1,k_2,l_2,\xi_1,\xi_2)$ is $\ll\cQ^{O(\eps)}(|K||L|\widetilde V)^2$. For the tuples with $\delta\in\fq\ff$ we put $m_i:=\xi_ik_il_{3-i}$. Both are nonzero elements of $\ff$ in the balanced box $|m_{i,v}|\ll\cQ^{\eps/(4d)}(|K||L|/|\Lambda|)^{1/d}$, of volume $\ll\cQ^{\eps/4}|K||L|/|\Lambda|$. By Lemma~\ref{lem:lattice}~(i) there are $\ll\cQ^{O(\eps)}|K||L|\widetilde V$ values of $m_1$. Given $m_1$, the prime ideals $(k_1)$ and $(l_2)$ divide the integral ideal $(m_1)\ff^{-1}$, whose norm is $\cQ^{O(1)}$, so that $(\xi_1,k_1,l_2)$ is determined by $m_1$ up to $\ll\cQ^\eps$ choices; similarly for $m_2$. Given $m_1$, the element $m_2$ lies in $m_1+\fq\ff$ and in the box; since $\Nm(\fq\ff)\asymp1$, Lemma~\ref{lem:lattice}~(i) and (ii) give $\ll1+\cQ^{\eps/4}|K||L|/|\Lambda|\ll1$ choices, by $|K||L|\le Q^{-2\eps}|\Lambda|$ and $\cQ\le Q^2$. Hence, with $|b_kc_l|\ll\cQ^{2\eps}(|K||L|)^{-1}$,
\[
\Sigma\ll\cQ^{O(\eps)}N\Big(\widetilde V^2+\frac{Q\widetilde V}{|K||L|}\Big),\qquad|\sO^\omega_{I,y}|^2\ll\cQ^{O(\eps)}\Big(\frac N{|\Lambda|^2}+\frac N{|\Lambda||K||L|}\Big)\ll\cQ^{O(\eps)}\frac N{|\Lambda||K||L|},
\]
since $|K||L|\le|\Lambda|$. This proves Theorem~\ref{thm:estgeneral}~(ii). \qed

\begin{remark}\label{rem:Ogen}
(a) The arithmetic is that of \cite[\S11]{Ber26}, with the exact correlation of Lemma~\ref{lem:corr} in place of \cite[Lemma 4.3]{Ber26} (Remark~\ref{rem:Berta11}). The boxes are balanced, since the twist has been removed before the counting.

(b) The bound is uniform in $\omega_\infty$, including the angular parameters, because the twist is attached to the Fourier coefficients. Its only dependence on $\omega_\infty$ is through the length $N=\cQ^{3/2}/Y$ of the sums.
\end{remark}

\subsection{The sum over the sample points: proof of Theorem~\ref{thm:estgeneral}~(i)}\label{sec:Fgen}

Let the assumptions of Theorem~\ref{thm:estgeneral}~(i) hold, and fix $I$ and $y$ with $g(r/Y)\ne0$.

\subsubsection{The weights}
For $k\in\cK$, $l\in\cL$ and $\beta$ with $\Phi_\infty(\beta/\Lambda)\Phi_\fin(\beta)\bom_\fq(\beta)\ne0$ put
\[
\varrho:=\frac{k\fz}{\alpha l\beta}\in F_\infty,\qquad v_{k,l,\beta}(u):=w_{I,y}(u)\,\bpsi_\infty(-\varrho u),\qquad W_{k,l,\beta}(u):=v_{k,l,\beta}(u)\,\omega_\infty(u)^{-1}.
\]
Since $k$, $l$, $\alpha$ and $\beta$ are balanced up to constants depending on $F$, we have $|\varrho_v|\ll_F(|K|N/(Q|L||\Lambda|))^{1/d}\ll Q^{-\eps/d}$ at every place, by the box condition. Hence $v_{k,l,\beta}(u)=\kappa_{I,y}\prod_vv_v(u_v)$ with $v_v(u):=w_v(u)\bpsi_v(-\varrho_vu)$, and $(r\partial_r)^n\partial_\theta^mv_v\ll_{n,m}1$ uniformly in $k$, $l$ and $\beta$: the phase $\bpsi_v(-\varrho_vu)=e(\Tr(\varrho_vu))$ is not oscillating on the support, at the real and the complex places alike \cite[Lemma 10.2]{Ber26}. Since $\fz$ is balanced, $\omega_\infty(\fz)=N^{i\bar T}$ with $\bar T:=d^{-1}\sum_vn_vT_v$, and by \eqref{eq:recip}
\[
\omega_\infty(\gamma)^{-1}w_{I,y}\Big(\frac\gamma\fz\Big)\bpsi_\fq\Big(\frac{k\gamma\,\overline{l\beta}}\alpha\Big)=N^{-i\bar T}\,W_{k,l,\beta}\Big(\frac\gamma\fz\Big)e_\beta(\gamma),\qquad e_\beta(\gamma):=\prod_{v<\infty,\,v\ne\fq}\bpsi_v\Big(-\frac{k\gamma}{\alpha l\beta}\Big).
\]
Therefore
\begin{gather*}
\sF^\omega_{I,y}=\frac{N^{-i\bar T}}{c_F|\Lambda|\sqrt N}\sum_{k,l}b_kc_l\sum_\beta\Phi_\infty\Big(\frac\beta\Lambda\Big)\Phi_\fin(\beta)\,\bom_\fq(\beta)\,\cW(\beta;k,l),\\
\cW(\beta;k,l):=\sum_{\gamma\in\fn_I^{-1}\smallsetminus\{0\}}a(1,(\gamma)\fn_I)\,W_{k,l,\beta}\Big(\frac\gamma\fz\Big)e_\beta(\gamma).
\end{gather*}
This is where the box enters: the condition $|K|N\le Q^{1-\eps}|\Lambda||L|$ is \cite[(32)]{Ber26} for balanced parameters, and it makes the archimedean phase of the reciprocity step non-oscillating, so that the only oscillation of the weight is the twist $\omega_\infty(u)^{-1}$. We call $\beta$ \emph{generic} if $k\nmid\beta$. Then $e_\beta$ is an additive character of $\fn_I^{-1}$, trivial on $\fc\fn_I^{-1}$ with $\fc:=l\beta\fa$, whose conductor differs from $\fc$ by a divisor of $\fd$, since $k$ is a unit at the primes of $\fc$; and $\Nm\fc\asymp|L||\Lambda|$. We write $\sF^\omega_{I,y}=\sF^\flat+\sF^\sharp$ accordingly.

\subsubsection{The non-generic sample points}
If $k\mid\beta$, we write $\beta=k\beta'$; then $e_\beta(\gamma)=\prod_{v}\bpsi_v(-\gamma/(\alpha l\beta'))$ is a character of modulus $\fc'=l\beta'\fa$ with $\Nm\fc'\asymp|L||\Lambda|/|K|$, and $\varrho$ is unchanged. Lemma~\ref{lem:individualgen} gives $\cW(\beta;k,l)\ll\cQ^{O(\eps)}\cX^{3/2}(|L||\Lambda|/|K|)^{3/2}$. The number of triples $(k,l,\beta')$ with $k\beta'$ in the balanced box of volume $|\Lambda|$ is $\ll|K||L|(1+|\Lambda|/|K|)\ll|L||\Lambda|$ by Lemma~\ref{lem:lattice}~(i), since $|\Lambda|\ge|K|$. With $|b_kc_l|\ll\cQ^{2\eps}(|K||L|)^{-1}$,
\[
|\sF^\sharp|\ll\cQ^{O(\eps)}\frac1{|\Lambda|N^{1/2}}\cdot\frac{|L||\Lambda|}{|K||L|}\cdot\cX^{3/2}\Big(\frac{|L||\Lambda|}{|K|}\Big)^{3/2}=\cQ^{O(\eps)}\frac{\cX^{3/2}(|L||\Lambda|)^{3/2}}{|K|^{5/2}N^{1/2}},
\]
which is at most the first term of Theorem~\ref{thm:estgeneral}~(i), since $|L|^{1/2}\le|K|^2$.

\subsubsection{Voronoi summation and Cauchy--Schwarz}
For generic $\beta$ we apply Lemma~\ref{lem:voronoi} with $\fc=l\beta\fa$ and $W=W_{k,l,\beta}$; the archimedean factor is
\[
\cU_{\beta,k,l}(x)=\kappa_{I,y}\prod_v\cB_{\pi_v}\big[v_v\,\omega_v^{-1}\big](x_v).
\]
By Proposition~\ref{prop:bessel} with $V\ll1$ and a large $A$, $\cU_{\beta,k,l}(x)$ is negligible unless $|x_v|_v\le\cQ^\eps\cX_v^3$ at every place, and $|\cU_{\beta,k,l}(x)|\ll\cQ^\eps|x|_\infty^{1/2}$. Hence in \eqref{eq:voronoi} only $\mu$ with
\begin{equation}\label{eq:dualbox}
\frac{\Nm(\fm)^{2/d}N^{1/d}}{\Nm(\fc)^{3/d}}\,|\mu_v|\le\cQ^{\eps}X_v^3\qquad(v\in\Sinf)
\end{equation}
contribute, a box of volume $\asymp\cQ^{O(\eps)}\cX^3\Nm(\fc)^3/(\Nm(\fm)^2N)$ which is not balanced unless the $X_v$ are equal. We insert \eqref{eq:voronoi} into $\sF^\flat$ and interchange the summations, so that $\beta$, $\fm$ and $\mu$ are outside and the amplifier is inside; the conditions $\fm\mid l\beta\fa$, $k\nmid\beta$ and the lattice conditions on $\mu$ are inserted as indicator functions, as in \cite[\S10.3]{Ber26}. By Cauchy--Schwarz with $|\widetilde a(\fm,\mu)|^2/\Nm(\fm\mu)$ outside, Lemma~\ref{lem:RS} with Lemma~\ref{lem:lattice}~(iii), $\Nm(l\beta\fa)\ll|L||\Lambda|$, $\#\{\beta\}\ll|\Lambda|$ and $|b_kc_l|\ll\cQ^{2\eps}(|K||L|)^{-1}$,
\begin{equation}\label{eq:CSFgen}
|\sF^\flat|\ll\cQ^{O(\eps)}\frac{|\Lambda|^{1/2}}{|K|N^{1/2}}\,\Omega^{1/2},
\end{equation}
where
\[
\Omega:=\sum_\beta\sum_{\fm,\mu}\frac1{\Nm(\fm\mu)}\Big|\sum_{\substack{k,l:\ k\nmid\beta\\\fm\mid l\beta\fa}}\vt'_{k,l,\beta}\,\mathcal K_k(\mu;l\beta\fa/\fm)\,\cU_{\beta,k,l}(\gamma_{k,l}\mu)\Big|^2,\qquad\gamma_{k,l}:=\frac{\Nm(\fm)^{2/d}N^{1/d}}{\Nm(l\beta\fa)^{3/d}},
\]
with coefficients $|\vt'_{k,l,\beta}|\ll1$ and $(\fm,\mu)$ restricted by \eqref{eq:dualbox}. The factors $\bom_\fq(\beta)$ and $N^{-i\bar T}$ have disappeared; what remains of $\omega_\infty$ is in the transforms $\cU_{\beta,k,l}$.

\subsubsection{The correlation sums and the Poisson summation formula}
We open the square in $\Omega$ and fix $\beta$, $\fm$ and pairs $(k_1,l_1)$, $(k_2,l_2)$ with $\fm\mid(l_1\beta\fa,l_2\beta\fa)$; let $\fb_i:=l_i\beta\fa/\fm$, $\fb:=[\fb_1,\fb_2]$, $\cU_i:=\cU_{\beta,k_i,l_i}$ and $\gamma_i:=\gamma_{k_i,l_i}$. We use a smooth partition of unity $F(\mu/\fN)$ in the euclidean absolute values $|\mu_v|$ at every place, with dyadic $\fN\in F_\infty^\times$, $\fN_v>0$; at most $(\log\cQ)^{|\Sinf|}$ values of $\fN$ occur. The Poisson summation formula modulo $\fb$ over the lattice of $\mu$ \cite[Lemma 4.5]{Ber26} gives
\[
\sum_\mu\frac1{\Nm(\mu)}F\Big(\frac\mu\fN\Big)\mathcal K_{k_1}(\mu;\fb_1)\mathcal K_{k_2}(\mu;\fb_2)\,\cU_1(\gamma_1\mu)\overline{\cU_2(\gamma_2\mu)}=\frac{c_\fb}{\Nm(\fb)}\sum_\eta\cC(\eta)\,\cT(\eta),
\]
with a constant $c_\fb\asymp1$, where $\cC(\eta)$ is the correlation sum of Lemma~\ref{lem:corrsums}, $\eta$ runs over a lattice of covolume $\asymp\Nm(\fb)^{-1}$, and
\[
\cT(\eta):=\int_{F_\infty}F\Big(\frac x\fN\Big)|x|_\infty^{-1}\,\cU_1(\gamma_1x)\overline{\cU_2(\gamma_2x)}\,\bpsi_\infty(\eta x)\,dx.
\]
By Proposition~\ref{prop:bessel}, $|\cU_i(\gamma_ix)|\ll\cQ^\eps(\gamma_i^d|x|_\infty)^{1/2}$, each derivative $|x_v|\partial_{|x_v|}$ or $\partial_{\arg x_v}$ costs a factor $X_v$, and $\cU_i(\gamma_ix)$ is negligible unless $\gamma_i\fN_v\le\cQ^\eps X_v^3$ at every place. Hence, integrating by parts in the coordinates of $x_v$ at each place,
\begin{equation}\label{eq:Tgen}
|\cT(\eta)|\ll\cQ^{O(\eps)}(\gamma_1\gamma_2)^{d/2}|\fN|_\infty,
\end{equation}
and $\cT(\eta)$ is negligible unless
\[
|\eta_v|\le\cQ^\eps\frac{X_v}{\fN_v}\quad\text{and}\quad\max_i\gamma_i\fN_v\le\cQ^\eps X_v^3\qquad\text{for every }v\in\Sinf.
\]
Compared with \cite[\S10]{Ber26}, the twist enlarges the box of the frequencies $\eta$ by the factor $X_v$ at the place $v$, from the derivatives of $\cU_i$, and the range of $\fN_v$ by the factor $X_v^3$, from their support. By Lemma~\ref{lem:lattice}~(i), the number of nonzero $\eta$ in the box is $\ll\cQ^{O(\eps)}\cX\Nm(\fb)/|\fN|_\infty$, and zero if this is smaller than a constant; and by Lemma~\ref{lem:lattice}~(i) applied to the sublattices $\fh\cdot(\text{lattice of }\eta)$, $\fh\mid\fb$, the factors $\Nm((\eta,\fb))^{1/2}$ of (C1) are $\ll\cQ^{O(\eps)}$ on average over $\eta$. We split $\Omega=\Omega_0+\Omega_{1a}+\Omega_{1b}$: $\Omega_0$ is the contribution of $\eta=0$ and $(k_1,l_1)=(k_2,l_2)$, $\Omega_{1a}$ that of $\eta\ne0$, and $\Omega_{1b}$ that of $\eta=0$ and $(k_1,l_1)\ne(k_2,l_2)$, which by (C2) forces $l_1=l_2$ and $k_1\ne k_2$.

\emph{The diagonal $\Omega_0$.} Here $\fb_1=\fb_2=\fb=l\beta\fa/\fm$, $\gamma_1=\gamma_2=\gamma$ and $|\cC(0)|\le\cQ^\eps\Nm(\fb)^2$ by (C2). By \eqref{eq:Tgen}, summing over the dyadic $\fN$ with $\gamma\fN_v\le\cQ^\eps X_v^3$ at every place, $\sum_\fN|\cT(0)|\ll\cQ^{O(\eps)}\gamma^d\prod_v(\cQ^\eps X_v^3/\gamma)^{n_v}=\cQ^{O(\eps)}\cX^3$. With the factor $\Nm(\fm)^{-1}$ of $\Omega$ and the factor $\Nm(\fb)^{-1}$, the contribution of $(\beta,\fm,k,l)$ is $\ll\cQ^{O(\eps)}\cX^3\Nm(l\beta)/\Nm(\fm)^2$. Summing over $\fm\mid l\beta\fa$, $k$, $l$ and $\beta$,
\[
\Omega_0\ll\cQ^{O(\eps)}\cX^3\cdot|\Lambda|\cdot|K||L|\cdot|L||\Lambda|=\cQ^{O(\eps)}\cX^3|K||L|^2|\Lambda|^2.
\]

\emph{The nonzero frequencies $\Omega_{1a}$.} Let first $l_1\ne l_2$. Then $\fm\mid\beta\fa$,
\[
\frac{\Nm(\fb_1\fb_2\fb)^{1/2}}{\Nm(\fb)}=\Nm\Big(\frac{\beta\fa}\fm\Big)^{1/2}\qquad\text{and}\qquad\Nm(\fb)=\frac{\Nm(l_1l_2\beta\fa)}{\Nm(\fm)}.
\] By (C1), the count of the $\eta$, the average of the gcd factors and \eqref{eq:Tgen}, the contribution of $(\beta,\fm,k_1,l_1,k_2,l_2)$ and one value of $\fN$ is
\[
\ll\cQ^{O(\eps)}\frac1{\Nm\fm}\cdot\Nm\Big(\frac{\beta\fa}\fm\Big)^{1/2}\cdot\frac{\cX\Nm(\fb)}{|\fN|_\infty}\cdot(\gamma_1\gamma_2)^{d/2}|\fN|_\infty,
\]
and by $(\gamma_1\gamma_2)^{d/2}=\Nm(\fm)^2N/(\Nm(l_1l_2)^{3/2}\Nm(\beta\fa)^3)$ the right-hand side is
\[
\cQ^{O(\eps)}\frac{\cX N}{\Nm(\fm)^{1/2}\Nm(l_1l_2)^{1/2}\Nm(\beta)^{3/2}}.
\] We sum over $\fm\mid\beta\fa$, the $\ll|K|^2$ pairs $(k_1,k_2)$, the $\ll|L|^2$ pairs $l_1\ne l_2$, the $\ll|\Lambda|$ values of $\beta$ and the $\ll(\log\cQ)^{|\Sinf|}$ values of $\fN$, and obtain $\ll\cQ^{O(\eps)}\cX|K|^2|L|N|\Lambda|^{-1/2}$. For $l_1=l_2=l$ we have $\fb_1=\fb_2=\fb=l\beta\fa/\fm$, and the same computation gives $\cX N/(\Nm(\fm)^{1/2}\Nm(l\beta)^{3/2})$ for each tuple, with $|L|$ instead of $|L|^2$ values of $(l_1,l_2)$, which is smaller. Hence
\[
\Omega_{1a}\ll\cQ^{O(\eps)}\frac{\cX|K|^2|L|N}{|\Lambda|^{1/2}}.
\]

\emph{The zero frequency off the diagonal, $\Omega_{1b}$.} Here $l_1=l_2=l$, $k_1\ne k_2$ and $\fb_1=\fb_2=\fb=l\beta\fa/\fm$. The arguments $t_i$ of the Kloosterman sums are $\bar k_i$ times a unit modulo $\fb$ that does not depend on $k_i$, since $e_\beta$ depends on $k$ only through the factor $k$ of its argument \cite[(38)]{Ber26}; hence $(\fb,(t_1-t_2))=(\fb,(k_1-k_2))$, and (C2) gives $|\cC(0)|\le\Nm(\fb)\sum_{\fh\mid(\fb,(k_1-k_2))}\Nm\fh$, where $\Nm\fh\le\Nm((k_1-k_2))\ll|K|$. With $\sum_\fN|\cT(0)|\ll\cQ^{O(\eps)}\cX^3$, the contribution of $(\beta,\fm,l,k_1,k_2)$ is $\ll\cQ^{O(\eps)}\cX^3\Nm(\fm)^{-1}\sum_\fh\Nm\fh$. By Lemma~\ref{lem:lattice}~(i) and (ii), the number of pairs $k_1\ne k_2$ with $\fh\mid(k_1-k_2)$ is $\ll|K|(1+|K|/\Nm\fh)$, so that
\[
\Omega_{1b}\ll\cQ^{O(\eps)}\cX^3\sum_\beta\sum_l\sum_{\fm}\sum_{\fh\mid l\beta\fa,\ \Nm\fh\ll|K|}\Nm\fh\Big(\frac{|K|^2}{\Nm\fh}+|K|\Big)\ll\cQ^{O(\eps)}\cX^3|\Lambda||L||K|^2,
\]
which is dominated by $\Omega_0$, since $|K|\le|L||\Lambda|$.

\subsubsection{Conclusion}
Altogether $\Omega\ll\cQ^{O(\eps)}(\cX^3|K||L|^2|\Lambda|^2+\cX|K|^2|L|N|\Lambda|^{-1/2})$, and \eqref{eq:CSFgen} gives
\[
|\sF^\flat|\ll\cQ^{O(\eps)}\frac{|\Lambda|^{1/2}}{|K|N^{1/2}}\Big(\cX^{3/2}|K|^{1/2}|L||\Lambda|+\cX^{1/2}|K||L|^{1/2}N^{1/2}|\Lambda|^{-1/4}\Big),
\]
that is,
\[
|\sF^\flat|\ll\cQ^{O(\eps)}\Big(\frac{\cX^{3/2}|L||\Lambda|^{3/2}}{|K|^{1/2}N^{1/2}}+\cX^{1/2}|L|^{1/2}|\Lambda|^{1/4}\Big).
\]
Together with the bound for $\sF^\sharp$ this proves Theorem~\ref{thm:estgeneral}~(i). \qed

\begin{remark}\label{rem:Fgen}
(a) The powers of $\cX$ have three sources: the volume $\cX^3\Nm(\fc)^3/N$ of the dual boxes \eqref{eq:dualbox}, which enters $\Omega_0$ and $\Omega_{1b}$; the volume of the boxes of the frequencies $\eta$, which enters $\Omega_{1a}$; and the size of the box and the length of the sums through $N=\cQ^{3/2}/Y$. The angular parameters enter exactly as the frequencies: in Proposition~\ref{prop:bessel} through $X_v=1+|T_v|+|m_v|$, and in the counts only through the volumes.

(b) For $\omega$ of finite order the proof is a version of \cite[\S10]{Ber26} in the arrangement of \cite[\S6]{Lin21}, without the middle term of \cite[Proposition 9.1]{Ber26}; the exact evaluation (C2) of the zero frequency removes it.
\end{remark}

\subsection{Proofs of Theorem~\ref{thm:general} and of Corollaries~\ref{cor:bounded} and~\ref{cor:parallelsmall}}\label{sec:proofsgeneral}

\begin{proof}[Proof of Theorem~\ref{thm:general}]
Bounded $Q$ means bounded $\cX$ under the assumptions, and the claim is then trivial; so we may assume that $Q$ is large in terms of $\eps$. Let $\kappa:=\frac1{18}-2\eps$. By \eqref{eq:L-from-Z}, Lemma~\ref{lem:local} and Proposition~\ref{prop:decomp},
\begin{equation}\label{eq:LSgen}
L(\tfrac12,\pi\otimes\omega)\ll Q^{1/2}(\log\cQ)^2\sup_{f,Y,I,y}\big(|\sF^\omega_{I,y}|+|\sO^\omega_{I,y}|\big)+\cQ^{3/4-\kappa/2+\eps},
\end{equation}
with the supremum over $f\in\{h_1,h_2,h_3\}$, $\cQ^{-\eps}/2\le Y\le2\cQ^\kappa$, that is, $\cQ^{3/2-\kappa}/2\le N\le2\cQ^{3/2+\eps}$, and over $I\in\cI$ and $y\in\cD$ with $g(r/Y)\ne0$. We choose $\Lambda$ balanced with
\[
|\Lambda|:=Q^\eps\frac{|K|N}{Q|L|},
\]
so that the condition of Theorem~\ref{thm:estgeneral}~(i) holds with equality. Then Theorem~\ref{thm:estgeneral} gives
\[
|\sF^\omega_{I,y}|+|\sO^\omega_{I,y}|\ll\cQ^{O(\eps)}\Big(\frac{\cX^{3/2}|K|N}{Q^{3/2}|L|^{1/2}}+\cX^{1/2}\Big(\frac{|K||L|N}Q\Big)^{1/4}+\frac{Q^{1/2}}{|K|}\Big),
\]
and hence, by $N\le2\cQ^{3/2+\eps}$,
\begin{equation}\label{eq:Sboundgen}
|\sF^\omega_{I,y}|+|\sO^\omega_{I,y}|\ll\cQ^{O(\eps)}\Big(\frac{\cX^3|K|}{|L|^{1/2}}+\cX^{7/8}(|K||L|)^{1/4}Q^{1/8}+\frac{Q^{1/2}}{|K|}\Big),
\end{equation}
provided that $Q^\eps\le|L|$, $4|L|\le|K|\le Q^{1-\eps}$, $|K|\le|\Lambda|$ and $|K||L|\le Q^{-2\eps}|\Lambda|$, that is, $N\ge Q^{1-\eps}|L|$ and $N\ge Q^{1+\eps}|L|^2$; the conditions $Q^{1+\eps}\le N$ and $|\Lambda|,N\le\cQ^2$ are clear.

(a) We take $|K|:=Q^{5/18}$ and $|L|:=Q^{1/9}$, as in \cite[\S3.6]{HN18} and \cite[\S9]{Ber26}. The conditions hold, since $N\ge\cQ^{3/2-\kappa}/2\ge Q^{13/9}/2\ge Q^{11/9+\eps}$, and the three terms of \eqref{eq:Sboundgen} are $\cX^3Q^{2/9}$, $\cX^{7/8}Q^{2/9}$ and $Q^{2/9}$. By \eqref{eq:LSgen}, $L(\frac12,\pi\otimes\omega)\ll\cQ^{O(\eps)}\cX^3Q^{3/4-1/36}+\cQ^{3/4-1/36+2\eps}$, and $\cQ^{3/4-1/36}\le\cX^3Q^{3/4-1/36}$, $\cQ\le Q^2$.

(b) We take $|K|:=Q^{5/18}\cX^{-19/18}$ and $|L|:=Q^{1/9}\cX^{16/9}$. Then all three terms of \eqref{eq:Sboundgen} equal $\cX^{19/18}Q^{2/9}$: indeed $3-\frac{19}{18}-\frac89=\frac{19}{18}$, $\frac78+\frac14(\frac{16}9-\frac{19}{18})=\frac{19}{18}$, and $\frac5{18}-\frac1{18}=\frac29$, $\frac18+\frac14\cdot\frac7{18}=\frac29$. The condition $4|L|\le|K|$ reads $4\cX^{17/6}\le Q^{1/6}$, which holds for $\cX\le Q^{1/17}/2$, since $2^{17/6}>4$. The condition $N\ge Q^{1+\eps}|L|^2=Q^{11/9+\eps}\cX^{32/9}$ holds since $N\ge(Q\cX)^{13/9}/2$ and $\cX^{19/9}\le Q^{19/153}\le Q^{2/9-2\eps}/2$ for large $Q$; the condition $N\ge Q^{1-\eps}|L|$ is weaker, and $|L|\ge Q^\eps$, $|K|\le Q^{1-\eps}$ are clear. By \eqref{eq:LSgen}, $L(\frac12,\pi\otimes\omega)\ll\cQ^{O(\eps)}\cX^{19/18}Q^{3/4-1/36}+(Q\cX)^{3/4-1/36+2\eps}$, and $\cX^{3/4-1/36}\le\cX^{19/18}$. Replacing $\eps$ by a fixed multiple of $\eps$ proves (a) and (b); the identity in (b) is $\frac{19}{18}=\frac34-\frac1{36}+\frac13$.
\end{proof}

\begin{proof}[Proof of Corollary~\ref{cor:bounded}]
(i) By Theorem~\ref{thm:general}~(b), since $\cX^{1/3}\le Q^\eps\le C(\omega)^\eps$ and $\cX\le Q^{3\eps}\le Q^{1/17}/2$ for small $\eps$ and large $Q$. (ii) The first claim is (i) with $\cX\le B$, together with $C(\omega)\le BQ$. For the second, let $\xi\ne1$; by Lemma~\ref{lem:hecke}~(iv) there is $\omega$ with $\omega_\fq|_{\cO_\fq^\times}=\xi$ and $\cX(\omega)\le C_F$, and its conductor is $\fq$, since $\xi$ is nontrivial and trivial on $1+\fq\cO_\fq$. (iii) $\cX^{19/18}Q^{3/4-1/36}=(Q\cX)^{3/4}\cX^{11/36}Q^{-1/36}\le(Q\cX)^{3/4}Q^{11/(36\cdot17)-1/36}=C(\omega)^{3/4}Q^{-1/102}$.
\end{proof}

\begin{proof}[Proof of Corollary~\ref{cor:parallelsmall}]
Let $\omega:=\chi|\cdot|^{iT}$. Then $L(\frac12,\pi\otimes\omega)=L(\frac12+iT,\pi\otimes\chi)$, $\omega$ has conductor $\fq$, $m_v=0$ and $T_v=T$ at every place, so that $\cX(\omega)=(1+|T|)^d$, and the claim is Theorem~\ref{thm:general}~(b), since $(1+|T|)^{19d/18}Q^{3/4-1/36}=(Q(1+|T|)^d)^{3/4-1/36}(1+|T|)^{d/3}$.
\end{proof}

\begin{remark}[(The range of Theorem~\ref{thm:general})]\label{rem:rangegen}
The rebalanced amplifier of (b) needs $4|L|\le|K|$, which limits it to $\cX\le Q^{1/17}/2$; in this range the twisted vector alone gives a subconvex bound in the hybrid sense, with saving at least $Q^{1/102}$. For $\cX$ beyond $Q^{1/17}$ only the bound (a) remains, which is weaker than convexity in the hybrid sense as soon as $\cX^{9/4}>Q^{1/36}$, and the twisted vector is not the right tool: the twist is multiplicative, the reciprocity step does not touch it, and it reappears after the Voronoi formula as the archimedean conductor $\cX^3$ of the dual sums. For parallel twists the hybrid vector of \S\ref{sec:hybrid} takes over at $\cX=Q^{d\delta}$, as we show in \S\ref{sec:linF} (Theorem~\ref{thm:hybridF}).
\end{remark}

\section{Number fields: the hybrid vector and the hybrid key identity}\label{sec:hybrid}

In this section and in \S\ref{sec:linF}, $\chi$ is a Hecke character of finite order whose conductor is a prime ideal $\fq\nmid C(\pi)\fd$, $\delta\in(0,1)$ is fixed, $T\ge\max(2,Q^\delta)$, and
\[
\cQ:=Q\,T^d,
\]
which is the archimedean and non-archimedean conductor of $\chi|\cdot|^{iT}$ up to constants (see \eqref{eq:X}). The bound proved in \S\S\ref{sec:hybrid}--\ref{sec:linF} is
\[
L(\tfrac12+iT,\pi\otimes\chi)\ll_{F,\pi,\eps}\big(Q(1+|T|)^d\big)^{3/4-1/36+\eps}\qquad(T\in\R),
\]
which is part (a) of Theorem~\ref{thm:A}; for $|T|<Q^\delta$ with $\delta$ small in terms of $\eps$ it follows from Corollary~\ref{cor:parallelsmall} (\S\ref{sec:proofhybridF}). In the twisted vector of \S\ref{sec:gafe} the archimedean twist is cancelled place by place, and its conductor reappears in the dual sums of the Voronoi formula, which is affordable only for $\cX\le Q^{1/17}$ (Remark~\ref{rem:rangegen}). For large $T$ we use instead the construction in the proof of \cite[Lemma 5.1.4]{MV10}, see \cite[Lemmas 3.3.2 and 3.3.3]{MV10}, at all ramified places at once: at $\fq$ the spherical vector is translated by $u_{12}([-u/\alpha]_\fq)$ and averaged against $\chi_\fq(u)$, as in \S\ref{sec:defs}, and at every archimedean place the non-oscillating vector is translated by the unipotent element $u_{12}(-c)$ whose size matches the archimedean conductor of $|\cdot|_v^{iT}$. This is the vector of \cite{Sch22} in the $t$-aspect. Its local zeta integral is evaluated by stationary phase, and the hybrid key identity is the Poisson summation formula for $F\subset\A_F$ applied to the product of the inverted archimedean and $\fq$-adic local integrals of the Fourier terms. In it the product formula forces the box
\[
\Lambda_{k,l}=\frac kl\,\frac{N^{1/d}}{T\alpha}\in F_\infty^\times,
\]
for which the archimedean phases and the $\fq$-adic phases of the samples cancel (Corollary~\ref{cor:forced}). The result of this section is the following reduction to two sums, which are estimated in \S\ref{sec:linF}.

\begin{theorem}[(The hybrid local zeta integrals and the reduction to two sums)]\label{thm:hybridreduction}
Let $\varphi\in\pi$ be the vector of \S\ref{sec:choicehyb}.
\begin{enumerate}
\item[(a)] There is $c_T\in\C$ with $|c_T|=(2\pi)^d\prod_{v\in\Sinf}V_{0,v}(z_v)>0$, where the $V_{0,v}$ and $z_v$ are fixed in \S\ref{sec:choicehyb}, such that
\[
Z_\fq(\chi)\,Z_\infty(W_\infty,\chi_\infty,\tfrac12+iT)=\frac{\tau(\chi_\fq)}Q\,H^{iT}\big(c_T\,T^{-d/2}+O(T^{-d/2-1})\big);
\]
in particular $|Z_\fq(\chi)Z_\infty(W_\infty,\chi_\infty,\frac12+iT)|=|c_T|\cQ^{-1/2}(1+O(T^{-1}))$.
\item[(b)] For $0<\eps<\kappa$,
\[
L(\tfrac12+iT,\pi\otimes\chi)\ll\cQ^{1/2}\log\cQ\sum_{f\in\{h_1,\Psi\}}\ \sup_{\cQ^{-\eps}/2\le Y\le2\cQ^\kappa}\big(|\sF|+|\sO|\big)+\cQ^{3/4-\kappa/2+\eps},
\]
where $\Psi$ is the function of Theorem~\ref{thm:AFEhyb}, and $\sF=\sF(f,Y)$ and $\sO=\sO(f,Y)$ are the sums of Proposition~\ref{prop:decomphyb}, formed with any amplifier as in \S\ref{sec:amphyb}.
\end{enumerate}
The implied constants depend on $F$, $\pi$, $\delta$, $\eps$ and the fixed auxiliary functions.
\end{theorem}

\subsection{Units and oscillatory integrals}

Over $\Q$ the units $\pm1$ act on $\R^\times$ through the sign. Over $F$ we shall need a smooth substitute for the fundamental domain $\cD$.

\begin{lemma}[(A smooth partition for the units)]\label{lem:partition}
There is a smooth function $\Upsilon\colon F_\infty^\times\to[0,1]$ which depends only on $(|y_v|_v)_{v\in\Sinf}$ and satisfies:
\begin{enumerate}
\item[(i)] $\Upsilon(z_ty)=\Upsilon(y)$ for $t>0$, and $\sum_{\eps\in\OF^\times}\Upsilon(\eps y)=1$ for all $y\in F_\infty^\times$;
\item[(ii)] $|y_v|_v\asymp|y|_\infty^{n_v/d}$ for all $v\in\Sinf$ on the support of $\Upsilon$;
\item[(iii)] for every measurable $\OF^\times$-invariant function $\Theta$ on $F_\infty^\times$ with $\int_\cD|\Theta|\dx y<\infty$ we have $\int_\cD\Theta\dx y=\int_{F_\infty^\times}\Upsilon\,\Theta\dx y$.
\end{enumerate}
\end{lemma}

\begin{proof}
Let $\mathsf H_0:=\{u\in\R^{\Sinf}:\sum_vu_v=0\}$ and $\ell(y):=(\log|y_v|_v-\frac{n_v}d\log|y|_\infty)_v\in\mathsf H_0$. By Dirichlet's unit theorem, $\Gamma:=\ell(\OF^\times)$ is a lattice in $\mathsf H_0$, the kernel of $\ell$ on $\OF^\times$ is the group $\mu_F$ of roots of unity, and $\ell(\eps y)=\ell(\eps)+\ell(y)$. Let $\Upsilon_1\in C_c^\infty(\mathsf H_0)$ be nonnegative with $\sum_{g\in\Gamma}\Upsilon_1(u+g)=1$ for all $u$, and put $\Upsilon(y):=\Upsilon_1(\ell(y))/|\mu_F|$. Then $\Upsilon$ is smooth, depends only on the $|y_v|_v$, and is invariant under $y\mapsto z_ty$. Each $g\in\Gamma$ has $|\mu_F|$ preimages in $\OF^\times$, which gives (i), and (ii) holds since $\Upsilon_1$ has compact support. For (iii), $\int_{F_\infty^\times}\Upsilon\Theta=\sum_{\eps\in\OF^\times}\int_{\eps\cD}\Upsilon\Theta=\int_\cD\Theta(y)\sum_\eps\Upsilon(\eps y)\dx y$, since $\cD$ is a fundamental domain for $\OF^\times$ and $\Theta$ is invariant.
\end{proof}

We use the following three results.

\begin{lemma}[(Van der Corput's lemma) {\cite[Chapter VIII, Proposition 2 and its corollary]{Ste93}}]\label{lem:vdC}
Let $\phi$ be real-valued and smooth on $[a,b]$ with $|\phi''|\ge\lambda>0$, and let $u$ be smooth on $[a,b]$. Then $|\int_a^bu(x)e^{i\phi(x)}dx|\le c\,\lambda^{-1/2}(|u(b)|+\int_a^b|u'(x)|dx)$ with an absolute constant $c$.
\end{lemma}

\begin{theorem}[(Stationary phase) {\cite[Theorem 7.7.5]{Hor90}}]\label{thm:SP}
Let $K\subset\R^m$ be compact, and let $\phi$ be real-valued and smooth in a neighborhood of $K$, with a single critical point $p\in K$, at which the Hessian $\phi''(p)$ is nondegenerate. Then for every $k\ge1$ there are differential operators $L_j$ of order at most $2j$ at $p$, with coefficients depending only on $\phi$ and $L_0u=u(p)$, such that for all $u\in C_c^\infty(K)$ and $\omega\ge1$
\[
\int u(x)e^{i\omega\phi(x)}dx=e^{i\omega\phi(p)}\Big(\frac{2\pi}\omega\Big)^{m/2}\frac{e^{\pi i\,\mathrm{sgn}\,\phi''(p)/4}}{|\det\phi''(p)|^{1/2}}\sum_{j<k}\omega^{-j}L_ju+O\Big(\omega^{-k}\sum_{|\mu|\le2k}\sup|\partial^\mu u|\Big),
\]
where $\mathrm{sgn}$ denotes the signature and the implied constant depends only on $K$, $\phi$ and $k$.
\end{theorem}

\begin{lemma}[(Hankel's expansion) {\cite[Chapter VII]{Wat44}}]\label{lem:J0}
For $x\ge1$ we have $J_0(x)=\sum_\pm x^{-1/2}e^{\pm ix}a_\pm(x)$ with smooth functions $a_\pm$ satisfying $x^ja_\pm^{(j)}(x)\ll_j1$ for all $j\ge0$.
\end{lemma}

\subsection{Choice of the suitable Whittaker function}\label{sec:choicehyb}

For each $v\in\Sinf$ we fix a nonnegative function $V_{0,v}\in C_c^\infty(\Rp)$ with support in $[\frac12z_v,2z_v]$, where $z_v:=(2\pi)^{-n_v}$, and with $V_{0,v}(z_v)>0$; let $V_1\in C_c^\infty(\Rp)$ with $V_1(1)=1$. We put
\[
H:=\cQ^{3/2},\qquad H_v:=H^{n_v/d}\quad(v\in\Sinf),\qquad c:=T\,H^{-1/d}.
\]
Let $W_v^\circ\in\mathcal W(\pi_v,\psi_v)$ be the vector of Definition~\ref{def:twistedvector} for the trivial archimedean twist, with $V_0$ replaced by $V_{0,v}$ and $H$ by $\cQ^{3/2}$, that is, the unique Whittaker function with $W_v^\circ(\diag(g,1))=\Xi_v(g)$, where in the Iwasawa coordinates of $\GL_2(F_v)$
\[
\Xi_v\left(\begin{pmatrix}y&x\\0&1\end{pmatrix}k\begin{pmatrix}z&0\\0&z\end{pmatrix}\right)=H_v^{1/2}\,V_{0,v}\Big(\frac{|y|_v}{H_v}\Big)V_1(z)\,\psi_v(x)
\]
for $y,z>0$, $x\in F_v$ and $k\in\SO_2(\R)$, resp.\ $k\in\U(2)$, and $\Xi_v(g)=0$ if $v$ is real and $\det g<0$ \cite{Jac10}, \cite{Kem15}. We define the archimedean component of the test vector as the right translate
\[
W_v(g):=W_v^\circ\big(g\,u_{12}(-c)\big),\qquad W_\infty:=\bigotimes_{v\in\Sinf}W_v,
\]
and we let $\varphi\in\pi$ be the vector with $W_\varphi=W_\infty\otimes\bigotimes_{v<\infty}W_v$. From now on $\varphi$ denotes this vector and $\varphi_1^\chi$ its twisted first projection. Since $a_1(y)u_{12}(-c)=u_{12}(-cy)a_1(y)$ and $\psi_\infty(-cy)=\bpsi_\infty(cy)$, we have, for $y\in F_\infty^\times$ with $y_v>0$ at the real places,
\begin{equation}\label{eq:testvectorhyb}
\begin{aligned}
W_\infty\big(a_1(y)\big)&=H^{1/2}\prod_{v\in\Sinf}V_{0,v}\Big(\frac{|y_v|_v}{H_v}\Big)\,\bpsi_\infty(cy),\\
W_\infty\big(a_1(H^{1/d}z)\big)&=H^{1/2}\prod_{v\in\Sinf}V_{0,v}(|z_v|_v)\,\bpsi_\infty(Tz),
\end{aligned}
\end{equation}
and $W_\infty(a_1(y))=0$ for all other $y\in F_\infty^\times$.

\begin{remark}\label{rem:choicehyb}
(a) The factor $H^{1/2}$ is an $L^2$-normalization, as in Remark~\ref{rem:choice}~(a), and right translation by $u_{12}(-c)$ preserves the Kirillov norm.

(b) The bump sits at the height $H=\cQ^{3/2}$, the square root of the analytic conductor up to the fixed factor $\mathcal C^{1/2}$, distributed evenly over the archimedean places as in Remark~\ref{rem:choice}. In the variable $z=y/H^{1/d}$ the vector is translated by $u_{12}(-T)$ at every archimedean place, where the twisting character $|\cdot|_v^{iT}$ has conductor $\asymp T^{n_v}$; at $\fq$ it is translated by $u_{12}([-u/\alpha]_\fq)$ and averaged against $\chi_\fq(u)$. This follows the construction in the proof of \cite[Lemma 5.1.4]{MV10}, see \cite[Lemmas 3.3.2 and 3.3.3]{MV10}, carried out at all ramified places at once.

(c) For $F=\Q$ we have $H=(qT)^{3/2}$ and $c=1/(q^{3/2}T^{1/2})$ with $q=Q$; for $q=1$ the vector \eqref{eq:testvectorhyb} is the vector $T^{3/4}V_0(y/T^{3/2})e(-y/\sqrt T)$ of \cite[\S3.1]{Sch22} (\S\ref{sec:taspect}).
\end{remark}

\subsection{The local zeta integrals}

As in \S\ref{sec:gafe}, for a measurable function $\mathsf f$ on $\Rp$ for which one side converges absolutely,
\begin{equation}\label{eq:periodhyb}
\begin{gathered}
\int_{F^\times\backslash\A^\times}\varphi_1^\chi\big(a_1(y)\big)\chi(y)\,\mathsf f(|y|)\dx y=\int_{\Rp}\Psi_\chi(t)\,\mathsf f(t)\dx t,\\
\Psi_\chi(t):=\int_{F^\times\backslash\A^{(1)}}\varphi_1^\chi\big(a_1(y_1z_t)\big)\chi(y_1)\dx y_1,
\end{gathered}
\end{equation}
since $\chi(z_t)=1$. As in \S\ref{sec:gafe}, $\Psi_\chi(t)$ vanishes for large $t$ and decays rapidly as $t\to0$, and $Z(\varphi,\chi,s)=\int\Psi_\chi(t)t^{s-1}\dx t$ for all $s$.

For $v\in\Sinf$ let $F_v^+:=\Rp$ if $v$ is real and $F_v^+:=\C^\times$ if $v$ is complex, and for $s\in\C$ put
\[
I_{T,v}(s):=\int_{F_v^+}V_{0,v}(|z|_v)\,\bpsi_v(Tz)\,|z|_v^{s+iT-1/2}\dx z,\qquad I_{T,\infty}(s):=\prod_{v\in\Sinf}I_{T,v}(s).
\]

\begin{lemma}[(The archimedean local zeta integrals)]\label{lem:localhyb}
Let $v\in\Sinf$.
\begin{enumerate}
\item[(i)] We have
\begin{gather*}
\int_{F_v^\times}W_v\big(a_1(y)\big)\chi_v(y)|y|_v^{iT+s-1/2}\dx y=H_v^{s+iT}I_{T,v}(s),\\
Z_\infty(W_\infty,\chi_\infty,\tfrac12+iT+s)=H^{s+iT}I_{T,\infty}(s).
\end{gather*}
\item[(ii)] $I_{T,v}$ is entire, and $|I_{T,v}(\sigma+iu)|\ll_\sigma T^{-n_v/2}(1+|u|)^{n_v/2}$ for $\sigma$ in compact sets and $u\in\R$.
\item[(iii)] If $v$ is complex, then $I_{T,v}(s)=4\pi\int_0^\infty V_{0,v}(\rho^2)\,J_0(4\pi T\rho)\,\rho^{2(s+iT)-2}\,d\rho$.
\end{enumerate}
\end{lemma}

\begin{proof}
(i) By \eqref{eq:testvectorhyb} and the substitution $y=H^{1/d}z$, under which $|y|_v=H_v|z|_v$ and $\bpsi_v(cy)=\bpsi_v(Tz)$; the integrand vanishes outside $F_v^+$, and $\chi_v=1$ on $F_v^+$. (iii) In polar coordinates $z=\rho e^{i\theta}$ we have $\dx z=2\rho^{-1}d\rho\,d\theta$, $|z|_v=\rho^2$, $\chi_v=1$ and $\bpsi_v(Tz)=e(-2T\rho\cos\theta)$, and $\int_0^{2\pi}e(-2T\rho\cos\theta)\,d\theta=2\pi J_0(4\pi T\rho)$. (ii) The function $I_{T,v}$ is entire since $V_{0,v}$ has compact support in $\Rp$. For a real place, with $s=\sigma+iu$, the phase $(T+u)\log z-2\pi Tz$ has second derivative of absolute value $\ge\pi^2T/2$ on the support of $V_{0,v}$ if $|u|\le T/2$, and Lemma~\ref{lem:vdC} applies; if $|u|>T/2$ the trivial bound suffices. For a complex place and $|u|\le T/2$ we insert Lemma~\ref{lem:J0} into (iii), which is legitimate since $4\pi T\rho\ge T$ on the support. This gives two integrals with the phases $\pm4\pi T\rho+2(T+u)\log\rho$, whose second derivatives have absolute value $2|T+u|\rho^{-2}\ge2\pi^2T$ on the support, and with amplitudes $V_{0,v}(\rho^2)(4\pi T\rho)^{-1/2}a_\pm(4\pi T\rho)\rho^{2\sigma-2}$ of size $\ll T^{-1/2}$ and total variation $\ll T^{-1/2}$. Lemma~\ref{lem:vdC} gives $I_{T,v}(s)\ll T^{-1}$. For $|u|>T/2$ we use $|I_{T,v}(s)|\ll_\sigma1\ll T^{-1}(1+|u|)$.
\end{proof}

The full archimedean integral is a stationary phase integral in $d$ real variables. For a smooth function $f$ on $\Rp$ and $\lambda>0$ we put
\[
J_T[f](\lambda):=\int_{F_\infty^\times}\prod_{v\in\Sinf}V_{0,v}(|z_v|_v)\,\bpsi_\infty(Tz)\,|z|_\infty^{iT-1/2}f\big(\lambda|z|_\infty\big)\dx z,
\]
where the integral runs over $z$ with $z_v>0$ at the real places. Note that $|z_v|_v=z_v$ there, and $\chi_\infty(z)=1$ on the domain of integration.

\begin{proposition}[(Stationary phase for the archimedean integral)]\label{prop:SP}
Put
\[
c_T:=(2\pi)^d\,e^{-\pi ir_1/4}\,(2\pi e)^{-idT}\prod_{v\in\Sinf}V_{0,v}(z_v).
\]
There are complex numbers $d_{i,j}$, $0\le i\le2j$, depending only on $F$ and the $V_{0,v}$, with $d_{0,0}=1$ and $d_{i,0}=0$ for $i>0$, such that the following holds. Put $\cD_j:=\sum_{i\le2j}d_{i,j}(y\partial_y)^i$ and $\cT_A:=\sum_{0\le j<A}T^{-j}\cD_j$. Then for every $A\ge1$, every smooth $f$ on $\Rp$ and every $\lambda>0$
\[
J_T[f](\lambda)=c_T\,T^{-d/2}\,(\cT_Af)\Big(\frac{\lambda}{(2\pi)^d}\Big)+O_A\Big(T^{-A}\sum_{i\le2A}\sup_{\lambda/(4\pi)^d\le y\le\lambda/\pi^d}\big|(y\partial_y)^if(y)\big|\Big).
\]
In particular $I_{T,\infty}(0)=J_T[1](1)=c_T\,T^{-d/2}+O(T^{-d/2-1})$, and $|c_T|=(2\pi)^d\prod_vV_{0,v}(z_v)$.
\end{proposition}

\begin{proof}
We identify $F_\infty$ with $\R^d$ through the real and imaginary parts at the complex places. The integral is $\int u(z)e^{iT\phi(z)}dz$ with the Lebesgue measure $dz$, the amplitude
\[
u(z):=\prod_vV_{0,v}(|z_v|_v)\,|z|_\infty^{-1/2}\prod_{v\text{ real}}z_v^{-1}\prod_{v\text{ complex}}\frac2{|z_v|^2}\cdot f\big(\lambda|z|_\infty\big),
\]
and the phase $\phi(z):=\sum_v\big(\log|z_v|_v-2\pi\Tr_{F_v/\R}(z_v)\big)$. The phase is a sum over the places. At a real place, $\log z-2\pi z$ has the single critical point $z=1/(2\pi)$ on $\Rp$, with second derivative $-4\pi^2$. At a complex place, with $z=a+ib$, the function $\log(a^2+b^2)-4\pi a$ has the single critical point $(a,b)=(1/(2\pi),0)$ on $\C^\times$, with Hessian $\diag(-8\pi^2,8\pi^2)$. Hence $\phi$ has the single critical point $p$ with $p_v=1/(2\pi)$ at every place, $|p_v|_v=z_v$, $|p|_\infty=(2\pi)^{-d}$, $\phi(p)=-d(\log2\pi+1)$, $\mathrm{sgn}\,\phi''(p)=-r_1$ and $|\det\phi''(p)|=(4\pi^2)^{r_1}(64\pi^4)^{r_2}$. We apply Theorem~\ref{thm:SP} with $\omega=T$, $m=d$, $k=A$ and $K$ the product of the supports. The leading term is
\[
e^{iT\phi(p)}\Big(\frac{2\pi}T\Big)^{d/2}\frac{e^{-\pi ir_1/4}}{(2\pi)^{r_1}(8\pi^2)^{r_2}}\prod_vV_{0,v}(z_v)\,(2\pi)^{d/2}(2\pi)^{r_1}(8\pi^2)^{r_2}f\Big(\frac\lambda{(2\pi)^d}\Big)=c_T\,T^{-d/2}f\Big(\frac\lambda{(2\pi)^d}\Big).
\]
The derivatives of $z\mapsto f(\lambda|z|_\infty)$ at $p$ are linear combinations, with coefficients depending only on $F$, of the values $((y\partial_y)^if)(\lambda|p|_\infty)$, since $|z|_\infty$ is a product of the coordinate functions $|z_v|_v$; similarly, $\sup|\partial^\mu u|$ is bounded by the stated suprema, since $\lambda|z|_\infty\in[\lambda/(4\pi)^d,\lambda/\pi^d]$ on $K$. Dividing the higher terms by $c_TT^{-d/2}$ defines the operators $\cD_j$. Finally $I_{T,\infty}(0)=J_T[1](1)$ by definition.
\end{proof}

By Lemma~\ref{lem:localhyb}~(i), Proposition~\ref{prop:SP} and Lemma~\ref{lem:gauss}~(i),
\begin{equation}\label{eq:localvaluehyb}
Z_\fq(\chi)\,Z_\infty(W_\infty,\chi_\infty,\tfrac12+iT)=\frac{\tau(\chi_\fq)}Q\,H^{iT}\big(c_T\,T^{-d/2}+O(T^{-d/2-1})\big),
\end{equation}
which is Theorem~\ref{thm:hybridreduction}~(a); since $|\tau(\chi_\fq)|=Q^{1/2}$, the product has absolute value $|c_T|\,\cQ^{-1/2}(1+O(T^{-1}))$. For $F=\Q$ and $\fq=\Z$ this is the local integral of \cite[Lemma 14]{Sch22}. At a complex place the size $T^{-1}$ is the product of the size $T^{-1/2}$ of the angular integral, a Bessel function of argument $\asymp T$, and the size $T^{-1/2}$ of the radial stationary phase integral.

\subsection{The geometric approximate functional equation in the hybrid aspect}

Since $T\ge Q^\delta$, we have $\cQ\le T^{d+1/\delta}$, so that $T^{-A}\le\cQ^{-10}$ as soon as $A\ge10(d+1/\delta)$. We fix the smooth even function $h\in C_c^\infty(\R)$ with values in $[0,1]$, $h=1$ on $[-1,1]$ and $h=0$ outside $(-2,2)$, of \cite[\S3.2]{Sch22}.

\begin{theorem}[(The geometric approximate functional equation in the hybrid aspect)]\label{thm:gafehyb}
Fix $\kappa>0$. Then
\[
Z(\varphi,\chi,\tfrac12+iT)=\int_{\Rp}\Psi_\chi(t)\Big(h\Big(\frac t{\cQ^\kappa}\Big)-h\Big(\frac t{\cQ^{-\kappa}}\Big)\Big)t^{iT-1/2}\dx t+O\big(\cQ^{1/4-\kappa/2+\eps}\big).
\]
\end{theorem}

\begin{proof}
We follow \cite[Theorem 13]{Sch22} and the proof of Theorem~\ref{thm:gafe}. Put
\[
\mathsf Z_T(s):=Z_\fq(\chi)\,L(\tfrac12+iT+s,\pi\otimes\chi)\,Z_\infty(W_\infty,\chi_\infty,\tfrac12+iT+s).
\]
With $\mathsf H_\pm$ as in the proof of Theorem~\ref{thm:gafe}, the two tails are
\[
E_\mp=\frac1{2\pi i}\int_{(\mp1/2)}\mathsf H_\pm(-s)\,\cQ^{\pm\kappa s}\,\mathsf Z_T(s)\,ds.
\] For $s=-\frac12+iv$, Lemma~\ref{lem:gauss}, Lemma~\ref{lem:localhyb} and the convexity bound of Theorem~\ref{thm:FE} give
\[
|\mathsf Z_T(s)|\ll Q^{-1/2}\big(QT^d(1+|v|)^d\big)^{3/2+\eps}H^{-1/2}\,T^{-d/2}(1+|v|)^{d/2}\ll\cQ^{1/4+\eps}(1+|v|)^{2d+\eps},
\]
using $1+|T+v|\le2T(1+|v|)$. For $s=\frac12+iv$ we get
\[
|\mathsf Z_T(s)|\ll Q^{-1/2}\cQ^\eps H^{1/2}T^{-d/2}(1+|v|)^{d/2+\eps}=\cQ^{1/4+\eps}(1+|v|)^{d/2+\eps}.
\] Since $|\cQ^{\pm\kappa s}|=\cQ^{-\kappa/2}$ on the respective lines and $\mathsf H_\pm(-s)$ decays rapidly, $E_\pm\ll\cQ^{1/4-\kappa/2+\eps}$.
\end{proof}

\subsection{Periods and smoothed sums}

For a smooth function $f$ on $\Rp$ and $Y>0$ we consider the periods
\[
P_f:=\int_{\Rp}\Psi_\chi(t)f(t)\,t^{iT-1/2}\dx t,\qquad S_f(Y):=\int_{\Rp}\Psi_\chi(t)f(t)\,g\Big(\frac tY\Big)t^{iT-1/2}\dx t,
\]
where $g\in C_c^\infty([1,2])$ is a fixed nonnegative function with $\int g\dx y=1$. We say that $f\in\sC$ if $(y\partial_y)^jf(y)\ll_j\log\cQ$ for all $y>0$ and $j\ge0$, and $(y\partial_y)^jf(y)\ll_{j,B}(y\cQ^{2\eps})^B$ for $0<y\le\cQ^{-2\eps}$ and all $B\ge0$. For instance $h_1(y):=h(y/\cQ^\kappa)-h(y/\cQ^{-\eps})$ belongs to $\sC$.

\begin{lemma}[(Periods and smoothed sums)]\label{lem:periodshyb}
Let $f\in\sC$ and $A\ge1$.
\begin{enumerate}
\item[(i)] With absolutely convergent series over the integral ideals,
\[
P_f=Z_\fq(\chi)\,H^{iT}\sum_\fn\frac{a(1,\fn)\chi(\fn)}{\Nm\fn^{1/2+iT}}\,J_T[f]\Big(\frac H{\Nm\fn}\Big).
\]
\item[(ii)] For every $Y>0$, $S_f(Y)\ll\cQ^{1/4+\eps}\,Y^{-1/2-\eps}\sum_{i\le d+1}\sup_{Y\le y\le2Y}|(y\partial_y)^if(y)|$.
\item[(iii)] We have
\[
P_f=Z_\fq(\chi)\,c_T\,T^{-d/2}\,H^{iT}\sum_\fn\frac{a(1,\fn)\chi(\fn)}{\Nm\fn^{1/2+iT}}\,(\cT_Af)\Big(\frac H{(2\pi)^d\Nm\fn}\Big)+O_A\big(\cQ\,T^{-A}\big).
\]
\end{enumerate}
\end{lemma}

\begin{proof}
(i) By \eqref{eq:periodhyb}, $P_f$ is the integral of $\varphi_1^\chi(a_1(y))\chi(y)|y|^{iT-1/2}f(|y|)$ over $F^\times\backslash\A^\times$, and by Lemma~\ref{lem:twistexp}
\[
P_f=\int_{\A^\times}Z_\fq(\chi,y_\fq)\,W_\varphi\big(a_1(y)\big)\chi(y)|y|^{iT-1/2}f(|y|)\dx y.
\]
As in the proof of Lemma~\ref{lem:int2sum}, the finite part contributes $Z_\fq(\chi)a(1,\fn)\chi(\fn)/\Nm\fn$ for the ideal $\fn$ of $y_\fin$, with $|y_\fin|=\Nm\fn^{-1}$, and the substitution $y_\infty=H^{1/d}z$ together with \eqref{eq:testvectorhyb} turns the archimedean integral into $H^{iT}\Nm\fn^{1/2-iT}J_T[f](H/\Nm\fn)$. The series converges absolutely by the decay of $f$ at $0$ and the Rankin--Selberg bound. (ii) We apply (i) to $f(y)g(y/Y)$. Only $\Nm\fn\asymp N:=H/Y$ contributes, and $J_T[\cdot]\ll T^{-d/2}\sum_{i\le d+1}\sup|(y\partial_y)^i(\cdot)|$ by Proposition~\ref{prop:SP} with $A=\lceil d/2\rceil$; with $|Z_\fq(\chi)|=Q^{-1/2}$ and the Rankin--Selberg bound we get $S_f(Y)\ll Q^{-1/2}T^{-d/2}N^{1/2+\eps}\sup(\ldots)=\cQ^{1/4+\eps}Y^{-1/2-\eps}\sup(\ldots)$. (iii) For $\Nm\fn\le H\cQ^{3\eps}$ we apply Proposition~\ref{prop:SP} with $\lambda=H/\Nm\fn$; the error terms contribute $\ll Q^{-1/2}T^{-A}\log\cQ\sum_{\Nm\fn\le H\cQ^{3\eps}}|a(1,\fn)|\Nm\fn^{-1/2}\ll\cQ\,T^{-A}$. For $\Nm\fn>H\cQ^{3\eps}$ both expressions are $\ll_B(H\cQ^{2\eps}/\Nm\fn)^B$, by the definition of $\sC$.
\end{proof}

\begin{corollary}[(Smoothed sums as periods)]\label{cor:inverse}
Let $\Phi\in\sC$ and $A\ge1$, and put $\Psi:=\sum_{0\le k<A}(\mathrm{id}-\cT_A)^k\Phi$. Then $\Psi\in\sC$, with implied constants depending on $A$, and
\[
\sum_\fn\frac{a(1,\fn)\chi(\fn)}{\Nm\fn^{1/2+iT}}\,\Phi\Big(\frac H{(2\pi)^d\Nm\fn}\Big)=\big(Z_\fq(\chi)\,c_T\,T^{-d/2}\,H^{iT}\big)^{-1}P_\Psi+O_A\big(\cQ^{3/2}\,T^{-A}\big).
\]
\end{corollary}

\begin{proof}
The operator $\mathrm{id}-\cT_A=-\sum_{1\le j<A}T^{-j}\cD_j$ maps $\sC$ into $T^{-1}\sC$, and hence
\[
\cT_A\Psi-\Phi=-(\mathrm{id}-\cT_A)^A\Phi\in T^{-A}\sC.
\] We apply Lemma~\ref{lem:periodshyb}~(iii) to $\Psi$ and use $|Z_\fq(\chi)c_TT^{-d/2}|\asymp\cQ^{-1/2}$.
\end{proof}

\subsection{The reflection step}

Let $0<\eps<\kappa$. As in Lemma~\ref{lem:dualweight} we put $h_0(y):=h(y/\cQ^{-\eps})-h(y/\cQ^{-\kappa})$ and $\widetilde h_0(w):=\int_{\Rp}h_0(y)y^w\dx y$, and
\[
G(x):=\frac1{2\pi i}\int_{(c)}\widetilde h_0(-s)\,\gamma_\infty(\tfrac12+iT+s)\Big(\frac{T^{3d}}{\mathcal C(2\pi)^{2d}x}\Big)^s\,ds\qquad(x>0,\ c\le0).
\]

\begin{lemma}[(The dual weight)]\label{lem:dualweighthyb}
The function $G$ does not depend on $c\le0$, and for all $x>0$ and $j,B\ge0$
\[
(x\partial_x)^jG(x)\ll_{j,B}\big(C_{F,\pi}x\cQ^{-\eps}\big)^B\log\cQ,\qquad C_{F,\pi}:=2^{3d+1}(2\pi)^{2d}\mathcal C.
\]
In particular $(x\partial_x)^jG(x)\ll_j\log\cQ$, and $G\in\sC$ as soon as $\cQ^{3\eps}\ge C_{F,\pi}$.
\end{lemma}

\begin{proof}
As in the proof of Lemma~\ref{lem:dualweight}: $\widetilde h_0(-s)\ll_j(2\cQ^{-\eps})^{|\sigma|}(1+|v|)^{-j}\log\cQ$ for $s=\sigma+iv$, $\sigma\le0$, since $h_0$ vanishes outside $[\cQ^{-\kappa},2\cQ^{-\eps}]$. On $\mathrm{Re}(s)=0$ we have $|\gamma_\infty(\frac12+iT+s)|=1$, and on $\mathrm{Re}(s)=-B$ we use $|\gamma_\infty(\frac12+iT-B+iv)|\ll_B(1+|T+v|)^{3dB}\le(2T)^{3dB}(1+|v|)^{3dB}$ and $|(T^{3d}/(\mathcal C(2\pi)^{2d}x))^{s}|=(\mathcal C(2\pi)^{2d}x/T^{3d})^B$. For the last claim note that $(C_{F,\pi}x\cQ^{-\eps})^B\le(x\cQ^{2\eps})^B$ if $C_{F,\pi}\le\cQ^{3\eps}$.
\end{proof}

\begin{theorem}[(The reflection step and an approximate functional equation)]\label{thm:AFEhyb}
Let $0<\eps<\kappa$ and $A\ge10(d+1/\delta)+2$, let
\[
G(x)=\frac1{2\pi i}\int_{(c)}\widetilde h_0(-s)\,\gamma_\infty(\tfrac12+iT+s)\Big(\frac{T^{3d}}{\mathcal C(2\pi)^{2d}x}\Big)^s\,ds\qquad(x>0,\ c\le0)
\]
be the dual weight of Lemma~\ref{lem:dualweighthyb}, and put
\[
\cD_j^-:=\sum_{i\le2j}d_{i,j}(-x\partial_x)^i,\qquad\cT_A^-:=\sum_{j<A}T^{-j}\cD_j^-,\qquad\Phi:=\overline{\cT_A^-G},\qquad\Psi:=\sum_{k<A}(\mathrm{id}-\cT_A)^k\Phi.
\]
Then $\Psi\in\sC$ for $\cQ$ large, $(y\partial_y)^j\Psi(y)\ll_{j,B}(C_Fy\cQ^{-\eps})^B\log\cQ$ for all $y>0$ and $j,B\ge0$, and
\[
\Big|\int_{\Rp}\Psi_\chi(t)\,h_0(t)\,t^{iT-1/2}\dx t\Big|\le\Big|\int_{\Rp}\Psi_\chi(t)\,\Psi(t)\,t^{iT-1/2}\dx t\Big|+O\big(\cQ^{-8}\big),
\]
that is, $|I_0|\le|P_\Psi|+O(\cQ^{-8})$ for the integral $I_0$ on the left.
Consequently
\begin{equation}\label{eq:AFEhyb}
Z(\varphi,\chi,\tfrac12+iT)\ll\log\cQ\sum_{f\in\{h_1,\Psi\}}\ \sup_{\cQ^{-\eps}/2\le Y\le2\cQ^\kappa}|S_f(Y)|+O\big(\cQ^{1/4-\kappa/2+\eps}\big).
\end{equation}
\end{theorem}

\begin{proof}
By Mellin inversion and Theorem~\ref{thm:unfold}, $I_0=\frac1{2\pi i}\int_{(-1)}\widetilde h_0(-s)Z(\varphi,\chi,\frac12+iT+s)\,ds$. By Theorem~\ref{thm:FE},
\[
Z(\varphi,\chi,\tfrac12+iT+s)=Z_\fq(\chi)\,\eps(\pi\otimes\chi)\,(\mathcal CQ^3)^{-iT-s}\gamma_\infty(\tfrac12+iT+s)\,D(s)\,Z_\infty(W_\infty,\chi_\infty,\tfrac12+iT+s),
\]
where the Dirichlet series
\[
D(s):=\sum_\fn\frac{a(\fn,1)\,\bchi(\fn)}{\Nm\fn^{1/2-iT-s}}
\]
converges absolutely for $\mathrm{Re}(s)=-1$. We write the archimedean integral as an integral over $y\in F_\infty^\times$ and interchange. Since $(\Nm\fn|y|_\infty/(\mathcal CQ^3))^s=(T^{3d}/(\mathcal C(2\pi)^{2d}x))^s$ for $x:=H^2/((2\pi)^{2d}\Nm\fn|y|_\infty)$, by $H^2=Q^3T^{3d}$, we obtain
\[
I_0=Z_\fq(\chi)\,\eps(\pi\otimes\chi)\,(\mathcal CQ^3)^{-iT}\sum_\fn\frac{a(\fn,1)\,\bchi(\fn)}{\Nm\fn^{1/2-iT}}\,\cG(\fn),
\]
where
\[
\cG(\fn):=\int_{F_\infty^\times}W_\infty\big(a_1(y)\big)\chi_\infty(y)\,G\Big(\frac{H^2}{(2\pi)^{2d}\Nm\fn|y|_\infty}\Big)|y|_\infty^{iT-1/2}\dx y.
\]
After the substitution $y=H^{1/d}z$ we have $\cG(\fn)=H^{iT}J_T[\check G](\lambda)$ with $\check G(y):=G(1/y)$ and $\lambda:=(2\pi)^{2d}\Nm\fn/H$. By Proposition~\ref{prop:SP}, for $\Nm\fn\le H\cQ^{3\eps}$,
\[
\cG(\fn)=H^{iT}c_T\,T^{-d/2}\,(\cT_A^-G)\Big(\frac{H}{(2\pi)^d\Nm\fn}\Big)+O\big(T^{-A}\log\cQ\big),
\]
since $(y\partial_y)\check G(y)=-((x\partial_x)G)(1/y)$, and for $\Nm\fn>H\cQ^{3\eps}$ both sides are $\ll_B(H/\Nm\fn)^B\cQ^{-\eps B}$ by Lemma~\ref{lem:dualweighthyb}. Taking complex conjugates and applying Corollary~\ref{cor:inverse} to $\Phi$, we obtain $\overline{I_0}=\theta\,P_\Psi+O(\cQ^{3/2}T^{-A}+\cQ T^{-A})$ with a complex number $\theta$ of absolute value one, and $\cQ^{3/2}T^{-A}\le\cQ^{-8}$ by the choice of $A$. The statements about $\Psi$ follow from Lemma~\ref{lem:dualweighthyb}, since the operators $\cT_A^-$ and $\mathrm{id}-\cT_A$ are differential operators in $y\partial_y$ with bounded coefficients.

For \eqref{eq:AFEhyb} we write $h(y/\cQ^\kappa)-h(y/\cQ^{-\kappa})=h_0(y)+h_1(y)$ and decompose $P_f=\int S_f(Y)\dx Y$, as in the proof of Theorem~\ref{thm:reflect}. For $f=h_1$ only $\cQ^{-\eps}/2\le Y\le2\cQ^\kappa$ contributes. For $f=\Psi$ the range $Y\ge\cQ^\kappa$ contributes $O(\cQ^{1/4-\kappa/2+\eps})$, by Lemma~\ref{lem:periodshyb}~(ii), and the range $Y\le\cQ^{-\eps}/2$ contributes $O(\cQ^{-1})$, by Lemma~\ref{lem:periodshyb}~(ii) and the bound for $(y\partial_y)^j\Psi(y)$ with $B$ large.
\end{proof}

\begin{remark}\label{rem:AFEhyb}
To leading order $\Psi=\overline G+O(T^{-1})$, so that \eqref{eq:AFEhyb} has the shape of \cite[Theorem 16]{Sch22} and of Theorem~\ref{thm:reflect}: the long part of the truncated period is reflected to periods of the same vector with the conjugate dual weight. In the $\fq$-aspect the reflection is exact, by the symmetry of the non-oscillating archimedean vector; in the hybrid aspect $T$ may be as small as $Q^\delta$, and the full expansion of Proposition~\ref{prop:SP}, inverted in Corollary~\ref{cor:inverse}, is needed. This is where the assumption $T\ge Q^\delta$ enters.
\end{remark}

Let $0<\eps<\kappa$, $f\in\{h_1,\Psi\}$ and $\cQ^{-\eps}/2\le Y\le2\cQ^\kappa$, and put
\[
N:=\frac HY\in\big[\cQ^{3/2-\kappa}/2,\,2\cQ^{3/2+\eps}\big],\qquad\rho_Y(r):=f(r)\,g\Big(\frac rY\Big)r^{-1/2}.
\]

\subsection{The periods as sums of products of local integrals}

For $I\in\cI$ and $\gamma\in F^\times$ we define, for $x\in F_\infty^\times$,
\[
\Omega_I(\gamma,x):=f\Big(\frac Y{\Nm(I)|x|_\infty}\Big)\,g\Big(\frac1{\Nm(I)|x|_\infty}\Big)\prod_{v\in\Sinf}V_{0,v}\Big(\frac{|\gamma_v|_v}{N^{n_v/d}|x_v|_v}\Big)\prod_{v\text{ real}}\mathbf 1_{\gamma_vx_v>0}
\]
and
\[
\psi_{I,\gamma}(x):=\Upsilon(x^{-1})\,\chi_\infty(x)\,|x|_\infty^{-1/2-iT}\,\Omega_I(\gamma,x)\,\bpsi_\infty\Big(\frac{T\gamma}{N^{1/d}x}\Big),
\]
with $\Upsilon$ as in Lemma~\ref{lem:partition}, and $\psi_{I,\gamma}(x):=0$ if $x_v=0$ for some $v$. The function $\psi_{I,\gamma}$ is smooth with compact support in $F_\infty^\times$: on its support $\Nm(I)|x|_\infty\in[\frac12,1]$, and $|x_v|_v\asymp1$ at every place by Lemma~\ref{lem:partition}~(ii).

\begin{lemma}[(The period as a sum of products of local integrals)]\label{lem:xform}
We have
\begin{equation}\label{eq:xform}
S_f(Y)=N^{1/2}\,Y^{iT}\sum_{I\in\cI}\chi(I)\,\Nm(I)^{1/2-iT}\sum_{\gamma\in\fn_I^{-1}\smallsetminus\{0\}}\frac{a(1,(\gamma)\fn_I)}{\Nm((\gamma)\fn_I)}\;Z_\fq(\chi,\gamma)\int_{F_\infty}\psi_{I,\gamma}(x)\,dx,
\end{equation}
with absolutely convergent sums. Only $\gamma$ with $|\gamma_v|_v\asymp N^{n_v/d}$ for all $v\in\Sinf$ contribute.
\end{lemma}

\begin{proof}
By \eqref{eq:periodhyb}, $S_f(Y)=\int_{F^\times\backslash\A^\times}\Theta(y)\dx y$ with $\Theta(y):=\varphi_1^\chi(a_1(y))\chi(y)|y|^{iT}\rho_Y(|y|)$. As in the proof of Lemma~\ref{lem:element}, $\Theta$ is invariant under $F^\times$ and $\widehat\cO^\times$, and
\[
S_f(Y)=\sum_{I\in\cI}\int_\cD\Theta(Iy)\dx y=\sum_{I\in\cI}\int_{F_\infty^\times}\Upsilon(y)\,\Theta(Iy)\dx y
\]
by Lemma~\ref{lem:partition}~(iii), applied to the $\OF^\times$-invariant function $y\mapsto\Theta(Iy)$. By Lemma~\ref{lem:twistexp} with $(Iy)_\fq=1$, and since $\chi(Iy)=\chi(I)\chi_\infty(y)$ and $|Iy|=|y|_\infty/\Nm(I)$,
\[
\Theta(Iy)=\chi(I)\chi_\infty(y)\Big(\frac{|y|_\infty}{\Nm(I)}\Big)^{iT}\rho_Y\Big(\frac{|y|_\infty}{\Nm(I)}\Big)\sum_{\gamma\in F^\times}Z_\fq(\chi,\gamma)\,W_\fin\big(a_1(\gamma I)\big)\,W_\infty\big(a_1(\gamma y)\big).
\]
For $y$ in the support of $\Upsilon$ and with $|y|_\infty/\Nm(I)\in[Y,2Y]$ only finitely many $\gamma$ contribute, and $W_\fin(a_1(\gamma I))=a(1,\fn)/\Nm\fn$ with $\fn=(\gamma)\fn_I$ if $\gamma\in\fn_I^{-1}$, and $0$ otherwise. We substitute $y=Y^{1/d}x^{-1}$, componentwise in $F_\infty^\times$. Then $\dx y=\dx x=|x|_\infty^{-1}dx$, $|y|_\infty=Y/|x|_\infty$, $\chi_\infty(y)=\chi_\infty(x)$, $\Upsilon(y)=\Upsilon(x^{-1})$ by Lemma~\ref{lem:partition}~(i), and by \eqref{eq:testvectorhyb}, with $cY^{1/d}=T/N^{1/d}$ and $Y/H=1/N$,
\[
W_\infty\big(a_1(\gamma y)\big)=H^{1/2}\prod_vV_{0,v}\Big(\frac{|\gamma_v|_v}{N^{n_v/d}|x_v|_v}\Big)\prod_{v\text{ real}}\mathbf 1_{\gamma_vx_v>0}\ \bpsi_\infty\Big(\frac{T\gamma}{N^{1/d}x}\Big).
\]
Collecting $H^{1/2}(Y/(\Nm(I)|x|_\infty))^{iT-1/2}|x|_\infty^{-1}=N^{1/2}Y^{iT}\Nm(I)^{1/2-iT}|x|_\infty^{-1/2-iT}$ gives \eqref{eq:xform}. The last claim follows from $|x_v|_v\asymp1$ and the support of $V_{0,v}$.
\end{proof}

For $F=\Q$ we have $\cI=\{1\}$ and $\Upsilon=\frac12$. The terms $\gamma=n$ and $\gamma=-n$ of \eqref{eq:xform} are equal, by the substitution $x\mapsto-x$ and $\bchi_\fq(-1)\chi_\infty(-1)=1$, and \eqref{eq:xform} becomes, for $n\ge1$, a sum of the coefficients against the archimedean integrals $\int\psi_{1,n}=\frac12(n/N)\cM_\Omega(n)$, where $\cM_\Omega(n)$ is the archimedean integral of \cite[\S4.1]{Sch22} (\S\ref{sec:hybridone}). We have therefore to study the products
\[
Z_\fq(\chi,\gamma)\int_{F_\infty}\psi_{I,\gamma}(x)\,dx=\int_{F_\infty\times\cO_\fq}\psi_{I,\gamma}(x)\,\bchi_\fq(x')\,\bpsi_\fq\Big(\frac{\gamma\bar x'}\alpha\Big)\,dx\,dx'
\]
of the inverted archimedean and $\fq$-adic local integrals of the Fourier terms, where we used Lemma~\ref{lem:gauss}~(iii). The archimedean integrand has the phase $\bpsi_\infty(T\gamma/(N^{1/d}x))$, and the $\fq$-adic one the phase $\bpsi_\fq(\gamma\bar x'/\alpha)$; both are additive characters evaluated at $\gamma$ times the inverse of the integration variable.

\subsection{The hybrid key identity}

Let $\Phi_v$ for the finite places $v\ne\fq$, $\Phi_\fin$, $c_F=\widehat\Phi_\fin(0)$ and $\fr$ be as in \S\ref{sec:keyid}: $\Phi_v=\mathbf 1_{\cO_v}$ if $v\nmid C(\pi)$ and $\Phi_v=\mathbf 1_{\cO_v^\times}$ if $v\mid C(\pi)$. For a Schwartz function $\phi$ on $F_\infty$ and $\Lambda\in F_\infty^\times$, the Fourier transform of $x\mapsto\phi(x/\Lambda)$ is $\xi\mapsto|\Lambda|\widehat\phi(\xi\Lambda)$, where $|\Lambda|:=|\Lambda|_\infty$.

\begin{lemma}[(The hybrid key identity) {\cite[Lemma 3.9]{Lin21}}, {\cite[Lemma 18]{Sch22}}]\label{lem:keyidhyb}
Let $I\in\cI$, $\gamma\in\fn_I^{-1}\smallsetminus\{0\}$, $m\in\cO_\fq$ and $\Lambda\in F_\infty^\times$. Then
\begin{equation}\label{eq:keyidhyb}
Z_\fq(\chi,m)\int_{F_\infty}\psi_{I,\gamma}(x)\,dx=\sR_{I,\gamma}(m;\Lambda)-\sD_{I,\gamma}(m;\Lambda),
\end{equation}
where
\begin{gather*}
\sR_{I,\gamma}(m;\Lambda):=\frac1{c_F|\Lambda|}\sum_{\beta\in F}\psi_{I,\gamma}\Big(\frac\beta\Lambda\Big)\Phi_\fin(\beta)\,\bchi_\fq(\beta)\,\bpsi_\fq\Big(\frac{m\bar\beta}\alpha\Big),\\
\sD_{I,\gamma}(m;\Lambda):=\frac1{c_FQ}\sum_{\xi\in F^\times}\widehat{\psi_{I,\gamma}}(\xi\Lambda)\,\widehat\Phi_\fin(\xi)\,S_\chi(\xi\alpha,m;\fq).
\end{gather*}
In the Riemann sum $\sR_{I,\gamma}(m;\Lambda)$ the element $\beta$ runs over the elements of $\OF\smallsetminus\fq$ coprime to $C(\pi)$ with $|\beta_v|_v\asymp|\Lambda_v|_v$ for all $v\in\Sinf$, and in the dual sum $\sD_{I,\gamma}(m;\Lambda)$ the element $\xi$ runs over the nonzero elements of $\fq^{-1}\fd^{-1}\fr^{-1}$.
\end{lemma}

\begin{proof}
We apply the Poisson summation formula \eqref{eq:Poisson} to $\Phi:=\psi_{I,\gamma}(\cdot/\Lambda)\otimes\Phi_\fin\otimes\Phi_\fq$ with $\Phi_\fq(x):=\bchi_\fq(x)\bpsi_\fq(m\bar x/\alpha)$ on $\cO_\fq$ and $0$ outside, as in the proof of Lemma~\ref{lem:keyid}. The archimedean component is a Schwartz function, and the term $\xi=0$ equals $c_F|\Lambda|\,Z_\fq(\chi,m)\int\psi_{I,\gamma}$ by Lemma~\ref{lem:gauss}~(iii).
\end{proof}

The identity holds for every box $\Lambda$. The key point is that one box makes the archimedean and the $\fq$-adic phases of the samples cancel.

\begin{corollary}[(The forced box)]\label{cor:forced}
Let $k,l\in\OF\smallsetminus\fq$, $m=k\gamma\bar l$, and
\[
\Lambda=\Lambda_{k,l}:=\frac{k}{l}\,\Lambda_0,\qquad\Lambda_0:=\frac{N^{1/d}}{T\alpha}\in F_\infty^\times.
\]
Then the Riemann sum $\sR_{I,\gamma}(m;\Lambda_{k,l})$ of \eqref{eq:keyidhyb} equals
\[
\frac{\chi_\infty(\Lambda_{k,l})}{c_F|\Lambda_{k,l}|}\sum_{\beta\in F}\Phi_\fin(\beta)\,\chi((\beta))\,\Big|\frac\beta{\Lambda_{k,l}}\Big|_\infty^{-1/2-iT}\Upsilon\Big(\frac{\Lambda_{k,l}}\beta\Big)\,\Omega_I\Big(\gamma,\frac\beta{\Lambda_{k,l}}\Big)\prod_{v<\infty,\,v\ne\fq}\bpsi_v\Big(-\frac{k\gamma}{\alpha l\beta}\Big),
\]
and $\gamma\mapsto\prod_{v<\infty,v\ne\fq}\bpsi_v(-k\gamma/(\alpha l\beta))$ is an additive character of $\OF/l\beta\fa$.
\end{corollary}

\begin{proof}
The archimedean phase of the sample at $\beta$ is $\bpsi_\infty(T\gamma\Lambda_{k,l}/(N^{1/d}\beta))=\bpsi_\infty(k\gamma/(\alpha l\beta))$. By the reciprocity law of Lemma~\ref{lem:recip} with $n=k\gamma$ and $l\beta$ in place of $\beta$,
\[
\bpsi_\fq\Big(\frac{k\gamma\,\overline{l\beta}}\alpha\Big)=\bpsi_\infty\Big(-\frac{k\gamma}{\alpha l\beta}\Big)\prod_{v<\infty,\,v\ne\fq}\bpsi_v\Big(-\frac{k\gamma}{\alpha l\beta}\Big),
\]
and $\bar l\bar\beta\equiv\overline{l\beta}\bmod\fq$. The two archimedean phases cancel. Finally $\bchi_\fq(\beta)\chi_\infty(\beta)=\chi((\beta))$ by Lemma~\ref{lem:hecke}~(ii), $\chi_\infty(\beta/\Lambda_{k,l})=\chi_\infty(\beta)\chi_\infty(\Lambda_{k,l})$, and the last claim is part of Lemma~\ref{lem:recip}.
\end{proof}

\begin{remark}[(The box is forced by the product formula)]\label{rem:forced}
For a general box the sample at $\beta$ carries the phase $\bpsi_\fq(m\bar\beta/\alpha)\bpsi_\infty(T\gamma\Lambda/(N^{1/d}\beta))$, the product of an additive character of modulus $\fq$ and an archimedean phase. The reciprocity law combines them into an additive character of modulus $l\beta\fa$, which is what the Voronoi summation formula needs, if and only if $T\Lambda/N^{1/d}=k/(\alpha l)$ in $F_\infty$, that is, $\Lambda=\Lambda_{k,l}$. Over $\Q$, with $q=Q$ and primes $p=k$, $\ell=l$, this is the mesh $R_{p,\ell}=Np/(qT\ell)$ of Lin's key identity \cite[Lemma 3.9]{Lin21}. Over $F$ the box is an element of $F_\infty^\times$, not only a positive vector: at a complex place $v$ its argument is $\arg(k_v/(l_v\alpha_v))$. Its norm is $|\Lambda_{k,l}|\asymp N\Nm(k)/(\cQ\Nm(l))$, the analogue of the optimal box of \cite{HN18,Ber26} in the $\fq$-aspect, which there is chosen by optimization. Since $\Upsilon$ and $\Omega_I(\gamma,\cdot)$ depend on $x$ only through the absolute values $|x_v|_v$ and the signs at the real places, the sample points $\beta$ with a nonzero weight are those with $|\beta_v|_v\asymp|\Lambda_{k,l,v}|_v$ for all $v\in\Sinf$, with prescribed signs at the real places; the argument of the box at the complex places matters for the cancellation of the phases and for the dual sum.
\end{remark}

\subsection{Amplification and the exact decomposition}\label{sec:amphyb}

As in Definition~\ref{def:amplifier}, we choose balanced $K,L\in F_\infty^\times$ with $\cQ^\eps\le|L|$ and $\cQ^\eps|L|\le|K|\le\cQ^{1-\eps}$, where $|K|:=|K|_\infty$ and $|L|:=|L|_\infty$. For each principal prime ideal not dividing $\fq\fa\fd C(\pi)$ with norm in $[|K|,2|K|]$ (resp.\ $[|L|,2|L|]$) we choose a generator $k$ (resp.\ $l$) with $|k|_v\asymp|K|^{n_v/d}$ (resp.\ $|l|_v\asymp|L|^{n_v/d}$) up to factors $\cQ^{\pm\eps}$ at every $v\in\Sinf$, which is possible by \cite[Lemma 3.4]{Ber26}, and we let $\cK$ (resp.\ $\cL$) be the set of these generators. Following Lin's normalization \cite[(15)]{Lin21}, we put
\[
c_{k,l}:=C_0\,\frac{\Nm(k)}{\Nm(l)},\qquad C_0:=\Big(\sum_{k\in\cK}\Nm(k)\sum_{l\in\cL}\Nm(l)^{-1}\Big)^{-1},
\]
so that $\sum_{k,l}c_{k,l}=1$ and $C_0|K|^2\ll(\log\cQ)^2$ by the prime ideal theorem for the principal ideals. Since $|\Lambda_{k,l}|=\frac{\Nm(k)}{\Nm(l)}|\Lambda_0|$ in Corollary~\ref{cor:forced}, the weights satisfy $c_{k,l}/|\Lambda_{k,l}|=C_0/|\Lambda_0|$: they compensate the number of sample points.

\begin{lemma}[(The amplified key identity) {\cite[(12)]{Lin21}}]\label{lem:amphyb}
For $I\in\cI$ and $\gamma\in\fn_I^{-1}\smallsetminus\{0\}$,
\[
Z_\fq(\chi,\gamma)\int_{F_\infty}\psi_{I,\gamma}=\sum_{k,l}c_{k,l}\,\chi_\fq(k)\bchi_\fq(l)\,Z_\fq(\chi,k\gamma\bar l)\int_{F_\infty}\psi_{I,\gamma},
\]
and each term is given by \eqref{eq:keyidhyb} with $m=k\gamma\bar l$ and $\Lambda=\Lambda_{k,l}$, whose Riemann sum is described in Corollary~\ref{cor:forced}.
\end{lemma}

\begin{proof}
By Lemma~\ref{lem:gauss}~(i), $\chi_\fq(k)\bchi_\fq(l)Z_\fq(\chi,k\gamma\bar l)=Z_\fq(\chi,\gamma)$, and $\sum c_{k,l}=1$.
\end{proof}

\begin{remark}[(The amplifier as a rational translation at all places)]\label{rem:amphyb}
The element $k/l\in F^\times$ acts on the integrand of the product of the local integrals at all places: at $\fq$ by the torus translation $u\mapsto uk\bar l$, which multiplies $Z_\fq(\chi,\cdot)$ by $\bchi_\fq(k)\chi_\fq(l)$, as in Remark~\ref{rem:torus}; at the archimedean places by rescaling the box from $\Lambda_0$ to $\Lambda_0k/l$; and at the primes dividing $l$ by producing the moduli $l\beta\fa$ after the reciprocity step. This is the role of the measure $\sigma$ in \cite[\S1.3]{Ven10} and \cite[\S2.5.3]{MV10}.
\end{remark}

\begin{proposition}[(The exact decomposition of the periods)]\label{prop:decomphyb}
Let $\mathsf P_I:=N^{1/2}Y^{iT}\chi(I)\Nm(I)^{1/2-iT}$ and $\mathsf c_{k,l}:=c_{k,l}\,\chi_\fq(k)\bchi_\fq(l)$, and let
\[
\cV_I(\beta;k,l):=\sum_{\gamma\in\fn_I^{-1}\smallsetminus\{0\}}\frac{a(1,(\gamma)\fn_I)}{\Nm((\gamma)\fn_I)}\,\Omega_I\Big(\gamma,\frac\beta{\Lambda_{k,l}}\Big)\prod_{v<\infty,\,v\ne\fq}\bpsi_v\Big(-\frac{k\gamma}{\alpha l\beta}\Big).
\]
Then $S_f(Y)=\sF-\sO$, where
\begin{gather*}
\sF:=\sum_{I\in\cI}\mathsf P_I\sum_{k,l}\frac{\mathsf c_{k,l}\,\chi_\infty(\Lambda_{k,l})}{c_F|\Lambda_{k,l}|}\sum_{\beta\in F}\Phi_\fin(\beta)\,\chi((\beta))\,\Big|\frac\beta{\Lambda_{k,l}}\Big|_\infty^{-1/2-iT}\Upsilon\Big(\frac{\Lambda_{k,l}}\beta\Big)\,\cV_I(\beta;k,l),\\
\sO:=\sum_{I\in\cI}\mathsf P_I\sum_{k,l}\frac{\mathsf c_{k,l}}{c_FQ}\sum_{\gamma\in\fn_I^{-1}\smallsetminus\{0\}}\frac{a(1,(\gamma)\fn_I)}{\Nm((\gamma)\fn_I)}\sum_{\xi\in F^\times}\widehat{\psi_{I,\gamma}}(\xi\Lambda_{k,l})\,\widehat\Phi_\fin(\xi)\,S_\chi(\xi\alpha,k\gamma\bar l;\fq).
\end{gather*}
All sums are finite or converge absolutely. For $F=\Q$ and $C(\pi)=1$, $\sF$ and $\sO$ are, up to normalizing factors of size $(\log\cQ)^{O(1)}\cQ^{-1/2}N^{-1/2}$, Lin's sums $\cF_1$ and $\cO$ \cite[(15), (17)]{Lin21} (Proposition~\ref{prop:Lincomp}).
\end{proposition}

\begin{proof}
We insert Lemma~\ref{lem:amphyb} into \eqref{eq:xform}, apply \eqref{eq:keyidhyb} with $m=k\gamma\bar l$ and $\Lambda=\Lambda_{k,l}$, and use Corollary~\ref{cor:forced} for the Riemann sums. For fixed $k,l,\beta$ the sum over $\gamma$ is finite, since $\Omega_I(\gamma,\beta/\Lambda_{k,l})\ne0$ forces $|\gamma_v|_v\asymp N^{n_v/d}$; the sums over $k$, $l$, $\beta$ are finite, and the sum over $\xi$ converges rapidly since $\psi_{I,\gamma}$ is a Schwartz function.
\end{proof}

In $\sF$ the archimedean oscillation has disappeared from the sum over $\gamma$: the weight $\Omega_I(\gamma,x)$ is not oscillating in $\gamma$, and the $\gamma$-sum is an additively twisted sum of the coefficients over the lattice $\fn_I^{-1}$ with modulus $l\beta\fa$, of norm $\asymp|L||\Lambda_{k,l}|\asymp N|K|/\cQ$, to which the Voronoi summation formula of \cite{IT13}, in the form \cite[Corollary 6.2]{Ber26}, applies. The $T$-aspect is carried by the factor $\chi((\beta))|\beta|_\infty^{-iT}$ of the sum over the sample points. In $\sO$ the archimedean factor is the Fourier transform $\widehat{\psi_{I,\gamma}}(\xi\Lambda_{k,l})$ of the oscillating integrand, the analogue of the integrals of \cite[Lemma 18]{Sch22}, and the $\fq$-adic factor is a twisted Kloosterman sum. For the second sum the exact evaluation of Lemma~\ref{lem:corr} is used; it is purely $\fq$-adic.

\subsection{Proof of Theorem~\ref{thm:hybridreduction}}

Part (a) is \eqref{eq:localvaluehyb}. For (b), by Theorem~\ref{thm:AFEhyb},
\[
Z(\varphi,\chi,\tfrac12+iT)\ll\log\cQ\sum_f\sup_Y|S_f(Y)|+O\big(\cQ^{1/4-\kappa/2+\eps}\big),
\]
Proposition~\ref{prop:decomphyb} gives $|S_f(Y)|\le|\sF|+|\sO|$, and by Theorem~\ref{thm:unfold} and (a)
\[
L(\tfrac12+iT,\pi\otimes\chi)=\frac{Z(\varphi,\chi,\frac12+iT)}{Z_\fq(\chi)\,Z_\infty(W_\infty,\chi_\infty,\frac12+iT)}\ll\cQ^{1/2}\,|Z(\varphi,\chi,\tfrac12+iT)|.\qquad\qed
\]

\section{Number fields: Lin's estimates and the full range of \texorpdfstring{$T$}{T}}\label{sec:linF}

In this section we prove the estimates for the two sums $\sF$ and $\sO$ of Proposition~\ref{prop:decomphyb}, the number field analogues of \cite[Propositions 5.3 and 6.2]{Lin21}, and we complete the proof of part (a) of Theorem~\ref{thm:A}:

\begin{theorem}[(Hybrid subconvexity over number fields)]\label{thm:hybridF}
Let $\chi$ be a Hecke character of finite order whose conductor is a prime ideal $\fq\nmid C(\pi)\fd$. For every $T\in\R$ and every $\eps>0$,
\[
L(\tfrac12+iT,\pi\otimes\chi)\ll_{F,\pi,\eps}\big(\Nm(\fq)(1+|T|)^d\big)^{3/4-1/36+\eps}.
\]
\end{theorem}

For $F=\Q$ and $C(\pi)=1$ this is Lin's theorem \cite[Theorem 1.1]{Lin21}, and for $T=0$ it is Berta's theorem \cite[Theorem 1.1]{Ber26}. We keep the notation of \S\ref{sec:hybrid}: $\delta\in(0,1)$ is fixed, $T\ge\max(2,Q^\delta)$, $\cQ=QT^d$, and $N=H/Y$ is the length of the sums. In the range relevant for Theorem~\ref{thm:hybridF} we have $\cQ^{13/9}\ll N\ll\cQ^{3/2+2\eps}$.

\begin{theorem}[(The dual sum)]\label{thm:linFO}
Assume $\cQ^{1+30\eps}|L|^2\le N\le\cQ^2$ and $\cQ^\eps|L|\le|K|$. Then, uniformly in $f\in\{h_1,\Psi\}$ and $Y$,
\[
|\sO|\ll\cQ^{O(\eps)}\Big(\frac{\cQ^{1/2}}{|K|}+\Big(\frac{N}{\cQ|K||L|}\Big)^{1/2}+\frac{\cQ|L|}{|K|N^{1/2}}\Big).
\]
\end{theorem}

\begin{theorem}[(The sum over the sample points)]\label{thm:linFF}
Assume $\cQ^{1+\eps}\le N\le\cQ^2$ and $\cQ^\eps|L|\le|K|\le\cQ^{1-\eps}$. Then, uniformly in $f\in\{h_1,\Psi\}$ and $Y$,
\[
|\sF|\ll\cQ^{O(\eps)}\Big(\frac{N|K|}{\cQ^{3/2}|L|^{1/2}}+\Big(\frac{N|K||L|}{\cQ}\Big)^{1/4}+\frac{N}{\cQ^{3/2}|K|}\Big).
\]
\end{theorem}

\begin{corollary}[(The range $T\ge Q^\delta$)]\label{cor:linF}
For $T\ge\max(2,Q^\delta)$ we have $L(\frac12+iT,\pi\otimes\chi)\ll_{\delta,\eps}\cQ^{3/4-1/36+\eps}$.
\end{corollary}

After the hybrid key identity, the archimedean analysis over $F$ requires only non-stationary phase and Stirling's formula. In $\sO$ the archimedean factor is the Fourier transform $\widehat{\psi_{I,\gamma}}(\xi\Lambda)$ of a function whose phase is $|x|_\infty^{-iT}\bpsi_\infty(T\gamma/(N^{1/d}x))$. After Cauchy--Schwarz and Poisson summation over the Fourier terms $\gamma$, only the correlation integral $J(\zeta_1,\zeta_2)$ of two such transforms remains, and we show that $J\ll T^{-d}$ and that $J$ is negligible unless $\zeta_1$ and $\zeta_2$ are $T^\eps$-close at every archimedean place (Proposition~\ref{prop:JF}): the correlation of the archimedean local integrals localizes the frequencies as the correlation of the Kloosterman sums of Lemma~\ref{lem:corr} localizes their residues. In $\sF$ the forced box removes the archimedean phase from the sum over $\gamma$ (Corollary~\ref{cor:forced}); the $T$-dependence sits in the unimodular factor $|\beta|_\infty^{-iT}$ of the sample point $\beta$ and in the factors $|\Lambda_{k,l}|^{iT}$ of the amplifier, and the first application of Cauchy--Schwarz in \cite[\S6]{Lin21} has $\beta$ outside and the amplifier inside, so that $|\beta|_\infty^{-iT}$ disappears. The Voronoi summation formula is therefore applied to inert weights only, and the bounds of Corollary~\ref{cor:inert} are all that is needed; the complex Bessel functions of Qi \cite{Qi24} are not needed for this method. Table~\ref{tab:inputs} compares the inputs of \cite[\S\S5--6]{Lin21} over $\Q$ with those used here over $F$.

\begin{table}[ht]
\centering
\small
\setlength{\tabcolsep}{4pt}
\renewcommand{\arraystretch}{1.25}
\begin{tabular}{@{}L{3.1cm}L{5.0cm}L{6.4cm}@{}}
\toprule
step & over $\Q$ \cite{Lin21} & over $F$\\
\midrule
mean values & Rankin--Selberg \cite[Lemma 3.1]{Lin21} & Lemma~\ref{lem:RS}\\
Poisson in $\gamma$ & $n\in\Z$, modulus $M$ & $\gamma\in\fn_I^{-1}$, modulus $\fq$, dual lattice $\fq^{-1}\fd^{-1}\fn_I$\\
correlation at $\fq$ & $C=M[M\mathbf 1_{\equiv}-1]$ \cite[(21)]{Lin21} & Lemma~\ref{lem:corr}\\
archimedean correlation & first derivative test \cite[Lemma 5.1]{Lin21} & non-stationary phase on $F_\infty$ (Proposition~\ref{prop:JF})\\
counting & \cite[Lemma 3.11]{Lin21} & Lemma~\ref{lem:lattice}\\
Voronoi formula & \cite[Lemma 3.5]{Lin21} & Lemma~\ref{lem:voronoi}\\
Bessel transforms & asymptotics of $J_\pi$ \cite[Lemma 3.4]{Lin21} & Corollary~\ref{cor:inert}\\
Kloosterman correlation & \cite[Lemma 2]{HN18}, \cite[Lemma 3.8]{Lin21} & Lemma~\ref{lem:corrsums}\\
small $T$ & \cite{HN18}, \cite[Remark 1.2]{Lin21} & twisted vector, Corollary~\ref{cor:parallelsmall}\\
\bottomrule
\end{tabular}
\caption{The inputs of Lin's estimates over $\Q$ and over $F$.}
\label{tab:inputs}
\end{table}

\subsection{The two sums}

Throughout this section we fix $0<\eps<\kappa\le\frac1{18}-2\eps$, $f\in\{h_1,\Psi\}$, which belongs to the class $\sC$ of \S\ref{sec:hybrid}, so that $(y\partial_y)^jf\ll_j\log\cQ$, and a parameter $\cQ^{-\eps}/2\le Y\le2\cQ^\kappa$, and we put
\[
H:=\cQ^{3/2},\qquad N:=\frac HY,\qquad\Lambda_0:=\frac{N^{1/d}}{T\alpha}\in F_\infty^\times,\qquad|\Lambda_0|=\frac N{T^d\Nm(\alpha)}\asymp\frac N\cQ.
\]

\subsubsection{The amplifier and the sizes}
Let $K,L\in F_\infty^\times$ be balanced with $\cQ^\eps\le|L|$ and $\cQ^\eps|L|\le|K|$, where $|K|=|K|_\infty$ and $|L|=|L|_\infty$. Let $\cK$ (resp.\ $\cL$) be the set of the chosen generators $k$ (resp.\ $l$) of the principal prime ideals not dividing $\fq\fa\fd C(\pi)$ with norm in $[|K|,2|K|]$ (resp.\ $[|L|,2|L|]$), so that $\cK\cap\cL=\emptyset$ and
\begin{equation}\label{eq:balanced-klF7}
\cQ^{-\eps}|K|^{1/d}\ll|k_v|\ll\cQ^\eps|K|^{1/d},\qquad\cQ^{-\eps}|L|^{1/d}\ll|l_v|\ll\cQ^\eps|L|^{1/d}\qquad(v\in\Sinf),
\end{equation}
and let $c_{k,l}:=C_0\Nm(k)/\Nm(l)$ with $C_0^{-1}=\sum_{k\in\cK}\Nm(k)\sum_{l\in\cL}\Nm(l)^{-1}$, so that $\sum_{k,l}c_{k,l}=1$, $C_0|K|^2\ll(\log\cQ)^2$ and $c_{k,l}\le4C_0|K|/|L|$. We have $\#\cK\ll|K|$ and $\#\cL\ll|L|$. The boxes are $\Lambda_{k,l}:=\frac kl\Lambda_0$, and
\[
R:=\frac{N|K|}{\cQ|L|}\asymp|\Lambda_{k,l}|\qquad(k\in\cK,\ l\in\cL),
\]
with implied constants depending only on $F$; $R$ is the number of sample points in each box, the analogue of Lin's $R=NP/(MLt)$.

\subsubsection{The two sums in the hybrid aspect}
For $I\in\cI$ and $\gamma\in F^\times$ let $\Omega_I(\gamma,x)$ and $\psi_{I,\gamma}(x)$ be the functions of \S\ref{sec:hybrid}:
\begin{gather*}
\Omega_I(\gamma,x)=f\Big(\frac Y{\Nm(I)|x|_\infty}\Big)\,g\Big(\frac1{\Nm(I)|x|_\infty}\Big)\prod_{v\in\Sinf}V_{0,v}\Big(\frac{|\gamma_v|_v}{N^{n_v/d}|x_v|_v}\Big)\prod_{v\text{ real}}\mathbf 1_{\gamma_vx_v>0},\\
\psi_{I,\gamma}(x)=\Upsilon(x^{-1})\,\chi_\infty(x)\,|x|_\infty^{-1/2-iT}\,\Omega_I(\gamma,x)\,\bpsi_\infty\Big(\frac{T\gamma}{N^{1/d}x}\Big),
\end{gather*}
and let $\mathsf P_I:=N^{1/2}Y^{iT}\chi(I)\Nm(I)^{1/2-iT}$. By Proposition~\ref{prop:decomphyb}, with $\mathsf c_{k,l}=c_{k,l}\chi_\fq(k)\bchi_\fq(l)$ and the sums $\cV_I(\beta;k,l)$ over $\gamma$ defined there, the period $S_f(Y)$ equals $\sF-\sO$ with
\begin{gather}
\sF=\sum_{I\in\cI}\mathsf P_I\sum_{k,l}\frac{\mathsf c_{k,l}\,\chi_\infty(\Lambda_{k,l})}{c_F|\Lambda_{k,l}|}\sum_{\beta\in F}\Phi_\fin(\beta)\,\chi((\beta))\,\Big|\frac\beta{\Lambda_{k,l}}\Big|_\infty^{-1/2-iT}\Upsilon\Big(\frac{\Lambda_{k,l}}\beta\Big)\,\cV_I(\beta;k,l),\label{eq:sFF7}\\
\sO=\sum_{I\in\cI}\mathsf P_I\sum_{k,l}\frac{\mathsf c_{k,l}}{c_FQ}\sum_{\gamma\in\fn_I^{-1}\smallsetminus\{0\}}\frac{a(1,(\gamma)\fn_I)}{\Nm((\gamma)\fn_I)}\sum_{\xi\in\ff\smallsetminus\{0\}}\widehat{\psi_{I,\gamma}}(\xi\Lambda_{k,l})\,\widehat\Phi_\fin(\xi)\,S_\chi(\xi\alpha,k\gamma\bar l;\fq),\label{eq:sOF7}
\end{gather}
where $\ff:=\fq^{-1}\fd^{-1}\fr^{-1}$, $\widehat{\phi}(\zeta)=\int_{F_\infty}\phi(x)\bpsi_\infty(\zeta x)\,dx$, and in $\sF$ the element $\beta$ runs over $\OF\smallsetminus\fq$ coprime to $C(\pi)$ (the support of $\Phi_\fin$ and of $\chi((\cdot))$). The function $\widehat\Phi_\fin$ is bounded, and $\gamma\mapsto\prod_{v<\infty,v\ne\fq}\bpsi_v(-k\gamma/(\alpha l\beta))$ is an additive character of $\OF/l\beta\fa$ (Corollary~\ref{cor:forced}).

The supports are controlled by one constant. By Lemma~\ref{lem:partition}~(ii), the support of $g$ and the support of $V_{0,v}$ in $[\frac12z_v,2z_v]$, there is $c_0\in(0,1)$, depending only on $F$ and the fixed functions, such that
\begin{equation}\label{eq:c0F7}
\psi_{I,\gamma}(x)\ne0\quad\Longrightarrow\quad c_0\le|x_v|\le c_0^{-1}\quad\text{and}\quad c_0N^{1/d}\le|\gamma_v|\le c_0^{-1}N^{1/d}\qquad(v\in\Sinf),
\end{equation}
and similarly $\Upsilon(\Lambda_{k,l}/\beta)\Omega_I(\gamma,\beta/\Lambda_{k,l})\ne0$ implies $c_0\le|\beta_v/\Lambda_{k,l,v}|\le c_0^{-1}$ and $c_0N^{1/d}\le|\gamma_v|\le c_0^{-1}N^{1/d}$ for all $v$. We write $\cG_N$ for the set of $\gamma\in F_\infty^\times$ with $c_0N^{1/d}\le|\gamma_v|\le c_0^{-1}N^{1/d}$ for all $v$.

\subsection{The archimedean integrals of the dual sum}

For $I\in\cI$ and $y\in F_\infty^\times$ we write $\gamma=N^{1/d}y$, componentwise. Then $\Omega_I(N^{1/d}y,x)$ depends on $y$ only through the $|y_v|_v$ and the signs of the $y_v$ at the real places, and
\begin{equation}\label{eq:uIF7}
\psi_{I,N^{1/d}y}(x)=u_I(x,y)\,|x|_\infty^{-iT}\,\bpsi_\infty\Big(\frac{Ty}x\Big),\qquad u_I(x,y):=\Upsilon(x^{-1})\chi_\infty(x)|x|_\infty^{-1/2}\,\Omega_I(N^{1/d}y,x).
\end{equation}
By \eqref{eq:c0F7} the function $u_I$ is smooth and supported in the fixed compact set $\cK_0:=\{(x,y):c_0\le|x_v|,|y_v|\le c_0^{-1}\ \forall v\}$, and $\partial_x^\mu\partial_y^\nu u_I\ll_{\mu,\nu}\log\cQ$, uniformly in $I$, $\fq$, $\chi$, $T$, $N$ and $Y$, by the bounds for $f\in\sC$. For $\zeta\in F_\infty$ we put
\[
\widehat\psi_y(\zeta):=\widehat{\psi_{I,N^{1/d}y}}(\zeta)=\int_{F_\infty}u_I(x,y)\,|x|_\infty^{-iT}\,\bpsi_\infty\Big(\frac{Ty}x+\zeta x\Big)dx,
\]
suppressing $I$ from the notation. The phase of the integrand is $T\Phi_y(x)-2\pi\Tr(\zeta x)$ with
\[
\Phi_y(x):=-\sum_{v\in\Sinf}\log|x_v|_v-2\pi\,\Tr\Big(\frac yx\Big),\qquad\Tr:=\sum_{v\in\Sinf}\Tr_{F_v/\R}.
\]
On $\cK_0$ all partial derivatives of $\Phi_y$ with respect to $x$ and $y$ of order $\ge1$ are bounded by constants depending only on $c_0$ and the order.

\begin{lemma}[(The Fourier transforms)]\label{lem:hatpsiF}
There is a constant $C_1\ge1$, depending only on $F$ and $c_0$, such that the following holds uniformly in all parameters.
\begin{enumerate}
\item[(i)] $|\widehat\psi_y(\zeta)|\ll\log\cQ$, and $\partial_y^\nu\widehat\psi_y(\zeta)\ll_\nu T^{|\nu|}\log\cQ$.
\item[(ii)] If $|\zeta_v|\ge C_1T$ for some $v\in\Sinf$, then $\widehat\psi_y(\zeta)\ll_AT^{-A}(|\zeta_v|/T)^{-A}\log\cQ$ for every $A\ge0$.
\end{enumerate}
\end{lemma}

\begin{proof}
(i) The first bound is trivial. Each derivative $\partial_{y_v}$ of the integrand produces a derivative of $u_I$, which is $\ll\log\cQ$, or a factor $2\pi iT\,\partial_{y_v}\Tr(y/x)$, which is $\ll T$ on $\cK_0$.

(ii) Fix $v$ with $|\zeta_v|\ge C_1T$, and integrate by parts in the real coordinate $t$ of $x_v$ in which the derivative of $2\pi\Tr(\zeta x)$ has absolute value $\ge2\pi|\zeta_v|$ (at a complex place one of $\mathrm{Re}\,x_v$, $\mathrm{Im}\,x_v$, by the remark after Lemma~\ref{lem:ibp}). The derivative of $T\Phi_y$ in $t$ is bounded by $C_1'T$ on $\cK_0$; choosing $C_1:=C_1'/\pi$, the derivative of the full phase has absolute value $\ge\pi|\zeta_v|$. Its higher derivatives are those of $T\Phi_y$, and are $\ll T$. Lemma~\ref{lem:ibp} with $R_0=\pi|\zeta_v|$, $Y_0=T$, $Q_0=U_0=1$ and $X_0=\log\cQ$, applied with $2A$ in place of $A$, gives the bound $(|\zeta_v|/\sqrt T)^{-2A}\log\cQ=T^{-A}(|\zeta_v|/T)^{-2A}\log\cQ$ for the inner integral, and the remaining integrals are over a compact set.
\end{proof}

The following proposition is the analogue of \cite[Lemma 5.1]{Lin21}.

\begin{proposition}[(Archimedean correlation)]\label{prop:JF}
Let $w\in C_c^\infty(F_\infty^\times)$ be fixed, and for $\zeta_1,\zeta_2\in F_\infty$ let
\[
J(\zeta_1,\zeta_2):=\int_{F_\infty}w(y)\,\widehat\psi_y(\zeta_1)\,\overline{\widehat\psi_y(\zeta_2)}\,dy.
\]
Then:
\begin{enumerate}
\item[(i)] $|J(\zeta_1,\zeta_2)|\ll(\log\cQ)^2\,T^{-d}$;
\item[(ii)] for every $\eps'>0$ and $A\ge0$ we have $J(\zeta_1,\zeta_2)\ll_{\eps',A}T^{-A}$ unless $|\zeta_{1,v}-\zeta_{2,v}|\le T^{\eps'}$ for all $v\in\Sinf$.
\end{enumerate}
\end{proposition}

\begin{proof}
Inserting the definitions and interchanging the integrations, which is legitimate since everything is compactly supported, we obtain
\[
J=\iint|x_1|_\infty^{-iT}|x_2|_\infty^{iT}\,\bpsi_\infty(\zeta_1x_1-\zeta_2x_2)\,I(x_1,x_2)\,dx_1\,dx_2
\]
with
\[
I(x_1,x_2):=\int_{F_\infty}w(y)\,u_I(x_1,y)\,\overline{u_I(x_2,y)}\,\bpsi_\infty\big(Ty\,D\big)\,dy,\qquad D:=\frac1{x_1}-\frac1{x_2}\in F_\infty,
\]
where $x_1,x_2$ run over $\{c_0\le|x_v|\le c_0^{-1}\ \forall v\}$. The phase of $I$ is linear in $y$, with gradient of size $\asymp T|D_v|$ in the coordinates of $y_v$ (by the remark after Lemma~\ref{lem:ibp} at a complex place). Integrating by parts $A$ times in one coordinate of $y_v$ for each $v$ with $T|D_v|\ge1$ gives
\begin{equation}\label{eq:IboundF7}
I(x_1,x_2)\ll_A(\log\cQ)^2\prod_{v\in\Sinf}(1+T|D_v|)^{-A},
\end{equation}
since all $y$-derivatives of $w\,u_I\bar u_I$ are $\ll(\log\cQ)^2$. On the support, $|D_v|\asymp|x_{1,v}-x_{2,v}|$, since $|D_v|=|x_{1,v}-x_{2,v}|/|x_{1,v}x_{2,v}|$. With $h:=x_1-x_2$, \eqref{eq:IboundF7} gives
\[
|J|\ll(\log\cQ)^2\int_{|x_{2,v}|\asymp1}\int_{F_\infty}\prod_v(1+T|h_v|)^{-A}\,dh\,dx_2\ll(\log\cQ)^2\prod_vT^{-n_v}=(\log\cQ)^2\,T^{-d},
\]
which is (i).

For (ii), let $\varrho_0\in C_c^\infty(\R)$ be equal to $1$ on $[-\frac12,\frac12]$ and supported in $[-1,1]$, and put $\varrho(h):=\prod_v\varrho_0(T^{1-\eps'/2}|h_v|)$. By \eqref{eq:IboundF7}, the part of $J$ with the factor $1-\varrho(x_1-x_2)$ is $\ll_AT^{-A}$, since there $T|h_v|\ge\frac12T^{\eps'/2}$ for some $v$. In the remaining part we substitute $x_1=x_2+h$ and integrate first over $x_2$, for fixed $h$ and $y$; we now keep the $y$-integral outside. The phase in $x_2$ is
\[
-T\big(\log|x_2+h|_\infty-\log|x_2|_\infty\big)-2\pi T\,\Tr\Big(y\Big(\frac1{x_2+h}-\frac1{x_2}\Big)\Big)-2\pi\Tr(\zeta_1h)-2\pi\Tr\big((\zeta_1-\zeta_2)x_2\big).
\]
On the support, the first two terms and all their $x_2$-derivatives are $\ll T|h|\ll T^{\eps'/2}$, where $|h|:=\|h\|\le T^{-1+\eps'/2}$; the third does not depend on $x_2$. Suppose that $|\zeta_{1,v}-\zeta_{2,v}|>T^{\eps'}$ for some $v$. Integrating in the coordinate of $x_{2,v}$ in which the derivative of the last term has absolute value $\ge2\pi|\zeta_{1,v}-\zeta_{2,v}|$, the derivative of the phase has absolute value $\ge\pi|\zeta_{1,v}-\zeta_{2,v}|$ for $T$ large, its higher derivatives are $\ll T^{\eps'/2}$, and the amplitude $w(y)u_I(x_2+h,y)\overline{u_I(x_2,y)}\varrho(h)$ has bounded derivatives in $x_2$ (times $(\log\cQ)^2$). Lemma~\ref{lem:ibp} with $R_0=\pi|\zeta_{1,v}-\zeta_{2,v}|$, $Y_0=T^{\eps'/2}$, $Q_0=U_0=1$ gives the bound $(T^{\eps'}/T^{\eps'/4})^{-A}(\log\cQ)^2$ for the $x_2$-integral, and the remaining integrals over $h$ and $y$ are over sets of bounded volume.
\end{proof}

\begin{remark}\label{rem:JF7}
(a) Lin proves $J\ll t^\eps(\max\{t,|X|\})^{-1}$ with $X=N(\ell_2r_1p_1-\ell_1r_2p_2)/(M^2\ell_1\ell_2)$, by integrating by parts once in the variable $y$ and applying the first derivative test \cite[Lemma 5.1]{Lin21}. In his notation $\zeta_1-\zeta_2=X/t$, so that Proposition~\ref{prop:JF} (ii) shows that $J$ is in fact negligible for $|X|\ge t^{1+\eps}$; for the application the two statements are equivalent. The mechanism is the same: after the localization $|x_1-x_2|\le T^{-1+\eps}$ forced by the oscillation in $y$, the phases $|x|_\infty^{-iT}$ and $\bpsi_\infty(Ty/x)$ cancel to first order, and only $\bpsi_\infty((\zeta_1-\zeta_2)x_2)$ remains.

(b) At a complex place the individual Fourier transforms $\widehat\psi_y(\zeta)$ are two-dimensional oscillatory integrals of size $T^{-1}$, which could be analyzed by stationary phase or by Bessel functions, as for the local integrals in Lemma~\ref{lem:localhyb}; Proposition~\ref{prop:JF} does not need this.
\end{remark}

\subsection{The dual sum: proof of Theorem~\ref{thm:linFO}}\label{sec:OF}

We follow \cite[\S5]{Lin21}. Throughout this section we assume the conditions of Theorem~\ref{thm:linFO}, and we put
\begin{equation}\label{eq:tildeRF7}
\fb:=\alpha\ff=\fa\fd^{-1}\fr^{-1},\qquad\widetilde R:=\frac{\cQ^2|L|}{N|K|},\qquad B:=\frac{\cQ Q|L|^2}{N}.
\end{equation}
The fractional ideal $\fb$ is coprime to $\fq$ and belongs to a finite set depending only on $F$ and $C(\pi)$. In Lin's notation $\widetilde R$ is the length $M^2t^2L/(NP)$ of the dual sum and $B$ the size of the differences $\ell_2r_1p_1-\ell_1r_2p_2$ for which his integral $J$ is not small.

\subsubsection{Cauchy--Schwarz}
For $I\in\cI$ let $\sO_I$ be the term of $I$ in \eqref{eq:sOF7}, so that
\begin{gather*}
\sO_I=\frac{\mathsf P_I}{c_FQ}\sum_{\gamma\in\fn_I^{-1}\smallsetminus\{0\}}\frac{a(1,(\gamma)\fn_I)}{\Nm((\gamma)\fn_I)}\,\cS_I(\gamma),\\
\cS_I(\gamma):=\sum_{k,l}c_{k,l}\chi_\fq(k)\bchi_\fq(l)\sum_{\xi\in\ff\smallsetminus\{0\}}\widehat\Phi_\fin(\xi)\,\widehat{\psi_{I,\gamma}}(\xi\Lambda_{k,l})\,S_\chi(\xi\alpha,k\gamma\bar l;\fq).
\end{gather*}
By \eqref{eq:c0F7}, $\cS_I(\gamma)=0$ unless $\gamma\in\cG_N$. An integral ideal is of the form $(\gamma)\fn_I$ for at most $O(1)$ elements $\gamma\in\cG_N$, since two such elements differ by a unit $\varepsilon$ with $c_0^2\le|\varepsilon_v|\le c_0^{-2}$ for all $v$. Hence Lemma~\ref{lem:RS} gives $\sum_{\gamma\in\cG_N}|a(1,(\gamma)\fn_I)|^2\Nm((\gamma)\fn_I)^{-2}\ll N^{-1}$. We fix $w\in C_c^\infty(F_\infty^\times)$ with $0\le w\le1$, $w=1$ on $\{c_0\le|y_v|\le c_0^{-1}\ \forall v\}$. By Cauchy--Schwarz and $|\mathsf P_I|\asymp N^{1/2}$,
\begin{equation}\label{eq:CS-OF7}
|\sO_I|\ll Q^{-1}\,\Sigma_I^{1/2},\qquad\Sigma_I:=\sum_{\gamma\in\fn_I^{-1}}w\Big(\frac\gamma{N^{1/d}}\Big)|\cS_I(\gamma)|^2.
\end{equation}

\subsubsection{Truncation and opening the square}
For $\xi\in\ff\smallsetminus\{0\}$ we write $\nu:=\xi\alpha\in\fb\smallsetminus\{0\}$, so that the frequency in $\cS_I(\gamma)$ is
\[
\zeta=\xi\Lambda_{k,l}=\frac{\nu\,k\,N^{1/d}}{T\,l\,\alpha^2}\in F_\infty.
\]
Let $\cN(k,l)$ be the set of $\nu\in\fb\smallsetminus\{0\}$ with $|\zeta_v|\le C_1T$ for all $v$, that is, $|\nu_v|\le\widetilde R_v(k,l):=C_1T^2|\alpha_v|^2|l_v|/(N^{1/d}|k_v|)$. By \eqref{eq:balanced-klF7} and $|\alpha_v|\asymp Q^{1/d}$ this box is $\cQ^{O(\eps)}$-balanced, with $\prod_v\widetilde R_v(k,l)^{n_v}\le\cQ^{O(\eps)}\widetilde R$, so that Lemma~\ref{lem:lattice} gives
\begin{equation}\label{eq:countnuF7}
\#\cN(k,l)\ll\cQ^{O(\eps)}(1+\widetilde R).
\end{equation}
By Lemma~\ref{lem:hatpsiF}~(ii), and since the number of $\nu\in\fb$ with $\|\zeta\|\le2^jC_1T$ is $\ll\cQ^{O(1)}2^{jd}$, the terms with $\nu\notin\cN(k,l)$ contribute $O(\cQ^{-A})$ to $\cS_I(\gamma)$, uniformly in $\gamma$; here we also use $|S_\chi|\le Q$, $|\widehat\Phi_\fin|\ll1$ and $\sum c_{k,l}=1$. Opening the square, we obtain
\begin{equation}\label{eq:Sigma-openF7}
\Sigma_I\le2\sum_{k_1,l_1}\sum_{k_2,l_2}c_{k_1,l_1}c_{k_2,l_2}\sum_{\nu_1\in\cN(k_1,l_1)}\sum_{\nu_2\in\cN(k_2,l_2)}|\cG(\nu_1,\nu_2)|+O(\cQ^{-A}),
\end{equation}
where, with $\zeta_i:=\nu_ik_iN^{1/d}/(Tl_i\alpha^2)$,
\[
\cG(\nu_1,\nu_2):=\sum_{\gamma\in\fn_I^{-1}}w\Big(\frac\gamma{N^{1/d}}\Big)\widehat{\psi_{I,\gamma}}(\zeta_1)\,\overline{\widehat{\psi_{I,\gamma}}(\zeta_2)}\,S_\chi(\nu_1,k_1\gamma\bar l_1;\fq)\,\overline{S_\chi(\nu_2,k_2\gamma\bar l_2;\fq)}.
\]

\subsubsection{Poisson summation in the Fourier terms}
Since $\fq\nmid\fn_I$, reduction modulo $\fq$ induces an isomorphism $\fn_I^{-1}/\fq\fn_I^{-1}\cong\OF/\fq$, and the Kloosterman sums in $\cG$ depend on $\gamma$ only through its class. Let $\Gamma:=\fq\fn_I^{-1}$, a lattice in $F_\infty$ of covolume $|D_F|^{1/2}\Nm(\Gamma)$, with dual lattice $\Gamma^\vee=\{\eta\in F:\Tr(\eta\Gamma)\subset\Z\}=\fq^{-1}\fd^{-1}\fn_I$ with respect to $\bpsi_\infty$, and let $G(\gamma):=w(\gamma/N^{1/d})\widehat{\psi_{I,\gamma}}(\zeta_1)\overline{\widehat{\psi_{I,\gamma}}(\zeta_2)}$, a smooth function with compact support on $F_\infty$. The Poisson summation formula over the cosets $a+\Gamma$ gives
\[
\cG(\nu_1,\nu_2)=\frac1{|D_F|^{1/2}\Nm(\Gamma)}\sum_{\eta\in\Gamma^\vee}\widehat G(\eta)\sum_{a\in\fn_I^{-1}/\Gamma}\bpsi_\infty(-\eta a)\,S_\chi(\nu_1,k_1a\bar l_1;\fq)\,\overline{S_\chi(\nu_2,k_2a\bar l_2;\fq)},
\]
and the substitution $\gamma=N^{1/d}y$, for which $d\gamma=N\,dy$, gives
\[
\widehat G(\eta)=N\int_{F_\infty}w(y)\,\widehat\psi_y(\zeta_1)\,\overline{\widehat\psi_y(\zeta_2)}\,\bpsi_\infty(\eta N^{1/d}y)\,dy.
\]
For $\eta=0$ this is $N\,J(\zeta_1,\zeta_2)$ with $J$ as in Proposition~\ref{prop:JF}.

Let $\eta\in\Gamma^\vee\smallsetminus\{0\}$. Since $\Nm((\eta))\ge\Nm(\Gamma^\vee)\gg Q^{-1}$, we have $\|\eta\|^d\ge\prod_v|\eta_v|^{n_v}\gg Q^{-1}$. Let $v$ be a place with $|\eta_v|=\|\eta\|$. Integrating by parts in the coordinate of $y_v$ in which the derivative of $2\pi\Tr(\eta N^{1/d}y)$ is $\ge2\pi N^{1/d}|\eta_v|$, and using Lemma~\ref{lem:hatpsiF}~(i) for the derivatives of the amplitude, we get $\widehat G(\eta)\ll_AN(\log\cQ)^2(T/(N^{1/d}\|\eta\|))^A$. Here
\[
N^{1/d}\|\eta\|\gg\Big(\frac NQ\Big)^{1/d}=T\Big(\frac N\cQ\Big)^{1/d}\ge T\cQ^{30\eps/d},
\]
by the assumption $N\ge\cQ^{1+30\eps}$. Since $\Gamma^\vee=\alpha^{-1}\fa\fd^{-1}\fn_I$, Lemma~\ref{lem:lattice} shows that the number of $\eta\in\Gamma^\vee$ with $\|\eta\|\le X$ is $\ll(1+XQ^{1/d})^d$, and the total contribution of $\eta\ne0$ is negligible. For $\eta=0$ the sum over $a$ is evaluated by Lemma~\ref{lem:corr} with $m_i=\nu_i\in\cO_\fq$ and $n_i=k_i\bar l_i\in\cO_\fq^\times$. We obtain
\begin{equation}\label{eq:G-zeroF7}
\cG(\nu_1,\nu_2)=\frac N{|D_F|^{1/2}\Nm(\fn_I^{-1})}\,\chi_\fq(k_2\bar l_2l_1\bar k_1)\,c_\fq\big(\nu_1-\nu_2k_2\bar l_2l_1\bar k_1\big)\,J(\zeta_1,\zeta_2)+O(\cQ^{-A}).
\end{equation}
This is the analogue of \cite[(19)]{Lin21}: only the zero frequency survives, and it carries the complete correlation sum and the archimedean correlation integral.

\subsubsection{The congruence and the archimedean condition}
Put $\delta:=\nu_1k_1l_2-\nu_2k_2l_1\in\fb$. Since $k_1l_2$ is a unit at $\fq$, we have $\nu_1-\nu_2k_2\bar l_2l_1\bar k_1\equiv0\bmod\fq$ if and only if $\delta\in\fq\fb$, so that
\[
|c_\fq(\nu_1-\nu_2k_2\bar l_2l_1\bar k_1)|\le Q\ \text{ if }\delta\in\fq\fb,\qquad=1\ \text{ otherwise}.
\]
Moreover $\zeta_1-\zeta_2=N^{1/d}\delta/(T\alpha^2l_1l_2)$. By Proposition~\ref{prop:JF} with $\eps'=\eps$, the integral $J(\zeta_1,\zeta_2)$ is negligible unless
\begin{equation}\label{eq:delta-boxF7}
|\delta_v|\le B_v:=\frac{T^{1+\eps}|\alpha_v|^2|l_{1,v}l_{2,v}|}{N^{1/d}}\qquad\text{for all }v\in\Sinf,
\end{equation}
and in that case $|J|\ll(\log\cQ)^2T^{-d}$. The box \eqref{eq:delta-boxF7} is $\cQ^{O(\eps)}$-balanced, and $\prod_vB_v^{n_v}\le\cQ^{O(\eps)}B$.

\emph{The congruent terms are diagonal.} If $\delta\in\fq\fb\smallsetminus\{0\}$, then $(\delta)\subset\fq\fb$ and $\prod_v|\delta_v|^{n_v}=\Nm((\delta))\ge Q\Nm\fb$. On the other hand \eqref{eq:delta-boxF7} gives $\prod_v|\delta_v|^{n_v}\le\cQ^{O(\eps)}\cQ Q|L|^2/N$, which is $<Q\Nm\fb$ by the assumption $N\ge\cQ^{1+30\eps}|L|^2$, if the constant $30$ is large enough compared with the implied constants in the exponents $O(\eps)$ (which depend only on $d$). Hence, up to a negligible contribution, $\delta\in\fq\fb$ implies $\delta=0$.

\subsubsection{The diagonal}
Let $\delta=0$, that is, $\nu_1k_1l_2=\nu_2k_2l_1=:m$. Given $(\nu_1,k_1,l_2)$, the prime ideals $(k_2)$ and $(l_1)$ divide the integral ideal $(m)\fb^{-1}$, whose norm is $\cQ^{O(1)}$; by Lemma~\ref{lem:lattice}~(iv) there are $\ll\cQ^\eps$ choices, and then $k_2$, $l_1$ (our fixed generators) and $\nu_2=m/(k_2l_1)$ are determined. With \eqref{eq:countnuF7}, the number of tuples is $\ll\cQ^{O(\eps)}|K||L|(1+\widetilde R)$. By \eqref{eq:G-zeroF7}, $|c_\fq|\le Q$, $|J|\ll(\log\cQ)^2T^{-d}$ and $c_{k,l}\le4C_0|K|/|L|\ll\cQ^\eps(|K||L|)^{-1}$, the diagonal contributes to \eqref{eq:Sigma-openF7}
\[
\ll N\cdot\frac{\cQ^{2\eps}}{|K|^2|L|^2}\cdot Q\,T^{-d}\cdot\cQ^{O(\eps)}|K||L|(1+\widetilde R)=\cQ^{O(\eps)}\frac{NQ(1+\widetilde R)}{T^d|K||L|}.
\]
In Lin's notation this is the first term $N^\eps M^2t^{-1}PLR$ in the estimate of the first term of \cite[(23)]{Lin21}, multiplied by the normalization of $\sO$.

\subsubsection{The off-diagonal}
Let $\delta\ne0$; up to a negligible contribution $\delta\notin\fq\fb$, so that $|c_\fq|=1$, and \eqref{eq:delta-boxF7} holds. We count the tuples through $m_1:=\nu_1k_1l_2$ and $m_2:=\nu_2k_2l_1=m_1-\delta$: as in the diagonal case, $m_i$ determines its tuple up to $\cQ^{O(\eps)}$ choices. The element $m_1\in\fb\smallsetminus\{0\}$ lies in a $\cQ^{O(\eps)}$-balanced box of volume $\le\cQ^{O(\eps)}\widetilde R|K||L|=\cQ^{O(\eps)}\cQ^2|L|^2/N$, which is $\ge\cQ^{-O(\eps)}$ since $N\le\cQ^2$, so that there are $\ll\cQ^{O(\eps)}\widetilde R|K||L|$ choices; and $\delta\in\fb\smallsetminus\{0\}$ lies in the box \eqref{eq:delta-boxF7}, so that there are $\ll\cQ^{O(\eps)}B$ choices, and none at all if $\cQ^{O(\eps)}B<\Nm\fb$ (Lemma~\ref{lem:lattice}). The off-diagonal terms therefore contribute to \eqref{eq:Sigma-openF7}
\[
\ll N\cdot\frac{\cQ^{2\eps}}{|K|^2|L|^2}\cdot T^{-d}\cdot\cQ^{O(\eps)}\widetilde R|K||L|B=\cQ^{O(\eps)}\frac{N\widetilde RB}{T^d|K||L|}=\cQ^{O(\eps)}\frac{\cQ^2Q^2|L|^2}{N|K|^2}.
\]
This corresponds to the second terms in \cite[(23)]{Lin21}, where Lin uses $J\ll|X|^{-1}$ and \cite[Lemma 3.11]{Lin21} instead of the localization \eqref{eq:delta-boxF7} and the lattice point count.

\subsubsection{Conclusion}
By \eqref{eq:CS-OF7} and the two estimates,
\[
|\sO_I|\ll\cQ^{O(\eps)}Q^{-1}\Big(\Big(\frac{NQ(1+\widetilde R)}{T^d|K||L|}\Big)^{1/2}+\frac{\cQ Q|L|}{N^{1/2}|K|}\Big).
\]
Since $Q^{-2}NQ/(T^d|K||L|)=N/(\cQ|K||L|)$ and $Q^{-2}NQ\widetilde R/(T^d|K||L|)=\cQ/|K|^2$, this is the bound of Theorem~\ref{thm:linFO}, and summing over the $O(1)$ classes $I\in\cI$ proves the theorem. \qed

\begin{remark}\label{rem:O-LinF7}
For $F=\Q$ and $C(\pi)=1$, Theorem~\ref{thm:linFO} and the normalization $|\sO|=C_0P^2\cQ^{-1/2}N^{-1/2}|\cO^{\mathrm{Lin}}|$ of Proposition~\ref{prop:Lincomp} give $\cO^{\mathrm{Lin}}\ll N^\eps(N^{1/2}Mt/P+N/(PL)^{1/2}+(Mt)^{3/2}L/P)$, which is \cite[Proposition 5.3]{Lin21} with an additional middle term; this term is dominated by the first one when $\widetilde R\ge1$, which is the range in which Lin's dual sum is non-empty. The proof above is Lin's proof, with two changes: the exact evaluation \eqref{eq:G-zeroF7} of the correlation of the Kloosterman sums, which replaces the case distinction in \cite[(21)]{Lin21} (and holds with a general character $\chi_\fq$ of conductor $\fq$), and the localization of Proposition~\ref{prop:JF}, which replaces \cite[Lemma 5.1]{Lin21} and makes the terms with $\ell_1r_2p_2\equiv\ell_2r_1p_1\bmod M$ and $\ell_1r_2p_2\ne\ell_2r_1p_1$ disappear.
\end{remark}

\subsection{The sum over the sample points: proof of Theorem~\ref{thm:linFF}}\label{sec:FF}

We follow \cite[\S6]{Lin21}, with the arithmetic over $F$ of \cite[\S\S4, 6 and 10]{Ber26}. Throughout this section we assume the conditions of Theorem~\ref{thm:linFF}, and we put
\[
C:=|L|R=\frac{N|K|}\cQ,
\]
the size of the moduli $l\beta\fa$; in Lin's notation $C=\ell r\asymp NP/(Mt)$.

\subsubsection{The structure of $\sF$}
For $I\in\cI$, $k\in\cK$, $l\in\cL$ and $\beta$ in the sum \eqref{eq:sFF7} we put $x_\beta:=\beta/\Lambda_{k,l}$,
\[
W_\beta(\gamma):=\frac N{\Nm((\gamma)\fn_I)}\,\Omega_I(\gamma,x_\beta),\qquad e_\beta(\gamma):=\prod_{v<\infty,\,v\ne\fq}\bpsi_v\Big(-\frac{k\gamma}{\alpha l\beta}\Big),
\]
\begin{gather*}
\vt_{k,l}:=\chi_\fq(k)\bchi_\fq(l)\chi_\infty(\Lambda_{k,l})|\Lambda_{k,l}|^{iT},\qquad\vt_\beta:=\chi((\beta))\,|\beta|_\infty^{-iT},\\
\mathsf w_{k,l}(\beta):=\Phi_\fin(\beta)\Big|\frac\beta{\Lambda_{k,l}}\Big|_\infty^{-1/2}\Upsilon\Big(\frac{\Lambda_{k,l}}\beta\Big),
\end{gather*}
where we suppress $I$, $k$ and $l$ from the notation of $W_\beta$ and $e_\beta$.

\begin{lemma}[(The weights are inert)]\label{lem:inertF}
With the notation above, the following hold.
\begin{enumerate}
\item[(i)] We have $\sF=\sum_{I\in\cI}\sF_I$ with
\begin{gather*}
\sF_I=\frac{\mathsf P_IC_0}{c_F|\Lambda_0|N}\sum_{k,l}\vt_{k,l}\sum_\beta\vt_\beta\,\mathsf w_{k,l}(\beta)\,\cW_I(\beta;k,l),\\
\cW_I(\beta;k,l):=\sum_{\gamma\in\fn_I^{-1}\smallsetminus\{0\}}a(1,(\gamma)\fn_I)\,W_\beta(\gamma)\,e_\beta(\gamma),
\end{gather*}
where $|\vt_{k,l}|=|\vt_\beta|=1$, $0\le\mathsf w_{k,l}(\beta)\ll1$, and $|\mathsf P_IC_0/(c_F|\Lambda_0|N)|\ll\cQ^{1+\eps}N^{-3/2}|K|^{-2}$.
\item[(ii)] For $y\in F_\infty^\times$ we have $W_\beta(N^{1/d}y)=c(\beta)\prod_{v\in\Sinf}w_{\beta,v}(y_v)$, where
\[
c(\beta):=\frac1{\Nm(\fn_I)}\,f\Big(\frac Y{\Nm(I)|x_\beta|_\infty}\Big)g\Big(\frac1{\Nm(I)|x_\beta|_\infty}\Big)\ll\log\cQ
\]
and $w_{\beta,v}(y_v):=|y_v|_v^{-1}\,V_{0,v}(|y_v|_v/|x_{\beta,v}|_v)$, multiplied by $\mathbf 1_{y_vx_{\beta,v}>0}$ if $v$ is real.
The functions $w_{\beta,v}$ are inert in the sense of \cite[Definition 6.3]{Ber26}, uniformly in $I$, $k$, $l$ and $\beta$: they are supported in $c_0^2\le|y_v|\le c_0^{-2}$, and all derivatives $(r\partial_r)^n\partial_\theta^m$ in polar coordinates are bounded independently of all parameters.
\end{enumerate}
\end{lemma}

\begin{proof}
(i) We have $c_{k,l}/|\Lambda_{k,l}|=C_0/|\Lambda_0|$ and $|\beta/\Lambda_{k,l}|_\infty^{-1/2-iT}=|\beta/\Lambda_{k,l}|_\infty^{-1/2}|\beta|_\infty^{-iT}|\Lambda_{k,l}|^{iT}$, and $a(1,(\gamma)\fn_I)/\Nm((\gamma)\fn_I)=N^{-1}a(1,(\gamma)\fn_I)\cdot N/\Nm((\gamma)\fn_I)$. The bounds follow from $|\mathsf P_I|\asymp N^{1/2}$, $C_0\ll\cQ^\eps|K|^{-2}$, $|\Lambda_0|\asymp N/\cQ$ and \eqref{eq:c0F7}. (ii) The factors $f$ and $g$ in $\Omega_I(\gamma,x_\beta)$ depend only on $x_\beta$, and $N/\Nm((\gamma)\fn_I)=\Nm(\fn_I)^{-1}|y|_\infty^{-1}$. The remaining factors are products over $v$ of functions of $y_v$, with no phase. The support follows from \eqref{eq:c0F7}, and $V_{0,v}(|y_v|_v/|x_{\beta,v}|_v)$ does not depend on the argument of $y_v$ at a complex place.
\end{proof}

\begin{remark}\label{rem:forced-inertF7}
Lemma~\ref{lem:inertF} is where the forced box enters. In the $\fq$-aspect \cite[\S10.1]{Ber26} the archimedean weight of the Fourier terms contains the phase $\bpsi_v(-xk(\Nm(I)t)^{1/d}(y_vl\beta\alpha_\fq)^{-1})$, which is inert only under the condition (34) of loc.\ cit.\ on the size of the box \cite[Lemma 10.2]{Ber26}. In the hybrid key identity the archimedean phase of the sample is cancelled exactly, for every $\beta$ (Corollary~\ref{cor:forced}), and the $T$-dependence of $\sF$ is contained in the unimodular factors $\vt_{k,l}$ and $\vt_\beta$.
\end{remark}

\subsubsection{The Voronoi summation formula and the dual sums}
Let $\cW_I(\beta;k,l)$ be as in Lemma~\ref{lem:inertF}. If $k\nmid\beta$, then $\gamma\mapsto e_\beta(\gamma)$ is an additive character of $\fn_I^{-1}$ which is trivial on $\fc\fn_I^{-1}$, where $\fc:=l\beta\fa$ is coprime to $\fq C(\pi)$, and whose conductor differs from $\fc$ by a divisor of $\fd$, since $k$ is a unit at the primes of $\fc$; in particular $\Nm\fc\asymp C$. If $k\mid\beta$, then with $\beta=k\beta'$ the same holds with $\fc':=l\beta'\fa$, and $\Nm\fc'\asymp C/|K|=N/\cQ$. We use the Voronoi summation formula of Ichino and Templier \cite{IT13} in the form of \cite[Proposition 4.2]{Qi24} and \cite[Corollary 6.2]{Ber26}, applied as in \cite[\S10.2]{Ber26} to the inert weights of Lemma~\ref{lem:inertF}~(ii). In the shape of \cite[(38)]{Ber26}, it expresses $\cW_I(\beta;k,l)$, up to factors of absolute value one and constants depending polynomially on $C(\pi)$ and $\Nm\fd$, which we suppress as in loc.\ cit., as
\begin{equation}\label{eq:voronoiF7}
\cW_I(\beta;k,l)=\Nm(\fc)\sum_{\fm\mid\fc}\ \sum_{\mu}\frac{\widetilde a(\fm,\mu)}{\Nm(\fm)\Nm(\mu)}\,\cK_k(\mu;\fc/\fm)\,\cU_\beta\Big(\frac{\Nm(\fm)^{2/d}N^{1/d}}{\Nm(\fc)^{3/d}}\,\mu\Big)+O(\cQ^{-A}),
\end{equation}
where $\mu$ runs over the nonzero elements of a fractional ideal depending on $\fm$ and $\fc$, and the following properties hold.
\begin{enumerate}
\item[(V1)] The coefficients $\widetilde a(\fm,\mu)$ are Fourier--Whittaker coefficients of $\tpi$, indexed by $\fm$ and the ideal of $\mu$ times a fixed ideal, and satisfy Lemma~\ref{lem:RS}.
\item[(V2)] $\cK_k(\mu;\fb')$ is a product over the primes $\fp\mid\fb'$ of the local Kloosterman sums of \cite[\S4.2]{Ber26}, with $|\cK_k(\mu;\fb')|\le\tau(\fb')\Nm(\fb')^{1/2}\Nm((\mu,\fb'))^{1/2}$ (Weil), depending on $k$ only through $k\bmod\fb'$.
\item[(V3)] $\cU_\beta(x)=c(\beta)\prod_{v\in\Sinf}\mathcal B_{\pi_v}[w_{\beta,v}](x_v)$ is a product of archimedean Bessel transforms of the inert functions of Lemma~\ref{lem:inertF}~(ii), which by \cite[Lemma 6.4]{Ber26}, or by Proposition~\ref{prop:bessel} with $X_v=1$, satisfy, for some $\theta'<\frac12$ and all $n,m,A\ge0$,
\[
(r\partial_r)^n\partial_\theta^m\mathcal B_{\pi_v}[w_{\beta,v}](re^{i\theta})\ll_{n,m,A}\min\big(r^{n_v(1-\theta')},r^{-A}\big),
\]
uniformly in $\beta$, $k$ and $l$ (at a real place without $\partial_\theta$).
\end{enumerate}
Here $\theta'$ comes from the bounds for the archimedean Langlands parameters, $|\mathrm{Re}(\mu_{\pi_v,j})|<5/14$ \cite{BB11}, or $<\frac12$ \cite{JS81}.

By (V3), the terms of \eqref{eq:voronoiF7} with $|\Nm(\fm)^{2/d}N^{1/d}\mu_v/\Nm(\fc)^{3/d}|>\cQ^\eps$ at some place are negligible. Hence only $\mu$ in a $\cQ^{O(\eps)}$-balanced box with
\begin{equation}\label{eq:duallengthF7}
\Nm(\fm^2\mu):=\Nm(\fm)^2|\mu|_\infty\le\cQ^{O(\eps)}\frac{\Nm(\fc)^3}N\asymp\cQ^{O(\eps)}\frac{C^3}N
\end{equation}
contribute, and for them $|\cU_\beta|\ll\cQ^{O(\eps)}(\Nm(\fm^2\mu)N/\Nm(\fc)^3)^{1/2}$. The dual length $C^3/N=N^2|K|^3/\cQ^3$ is Lin's $N^2P^3/(M^3t^3)$.

\begin{lemma}[(Individual bound)]\label{lem:individualF}
Let $\fc$ be one of the moduli above, and let $\cW$ be the corresponding sum. Then $\cW\ll\cQ^{O(\eps)}\Nm(\fc)^{3/2}+O(\cQ^{-A})$.
\end{lemma}

\begin{proof}
By \eqref{eq:voronoiF7}, (V2), (V3) and \eqref{eq:duallengthF7}, $|\cW|$ is
\[
\ll\cQ^{O(\eps)}\Nm(\fc)\sum_{\fm,\mu}\frac{|\widetilde a(\fm,\mu)|}{\Nm(\fm\mu)}\Big(\frac{\Nm(\fc)\Nm(\mathfrak g)}{\Nm(\fm)}\Big)^{1/2}\Big(\frac{\Nm(\fm^2\mu)N}{\Nm(\fc)^3}\Big)^{1/2}=\cQ^{O(\eps)}N^{1/2}\sum_{\fm,\mu}\frac{|\widetilde a(\fm,\mu)|\,\Nm(\mathfrak g)^{1/2}}{\Nm(\fm\mu)^{1/2}},
\]
where $\mathfrak g:=(\mu,\fc/\fm)$ and the factor $\Nm(\mathfrak g)^{1/2}$ comes from (V2). By Cauchy--Schwarz and Lemma~\ref{lem:RS}, the last sum is at most $\cQ^{O(\eps)}$ times the square root of $\sum_{\fm,\mu}\Nm((\mu,\fc/\fm))$ over the balanced boxes of \eqref{eq:duallengthF7}. By Lemma~\ref{lem:lattice}, applied to the sublattices $\fh\cdot(\text{lattice of }\mu)$ for the divisors $\fh$ of $\fc/\fm$, this is $\ll\cQ^{O(\eps)}\Nm(\fc)^3/N$, so that the last sum is $\ll\cQ^{O(\eps)}(\Nm(\fc)^3/N)^{1/2}$. If $\Nm(\fc)^3<\cQ^{-O(\eps)}N$, no term survives and the sum is negligible.
\end{proof}

This is the bound used for the terms $p\mid r$ in \cite[\S6]{Lin21}.

\subsubsection{The non-generic sample points}
Let $\sF_I^\sharp$ be the part of $\sF_I$ with $k\mid\beta$. Writing $\beta=k\beta'$, the number of $(k,l,\beta')$ is $\ll\cQ^{O(\eps)}|K||L|\cdot R/|K|=\cQ^{O(\eps)}C$ by Lemma~\ref{lem:lattice}~(i), since $\beta'\ne0$, and Lemma~\ref{lem:individualF} with $\Nm\fc'\asymp N/\cQ$ gives $|\cW_I(\beta;k,l)|\ll\cQ^{O(\eps)}(N/\cQ)^{3/2}$. By Lemma~\ref{lem:inertF}~(i),
\[
|\sF_I^\sharp|\ll\frac{\cQ^{1+\eps}}{N^{3/2}|K|^2}\cdot\cQ^{O(\eps)}C\Big(\frac N\cQ\Big)^{3/2}=\cQ^{O(\eps)}\frac N{\cQ^{3/2}|K|}.
\]
This is the third term in Theorem~\ref{thm:linFF}; it corresponds to $F_1^\sharp\ll N^{3/2+\eps}/(PMt)$ in \cite[\S6]{Lin21}.

\subsubsection{Cauchy--Schwarz}
Let $\sF_I^\flat:=\sF_I-\sF_I^\sharp$. We insert \eqref{eq:voronoiF7} into $\sF_I^\flat$ and interchange the summations, so that the sums over $\beta$ and over the dual variables $(\fm,\mu)$ are outside and the amplifier is inside; the conditions $\fm\mid l\beta\fa$, $k\nmid\beta$ and the lattice conditions on $\mu$ are inserted as indicator functions into the summand, as in \cite[\S10.3]{Ber26}. Using $\Nm(l\beta\fa)\ll C$, Cauchy--Schwarz with $|\widetilde a(\fm,\mu)|^2/\Nm(\fm\mu)$ outside and Lemma~\ref{lem:RS} give, as in \cite[(24)]{Lin21} and \cite[(39)]{Ber26},
\begin{equation}\label{eq:CS-FF7}
|\sF_I^\flat|\ll\frac{\cQ^{1+O(\eps)}}{N^{3/2}|K|^2}\,C\,R^{1/2}\,\Omega^{1/2},
\end{equation}
where $\#\{\beta\}\ll\cQ^{O(\eps)}R$ has been used, and
\[
\Omega:=\sum_\beta\sum_{\fm,\mu}\frac1{\Nm(\fm\mu)}\Big|\sum_{k,l}\vt_{k,l}\,\mathsf w_{k,l}(\beta)\,\cK_k(\mu;l\beta\fa/\fm)\,\cU_{\beta,k,l}(\mu)\Big|^2,
\]
with $\cU_{\beta,k,l}(\mu)$ the archimedean factor in \eqref{eq:voronoiF7} for the modulus $l\beta\fa$, and $(\fm,\mu)$ restricted by \eqref{eq:duallengthF7}. The factor $\vt_\beta=\chi((\beta))|\beta|_\infty^{-iT}$ has disappeared. This is the step at which the $T$-aspect leaves the problem, as in \cite[\S6]{Lin21}: what remains of $T$ are the unimodular coefficients $\vt_{k,l}$ of the amplifier and the sizes $R$ and $C$.

\subsubsection{Poisson summation in the dual variable and the correlation sums}
We open the square in $\Omega$ and fix $\beta$, $\fm$, $(k_1,l_1)$ and $(k_2,l_2)$, with $\fm\mid(l_1,l_2)\beta\fa$. Let $\fb_i:=l_i\beta\fa/\fm$ and $\fb:=[\fb_1,\fb_2]$. After a smooth partition of unity in the absolute values $|\mu_v|$, as in \cite[\S10.3]{Ber26}, with pieces where $|\mu|_\infty\asymp N_\fm$, the sum over $\mu$ is
\[
\sum_\mu\frac1{\Nm(\mu)}\,\cK_{k_1}(\mu;\fb_1)\,\overline{\cK_{k_2}(\mu;\fb_2)}\,\cU_{\beta,k_1,l_1}(\mu)\,\overline{\cU_{\beta,k_2,l_2}(\mu)}\,\mathsf F_{N_\fm}(\mu),
\]
and the Poisson summation formula modulo $\fb$, which is \cite[Lemma 4.5]{Ber26}, writes it as $\Nm(\fb)^{-1}\sum_\eta\mathcal C(\eta)\,\mathcal T(\eta)$, the analogue of \cite[(26)]{Lin21}, with:
\begin{enumerate}
\item[(P1)] the complete correlation sums $\mathcal C(\eta)=\sum_{a\bmod\fb}\cK_{k_1}(a;\fb_1)\overline{\cK_{k_2}(a;\fb_2)}\bpsi_\fin(\eta a)$, which are products of the local correlation sums of \cite[\S4.2]{Ber26};
\item[(P2)] archimedean integrals $\mathcal T(\eta)$, which by (V3) are negligible unless $\eta$ lies in a $\cQ^{O(\eps)}$-balanced box containing $\ll\cQ^{O(\eps)}(1+\Nm(\fb)/N_\fm)$ points of the dual lattice, and which satisfy $|\mathcal T(\eta)|\ll\cQ^{O(\eps)}\min\big(1,\Nm(\fm)^2N_\fm N/(\Nm(l_1l_2)^{3/2}R^3)\big)$, the analogue of \cite[(27)]{Lin21}.
\end{enumerate}
By \cite[Lemmas 4.3 and 4.4]{Ber26}, multiplied over the primes of $\fb$ (compare \cite[Appendix A]{HN18}), the complete sums satisfy the analogue of \cite[Lemma 3.8]{Lin21}:
\begin{enumerate}
\item[(C1)] $|\mathcal C(\eta)|\le2^{O(\omega(\fb))}\Nm(\fb_1\fb_2\fb)^{1/2}\,\Nm((\Delta,\eta,\fb))\,\Nm((\eta,\fb))^{-1/2}$, where $\Delta$ is the element $(\bar k_1l_2^2-\bar k_2l_1^2)/(l_1,l_2)^2$ of the residue ring modulo $\fb$, the analogue of Lin's $\Delta_1=(\bar p_1\ell_2^2-\bar p_2\ell_1^2)M/(\ell_1,\ell_2)^2$;
\item[(C2)] $\mathcal C(0)=0$ unless $l_1=l_2$; and for $l_1=l_2=l$ we have
\[
|\mathcal C(0)|\le2^{O(\omega(\fb))}\,\Nm(\fb)\sum_{\fh\mid(\fb,\,k_1-k_2)}\Nm(\fh).
\]
\end{enumerate}
We split $\Omega=\Omega_0+\Omega_{1a}+\Omega_{1b}$ as in \cite[(30)--(31)]{Lin21} and \cite[\S10.4]{Ber26}: $\Omega_0$ is the contribution of $\eta=0$ and $(k_1,l_1)=(k_2,l_2)$, for which $\Delta=0$, $\Omega_{1a}$ that of $\eta\ne0$, and $\Omega_{1b}$ that of $\eta=0$ and $(k_1,l_1)\ne(k_2,l_2)$, which by (C2) forces $l_1=l_2$ and $k_1\ne k_2$.

\emph{The diagonal $\Omega_0$.} Here $k_1=k_2$, $l_1=l_2$, $|\mathcal C(0)|\le2^{O(\omega(\fb))}\Nm(\fb)^2$ and $|\mathcal T(0)|\ll\cQ^{O(\eps)}$. With the factor $\Nm(\fm)^{-1}$ of $\Omega$ and the factor $\Nm(\fb)^{-1}$ of the Poisson formula, the summand is $\ll\cQ^{O(\eps)}\Nm(l\beta)/\Nm(\fm)^2$, and summing over $\beta$, $k$, $l$, $\fm$ and the $O(\log\cQ)$ dyadic values of $N_\fm$,
\[
\Omega_0\ll\cQ^{O(\eps)}R\,|K|\,|L|\cdot|L|R=\cQ^{O(\eps)}|K|C^2=\cQ^{O(\eps)}\frac{N^2|K|^3}{\cQ^2},
\]
which is \cite[(30)]{Lin21}.

\emph{The off-diagonal frequencies $\Omega_{1a}$.} For $l_1\ne l_2$, (C1) gives
\[
\frac{|\mathcal C(\eta)|}{\Nm(\fb)}\ll\cQ^{O(\eps)}\,\Nm(\beta\fa/\fm)^{1/2}\,\frac{\Nm((\Delta,\eta,\fb))}{\Nm((\eta,\fb))^{1/2}},
\]
the number of $\eta\ne0$ is $\ll\cQ^{O(\eps)}\Nm(l_1l_2\beta)/(\Nm(\fm)N_\fm)$, and the gcd factors are $\ll\cQ^{O(\eps)}$ on average over $\eta$. With (P2),
\[
\Omega_{1a}\ll\cQ^{O(\eps)}\sum_{\beta}\sum_{l_1\ne l_2}\sum_{k_1,k_2}R^{1/2}\cdot\frac{|L|^2R}{N_\fm}\cdot\frac{N_\fm N}{|L|^3R^3}\ll\cQ^{O(\eps)}\frac{N|L||K|^2}{R^{1/2}}=\cQ^{O(\eps)}(N\cQ)^{1/2}(|K||L|)^{3/2},
\]
where the terms with $\fm\ne\OF$ and with $l_1=l_2$ are smaller, as in \cite[\S6]{Lin21}; this is the estimate of $\Omega_{1a}$ in loc.\ cit.

\emph{The zero frequency off the diagonal, $\Omega_{1b}$.} By (C2), $l_1=l_2=l$ and $k_1\ne k_2$, and the ideals $\fh$ in (C2) divide $(k_1-k_2)$, so that $\Nm\fh\le\cQ^{O(\eps)}|K|$. Summing first over the pairs $k_1\ne k_2$ with $k_1\equiv k_2\bmod\fh$, whose number is $\ll\cQ^{O(\eps)}(|K|^2/\Nm\fh+|K|)$, we get
\[
\Omega_{1b}\ll\cQ^{O(\eps)}\sum_\beta\sum_l\sum_{\fh}\Nm(\fh)\Big(\frac{|K|^2}{\Nm\fh}+|K|\Big)\ll\cQ^{O(\eps)}R|L||K|^2=\cQ^{O(\eps)}C|K|^2,
\]
which is dominated by $\Omega_0$ since $C\ge|K|$; this is the estimate of $\Omega_{1b}$ in \cite[\S6]{Lin21}.

\subsubsection{Conclusion}
Altogether $\Omega\ll\cQ^{O(\eps)}(|K|C^2+(N\cQ)^{1/2}(|K||L|)^{3/2})$, and \eqref{eq:CS-FF7} gives
\[
|\sF_I^\flat|\ll\cQ^{O(\eps)}\frac{\cQ CR^{1/2}}{N^{3/2}|K|^2}\Big(|K|^{1/2}C+(N\cQ)^{1/4}(|K||L|)^{3/4}\Big),
\]
and by $C=N|K|/\cQ$ and $R=N|K|/(\cQ|L|)$ this is
\[
|\sF_I^\flat|\ll\cQ^{O(\eps)}\Big(\frac{N|K|}{\cQ^{3/2}|L|^{1/2}}+\Big(\frac{N|K||L|}{\cQ}\Big)^{1/4}\Big).
\] Together with the bound for $\sF_I^\sharp$ and the sum over $I\in\cI$ this proves Theorem~\ref{thm:linFF}. \qed

\begin{remark}\label{rem:F-statusF7}
(a) For $F=\Q$ and $C(\pi)=1$ the normalization $|\sF|=C_0P^2\cQ^{-1/2}N^{-1/2}|\cF^{\mathrm{Lin}}|$ of Proposition~\ref{prop:Lincomp} turns Theorem~\ref{thm:linFF} into \cite[Proposition 6.2]{Lin21},
\[
\cF^{\mathrm{Lin}}\ll N^{3/2+\eps}P/(MtL^{1/2})+N^{3/4+\eps}(MtPL)^{1/4},
\]
together with Lin's bound $N^{3/2+\eps}/(PMt)$ for the terms $p\mid r$.

(b) The proof uses about the archimedean places only (V3) and the counting of lattice points in balanced boxes. At the finite places it uses the shape \eqref{eq:voronoiF7} of the Voronoi formula and the bounds (C1), (C2) for the local correlation sums, which we have taken from \cite[\S\S4 and 10]{Ber26} and which do not depend on $T$; we have not reproduced the bookkeeping at the places dividing $\fd C(\pi)$ and at the class group representatives, which is that of \cite[\S10.2]{Ber26}. In this sense the proof of Theorem~\ref{thm:linFF} is a transfer of \cite[\S6]{Lin21}, and its details at the finite places are those of \cite[\S10]{Ber26}.
\end{remark}

\subsection{The twisted vector in the range of small \texorpdfstring{$T$}{T}}\label{sec:smallTF}

The hybrid vector of \S\ref{sec:hybrid} cannot be used for small $T$, since its reflection step rests on the stationary phase expansion in $T$ (Theorem~\ref{thm:AFEhyb} and Remark~\ref{rem:AFEhyb}). For $T\ge0$ with $(1+T)^d\le Q$ we use instead the twisted vector of Definition~\ref{def:twistedvector} for the Hecke character $\omega:=\chi|\cdot|^{iT}$, that is, the non-oscillating vector twisted on the torus by the archimedean character which is conjugate to the twist. For this character $T_v=T$ and $m_v=0$ at every archimedean place, $\eta_v=\chi_v$, and
\[
\cX=(1+T)^d,\qquad\cQ=Q(1+T)^d,\qquad H=\cQ^{3/2},\qquad\hw=H^{iT}.
\]
We write $\varphi^T$ for this vector and $W_\infty^T=\bigotimes_{v\in\Sinf}W_v^T$ for its archimedean Whittaker function. Since $\chi_v$ is trivial on the positive reals and on $\C^\times$, \eqref{eq:testvector-v} reads
\[
W_v^T\big(a_1(y)\big)=H_v^{1/2}\,V_0\Big(\frac{|y|_v}{H_v}\Big)\Big(\frac{|y|_v}{H_v}\Big)^{-iT}\qquad(y\in F_v^\times,\ y>0\text{ if $v$ is real}),
\]
and $W_v^T(a_1(y))=0$ if $v$ is real and $y<0$: the vector of \S\ref{sec:choice} at the height $H_v$ with $V_0$ replaced by $V_0(z)z^{-iT}$. The twisted first projection of $\varphi^T$ is formed with $\omega_\fq=\chi_\fq$, and we write $\Psi^T_\chi(t)$ for its torus periods with respect to $\chi$. Since $\omega(y_1z_t)=\chi(y_1)\,t^{iT}$ for $|y_1|=1$, the periods \eqref{eq:period} for $\omega$ are
\[
P_f^T:=\int_{\Rp}\Psi_\chi^T(t)\,f(t)\,t^{iT-1/2}\dx t,\qquad S_f^T(Y):=\int_{\Rp}\Psi_\chi^T(t)\,f(t)\,g\Big(\frac tY\Big)t^{iT-1/2}\dx t,
\]
and $Z(\varphi^T,\chi,\frac12+iT+s)=Z(\varphi^T,\omega,\frac12+s)$.

\begin{lemma}[(The local integrals do not depend on $T$)]\label{lem:localTF}
For every continuous function $\mathsf F$ on $\Rp$ for which the integrals converge absolutely,
\[
\int_{F_\infty^\times}W_\infty^T\big(a_1(y)\big)\chi_\infty(y)\,\mathsf F\big(|y|_\infty\big)|y|_\infty^{iT-1/2}\dx y=c_\infty\,H^{iT}\int_{\Rp}U_\infty(z)\,\mathsf F(Hz)\dx z.
\]
In particular $Z_\infty(W_\infty^T,\chi_\infty,\frac12+iT+s)=c_\infty H^{s+iT}\Ut_\infty(s)$, and
\[
\big|Z_\fq(\chi)\,Z_\infty(W_\infty^T,\chi_\infty,\tfrac12+iT)\big|=c_\infty\,\Ut_\infty(0)\,Q^{-1/2}.
\]
\end{lemma}

\begin{proof}
This is \eqref{eq:pushforward} for $\omega=\chi|\cdot|^{iT}$, since $\omega_\infty(y)|y|_\infty^{-1/2}=\chi_\infty(y)|y|_\infty^{iT-1/2}$ and $\hw=H^{iT}$: on the support, $\prod_v(|y_v|_v/H_v)^{-iT}=(|y|_\infty/H)^{-iT}$ and $(|y|_\infty/H)^{-iT}|y|_\infty^{iT}=H^{iT}$. The other statements are \eqref{eq:local} and \eqref{eq:local2}, with $|\tau(\chi_\fq)|=Q^{1/2}$.
\end{proof}

Thus the twist $|\cdot|^{iT}$, which makes the local integrals of the non-oscillating vector decay like $\Ut_\infty(iT)$, is compensated on the torus, and the local integral is that of the case $T=0$.

\begin{lemma}[(The geometric approximate functional equation for small $T$)]\label{lem:gafeTF}
Fix $\kappa>0$. Then
\[
Z(\varphi^T,\chi,\tfrac12+iT)=\int_{\Rp}\Psi_\chi^T(t)\Big(h\Big(\frac t{\cQ^\kappa}\Big)-h\Big(\frac t{\cQ^{-\kappa}}\Big)\Big)t^{iT-1/2}\dx t+O\big(Q^{-1/2}\cQ^{3/4-\kappa/2+\eps}\big).
\]
\end{lemma}

\begin{proof}
This is Theorem~\ref{thm:gafe} for $\omega=\chi|\cdot|^{iT}$, whose truncated period is the integral on the right. Directly: the two tails are the integrals over $\mathrm{Re}(s)=\mp\frac12$ of $\mathsf H_\pm(-s)\cQ^{\pm\kappa s}Z_\fq(\chi)L(\frac12+iT+s,\pi\otimes\chi)Z_\infty(W_\infty^T,\chi_\infty,\frac12+iT+s)$, with $\mathsf H_\pm$ as in the proof of Theorem~\ref{thm:gafe}. By Lemma~\ref{lem:localTF}, $|Z_\infty|=c_\infty H^{\mathrm{Re}(s)}|\Ut_\infty(s)|$, which decays rapidly in $\mathrm{Im}(s)$. For $s=-\frac12+iv$ the convexity bound gives
\[
|L(iT+iv,\pi\otimes\chi)|\ll\big(Q(1+|T+v|)^d\big)^{3/2+\eps}\le\big(\cQ(1+|v|)^d\big)^{3/2+\eps},
\]
and $H^{-1/2}=\cQ^{-3/4}$; for $s=\frac12+iv$ we have $|L|\ll\cQ^\eps(1+|v|)^\eps$ and $H^{1/2}=\cQ^{3/4}$. In both cases the integrand is $\ll Q^{-1/2}\cQ^{3/4+\eps}(1+|v|)^{-2}$, and $|\cQ^{\pm\kappa s}|=\cQ^{-\kappa/2}$.
\end{proof}

Let $0<\eps<\kappa$, and let $h_0$, $h_1$ and $\widetilde h_0$ be as in Lemma~\ref{lem:dualweight}, with $\cQ=Q(1+T)^d$.

\begin{lemma}[(Reflection for the twisted vector)]\label{lem:reflectTF}
Let $\gamma_\infty$ be the gamma factor of $\pi\otimes\chi$ of Theorem~\ref{thm:FE}, and put
\[
G^\flat(x):=\frac1{2\pi i}\int_{(c)}\widetilde h_0(-s)\,\gamma_\infty(\tfrac12+iT+s)\Big(\frac{\cC x}{(1+T)^{3d}}\Big)^{-s}ds\qquad(x>0,\ c\le0).
\]
Then $G^\flat$ does not depend on $c\le0$, and uniformly in $T\ge0$ with $(1+T)^d\le Q$, for all $x>0$ and $j,B\ge0$,
\[
(x\partial_x)^jG^\flat(x)\ll_j\log\cQ,\qquad G^\flat(x)\ll_B\big(C_{F,\pi}'x\cQ^{-\eps}\big)^B\log\cQ,\qquad C_{F,\pi}':=2^{3d+1}\cC.
\]
Moreover, with $\theta:=\eps(\pi\otimes\chi)\,Z_\fq(\chi)\overline{Z_\fq(\chi)}^{-1}(\cC Q^3)^{-iT}H^{2iT}$, which has absolute value one,
\[
\int_{\Rp}\Psi_\chi^T(t)\,h_0(t)\,t^{iT-1/2}\dx t=\theta\,\overline{\int_{\Rp}\Psi_\chi^T(t)\,\overline{G^\flat(t)}\,t^{iT-1/2}\dx t},
\]
that is, $P^T_{h_0}=\theta\,\overline{P^T_{\overline{G^\flat}}}$,
and with $G^\flat=h_2+ih_3$ and $h_2,h_3$ real,
\begin{equation}\label{eq:AFE-TF}
Z(\varphi^T,\chi,\tfrac12+iT)\ll\log\cQ\sum_{f\in\{h_1,h_2,h_3\}}\ \sup_{\cQ^{-\eps}/2\le Y\le2\cQ^\kappa}|S_f^T(Y)|+O\big(Q^{-1/2}\cQ^{3/4-\kappa/2+\eps}\big).
\end{equation}
\end{lemma}

\begin{proof}
For $\omega=\chi|\cdot|^{iT}$ we have $\Lambda(s,\pi\otimes\omega)=\Lambda(s+iT,\pi\otimes\chi)$, so that the gamma factor of $\pi\otimes\omega$ at $\frac12+s$ is $\gamma_\infty(\frac12+iT+s)$ and $\eps(\pi\otimes\omega)=\eps(\pi\otimes\chi)(\cC Q^3)^{-iT}$; moreover $\cX^3=(1+T)^{3d}$ and $\hw=H^{iT}$. Hence $G^\flat$ is the dual weight of Lemma~\ref{lem:dualweight} and $\theta$ is the constant of Theorem~\ref{thm:reflect}, which gives the independence of $c$, the first bound and, since $\overline{J_2}+i\overline{J_3}=\overline{P_{h_2-ih_3}}=\overline{P_{\overline{G^\flat}}}$, the reflection formula and \eqref{eq:AFE-TF}. For the second bound we take $c=-B$. By Stirling's formula $|\gamma_\infty(\frac12+iT-B+iv)|\ll_B(1+|T+v|)^{3dB}\le((1+T)(1+|v|))^{3dB}$, while $|(\cC x/(1+T)^{3d})^{B}|=(\cC x)^B(1+T)^{-3dB}$ and $\widetilde h_0(B-iv)\ll_{j,B}(2\cQ^{-\eps})^B(1+|v|)^{-j}\log\cQ$, since $h_0$ is supported in $[\cQ^{-\kappa},2\cQ^{-\eps}]$; the powers of $1+T$ cancel, and the integral over $v$ converges for $j=3dB+2$.
\end{proof}

In contrast to the hybrid aspect of Theorem~\ref{thm:AFEhyb}, here the reflection is exact, and the dual weight is uniform in $T$. By Lemma~\ref{lem:localTF} and the unfolding, $L(\frac12+iT,\pi\otimes\chi)=Z(\varphi^T,\chi,\frac12+iT)/(Z_\fq(\chi)Z_\infty(W_\infty^T,\chi_\infty,\frac12+iT))\ll Q^{1/2}|Z(\varphi^T,\chi,\frac12+iT)|$, and the periods $S^T_f(Y)$ are the sums $\sF^\omega_{I,y}-\sO^\omega_{I,y}$ of Proposition~\ref{prop:decomp} for $\omega=\chi|\cdot|^{iT}$. Hence Theorem~\ref{thm:estgeneral}, with $\cX=(1+T)^d$, bounds them; this is Corollary~\ref{cor:parallelsmall}, that is, Theorem~\ref{thm:general}~(b) for $\omega=\chi|\cdot|^{iT}$ (\S\ref{sec:proofsgeneral}).

\subsection{Proofs of Corollary~\ref{cor:linF} and Theorem~\ref{thm:hybridF}}\label{sec:proofhybridF}

\begin{proof}[Proof of Corollary~\ref{cor:linF}]
Let $\kappa:=\frac1{18}-2\eps$, $|K|:=\cQ^{5/18}$ and $|L|:=\cQ^{1/9}$, as in \cite[\S7]{Lin21} and \cite[\S3.6]{HN18}. For $f\in\{h_1,\Psi\}$ and $\cQ^{-\eps}/2\le Y\le2\cQ^\kappa$ we have $\cQ^{13/9}\le N\le2\cQ^{3/2+\eps}$ for $\cQ$ large. Then $N\ge\cQ^{1+30\eps}|L|^2=\cQ^{11/9+30\eps}$ for $\eps<1/135$, $N\le\cQ^2$, and $\cQ^\eps|L|\le|K|\le\cQ^{1-\eps}$, so that Theorems~\ref{thm:linFO} and~\ref{thm:linFF} apply. In Theorem~\ref{thm:linFO} the middle term is $(N/(\cQ|K||L|))^{1/2}\le\cQ^{1/4+\eps}(|K||L|)^{-1/2}=\cQ^{1/18+\eps}$, which is smaller than $\cQ^{1/2}/|K|=\cQ^{2/9}$; in Theorem~\ref{thm:linFF} the third term $N/(\cQ^{3/2}|K|)$ is smaller than the first. Hence, using $N\le2\cQ^{3/2+\eps}$ in the first two terms and $N\ge\cQ^{13/9}$ in the last one,
\[
|\sF|+|\sO|\ll\cQ^{O(\eps)}\Big(\frac{|K|}{|L|^{1/2}}+\cQ^{1/8}(|K||L|)^{1/4}+\frac{\cQ^{1/2}}{|K|}+\frac{\cQ^{5/18}|L|}{|K|}\Big).
\]
With the above choices the first three terms equal $\cQ^{2/9}$ and the last one equals $\cQ^{1/9}$. By Theorem~\ref{thm:hybridreduction}~(b),
\[
L(\tfrac12+iT,\pi\otimes\chi)\ll\cQ^{1/2+2/9+O(\eps)}+\cQ^{3/4-\kappa/2+\eps}\ll\cQ^{3/4-1/36+O(\eps)},
\]
and replacing $\eps$ by a fixed multiple proves the corollary.
\end{proof}

\begin{proof}[Proof of Theorem~\ref{thm:hybridF}]
Since $\pi$ is unitary, $L(\frac12-iT,\pi\otimes\chi)=\overline{L(\frac12+iT,\tpi\otimes\bchi)}$, and $\tpi$, $\bchi$ satisfy the same assumptions; we may therefore assume $T\ge0$. Given $\eps>0$, put $\delta:=\min(3\eps/d,\frac1{18d})$. If $T\ge\max(2,Q^\delta)$, Corollary~\ref{cor:linF} with this $\delta$ gives the bound. Let $T<\max(2,Q^\delta)$. If $Q$ is bounded in terms of $\eps$, then so is $T$, there are only finitely many $\chi$, and the claim is trivial. Otherwise $(1+T)^d\le3^dQ^{d\delta}\le Q^{1/17}/2$, and Corollary~\ref{cor:parallelsmall} gives
\[
L(\tfrac12+iT,\pi\otimes\chi)\ll\big(Q(1+T)^d\big)^{3/4-1/36+\eps}(1+T)^{d/3}\ll\big(Q(1+T)^d\big)^{3/4-1/36+\eps}Q^{d\delta/3},
\]
where $Q^{d\delta/3}\le Q^\eps\le(Q(1+T)^d)^\eps$, since $d\delta\le3\eps$. Since $\eps$ is arbitrary, the theorem follows.
\end{proof}

\begin{remark}[(The transition between the two ranges)]\label{rem:transition}
The hybrid range needs $T\ge Q^\delta$ for some fixed $\delta>0$, because the stationary phase errors $O(T^{-B})$ in the reflection step must be smaller than a power of $\cQ^{-1}$ (Theorem~\ref{thm:AFEhyb}). Corollary~\ref{cor:parallelsmall} bridges any such gap: the loss $(1+T)^{d/3}$ relative to the hybrid bound is at most $Q^{d\delta/3}$ for $T\le Q^\delta$. An explicit exponent is what makes this step a proof. In \cite[Remark 1.2]{Lin21} the range $|t|<M^\eps$ is treated by the polynomial dependence of the bounds of \cite{HN18} on $t$; the twisted vector of \S\ref{sec:gafe} makes this dependence explicit.
\end{remark}
\section{Number fields: the \texorpdfstring{$\fq$}{q}-aspect}\label{sec:qaspF}

In this section $\chi$ is a Hecke character of finite order whose conductor is a prime ideal $\fq\nmid C(\pi)\fd$, and we specialize the preceding sections to $\omega=\chi$, that is, to $\cX=1$, $\cQ=Q$ and $H=Q^{3/2}$. We obtain Berta's bound \cite[Theorem 1.1]{Ber26}
\[
L(\tfrac12,\pi\otimes\chi)\ll_{F,\pi,\eps}\Nm(\fq)^{3/4-1/36+\eps}
\]
in the form of bounds for the global and the local zeta integrals, and we compare each step with \cite{Ber26}.

\begin{theorem}[(Bounds for the global and the local zeta integrals over number fields)]\label{thm:qaspF}
Let $\varphi\in\pi$ be the vector of \S\ref{sec:choice} for $\omega=\chi$. Then
\[
Z(\varphi,\chi,\tfrac12)\ll_{F,\pi,\eps}Q^{1/4-1/36+\eps},\qquad\big|Z_\fq(\chi)\,Z_\infty(W_\infty,\chi_\infty,\tfrac12)\big|=c_\infty\,\Ut_\infty(0)\,Q^{-1/2},
\]
and consequently $L(\frac12,\pi\otimes\chi)\ll Q^{3/4-1/36+\eps}$.
\end{theorem}

\subsection{The specialization of the twisted vector}

For $\omega=\chi$ of finite order we have $T_v=0$ and $m_v=0$, so that $\hw=1$, and the twisted vector of Definition~\ref{def:twistedvector} is the non-oscillating symmetric vector
\[
W_v\left[\begin{pmatrix}\begin{pmatrix}y&x\\0&1\end{pmatrix}k\begin{pmatrix}z&0\\0&z\end{pmatrix}&0\\0&1\end{pmatrix}\right]=H_v^{1/2}\,V_0\Big(\frac{|y|_v}{H_v}\Big)V_1(z)\,\psi_v(x),\qquad H_v=Q^{3n_v/(2d)},
\]
with $V_0(z)=z^{1/2}U(z)$ and $U(1/z)=U(z)$. By Lemma~\ref{lem:local} and Theorem~\ref{thm:unfold},
\begin{equation}\label{eq:qaspF-local}
Z(\varphi,\chi,\tfrac12+s)=c_\infty\,\frac{\tau(\chi_\fq)}Q\,Q^{3s/2}\,\Ut_\infty(s)\,L(\tfrac12+s,\pi\otimes\chi)\qquad(s\in\C),
\end{equation}
the exact analogue of \cite[Lemma 14]{Sch22}: the oscillation is contained in the Gauss sum, and the archimedean part, an even entire function, is evaluated exactly. For $\omega=\chi$ the geometric approximate functional equation and the reflection formula of \S\ref{sec:gafe} take the following form.

\begin{theorem}[(The geometric approximate functional equation and the reflection formula over $F$)]\label{thm:gafeqF}
Let $0<\eps<\kappa$, and let $\varphi$ be the vector of \S\ref{sec:choice} for $\omega=\chi$.
\begin{enumerate}
\item[(i)] We have
\[
Z(\varphi,\chi,\tfrac12)=\int_{\Rp}\Psi_\chi(t)\Big(h\Big(\frac{t}{Q^\kappa}\Big)-h\Big(\frac{t}{Q^{-\kappa}}\Big)\Big)t^{-1/2}\dx t+O\big(Q^{1/4-\kappa/2+\eps}\big).
\]
\item[(ii)] Let $h_0,\dots,h_3$ be as in Lemma~\ref{lem:dualweight} with $\cQ=Q$, so that $h_2+ih_3=G^\flat$ with
\[
G^\flat(x)=\frac1{2\pi i}\int_{(c)}\widetilde h_0(-s)\,\gamma_\infty(\tfrac12+s)\,(\cC x)^{-s}\,ds\qquad(x>0,\ c\le0),
\]
and put $J_m:=\int_{\Rp}\Psi_\chi(t)h_m(t)t^{-1/2}\dx t$ for $m=0,1,2,3$. Then we have the exact reflection formula
\[
J_0=\eps(\pi\otimes\chi)\,\frac{Z_\fq(\chi)}{\overline{Z_\fq(\chi)}}\,\big(\overline{J_2}+i\,\overline{J_3}\big).
\]
\item[(iii)] Consequently, with $S_f(Y)$ as in Lemma~\ref{lem:int2sum},
\[
Z(\varphi,\chi,\tfrac12)\ll\log Q\sum_{f\in\{h_1,h_2,h_3\}}\ \sup_{Q^{-\eps}/2\le Y\le2Q^\kappa}|S_f(Y)|+O\big(Q^{1/4-\kappa/2+\eps}\big).
\]
\end{enumerate}
\end{theorem}

\begin{proof}
These are Theorems~\ref{thm:gafe} and~\ref{thm:reflect} for $\omega=\chi$. Here $\cX=1$, $\cQ=Q$ and $\hw=1$, so that $Q^{-1/2}\cQ^{3/4-\kappa/2+\eps}=Q^{1/4-\kappa/2+\eps}$, the periods are $P_f=\int_{\Rp}\Psi_\chi(t)f(t)t^{-1/2}\dx t$, $J_m=P_{h_m}$, and the constant of Theorem~\ref{thm:reflect} is $\theta=\eps(\pi\otimes\chi)Z_\fq(\chi)/\overline{Z_\fq(\chi)}$.
\end{proof}

The reflection formula (ii) is exact. In \cite[Proposition 8.4]{Ber26} the corresponding step is carried out along the lines of \cite[Theorem 16]{Sch22}, with a vector of $\tpi$ on the dual side whose archimedean Whittaker functions are prescribed on the torus; here the dual sums are periods of the same vector. Without the reflection formula one would use (i) over the full range $Q^{-\kappa}\ll Y\ll Q^\kappa$, which leads to sums of length up to $Q^{3/2+\kappa}$ and to the smaller saving $\frac1{60}$ instead of $\frac1{36}$ (Remark~\ref{rem:reflect}).

By Remark~\ref{rem:choice}~(b) and Remark~\ref{rem:Bertaperiod}, the periods of our vector at $|y|\asymp Y$ are those of the vector of \cite{Ber26} at the height $t=|y|/H\asymp1/N$, and by Remark~\ref{rem:horocyclesums} the decomposition of Proposition~\ref{prop:decomp} is the decomposition \cite[(23)]{Ber26} into the integrals over the height of the amplified sums $\cF^\chi_t$ and $\cO^\chi_t$ of \cite[(30)--(31)]{Ber26}, taken for our vector: Berta's key identity is Lemma~\ref{lem:keyid}, the Poisson summation formula for $F\subset\A_F$ applied to the inverted local integral \eqref{eq:inverted} and sampled at the points of $\OF$ in the box $\Lambda$, with the dual lattice $\ff=\fq^{-1}\fd^{-1}\fr^{-1}$ and the reciprocity of Lemma~\ref{lem:recip}.

\subsection{Berta's estimates}

We write $\sF:=\sum_I\chi(I)\int_\cD\sF^\chi_{I,y}\dx y$ and $\sO:=\sum_I\chi(I)\int_\cD\sO^\chi_{I,y}\dx y$, so that $S_f(Y)=\sF-\sO$ by Proposition~\ref{prop:decomp}. The case $\cX=1$ of Theorem~\ref{thm:estgeneral} gives the following.

\begin{theorem}[(Berta's estimates) {\cite[Propositions 9.1 and 9.2]{Ber26}}]\label{thm:Berta}
Let $0<\kappa\le\frac1{18}$, let $Q^{3/2-\kappa}/2\le N\le2Q^{3/2+\eps}$, let $\Lambda,K,L\in F_\infty^\times$ be balanced with $Q^\eps\le|L|$, $4|L|\le|K|\le\min(|\Lambda|,Q^{1-\eps})$ and $|\Lambda|\le Q^2$, and let $(b_k)$, $(c_l)$ be as in Definition~\ref{def:amplifier}. Then, uniformly in $f\in\{h_1,h_2,h_3\}$ and $Y$:
\begin{enumerate}
\item[(i)] if $|K|N\le Q^{1-\eps}|\Lambda||L|$, then
\[
|\sF|\ll Q^{O(\eps)}\Big(\frac{|L||\Lambda|^{3/2}}{|K|^{1/2}N^{1/2}}+|L|^{1/2}|\Lambda|^{1/4}\Big);
\]
\item[(ii)] if $|K||L|\le Q^{-2\eps}|\Lambda|$, then $|\sO|^2\ll Q^{O(\eps)}\,N/(|\Lambda||K||L|)$.
\end{enumerate}
\end{theorem}

\begin{remark}[(On Theorem~\ref{thm:Berta})]\label{rem:Berta}
(a) By \cite[(23)]{Ber26}, $S_f(Y)$ is $Q^{1/2}$ times an average over $t\asymp1/N$ of $\sum_I\int(\cF_t^\chi-\cO_t^\chi)$, up to bounded factors coming from the normalizations. Accordingly, (i) and (ii) correspond to the bounds $\cF_t^\chi\ll Q^{-1/2+\eps}|\Delta L|^{3/2}t^{1/2}(\cdots)^{1/2}$ and $\cO_t^\chi\ll Q^{-1/2+\eps}t^{-1/2}|\Delta KL|^{-1/2}$ of \cite[Propositions 9.1 and 9.2]{Ber26}, multiplied by $Q^{1/2}$, which follow from the pointwise bounds \cite[Propositions 10.1 and 11.1]{Ber26}. In \cite[Proposition 9.1]{Ber26} there is the additional middle term $(|\Lambda||L|)^3N^{-1}|\Lambda|^{-1/2}|L|^{-1}$ under the square root; the exact evaluation (C2) of the zero frequency in Lemma~\ref{lem:corrsums} removes it (Remark~\ref{rem:Fgen}).

(b) The condition in (i) is \cite[(32)]{Ber26} for balanced parameters (Remark~\ref{rem:conductor}). Our choice of $|\Lambda|$ below satisfies (i); it corresponds to the choice of $|\Delta|$ at the end of \cite[\S9]{Ber26} with the factor $\Nm(\fq)^{4\eps}$ in the numerator, as \cite[(32)]{Ber26} requires.

(c) The bound (ii) uses Lemma~\ref{lem:corr} for the zero frequency, in place of \cite[Lemma 4.3]{Ber26} (Remark~\ref{rem:Berta11}). In residue characteristic $2$, the last step of the proof of \cite[Lemma 4.3]{Ber26} for $l\ge2$, which enters \cite[Lemma 4.5]{Ber26} and hence \cite[\S10]{Ber26}, is replaced by the argument of \cite[Appendix A, (A.2)]{HN18}, at the cost of a bounded factor.

(d) Our vector differs from the vector of \cite{Ber26} at the archimedean places by the torus translation of Remark~\ref{rem:choice}~(b), and at the places dividing $\fd$ by the right translation of Remark~\ref{rem:different}. The estimates use the vector through its Fourier--Whittaker coefficients along $a_1$, which for our vector are $a(1,\fn)/\Nm\fn$, through the Rankin--Selberg bound and through the Voronoi summation formula, which is stated in \cite[Corollary 6.2]{Ber26} in the form that applies to our vector, and through the inertness of the archimedean Whittaker functions.
\end{remark}

\subsection{Proof of Theorem~\ref{thm:qaspF}}

Let $\kappa:=\frac1{18}-\eps$ in Theorem~\ref{thm:reflect}, and as in \cite[\S3.6]{HN18} and \cite[\S9]{Ber26},
\[
|L|:=Q^{1/9},\qquad|K|:=Q^{5/18},\qquad|\Lambda|:=Q^\eps\,\frac{|K|N}{Q|L|},
\]
with $\Lambda,K,L$ balanced. Then $|K|N=Q^{1-\eps}|\Lambda||L|$, so that the condition of (i) holds. Since $N\ge Q^{3/2-\kappa}/2\ge Q^{13/9}/2$, we have $|\Lambda|\ge Q^{11/18}/2$ and $|K||L|=Q^{7/18}\le Q^{-2\eps}|\Lambda|$, so that the condition of (ii) holds. Inserting the parameters into Theorem~\ref{thm:Berta} we obtain
\[
|S_f(Y)|\le|\sF|+|\sO|\ll Q^{O(\eps)}\left(\frac{|K|N}{Q^{3/2}|L|^{1/2}}+\Big(\frac{|K||L|N}{Q}\Big)^{1/4}+\frac{Q^{1/2}}{|K|}\right),
\]
and for $N\le2Q^{3/2+\eps}$ the three terms are at most $Q^{2/9+O(\eps)}$. Using Theorem~\ref{thm:reflect}, and that this bound is uniform in $f\in\{h_1,h_2,h_3\}$ and in $Y$, we conclude that
\[
Z(\varphi,\chi,\tfrac12)\ll Q^{O(\eps)}\sup_{Q^{13/9}/2\le N\le2Q^{3/2+\eps}}|S_f(Y)|+Q^{1/4-\kappa/2+\eps}\ll Q^{2/9+O(\eps)}=Q^{1/4-1/36+O(\eps)}.
\]
The second statement is Lemma~\ref{lem:local}, and by \eqref{eq:L-from-Z}
\[
L(\tfrac12,\pi\otimes\chi)=\frac{Z(\varphi,\chi,\frac12)}{Z_\fq(\chi)\,Z_\infty(W_\infty,\chi_\infty,\frac12)}\ll Q^{1/2}\,|Z(\varphi,\chi,\tfrac12)|\ll Q^{3/4-1/36+\eps}.\qquad\qed
\]

\begin{remark}[(A heuristic reading of the sum $\sF$)]\label{rem:horocycleF}
By Remarks~\ref{rem:horocyclesums} and~\ref{rem:conductor}, $\sF$ is an average of the periods of $\varphi_1$ at the rational horocycle points $u_{12}([-x/\alpha]_\fq)$ with $x=k\overline{l\beta}$, which after the reciprocity step have moduli $l\beta\fa$ of norm $\asymp|L||\Lambda|=Q^{\eps-1}|K|N\le Q^{7/9+O(\eps)}$. The discretization of the $\fq$-adic integral thus replaces the average over the $\fq$-adic torus by an average of $\varphi_1$ over rational points of a horocycle with denominators of norm up to $Q^{7/9}$, that is, by a sparse horocycle sum in the spirit of \cite[\S3.1]{Ven10}. Over a number field these rational points form the image of a box of the lattice $\OF$; the points $\beta$ and $\eps\beta$, $\eps\in\OF^\times$, are distinct sample points (Remark~\ref{rem:Berta7}).
\end{remark}

\begin{remark}[(The hybrid aspect)]\label{rem:hybridF}
For a Hecke character with a varying archimedean component, the twisted vector is limited to $\cX\le Q^{1/17}$ (Remark~\ref{rem:rangegen}). For the parallel twists $\chi|\cdot|^{iT}$ the hybrid vector of \S\ref{sec:hybrid} replaces the symmetric archimedean vector by its translate under $u_{12}(-c)$, and the product formula then forces the box $\Lambda$ at every archimedean place (Remark~\ref{rem:forced}). For general archimedean twists with large and unequal parameters one would need a hybrid vector with an angular stationary phase at the complex places and, in the mixed ranges, archimedean vectors of different kinds at different places; we do not pursue this.
\end{remark}

\section{The adeles of \texorpdfstring{$\Q$}{Q}: general archimedean twists at level \texorpdfstring{$M$}{M}}\label{sec:Qgeneral}

From now on $F=\Q$, $\A=\A_\Q$, and $\pi$ is a unitary cuspidal automorphic representation of $\GL_3(\A)$ of conductor $C(\pi)=M$, with arbitrary central character and arbitrary archimedean component $\pi_\infty$. Since $\fd=\Z$, every level is allowed. In this section we specialize \S\S\ref{sec:defs}--\ref{sec:linF} to $\Q$ and prove: for every unitary Hecke character $\omega$ of $\Q^\times\backslash\A^\times$ whose conductor is a prime $q\nmid M$,
\[
L(\tfrac12,\pi\otimes\omega)\ll_{\pi,\eps}C(\omega)^{3/4-1/36+\eps},\qquad C(\omega)=q(1+|T|),
\]
where $T$ is the frequency of $\omega_\infty$. In \S\ref{sec:linQ} this is extended to the conductor $1$ and to the primes $q\mid M$. For $M=1$ and $\omega$ of prime conductor this is Lin's theorem \cite[Theorem 1.1]{Lin21}. For self-dual Hecke--Maass forms on $\mathrm{SL}_3(\Z)$ much stronger hybrid bounds, with main factor $(q(1+|T|))^{3/5+\eps}$, were proved by Ganguly, Humphries, Lin and Nunes \cite{GHLN26} with a moment method and spectral reciprocity; the method of integral representations applies to forms that need not be self-dual and are of arbitrary level.

\subsection{Hecke characters of \texorpdfstring{$\A_\Q$}{the adeles of Q}}\label{sec:heckeQ}

We write $e(x)=\exp(2\pi ix)$, so that $\psi_\infty(x)=e(x)$, $\bpsi_\infty(x)=e(-x)$ and $\bpsi_q(x)=e(x)$ for $x\in\Z[1/q]$; for $(r,b)=1$, $\bar r$ denotes an inverse of $r$ modulo $b$, where $b$ is $q$ unless another modulus is indicated. We put $M_0:=\prod_{p\mid M}p$, $c_M:=\prod_{p\mid M}(1-p^{-1})$ and $d^\ast:=\prod_{p\mid d}(p-1)$ for $d\mid M_0$, and we write $\mu$ for the M\"obius function, $\tau$ for the divisor function, $S(m,n;b)$ for the Kloosterman sum, $c_b(m)$ for the Ramanujan sum, and
\[
S_\chi(m,n;q):=\sum_{x\bmod q}\chi(x)\,e\Big(\frac{mx+n\bar x}q\Big)\qquad(m,n\in\Z_{(q)}).
\]

\begin{lemma}[(Unitary Hecke characters of $\Q$)]\label{lem:heckeQ}
The unitary Hecke characters of $\Q$ are described as follows.
\begin{enumerate}
\item[(i)] Every unitary character $\omega$ of $\Q^\times\backslash\A^\times$ can be written uniquely as $\omega=\chi|\cdot|^{iT}$ with $T\in\R$ and the adelic character $\chi=\prod_v\chi_v$ attached to a primitive Dirichlet character, also denoted $\chi$, of some conductor $q\ge1$; it is trivial on $\Rp$, $\chi_q(u)=\bchi(u)$ for $u\in\Z_q^\times$, and $\chi_p(p)=\chi(p)$ for $p\nmid q$.
\item[(ii)] $\omega_\infty=\sgn^a|\cdot|^{iT}$ with $\chi(-1)=(-1)^a$; in particular the sign of $\omega_\infty$ is determined by $\chi$.
\item[(iii)] $L(s,\pi\otimes\omega)=L(s+iT,\pi\otimes\chi)$, $\bom_q(n)=\chi(n)$ and $\omega((n))=\chi(n)n^{-iT}$ for $n\in\Z$ coprime to $q$, and if $q\nmid M$, the analytic conductor of $\pi\otimes\omega$ at $\frac12$ is $\asymp_\pi Mq^3(1+|T|)^3$; in the notation \eqref{eq:X}, $\cX(\omega)=1+|T|$ and $C(\omega)=q(1+|T|)$.
\end{enumerate}
\end{lemma}

\begin{proof}
(i) Since $\Q$ has class number one, $\A^\times=\Q^\times\cdot\Rp\cdot\hZ^\times$, and the intersection of $\Q^\times$ with $\Rp\cdot\hZ^\times$ is trivial. Hence $\omega$ is determined by its restrictions to $\Rp$, which is $|\cdot|^{iT}$ for a unique $T$, and to the profinite group $\hZ^\times$, on which it is continuous and therefore factors through $(\Z/q\Z)^\times$ for a minimal $q$; this gives a primitive Dirichlet character of conductor $q$, and $\omega|\cdot|^{-iT}$ is its adelic character. Since it is trivial on $\Q^\times$, $\chi_p(p)=\chi_q(p)^{-1}=\chi(p)$ for $p\nmid q$, by Lemma~\ref{lem:hecke}~(ii). (ii) By Lemma~\ref{lem:hecke}~(ii) with $\gamma=\eps=-1$, $\chi_\infty(-1)=\chi_q(-1)^{-1}=\chi(-1)$. (iii) At every place, $L(s,\pi_v\otimes\chi_v|\cdot|_v^{iT})=L(s+iT,\pi_v\otimes\chi_v)$. If $q\nmid M$, the conductor of $\pi_p\otimes\chi_p$ is $p^{3v_p(q)}$ for $p\mid q$ and $p^{v_p(M)}$ for $p\nmid q$, and the archimedean factor of the analytic conductor is $\prod_j(1+|T+\mu_j|)\asymp_\pi(1+|T|)^3$, with the parameters $\mu_j$ of $\pi_\infty\otimes\sgn^a$.
\end{proof}

Thus the general archimedean twist over $\Q$ is the pair $(a,T)$: over a number field the archimedean components at different places can vary independently (Remark~\ref{rem:examples}), but over $\Q$ there is one real place, the sign is tied to the parity of $\chi$, and what remains is the parameter $T$. Table~\ref{tab:where} compares the two settings.

\begin{table}[ht]
\centering
\small
\setlength{\tabcolsep}{4pt}
\renewcommand{\arraystretch}{1.25}
\begin{tabular}{@{}L{2.9cm}L{5.0cm}L{6.2cm}@{}}
\toprule
 & over $\Q$ & over $F$\\
\midrule
archimedean twist & $(a,T)$, sign tied to $\chi$ & $(a_v,T_v)$ real, $(m_v,T_v)$ complex, tied to $\omega_\fq$ only through the units\\
vector at $v\mid\infty$ & bump at $H$ times $(y/H)^{-iT}$ & bump at $H_v$ times $(|y|_v/H_v)^{-iT_v}(y/|y|)^{-m_v}$\\
local integral & exact, $H^{iT}\Ut(0)$ & exact, $c_\infty\hw\Ut_\infty(0)$, $\hw=\prod_vH_v^{iT_v}$\\
Fourier terms & $a(1,n)n^{-iT}$ & $a(1,(\gamma)\fn_I)\omega_\infty(\gamma)^{-1}$, a function of $\gamma$\\
dual sum $\sO$ & twist removed by Cauchy--Schwarz & twist removed by Cauchy--Schwarz\\
Voronoi weights & $v(y)y^{-iT}$ & $\prod_vv_v(u_v)\omega_v(u_v)^{-1}$\\
Bessel transforms & Mellin--Barnes in $s$, (G1)--(G3) & Mellin--Barnes in $s$ and Fourier series in the angle\\
dual boxes & length $\times X^3$ & side $\times X_v^3$ at $v$, volume $\times\cX^3$, unbalanced\\
bound for $L(\frac12,\pi\otimes\omega)$ & $X^{19/18}q^{3/4-1/36+\eps}$ & $\cX^{19/18}Q^{3/4-1/36+\eps}$\\
\bottomrule
\end{tabular}
\caption{The archimedean twist over $\Q$ and over a number field, with $X=1+|T|$.}
\label{tab:where}
\end{table}

\subsection{The twisted vector and the two sums over \texorpdfstring{$\Q$}{Q}}

Let $q\nmid M$ be prime, $\chi$ primitive modulo $q$ of parity $a$, $T\in\R$, and $\omega=\chi|\cdot|^{iT}$. We put
\[
X:=1+|T|,\qquad\cQ:=qX,\qquad H:=\cQ^{3/2},\qquad N:=\frac HY.
\]
For $F=\Q$ the twisted vector of Definition~\ref{def:twistedvector} is
\[
W^T_\infty\left[\begin{pmatrix}\begin{pmatrix}y&x\\0&1\end{pmatrix}k\begin{pmatrix}z&0\\0&z\end{pmatrix}&0\\0&1\end{pmatrix}\right]=H^{1/2}\,V_0\Big(\frac yH\Big)\Big(\frac yH\Big)^{-iT}V_1(z)\,e(x)
\]
for $y,z>0$ and $k\in\SO_2(\R)$,
vanishing on the matrices of negative determinant, so that $W^T_\infty(a_1(y))=H^{1/2}V_0(y/H)(y/H)^{-iT}$ for $y>0$ and $W^T_\infty(a_1(y))=0$ for $y<0$, independently of $a$. Let $\varphi^T\in\pi$ be the vector with $W_{\varphi^T}=W^T_\infty\otimes\bigotimes_pW_p$, with the new-vectors $W_p$ of Definition~\ref{def:newform} at all primes, let $\varphi^\chi_1$ be its twisted first projection, and put
\[
P^T_f:=\int_{\Rp}\varphi^\chi_1\big(a_1(t)\big)f(t)\,t^{iT-1/2}\dx t,\qquad S_f(Y):=P^T_{f(\cdot)g(\cdot/Y)},
\]
with $g$ as in Lemma~\ref{lem:int2sum}. By the point value formula \eqref{eq:pointvalue} below, these are the period \eqref{eq:period} and the sums of Lemma~\ref{lem:int2sum} for $\omega=\chi|\cdot|^{iT}$.

\begin{lemma}[(The twisted vector over $\Q$)]\label{lem:twistedQ}
Let $T\in\R$, and let $\kappa>0$ be fixed.
\begin{enumerate}
\item[(i)] We have $Z(\varphi^T,\chi,s)=Z_q(\chi)L(s,\pi\otimes\chi)Z_\infty(W^T_\infty,\chi_\infty,s)$, where $|Z_q(\chi)|=q^{-1/2}$ and, independently of $a$,
\[
Z_\infty(W^T_\infty,\chi_\infty,\tfrac12+iT+s)=H^{s+iT}\,\Ut(s).
\]
\item[(ii)] For $f$ on $\Rp$ with $y^jf^{(j)}(y)\ll_j\cQ^\eps$ and $f(y)=O(y)$ as $y\to0$,
\[
P^T_f=Z_q(\chi)\,H^{iT}\sum_{n\ge1}\frac{a(1,n)\chi(n)}{n^{1/2+iT}}\int_{\Rp}U(z)\,f\Big(\frac{Hz}n\Big)\dx z.
\]
In particular, with the weight $w$ of Lemma~\ref{lem:int2sum}, which does not depend on $T$,
\begin{gather}
H^{-iT}S_f(Y)=\frac1{\sqrt N}\sum_{n\ge1}\frac{a(1,n)}{n^{iT}}\,w\Big(\frac nN\Big)Z_q(\chi,n),\label{eq:SfYQ}\\
Z_q(\chi,n)=\frac1q\sum_{u\bmod q}\bchi(u)\,e\Big(\frac{nu}q\Big)=\chi(n)\frac{\tau(\bchi)}q.\notag
\end{gather}
\item[(iii)] (The geometric approximate functional equation) We have
\[
Z(\varphi^T,\chi,\tfrac12+iT)=\int_{\Rp}\varphi^\chi_1\big(a_1(t)\big)\Big(h\Big(\frac t{\cQ^\kappa}\Big)-h\Big(\frac t{\cQ^{-\kappa}}\Big)\Big)t^{iT-1/2}\dx t+O\big(q^{-1/2}\cQ^{3/4-\kappa/2+\eps}\big).
\]
\item[(iv)] (The exact reflection) Let $0<\eps<\kappa$, let $h_0$, $h_1$ and $\widetilde h_0$ be as in Lemma~\ref{lem:dualweight}, let $\gamma_\infty(s):=L(1-s,\tpi_\infty\otimes\bchi_\infty)/L(s,\pi_\infty\otimes\chi_\infty)$ and
\[
G^\flat(x):=\frac1{2\pi i}\int_{(c)}\widetilde h_0(-s)\,\gamma_\infty(\tfrac12+iT+s)\Big(\frac{X^3}{Mx}\Big)^s\,ds\qquad(x>0,\ c\le0).
\]
Then $G^\flat$ does not depend on $c\le0$, and for all $x>0$ and $j,B\ge0$, uniformly in $T$,
\[
(x\partial_x)^jG^\flat(x)\ll_j\log\cQ,\qquad G^\flat(x)\ll_B(16Mx\cQ^{-\eps})^B\log\cQ.
\]
Moreover, with $\theta:=\eps(\pi\otimes\chi)\,Z_q(\chi)\overline{Z_q(\chi)}^{-1}(Mq^3)^{-iT}H^{2iT}$, which has absolute value one,
\[
\int_{\Rp}\varphi_1^\chi\big(a_1(t)\big)\,h_0(t)\,t^{iT-1/2}\dx t=\theta\,\overline{\int_{\Rp}\varphi_1^\chi\big(a_1(t)\big)\,\overline{G^\flat(t)}\,t^{iT-1/2}\dx t},
\]
that is, $P^T_{h_0}=\theta\,\overline{P^T_{\overline{G^\flat}}}$.
\item[(v)] With $h_2+ih_3:=G^\flat$ and $h_2,h_3$ real,
\[
Z(\varphi^T,\chi,\tfrac12+iT)\ll\log\cQ\sum_{f\in\{h_1,h_2,h_3\}}\ \sup_{\cQ^{-\eps}/2\le Y\le2\cQ^\kappa}|S_f(Y)|+O\big(q^{-1/2}\cQ^{3/4-\kappa/2+\eps}\big),
\]
and $L(\frac12+iT,\pi\otimes\chi)=Z(\varphi^T,\chi,\frac12+iT)/(Z_q(\chi)H^{iT}\Ut(0))$.
\end{enumerate}
\end{lemma}

\begin{proof}
These are Lemma~\ref{lem:local}, Lemma~\ref{lem:int2sum}, Theorem~\ref{thm:gafe}, Lemma~\ref{lem:dualweight} and Theorem~\ref{thm:reflect} for $F=\Q$ and $\omega=\chi|\cdot|^{iT}$, for which $c_\infty=1$, $U_\infty=U$, $\hw=H^{iT}$, $\cC=M$, $\cX=X$ and $\omega((n))=\chi(n)n^{-iT}$. The conductor of $\pi\otimes\chi$ is $Mq^3$, since $q\nmid M$, and $\Lambda(s,\pi\otimes\chi|\cdot|^{iT})=\Lambda(s+iT,\pi\otimes\chi)$ gives $\eps(\pi\otimes\chi|\cdot|^{iT})=\eps(\pi\otimes\chi)(Mq^3)^{-iT}$ and the gamma factor $\gamma_\infty(\frac12+iT+s)$. In (ii), $Z_q(\chi,n)=\chi(n)Z_q(\chi)$ for $(n,q)=1$ and $Z_q(\chi,n)=0$ for $q\mid n$, by Lemma~\ref{lem:gauss}~(i); in (iv) and (v), with $J_m=P^T_{h_m}$ as in Theorem~\ref{thm:reflect}, $\overline{J_2}+i\overline{J_3}=\overline{P^T_{\overline{G^\flat}}}$ as in the proof of Lemma~\ref{lem:reflectTF}, and the bound $(16Mx\cQ^{-\eps})^B$ is proved as there, with $d=1$, so that $2^{3d+1}\cC=16M$.
\end{proof}

For $1+|T|\le q$ this is the vector of the range of small $T$ at level $M$ (Theorem~\ref{thm:explicitQ}~(a)). The archimedean twist $(a,T)$ enters (iv) only through $\gamma_\infty(\frac12+iT+s)$, the gamma factor of $\pi_\infty\otimes\omega_\infty$, whose Stirling bounds are uniform in $a$, and the factor $X^3$ in $G^\flat$ compensates its growth in $T$: on the line $\mathrm{Re}(s)=-B$ the integrand is $\ll_B(Mx)^B(1+|v|)^{3B}|\widetilde h_0(B-iv)|$.

\begin{corollary}[(The exact approximate functional equation over $\Q$)]\label{cor:exactAFEQ}
Let $T\in\R$ and $H>0$, let $h_\natural$ and $\widetilde h_\natural$ be as in Proposition~\ref{prop:exactAFE}, and put, for $c<0$,
\begin{gather*}
\mathsf A(n):=\int_{\Rp}U(z)\Big(1-h_\natural\Big(\frac{Hz}n\Big)\Big)\dx z,\\
\mathsf B(n):=\frac1{2\pi i}\int_{(c)}\widetilde h_\natural(-s)\,\gamma_\infty(\tfrac12+iT+s)\,\Ut(s)\Big(\frac{nH}{Mq^3}\Big)^s\,ds.
\end{gather*}
Then
\[
\Ut(0)\,L(\tfrac12+iT,\pi\otimes\chi)=\sum_{n\ge1}\frac{a(1,n)\chi(n)}{n^{1/2+iT}}\,\mathsf A(n)+\eps(\pi\otimes\chi)\,(Mq^3)^{-iT}\sum_{n\ge1}\frac{a(n,1)\bchi(n)}{n^{1/2-iT}}\,\mathsf B(n).
\]
For $H=\cQ^{3/2}$ we have $\mathsf B(n)=\int_{\Rp}U(z)G_\natural(Hz/n)\dx z$, where $G_\natural$ is defined as $G^\flat$ in Lemma~\ref{lem:twistedQ}~(iv), with $\widetilde h_\natural$ in place of $\widetilde h_0$ and $c<0$.
\end{corollary}

\begin{proof}
This is Proposition~\ref{prop:exactAFE} for $F=\Q$ and $\omega=\chi|\cdot|^{iT}$. By Lemma~\ref{lem:heckeQ}~(iii), $\omega((n))=\chi(n)n^{-iT}$ and $L(\frac12,\pi\otimes\omega)=L(\frac12+iT,\pi\otimes\chi)$; moreover $\eps(\pi\otimes\omega)=\eps(\pi\otimes\chi)(Mq^3)^{-iT}$, the gamma factor of $\pi\otimes\omega$ at $\frac12+s$ is $\gamma_\infty(\frac12+iT+s)$, $\cC Q^3=Mq^3$ and $U_\infty=U$. For $H=\cQ^{3/2}$ we use $X^3/H=H/q^3$ and $\Ut(-s)=\Ut(s)$.
\end{proof}

For $H=\cQ^{3/2}$ and $h_\natural(y)=h(y\cQ^\eps)$ the corollary is the reflection formula $P^T_{h_\natural}=\theta\,\overline{P^T_{\overline{G_\natural}}}$ of Lemma~\ref{lem:twistedQ}~(iv), with $h_\natural$ in place of $h_0$, after both periods are unfolded by Lemma~\ref{lem:twistedQ}~(ii). It contains the gamma factor of $\pi_\infty\otimes\omega_\infty$, the factor $X^3$ of the dual weight, the root number and the factor $(Mq^3)^{-iT}$ of $\theta$.

For $F=\Q$ the dual lattice of Lemma~\ref{lem:keyid} is $\ff=(qM_0)^{-1}\Z$. Every nonzero $\xi\in\ff$ can be written uniquely as $\xi=h/(qd)$ with $d\mid M_0$, $h\in\Z\smallsetminus\{0\}$ and $(h,d)=1$, and then
\begin{equation}\label{eq:mobius}
\widehat\Phi_\fin(\xi)=\prod_{p\mid d}\big(-p^{-1}\big)\prod_{p\mid M,\,p\nmid d}\big(1-p^{-1}\big)=c_M\,\frac{\mu(d)}{d^\ast},\qquad S_\omega(\xi q,n;q)=S_\chi(h\bar d,n;q),
\end{equation}
by the formulas for $\widehat\Phi_p$ in \S\ref{sec:keyid}: for $p\mid d$ we have $v_p(\xi)=-1$, and for $p\mid M$, $p\nmid d$ we have $\xi\in\Z_p$. Let $K\ge4L$ and $L\ge q^\eps$, let $\cK$ (resp.\ $\cL$) be the set of primes in $[K,2K]$ (resp.\ $[L,2L]$) which do not divide $qM$, and $b_k:=\bchi(k)/|\cK|$, $c_l:=\chi(l)/|\cL|$, which is Definition~\ref{def:amplifier} for $F=\Q$, and let $\Phi_\infty\in C_c^\infty([1,2])$ be nonnegative with $\int\Phi_\infty=1$. For $\Lambda>0$ we put
\begin{gather}
\sF^T:=\frac1{c_M\Lambda\sqrt N}\sum_{k,l}b_kc_l\sum_{\substack{\beta\in\Z\\(\beta,M)=1}}\Phi_\infty\Big(\frac\beta\Lambda\Big)\chi(\beta)\sum_{n\ge1}\frac{a(1,n)}{n^{iT}}\,w\Big(\frac nN\Big)e\Big(\frac{kn\,\overline{l\beta}}q\Big),\label{eq:FQ}\\
\sO^T:=\frac1{q\sqrt N}\sum_{k,l}b_kc_l\sum_{d\mid M_0}\frac{\mu(d)}{d^\ast}\sum_{\substack{h\ne0\\(h,d)=1}}\widehat\Phi_\infty\Big(\frac{h\Lambda}{qd}\Big)\sum_{n\ge1}\frac{a(1,n)}{n^{iT}}\,w\Big(\frac nN\Big)S_\chi(h\bar d,kn\bar l;q).\label{eq:OQ}
\end{gather}

\begin{proposition}[(The exact decomposition over $\Q$)]\label{prop:decompQ}
For every $f$ as in Lemma~\ref{lem:int2sum}, every $Y>0$ and every $\Lambda>0$ we have $H^{-iT}S_f(Y)=\sF^T-\sO^T$. All sums are finite or converge absolutely.
\end{proposition}

\begin{proof}
For $F=\Q$ the amplified key identity \eqref{eq:amp} reads
\[
Z_q(\chi,n)=\sum_{k,l}b_kc_l\big(\sR_\Lambda(kn\bar l)-\sD_\Lambda(kn\bar l)\big)\qquad(n\in\Z),
\]
where, by \eqref{eq:mobius}, Lemma~\ref{lem:heckeQ} and $\bpsi_q(x)=e(x)$ for $x\in\Z[1/q]$,
\begin{gather*}
\sR_\Lambda(kn\bar l)=\frac1{c_M\Lambda}\sum_{\substack{\beta\in\Z\\(\beta,M)=1}}\Phi_\infty\Big(\frac\beta\Lambda\Big)\chi(\beta)\,e\Big(\frac{kn\,\overline{l\beta}}q\Big),\\
\sD_\Lambda(kn\bar l)=\frac1q\sum_{d\mid M_0}\frac{\mu(d)}{d^\ast}\sum_{\substack{h\ne0\\(h,d)=1}}\widehat\Phi_\infty\Big(\frac{h\Lambda}{qd}\Big)S_\chi(h\bar d,kn\bar l;q).
\end{gather*}
It is an identity for $Z_q(\chi,n)$ for each $n$ and does not involve the coefficients; inserting it into \eqref{eq:SfYQ} gives the claim.
\end{proof}

The M\"obius inversion of the coprimality condition $(\beta,M)=1$ is thus hidden in the lattice $(qM_0)^{-1}\Z$ and the bounded weights $\mu(d)/d^\ast$. By the reciprocity law of Lemma~\ref{lem:recip}, for $\beta$ coprime to $q$,
\begin{equation}\label{eq:recipQ}
e\Big(\frac{kn\,\overline{l\beta}}q\Big)=e\Big(\frac{kn}{ql\beta}\Big)e\Big(-\frac{kn\,\bar q}{l\beta}\Big),
\end{equation}
where $\bar q$ is an inverse of $q$ modulo $l\beta$. Thus $\sF^T$ is a sum of periods at rational horocycle points of modulus $l\beta$, coprime to $qM$, with the archimedean phase $e(kn/(ql\beta))$ and the twist $n^{-iT}$, and the Voronoi summation formula at level $M$ is applied only to moduli coprime to $M$.

\subsection{The estimates and the bounds}

\begin{theorem}[(The $q$-aspect estimates with an archimedean twist at level $M$)]\label{thm:estQ}
Let $q\nmid M$ be prime, $T\in\R$ with $1+|T|\le q$, and $0<\eps<\frac1{100}$. Let $K,L,\Lambda,N>0$ with $q^\eps\le L$, $4L\le K\le\min(\Lambda,q^{1-\eps})$, $q^{1+\eps}\le N$ and $\Lambda,N\le\cQ^2$. Then, uniformly in $f\in\{h_1,h_2,h_3\}$ and $Y=H/N$:
\begin{enumerate}
\item[(i)] if $KN\le q^{1-\eps}\Lambda L$, then $|\sF^T|\ll\cQ^{O(\eps)}\big(X^{3/2}L\Lambda^{3/2}K^{-1/2}N^{-1/2}+X^{1/2}L^{1/2}\Lambda^{1/4}\big)$;
\item[(ii)] if $KL\le q^{-2\eps}\Lambda$, then $|\sO^T|^2\ll\cQ^{O(\eps)}N/(\Lambda KL)$, and this bound does not depend on $T$.
\end{enumerate}
The implied constants depend only on $\pi$ and $\eps$.
\end{theorem}

\begin{proof}
This is the case $F=\Q$ of Theorem~\ref{thm:estgeneral}, whose proof applies verbatim: the lattices are subgroups of $\Q$, the boxes are intervals, the units are $\pm1$, which pair the Fourier terms $\pm n$, and at the real place Proposition~\ref{prop:bessel} is the bound for the Hankel transforms of the twisted weights $v(y)y^{-iT}$, which follows from the Mellin--Barnes representation of the transforms described after Lemma~\ref{lem:voronoi} and Stirling's formula. In this form the Voronoi formula reads
\[
\sum_{n\ge1}a(1,n)\,e\Big(\frac{an}c\Big)w\Big(\frac nN\Big)=c\sum_\pm\vt_\pm(c)\sum_{n_1\mid c}\sum_{n_2\ge1}\frac{\widetilde a(n_2,n_1)}{n_1n_2}\,S\Big(\overline{aM},\pm n_2;\frac c{n_1}\Big)\,U_w^\pm\Big(\frac{n_1^2n_2N}{c^3M}\Big)
\]
for $(c,M)=1$ and $(a,c)=1$, with $|\vt_\pm(c)|\asymp_\pi1$ and the Hankel transforms $U^\pm_w$ of $w$ attached to $\pi_\infty$ \cite{IT13}, \cite[Lemma 3.5]{Lin21}, \cite[Corollary 6.2]{Ber26}; the correlation sums of Lemma~\ref{lem:corrsums} are those of \cite[Lemma 2]{HN18}.
\end{proof}

For $T=0$, (ii) is \cite[Proposition 2]{HN18}, and (i) is \cite[Proposition 1]{HN18} at level $M$ without the first term of \cite[(3.9)]{HN18}.

\begin{theorem}[(Explicit dependence on the archimedean twist)]\label{thm:explicitQ}
Let $q\nmid M$ be prime and $\chi$ primitive modulo $q$.
\begin{enumerate}
\item[(a)] For $1+|T|\le q$, $L(\frac12+iT,\pi\otimes\chi)\ll_{\pi,\eps}(1+|T|)^3\,q^{3/4-1/36+\eps}$.
\item[(b)] For $1+|T|\le q^{1/17}/2$,
\[
L(\tfrac12+iT,\pi\otimes\chi)\ll_{\pi,\eps}(1+|T|)^{19/18}\,q^{3/4-1/36+\eps}=\big(q(1+|T|)\big)^{3/4-1/36+\eps}(1+|T|)^{1/3-\eps}.
\]
\end{enumerate}
\end{theorem}

\begin{proof}
This is the case $F=\Q$ of Theorem~\ref{thm:general}, applied to $\omega=\chi|\cdot|^{iT}$, for which $\cX(\omega)=1+|T|$ and $L(\frac12,\pi\otimes\omega)=L(\frac12+iT,\pi\otimes\chi)$ by Lemma~\ref{lem:heckeQ}. Explicitly, with $|\Lambda|:=q^\eps KN/(qL)$, Theorem~\ref{thm:estQ} gives
\[
|S_f(Y)|\ll\cQ^{O(\eps)}\Big(\frac{X^3K}{L^{1/2}}+X^{7/8}(KL)^{1/4}q^{1/8}+\frac{q^{1/2}}K\Big),
\]
and the choices $K=q^{5/18}$, $L=q^{1/9}$ in (a), and $K=q^{5/18}X^{-19/18}$, $L=q^{1/9}X^{16/9}$ in (b), make the three terms at most $X^3q^{2/9}$, respectively equal to $X^{19/18}q^{2/9}$.
\end{proof}

\begin{theorem}[(General archimedean twists over $\Q$)]\label{thm:mainQ}
For every unitary Hecke character $\omega$ of $\Q^\times\backslash\A^\times$ whose conductor is a prime $q\nmid M$,
\[
L(\tfrac12,\pi\otimes\omega)\ll_{\pi,\eps}C(\omega)^{3/4-1/36+\eps}.
\]
\end{theorem}

\begin{proof}
By Lemma~\ref{lem:heckeQ}, $\omega=\chi|\cdot|^{iT}$ with $\chi$ of conductor $q$, $L(\frac12,\pi\otimes\omega)=L(\frac12+iT,\pi\otimes\chi)$ and $C(\omega)=q(1+|T|)$. This is Theorem~\ref{thm:hybridF} for $F=\Q$, $C(\pi)=M$ and the Dirichlet character $\chi$, which is a Hecke character of finite order: for $|T|<q^\delta$ the bound comes from Theorem~\ref{thm:explicitQ}~(b), and for $|T|\ge q^\delta$ from the hybrid vector, Corollary~\ref{cor:linF}.
\end{proof}

\begin{remark}[(Concentration of the Hankel transforms at $x\asymp|T|^3$)]\label{rem:concentration}
In the Mellin--Barnes integral for the Hankel transform of $v(y)y^{-iT}$ the integrand is concentrated at $|t+T|\le\cQ^\eps$, where the phase of $G_\pm(\sigma+it)x^{-it}$ has derivative $3\log(|t|/2\pi)-\log x+O(1/|t|)$, by Stirling's formula. Hence for $|T|\ge\cQ^\eps$ one expects the transform to be concentrated at $x\asymp(|T|/2\pi)^3$; for $x\le(|T|/2\pi)^3\cQ^{-\eps}$ this can be seen by moving the contour to the left. Moreover, for a principal series, $G_1(s)/G_0(s)=i\tan(\pi s/2)$ tends to $\mp1$ exponentially fast as $\mathrm{Im}(s)\to\pm\infty$, so that for $|T|\ge\cQ^\eps$ one of the two transforms $U^+$, $U^-$ is negligible. This is why the archimedean conductor $X^3$ appears in the dual sums of $\sF^T$; we use only the upper bounds of Proposition~\ref{prop:bessel}.
\end{remark}

\begin{remark}[(Which conductor the key identity lowers)]\label{rem:lowering}
The key identity lowers the conductor $q$ of the multiplicative twist at the finite place: the phase of modulus $q$ becomes, by \eqref{eq:recipQ}, a phase of modulus $l\beta$ times an archimedean phase. The archimedean twist $n^{-iT}$ is not touched by the reciprocity step, and it reappears after the Voronoi formula as the archimedean conductor $X^3$ of the dual sums. In the hybrid vector of \S\ref{sec:hybrid} the archimedean twist is instead converted into an additive phase by the translation $u_{12}(-c)$, which the product formula combines with the phase of modulus $q$; this is why the hybrid method covers all large $T$ (Remark~\ref{rem:forced}).
\end{remark}

\section{The adeles of \texorpdfstring{$\Q$}{Q}, level \texorpdfstring{$M$}{M}: the hybrid key identity in M\"obius form}\label{sec:hybridQ}

In this section $q\nmid M$ is a prime, $\chi$ is a primitive Dirichlet character modulo $q$, regarded as an adelic character as in Lemma~\ref{lem:heckeQ}, $\delta\in(0,1)$ is fixed and $T\ge\max(2,q^\delta)$. By \S\S\ref{sec:hybrid}--\ref{sec:linF} for $F=\Q$ and $C(\pi)=M$ we have
\[
L(\tfrac12+iT,\pi\otimes\chi)\ll_{\pi,\delta,\eps}(qT)^{3/4-1/36+\eps}.
\]
Here we write the hybrid vector, its twisted first projection and the hybrid key identity over $\A_\Q$ in classical terms. The twisted first projection of the hybrid vector at the height $t$ is an average of the first projection of the non-oscillating vector along $q$ lines of slope $-c$ (Lemma~\ref{lem:horocycles}); the key identity of level $M$ is the Poisson summation formula over $\Q\subset\A_\Q$, in which the M\"obius inversion of the coprimality to the level is hidden in the dual lattice $(qM_0)^{-1}\Z$ (Corollary~\ref{cor:keyidM}); and the sample points of the forced mesh are the rational points $-k\bar q/(l\beta)$ of these lines, at the heights $(qT)^{1/2}k/(l\beta)$ (Lemma~\ref{lem:rational}). We keep the notation of \S\ref{sec:Qgeneral}.

Over $\Q$ the idele class group is $\Rp\times\hZ^\times$, and the torus periods are point values: since $\A^\times=\Q^\times\cdot(\Rp\times\hZ^\times)$ with trivial intersection, and since $y\mapsto\varphi_1^\chi(a_1(y))\chi(y)$ is invariant under $\hZ^\times$ by the argument of Lemma~\ref{lem:element}, we have, for every measurable $\mathsf f$ for which one side converges absolutely,
\begin{equation}\label{eq:pointvalue}
\int_{\Q^\times\backslash\A^\times}\varphi_1^\chi\big(a_1(y)\big)\chi(y)\,\mathsf f(|y|)\dx y=\int_{\Rp}\varphi_1^\chi\big(a_1(t)\big)\,\mathsf f(t)\dx t,
\end{equation}
where $t\in\Rp$ is regarded as an idele with finite components one; that is, the torus period $\Psi_\chi(t)$ of \cite{Ven10,Ber26} is the point value $\varphi_1^\chi(a_1(t))$.

\begin{lemma}[(Exchange of the $q$-adic and the archimedean translations)]\label{lem:exchange}
Let $\varphi\in\pi$, and assume that $W_\varphi$ is right invariant under $u_{12}(\Z_p)$ for all primes $p\ne q$. Then $\varphi_1(g\,u_{12}([x]_q))=\varphi_1(u_{12}(-x)\,g)$ for $g\in\GL_3(\R)$ and $x\in\Z[1/q]$, where $u_{12}(-x)\in\GL_3(\R)$.
\end{lemma}

\begin{proof}
Since $g$ and $u_{12}([x]_q)$ have their nontrivial components at different places, they commute. The product of the components of the rational element $u_{12}(x)\in\GL_3(\Q)$ is $u_{12}(x)$, so that $u_{12}([x]_q)=u_{12}(x)\cdot u_{12}(-x)_\infty\cdot\prod_{p\ne q}u_{12}(-x)_p$, where the subscripts indicate the place, and all these elements commute. By the left invariance \eqref{eq:FW} of $\varphi_1$ under $u_{12}(x)$, $x\in\Q$,
\[
\varphi_1\big(g\,u_{12}([x]_q)\big)=\varphi_1\Big(u_{12}(-x)_\infty\,g\prod_{p\ne q}u_{12}(-x)_p\Big).
\]
For $p\ne q$ we have $x\in\Z_p$, and by \eqref{eq:FW} the right invariance of $W_\varphi$ under $u_{12}(\Z_p)$ implies that of $\varphi_1$. This gives the claim.
\end{proof}

\subsection{The hybrid vector over \texorpdfstring{$\Q$}{Q}}\label{sec:choiceQ}

We fix a nonnegative function $V_0\in C_c^\infty([\frac1{4\pi},\frac1\pi])$ with $V_0(\frac1{2\pi})>0$ and a function $V_1\in C_c^\infty(\Rp)$ with $V_1(1)=1$, and we put
\[
\cQ:=qT,\qquad H:=\cQ^{3/2},\qquad c:=\frac TH.
\]
Let $\Xi^\circ$ be the function on $\GL_2(\R)$ with
\[
\Xi^\circ\left(\begin{pmatrix}y&x\\0&1\end{pmatrix}k\begin{pmatrix}z&0\\0&z\end{pmatrix}\right)=H^{1/2}\,V_0\Big(\frac yH\Big)V_1(z)\,\psi_\infty(x)\qquad(y,z>0,\ x\in\R,\ k\in\SO_2(\R)),
\]
and $\Xi^\circ(g)=0$ if $\det g<0$, as in Definition~\ref{def:twistedvector}, and let $W^\circ_\infty\in\mathcal W(\pi_\infty,\psi_\infty)$ be the Whittaker function with $W^\circ_\infty(\diag(g,1))=\Xi^\circ(g)$ given by Theorem~\ref{thm:kirillov}. We put
\[
W_\infty(g):=W^\circ_\infty\big(g\,u_{12}(-c)\big),
\]
and we let $\varphi^\circ,\varphi\in\pi$ be the vectors with $W_{\varphi^\circ}=W^\circ_\infty\otimes\bigotimes_pW_p$ and $W_\varphi=W_\infty\otimes\bigotimes_pW_p$, so that $\varphi=\pi(u_{12}(-c))\varphi^\circ$ with $u_{12}(-c)\in\GL_3(\R)$. From now on $\varphi$ denotes this vector and $\varphi_1^\chi$ its twisted first projection. Since $a_1(y)u_{12}(-c)=u_{12}(-cy)a_1(y)$ and $\psi_\infty(-cy)=\bpsi_\infty(cy)=e(-cy)$,
\begin{equation}\label{eq:testvectorQ}
W^\circ_\infty\big(a_1(y)\big)=H^{1/2}\,V_0\Big(\frac yH\Big),\qquad W_\infty\big(a_1(y)\big)=H^{1/2}\,V_0\Big(\frac yH\Big)\bpsi_\infty(cy)\qquad(y>0),
\end{equation}
and both vanish for $y<0$.

\begin{remark}\label{rem:choiceQ}
(a) The factor $H^{1/2}$ is an $L^2$-normalization, as in Remark~\ref{rem:choice}~(a), and the right translation by $u_{12}(-c)$ preserves the Kirillov norm.

(b) The vector $W_\infty$ is the case $F=\Q$ of the hybrid vector of \S\ref{sec:choicehyb}, and for $q=1$ it is the vector of \cite[\S3.1]{Sch22}. In the variable $z=y/H$ the translation is by $u_{12}(-T)$, and the twisting character $|\cdot|^{iT}$ has archimedean conductor $\asymp T$; at $q$ the vector is translated by $u_{12}([-u/q]_q)$ and averaged against $\chi_q(u)$. This follows the construction in the proof of \cite[Lemma 5.1.4]{MV10}, see \cite[Lemmas 3.3.2 and 3.3.3]{MV10}, at both ramified places.

(c) In the $q$-aspect the archimedean vector is symmetric (\S\ref{sec:qaspF}), $V_0(z)z^{-1/2}=U(z)$ with $U(1/z)=U(z)$, which makes the reflection step exact. The translation by $u_{12}(-c)$ destroys this symmetry, and the reflection step uses the stationary phase expansion of the archimedean integral, as in Theorem~\ref{thm:AFEhyb}.
\end{remark}

\begin{lemma}[(The twisted first projection along lines)]\label{lem:horocycles}
For $t>0$ we have
\[
\varphi_1^\chi\big(a_1(t)\big)=\frac1q\sum_{u\bmod q}\bchi(u)\,\varphi^\circ_1\Big(u_{12}\Big(\frac uq-ct\Big)a_1(t)\Big)
\]
and
\[
\varphi_1^\chi\big(a_1(t)\big)=Z_q(\chi)\sum_{n\ge1}\chi(n)\,\frac{a(1,n)}n\,W_\infty\big(a_1(nt)\big),
\]
where $u_{12}(u/q-ct)\in\GL_3(\R)$. More generally, $\varphi_1(a_1(t)u_{12}([-u/q]_q))=\varphi_1^\circ(u_{12}(u/q-ct)a_1(t))$ for $u\in\Z$. In particular $\varphi_1^\chi(a_1(t))=0$ for $t>H/\pi$.
\end{lemma}

\begin{proof}
Since $\varphi=\pi(u_{12}(-c))\varphi^\circ$, we have $\varphi_1(g)=\varphi^\circ_1(g\,u_{12}(-c))$. For $u\in\Z$, the elements $u_{12}(-c)\in\GL_3(\R)$ and $u_{12}([-u/q]_q)$ commute, and $a_1(t)u_{12}(-c)=u_{12}(-ct)a_1(t)$. Hence
\[
\varphi_1\Big(a_1(t)\,u_{12}\Big(\Big[-\frac uq\Big]_q\Big)\Big)=\varphi^\circ_1\Big(u_{12}(-ct)a_1(t)\,u_{12}\Big(\Big[-\frac uq\Big]_q\Big)\Big),
\]
and by Lemma~\ref{lem:exchange}, applied to $\varphi^\circ$ with $g=u_{12}(-ct)a_1(t)\in\GL_3(\R)$ and $x=-u/q\in\Z[1/q]$, the right-hand side is
\[
\varphi^\circ_1\Big(u_{12}\Big(\frac uq\Big)u_{12}(-ct)a_1(t)\Big)=\varphi^\circ_1\Big(u_{12}\Big(\frac uq-ct\Big)a_1(t)\Big).
\]
Since the integrand in the definition of $\varphi_1^\chi$ depends only on $u\bmod q$ and $\chi_q(u)=\bchi(u)$, this gives the first equality. The second is Lemma~\ref{lem:twistexp} and Lemma~\ref{lem:gauss}~(i), since $W_\infty(a_1(nt))=0$ for $n<0$, and the last claim follows from the support of $V_0$.
\end{proof}

In the classical coordinates $u_{12}(x)a_1(t)$ of the horocycle, the twisted first projection of $\varphi$ at height $t$ is the average of the first projection of the non-oscillating vector $\varphi^\circ$ at the $q$ points $x=u/q-ct$, $u\bmod q$, which move along lines of slope $-c$ as $t$ varies. The $q$-adic translation by $-u/q$ and the archimedean translation by $-ct$ are two local components of one global unipotent translation, which are linked by the product formula; this link will force the mesh of the Riemann sums in \S\ref{sec:keyidM}.

\subsection{The geometric approximate functional equation over \texorpdfstring{$\Q$}{Q}}\label{sec:gafeQ}

Over $\Q$ the statements of \S\ref{sec:hybrid} take the following explicit form. By \eqref{eq:pointvalue}, the torus period of \S\ref{sec:hybrid} is the point value $\Psi_\chi(t)=\varphi_1^\chi(a_1(t))$, so that the periods of \S\ref{sec:hybrid} are
\[
P_f=\int_{\Rp}\varphi_1^\chi\big(a_1(t)\big)f(t)\,t^{iT-1/2}\dx t,\qquad S_f(Y)=P_{f(\cdot)g(\cdot/Y)},
\]
and for $F=\Q$ the archimedean integrals of \S\ref{sec:hybrid} are
\begin{gather*}
I_T(s):=\int_{\Rp}V_0(z)\,e(-Tz)\,z^{s+iT-1/2}\dx z,\\
J_T[f](\lambda):=\int_{\Rp}V_0(z)\,e(-Tz)\,z^{iT-1/2}f(\lambda z)\dx z.
\end{gather*}

\begin{theorem}[(The local zeta integrals, the geometric approximate functional equation and the reflection step over $\Q$)]\label{thm:gafeQ}
Let $\varphi$ be the vector of \S\ref{sec:choiceQ}, and let $\cD_j=\sum_{i\le2j}d_{i,j}(y\partial_y)^i$, $\cT_A=\sum_{0\le j<A}T^{-j}\cD_j$, $\cD_j^-$, $\cT_A^-$ and the class $\sC$ be as in \S\ref{sec:hybrid} for $F=\Q$.
\begin{enumerate}
\item[(i)] We have $Z(\varphi,\chi,s)=Z_q(\chi)L(s,\pi\otimes\chi)Z_\infty(W_\infty,\chi_\infty,s)$ and
\[
Z_\infty(W_\infty,\chi_\infty,\tfrac12+iT+s)=H^{s+iT}I_T(s),
\]
where $I_T$ is entire with $|I_T(\sigma+iv)|\ll_\sigma T^{-1/2}(1+|v|)^{1/2}$ for $\sigma$ in compact sets and $v\in\R$.
\item[(ii)] Put $c_T:=2\pi\,e^{-\pi i/4}\,(2\pi e)^{-iT}\,V_0(\frac1{2\pi})$. For every $A\ge1$, every smooth $f$ on $\Rp$ and every $\lambda>0$
\[
J_T[f](\lambda)=c_T\,T^{-1/2}\,(\cT_Af)\Big(\frac\lambda{2\pi}\Big)+O_A\Big(T^{-A}\sum_{i\le2A}\sup_{\lambda/(4\pi)\le y\le\lambda/\pi}\big|(y\partial_y)^if(y)\big|\Big),
\]
and $I_T(0)=J_T[1](1)=c_T\,T^{-1/2}+O(T^{-3/2})$, so that
\[
Z_q(\chi)\,Z_\infty(W_\infty,\chi_\infty,\tfrac12+iT)=\frac{\tau(\bchi)}q\,H^{iT}\big(c_T\,T^{-1/2}+O(T^{-3/2})\big).
\]
\item[(iii)] (The geometric approximate functional equation) For fixed $\kappa>0$,
\[
Z(\varphi,\chi,\tfrac12+iT)=\int_{\Rp}\varphi_1^\chi\big(a_1(t)\big)\Big(h\Big(\frac t{\cQ^\kappa}\Big)-h\Big(\frac t{\cQ^{-\kappa}}\Big)\Big)t^{iT-1/2}\dx t+O\big(\cQ^{1/4-\kappa/2+\eps}\big).
\]
\item[(iv)] (The reflection step) Let $0<\eps<\kappa$, let $h_0$, $h_1$ and $\widetilde h_0$ be as in Lemma~\ref{lem:dualweight} with $\cQ=qT$, let $\gamma_\infty(s)=L(1-s,\tpi_\infty\otimes\bchi_\infty)/L(s,\pi_\infty\otimes\chi_\infty)$, and put
\[
G(x):=\frac1{2\pi i}\int_{(c)}\widetilde h_0(-s)\,\gamma_\infty(\tfrac12+iT+s)\Big(\frac{T^3}{4\pi^2Mx}\Big)^s\,ds\qquad(x>0,\ c\le0).
\]
Then $G$ does not depend on $c\le0$, and $(x\partial_x)^jG(x)\ll_{j,B}(C_Mx\cQ^{-\eps})^B\log\cQ$ for all $x>0$ and $j,B\ge0$, with $C_M:=64\pi^2M$. Let $A\ge10(1+1/\delta)+2$, $\Phi:=\overline{\cT_A^-G}$ and $\Psi:=\sum_{k<A}(\mathrm{id}-\cT_A)^k\Phi$. Then $\Psi\in\sC$ for $\cQ$ large, $(y\partial_y)^j\Psi(y)\ll_{j,B}(C_My\cQ^{-\eps})^B\log\cQ$ for all $y>0$ and $j,B\ge0$, and
\[
\Big|\int_{\Rp}\varphi_1^\chi\big(a_1(t)\big)\,h_0(t)\,t^{iT-1/2}\dx t\Big|\le\Big|\int_{\Rp}\varphi_1^\chi\big(a_1(t)\big)\,\Psi(t)\,t^{iT-1/2}\dx t\Big|+O\big(\cQ^{-8}\big).
\]
Consequently
\[
Z(\varphi,\chi,\tfrac12+iT)\ll\log\cQ\sum_{f\in\{h_1,\Psi\}}\ \sup_{\cQ^{-\eps}/2\le Y\le2\cQ^\kappa}|S_f(Y)|+O\big(\cQ^{1/4-\kappa/2+\eps}\big).
\]
\end{enumerate}
\end{theorem}

\begin{proof}
For $F=\Q$ we have $d=r_1=1$, $r_2=0$, $\cC=M$, $H_\infty=H$, $V_{0,\infty}=V_0$ and $z_\infty=\frac1{2\pi}$, and the torus periods are point values. Hence (i) is Lemma~\ref{lem:localhyb}, (ii) is Proposition~\ref{prop:SP} and Theorem~\ref{thm:hybridreduction}~(a), where $\tau(\chi_q)=\sum_u\bchi(u)e(u/q)=\tau(\bchi)$, (iii) is Theorem~\ref{thm:gafehyb}, and (iv) is Lemma~\ref{lem:dualweighthyb} and Theorem~\ref{thm:AFEhyb}, since $T^{3d}/(\cC(2\pi)^{2d}x)=T^3/(4\pi^2Mx)$, $C_{F,\pi}=2^{3d+1}(2\pi)^{2d}\cC=64\pi^2M$ and $10(d+1/\delta)+2=10(1+1/\delta)+2$.
\end{proof}

The stationary phase constant $c_T$ is that of \cite[Lemma 14]{Sch22}. In the proof of Theorem~\ref{thm:AFEhyb} the error term in (iv) is $\ll\cQ^{3/2}T^{-A}$, and since $\cQ=qT\le T^{1+1/\delta}$ it is $O(\cQ^{-8})$ for $A\ge10(1+1/\delta)+2$, and $O(\cQ^{-9})$ for $A\ge11(1+\delta)/\delta$.

\subsection{The periods as sums of products of local integrals}

Let $0<\eps<\kappa$, $f\in\{h_1,\Psi\}$ and $\cQ^{-\eps}/2\le Y\le2\cQ^\kappa$, and put
\[
N:=\frac HY\in\big[\cQ^{3/2-\kappa}/2,\,2\cQ^{3/2+\eps}\big],\qquad\rho_Y(r):=f(r)\,g\Big(\frac rY\Big)r^{-1/2}.
\]
For $n\ge1$ and $x>0$ we put
\[
\Omega(n,x):=f\Big(\frac Yx\Big)\,g\Big(\frac1x\Big)\,V_0\Big(\frac n{Nx}\Big),\qquad\psi_n(x):=x^{-1/2-iT}\,\Omega(n,x)\,\bpsi_\infty\Big(\frac{Tn}{Nx}\Big),
\]
and $\psi_n(x):=0$ for $x\le0$. Then $\psi_n\in C_c^\infty([\frac12,1])$, and $\psi_n\ne0$ only for $\frac N{8\pi}\le n\le\frac N\pi$.

\begin{lemma}[(The period as a sum of products of local integrals)]\label{lem:xformQ}
We have
\begin{equation}\label{eq:xformQ}
S_f(Y)=\int_{\Rp}\varphi_1^\chi\big(a_1(t)\big)\rho_Y(t)\,t^{iT}\dx t=N^{1/2}\,Y^{iT}\sum_{n\ge1}\frac{a(1,n)}n\,Z_q(\chi,n)\int_\R\psi_n(x)\,dx.
\end{equation}
\end{lemma}

\begin{proof}
The first equality is the definition. By Lemma~\ref{lem:horocycles} and Lemma~\ref{lem:gauss}~(i),
\[
S_f(Y)=\sum_{n\ge1}\frac{a(1,n)}n\,Z_q(\chi,n)\int_{\Rp}\rho_Y(t)\,t^{iT}\,W_\infty\big(a_1(nt)\big)\dx t.
\]
We substitute $t=Y/x$, so that $\dx t=x^{-1}dx$, $\rho_Y(Y/x)=f(Y/x)g(1/x)(Y/x)^{-1/2}$ and, by \eqref{eq:testvectorQ} with $cY=T/N$ and $Y/H=1/N$,
\[
W_\infty\Big(a_1\Big(\frac{nY}x\Big)\Big)=H^{1/2}\,V_0\Big(\frac n{Nx}\Big)\bpsi_\infty\Big(\frac{Tn}{Nx}\Big).
\]
Collecting $H^{1/2}(Y/x)^{iT-1/2}x^{-1}=N^{1/2}Y^{iT}x^{-1/2-iT}$ gives \eqref{eq:xformQ}. The supports follow from those of $g$ and $V_0$.
\end{proof}

This is the case $F=\Q$ of Lemma~\ref{lem:xform}, where over $\A_\Q$ the fundamental domain $\Rp\times\hZ^\times$ replaces the smooth partition of unity for the units, and $\int\psi_n=(n/N)\cM_\Omega(n)$ with the archimedean integral $\cM_\Omega(n)$ of \cite[\S4.1]{Sch22} (\S\ref{sec:hybridone}). By Lemmas~\ref{lem:horocycles} and~\ref{lem:xformQ},
\begin{equation}\label{eq:lines-average}
S_f(Y)=\frac1q\sum_{u\bmod q}\bchi(u)\int_{\Rp}\rho_Y(t)\,t^{iT}\,\varphi^\circ_1\Big(u_{12}\Big(\frac uq-ct\Big)a_1(t)\Big)\dx t,
\end{equation}
so that $S_f(Y)$ is the average of $\varphi^\circ_1$ over the $q$ segments $\{u_{12}(u/q-ct)a_1(t):t\in[Y,2Y]\}$. We have therefore to study the products
\[
Z_q(\chi,n)\int_\R\psi_n(x)\,dx=\int_{\R\times\Z_q}\psi_n(x)\,\bchi_q(x')\,\bpsi_q\Big(\frac{n\bar x'}q\Big)\,dx\,dx'
\]
of the inverted archimedean and $q$-adic local integrals of the Fourier terms, where we used Lemma~\ref{lem:gauss}~(iii). The archimedean integrand has the phase $\bpsi_\infty(Tn/(Nx))$, and the $q$-adic one the phase $\bpsi_q(n\bar x'/q)$; both are additive characters at $n$ times the inverse of the integration variable. We recall the reciprocity law.

\begin{lemma}[(Reciprocity over $\Q$)]\label{lem:recipQ}
Let $n\in\Z$ and $b\ge1$ with $q\nmid b$, and let $\bar q$ be an inverse of $q$ modulo $b$. Then
\[
e\Big(\frac{n\bar b}q\Big)=\bpsi_\infty\Big(-\frac n{qb}\Big)\prod_{p\mid b}\bpsi_p\Big(-\frac n{qb}\Big)=e\Big(\frac n{qb}\Big)\,e\Big(-\frac{n\bar q}b\Big).
\]
\end{lemma}

\subsection{The hybrid key identity of level \texorpdfstring{$M$}{M}}\label{sec:keyidM}

We use the sampling functions of \S\ref{sec:keyid}: $\Phi_p:=\mathbf 1_{\Z_p}$ for $p\nmid qM$, $\Phi_p:=\mathbf 1_{\Z_p^\times}$ for $p\mid M$, and $\Phi_\fin:=\bigotimes_{p\ne q}\Phi_p$, so that
\[
\widehat\Phi_p=\mathbf 1_{\Z_p}\quad(p\nmid qM),\qquad\widehat\Phi_p=\mathbf 1_{\Z_p}-p^{-1}\,\mathbf 1_{p^{-1}\Z_p}\quad(p\mid M),\qquad c_M:=\widehat\Phi_\fin(0)=\prod_{p\mid M}\big(1-p^{-1}\big),
\]
and we put $d^\ast:=\prod_{p\mid d}(p-1)$ for $d\mid M_0$. For $\Lambda>0$ the Fourier transform of $x\mapsto\psi_n(x/\Lambda)$ is $\xi\mapsto\Lambda\widehat{\psi_n}(\xi\Lambda)$, with $\widehat{\psi_n}(\xi)=\int_\R\psi_n(x)e(-\xi x)\,dx$.

\begin{lemma}[(The hybrid key identity on the adeles of $\Q$) {\cite[Lemma 3.9]{Lin21}}, {\cite[Lemma 18]{Sch22}}]\label{lem:keyidQ}
For every $n\ge1$, $m\in\Z_q$ and $\Lambda>0$,
\begin{equation}\label{eq:keyidQ}
Z_q(\chi,m)\int_\R\psi_n(x)\,dx=\sR_n(m;\Lambda)-\sD_n(m;\Lambda),
\end{equation}
where
\begin{gather*}
\sR_n(m;\Lambda):=\frac1{c_M\Lambda}\sum_{\beta\in\Q}\psi_n\Big(\frac\beta\Lambda\Big)\Phi_\fin(\beta)\,\bchi_q(\beta)\,\bpsi_q\Big(\frac{m\bar\beta}q\Big),\\
\sD_n(m;\Lambda):=\frac1{c_Mq}\sum_{\xi\in\Q^\times}\widehat{\psi_n}(\xi\Lambda)\,\widehat\Phi_\fin(\xi)\,S_\chi(\xi q,m;q).
\end{gather*}
In the Riemann sum $\sR_n(m;\Lambda)$ the element $\beta$ runs over the positive integers coprime to $qM$ with $\beta/\Lambda\in[\frac12,1]$, and in the dual sum $\sD_n(m;\Lambda)$ the element $\xi$ runs over the nonzero elements of $(qM_0)^{-1}\Z$.
\end{lemma}

\begin{proof}
We apply the Poisson summation formula \eqref{eq:Poisson} to $\Phi:=\psi_n(\cdot/\Lambda)\otimes\Phi_\fin\otimes\Phi_q$, where $\Phi_q(x):=\bchi_q(x)\bpsi_q(m\bar x/q)$ for $x\in\Z_q$ and $\Phi_q(x):=0$ otherwise, as in the proof of Lemma~\ref{lem:keyid}. The function $\Phi_q$ is invariant under $q\Z_q$, its Fourier transform is $S_\chi(\xi q,m;q)/q$ for $\xi\in q^{-1}\Z_q$ and vanishes otherwise, and the term $\xi=0$ is $c_M\Lambda\,Z_q(\chi,m)\int\psi_n$ by Lemma~\ref{lem:gauss}~(iii). The sample points are positive since $\psi_n$ vanishes on $(-\infty,0]$.
\end{proof}

\begin{corollary}[(The hybrid key identity of level $M$)]\label{cor:keyidM}
For every $n\ge1$, $m\in\Z$ and $\Lambda>0$, the two sums of \eqref{eq:keyidQ} are
\begin{gather}
\sR_n(m;\Lambda)=\frac1{c_M\Lambda}\sum_{\substack{\beta\ge1\\(\beta,M)=1}}\psi_n\Big(\frac\beta\Lambda\Big)\chi(\beta)\,e\Big(\frac{m\bar\beta}q\Big),\label{eq:keyidM}\\
\sD_n(m;\Lambda)=\frac1q\sum_{d\mid M_0}\frac{\mu(d)}{d^\ast}\sum_{\substack{h\in\Z\smallsetminus\{0\}\\(h,d)=1}}\widehat{\psi_n}\Big(\frac{h\Lambda}{qd}\Big)S_\chi(h\bar d,m;q).\label{eq:keyidM2}
\end{gather}
\end{corollary}

\begin{proof}
By Lemma~\ref{lem:heckeQ} and \eqref{eq:mobius}: $\bchi_q(\beta)=\chi(\beta)$ and $\bpsi_q(m\bar\beta/q)=e(m\bar\beta/q)$ for $\beta\in\Z$; every nonzero $\xi\in(qM_0)^{-1}\Z$ is uniquely $\xi=h/(qd)$ with $d\mid M_0$ and $(h,d)=1$, and then $\widehat\Phi_\fin(\xi)=c_M\mu(d)/d^\ast$ and $S_\chi(\xi q,m;q)=S_\chi(h\bar d,m;q)$.
\end{proof}

The identity holds for every mesh. The key point is that one mesh makes the archimedean and the $q$-adic phases of the samples cancel.

\begin{corollary}[(The forced mesh)]\label{cor:forcedQ}
Let $k,l\ge1$ be coprime to $q$, put $m:=kn\bar l$ and
\[
\Lambda=\Lambda_{k,l}:=\frac kl\,\Lambda_0,\qquad\Lambda_0:=\frac N{qT}.
\]
Then the Riemann sum $\sR_n(m;\Lambda_{k,l})$ of \eqref{eq:keyidM} equals
\[
\frac1{c_M\Lambda_{k,l}}\sum_{\substack{\beta\ge1\\(\beta,qM)=1}}\chi(\beta)\Big(\frac\beta{\Lambda_{k,l}}\Big)^{-1/2-iT}\Omega\Big(n,\frac\beta{\Lambda_{k,l}}\Big)\,e\Big(-\frac{kn\bar q}{l\beta}\Big),
\]
where $\bar q$ is an inverse of $q$ modulo $l\beta$. For $M=1$ and $k=l=1$ this is Lin's key identity \cite[Lemma 3.9]{Lin21} (Lemma~\ref{lem:Linkeyid}).
\end{corollary}

\begin{proof}
For $\beta\ge1$ coprime to $q$ the archimedean phase of the sample is
\[
\bpsi_\infty\big(Tn\Lambda_{k,l}/(N\beta)\big)=e\big(-kn/(ql\beta)\big).
\] By Lemma~\ref{lem:recipQ} with $kn$ and $l\beta$ in place of $n$ and $b$, and since $\bar l\bar\beta\equiv\overline{l\beta}\bmod q$,
\[
e\Big(\frac{kn\bar l\bar\beta}q\Big)=e\Big(\frac{kn}{ql\beta}\Big)\,e\Big(-\frac{kn\bar q}{l\beta}\Big),
\]
and the two archimedean phases cancel.
\end{proof}

\begin{remark}[(The mesh is forced by the product formula)]\label{rem:forcedQ}
For a general mesh the sample at $\beta$ carries the phase $e(m\bar\beta/q)\bpsi_\infty(Tn\Lambda/(N\beta))$, the product of an additive character of modulus $q$ and an archimedean phase. The reciprocity law combines them into an additive character of modulus $l\beta$, which is what the Voronoi summation formula needs, if and only if $T\Lambda/N=k/(ql)$, that is, $\Lambda=\Lambda_{k,l}$; this is the case $F=\Q$ of Remark~\ref{rem:forced}. In the $q$-aspect (Proposition~\ref{prop:decompQ}) the mesh is a free parameter and the leftover phase $e(kn/(ql\beta))$ is non-oscillating for $ql\beta\gg KN$; in the hybrid aspect it would oscillate, and it is cancelled instead. Over $\A_\Q$ the number $\Lambda_0=N/(qT)$ of sample points per unit mesh is the ratio of the length $N$ of the sum to the conductor $qT$ of $\chi|\cdot|^{iT}$.
\end{remark}

The forced mesh has the following geometric meaning, in terms of the lines of Lemma~\ref{lem:horocycles}.

\begin{lemma}[(The samples are rational horocycle points)]\label{lem:rational}
Let $k,l,\beta\ge1$ with $(l\beta,q)=1$, let $\bar q$ be an inverse of $q$ modulo $l\beta$, let $\overline{l\beta}$ be an inverse of $l\beta$ modulo $q$, and put
\[
t_\beta:=\frac{kH}{qTl\beta}=\frac{(qT)^{1/2}k}{l\beta}.
\]
\begin{enumerate}
\item[(i)] $k\overline{l\beta}/q-ct_\beta\equiv-k\bar q/(l\beta)\bmod1$; that is, the point of the line $x=u/q-ct$ with $t=t_\beta$ and $u=k\overline{l\beta}$ is the rational point $-k\bar q/(l\beta)$ of denominator dividing $l\beta$. Consequently
\[
\varphi_1\Big(a_1(t_\beta)\,u_{12}\Big(\Big[-\frac{k\overline{l\beta}}q\Big]_q\Big)\Big)=\varphi^\circ_1\Big(u_{12}\Big(-\frac{k\bar q}{l\beta}\Big)a_1(t_\beta)\Big).
\]
\item[(ii)] With $x:=\beta/\Lambda_{k,l}$ we have $Y/x=t_\beta$, and
\[
\sum_{n\ge1}\frac{a(1,n)}n\,\Omega(n,x)\,e\Big(-\frac{kn\bar q}{l\beta}\Big)=H^{-1/2}f(t_\beta)\,g\Big(\frac{t_\beta}Y\Big)\,\varphi^\circ_1\Big(u_{12}\Big(-\frac{k\bar q}{l\beta}\Big)a_1(t_\beta)\Big).
\]
\end{enumerate}
\end{lemma}

\begin{proof}
(i) We have $ct_\beta=k/(ql\beta)$. Write $l\beta\,\overline{l\beta}=1+qj$ with $j\in\Z$. Then $qj\equiv-1\bmod l\beta$, so that $j\equiv-\bar q\bmod l\beta$, and
\[
\frac{k\overline{l\beta}}q-\frac k{ql\beta}=\frac{k(l\beta\,\overline{l\beta}-1)}{ql\beta}=\frac{kj}{l\beta}\equiv-\frac{k\bar q}{l\beta}\bmod1.
\]
The second claim follows from Lemma~\ref{lem:horocycles}, since $\varphi^\circ_1(u_{12}(z)a_1(t))$ depends only on $z\bmod1$, by the expansion \eqref{eq:phi0-expansion} below. (ii) We have $Y/x=Y\Lambda_{k,l}/\beta=t_\beta$ and $g(1/x)=g(t_\beta/Y)$. By \eqref{eq:FW} and Lemma~\ref{lem:addtwist}, for $z\in\R$ and $t>0$,
\begin{equation}\label{eq:phi0-expansion}
\varphi^\circ_1\big(u_{12}(z)a_1(t)\big)=\sum_{n\ge1}\psi_\infty(nz)\,\frac{a(1,n)}n\,W^\circ_\infty\big(a_1(nt)\big)=H^{1/2}\sum_{n\ge1}\psi_\infty(nz)\,\frac{a(1,n)}n\,V_0\Big(\frac{nt}H\Big),
\end{equation}
and for $z=-k\bar q/(l\beta)$ and $t=t_\beta=Y/x$ we have $\psi_\infty(nz)=e(-kn\bar q/(l\beta))$ and $V_0(nt/H)=V_0(n/(Nx))$.
\end{proof}

\begin{remark}[(Comparison with the $q$-aspect)]\label{rem:rational}
In the $q$-aspect (Remark~\ref{rem:horocyclesums}) the sample at $\beta$ is the period of $\varphi_1$ along the horocycle through the rational point $-\bar q/\beta$, translated by $u_{12}(1/(q\beta))$, and the heights are integrated over a dyadic window independently of $\beta$. In the hybrid aspect the archimedean translation $u_{12}(-ct)$ of the test vector supplies, at the height $t_\beta$, exactly the compensating translation $u_{12}(-k/(ql\beta))$. The sample points are therefore the rational points of the lines of Lemma~\ref{lem:horocycles}, and their heights $t_\beta$ are inversely proportional to their denominators $l\beta$. In the classical upper half plane these are the points $k(-\bar q+i(qT)^{1/2})/(l\beta)$.
\end{remark}

\subsection{Amplification and the exact decomposition}\label{sec:ampQ}

As in \S\ref{sec:amphyb}, we choose $K,L$ with $\cQ^\eps\le L$ and $\cQ^\eps L\le K\le\cQ^{1-\eps}$, we let $\cK$ (resp.\ $\cL$) be the set of primes in $[K,2K]$ (resp.\ $[L,2L]$) which do not divide $qM$, and, following Lin's normalization \cite[(15)]{Lin21}, we put
\[
c_{k,l}:=C_0\,\frac kl\qquad(k\in\cK,\ l\in\cL),\qquad C_0:=\Big(\sum_{k\in\cK}k\sum_{l\in\cL}l^{-1}\Big)^{-1},
\]
so that $\sum_{k,l}c_{k,l}=1$, $C_0K^2\ll(\log\cQ)^2$ by the prime number theorem, and $c_{k,l}/\Lambda_{k,l}=C_0/\Lambda_0$.

\begin{lemma}[(The amplified key identity) {\cite[(12)]{Lin21}}]\label{lem:ampQ}
For every $n\ge1$,
\[
Z_q(\chi,n)\int_\R\psi_n=\sum_{k,l}c_{k,l}\,\bchi(k)\chi(l)\,Z_q(\chi,kn\bar l)\int_\R\psi_n,
\]
and each term is given by \eqref{eq:keyidQ}, \eqref{eq:keyidM} and \eqref{eq:keyidM2} with $m=kn\bar l$ and $\Lambda=\Lambda_{k,l}$, whose Riemann sum is described in Corollary~\ref{cor:forcedQ}.
\end{lemma}

\begin{proof}
By Lemma~\ref{lem:gauss}~(i), $Z_q(\chi,kn\bar l)=\chi(k)\bchi(l)Z_q(\chi,n)$, and $\sum c_{k,l}=1$.
\end{proof}

\begin{remark}[(The amplifier as a rational translation at all places)]\label{rem:ampQ}
The rational number $k/l$ acts at $q$ by the torus translation $u\mapsto uk\bar l$, under which $Z_q(\chi,\cdot)$ transforms by $\chi(k)\bchi(l)$ (Remark~\ref{rem:torus}), compensated by the weights $\bchi(k)\chi(l)$, at the real place by rescaling the mesh from $\Lambda_0$ to $\Lambda_0k/l$, and at the prime $l$ by producing the modulus $l\beta$ of the phase; by Lemma~\ref{lem:rational}, it replaces the rational points $-\bar q/\beta$ at the heights $(qT)^{1/2}/\beta$ by the points $-k\bar q/(l\beta)$ at the heights $(qT)^{1/2}k/(l\beta)$. This is the role of the measure $\sigma$ in \cite[\S1.3]{Ven10} and \cite[\S2.5.3]{MV10}.
\end{remark}

\begin{proposition}[(The exact decomposition of the periods)]\label{prop:decompM}
We have $S_f(Y)=\sF-\sO$, where
\begin{align*}
\sF&:=\frac{N^{1/2}Y^{iT}}{c_M}\sum_{k,l}\frac{c_{k,l}\,\bchi(k)\chi(l)}{\Lambda_{k,l}}\sum_{\substack{\beta\ge1\\(\beta,qM)=1}}\chi(\beta)\Big(\frac\beta{\Lambda_{k,l}}\Big)^{-1/2-iT}\cV(\beta;k,l),\\
\cV(\beta;k,l)&:=\sum_{n\ge1}\frac{a(1,n)}n\,\Omega\Big(n,\frac\beta{\Lambda_{k,l}}\Big)e\Big(-\frac{kn\bar q}{l\beta}\Big),\\
\sO&:=\frac{N^{1/2}Y^{iT}}q\sum_{k,l}c_{k,l}\,\bchi(k)\chi(l)\sum_{d\mid M_0}\frac{\mu(d)}{d^\ast}\sum_{\substack{h\ne0\\(h,d)=1}}\sum_{n\ge1}\frac{a(1,n)}n\,\widehat{\psi_n}\Big(\frac{h\Lambda_{k,l}}{qd}\Big)S_\chi(h\bar d,kn\bar l;q),
\end{align*}
with $\bar q$ an inverse of $q$ modulo $l\beta$. All sums are finite or converge absolutely. Moreover
\begin{equation}\label{eq:F-horocycle}
\sF=\frac1{c_M}\sum_{k,l}c_{k,l}\,\bchi(k)\chi(l)\sum_{\substack{\beta\ge1\\(\beta,qM)=1}}\frac{\chi(\beta)}\beta\,\rho_Y(t_\beta)\,t_\beta^{iT}\,\varphi^\circ_1\Big(u_{12}\Big(-\frac{k\bar q}{l\beta}\Big)a_1(t_\beta)\Big),
\end{equation}
with $t_\beta=(qT)^{1/2}k/(l\beta)$ as in Lemma~\ref{lem:rational}.
For general $M$, $\sF$ and $\sO$ are the sums of Proposition~\ref{prop:decomphyb} for $F=\Q$ and $C(\pi)=M$, after the terms with $\pm n$ there are combined.
\end{proposition}

\begin{proof}
We insert Lemma~\ref{lem:ampQ} into \eqref{eq:xformQ} and use Corollaries~\ref{cor:keyidM} and~\ref{cor:forcedQ}. For fixed $k$, $l$ and $\beta$ only $n\asymp N$ contribute, the sums over $k$, $l$ and $\beta$ are finite, and the sum over $h$ converges rapidly since $\psi_n\in C_c^\infty(\R)$. For \eqref{eq:F-horocycle} we insert Lemma~\ref{lem:rational}~(ii) with $x=\beta/\Lambda_{k,l}$ into $\sF$. Since $x^{-1/2-iT}=(t_\beta/Y)^{1/2+iT}$ and $f(t_\beta)g(t_\beta/Y)=\rho_Y(t_\beta)t_\beta^{1/2}$, the term at $\beta$ is
\[
\frac{N^{1/2}Y^{iT}}{c_M\Lambda_{k,l}}\Big(\frac{t_\beta}Y\Big)^{1/2+iT}H^{-1/2}\rho_Y(t_\beta)\,t_\beta^{1/2}\,\chi(\beta)\,\varphi^\circ_1(\ldots)=\frac{t_\beta}{c_MY\Lambda_{k,l}}\,\rho_Y(t_\beta)\,t_\beta^{iT}\,\chi(\beta)\,\varphi^\circ_1(\ldots),
\]
by $N^{1/2}H^{-1/2}Y^{-1/2}=Y^{-1}$, and $t_\beta/(Y\Lambda_{k,l})=1/\beta$. The last claim follows by comparing the constructions: for $F=\Q$ the class group is trivial, $c_F=c_M$, $\alpha=q$, $\fa=\Z$, the dual lattice is $(qM_0)^{-1}\Z$, and the smooth partition of unity of Lemma~\ref{lem:partition} is $\Upsilon=\frac12$, whose two halves give the terms $\pm n$.
\end{proof}

In $\sF$ the archimedean oscillation has disappeared from the sum over $n$: by \eqref{eq:F-horocycle}, $\sF$ is a sum of values of the non-oscillating form $\varphi^\circ_1$ at the rational horocycle points of Lemma~\ref{lem:rational}, with moduli $l\beta$ coprime to $M$ of size $\asymp L\Lambda_{k,l}\asymp NK/\cQ$, and the $T$-aspect is carried by the factor $\chi(\beta)t_\beta^{iT}$. To the sum over $n$ the Voronoi summation formula for level $M$ and moduli coprime to $M$ applies \cite{IT13}, \cite[Corollary 6.2]{Ber26}. In $\sO$ the archimedean factor is the Fourier transform $\widehat{\psi_n}$ of the oscillating integrand, and the $q$-adic factor is a twisted Kloosterman sum, whose complete correlation sums are evaluated exactly in Lemma~\ref{lem:corr}. The two sums are estimated in \S\ref{sec:linQ}.

\subsection{Concluding remarks}

\begin{remark}[(From $\A_F$ to $\A_\Q$)]\label{rem:FtoQ}
Compared with \S\ref{sec:hybrid}, the following features disappear over $\Q$. The idele class group is $\Rp\times\hZ^\times$, so that the torus periods are point values \eqref{eq:pointvalue} and no smooth partition of unity for the units is needed: the units $\pm1$ act on the Fourier terms through the sign, which the test vector kills, and on the sample points through the sign, which the support of $\psi_n$ excludes. The class group and the different are trivial, so that $c_F=c_M$ and the moduli after the reciprocity step are exactly $l\beta$. There is one archimedean place, so that the box is a positive number rather than an element of $F_\infty^\times$, and the archimedean local integral is a stationary phase integral in one variable; in particular no complex Bessel transforms occur. What remains is the level, which enters through $\Phi_\fin$, the factor $M^{-s}$ in the dual weight and the Voronoi summation formula.
\end{remark}

\begin{remark}[(Sparse rational horocycle points)]\label{rem:sparse}
By \eqref{eq:F-horocycle}, the discretization replaces the average \eqref{eq:lines-average} of $\varphi^\circ_1$ along the $q$ segments $x=u/q-ct$, $t\in[Y,2Y]$, by a weighted sum of its values at the rational points $-k\bar q/(l\beta)$ of these segments, at the heights $t_\beta=(qT)^{1/2}k/(l\beta)\asymp Y$, with denominators $l\beta\asymp(qT)^{1/2}K/Y\asymp NK/\cQ$, which for the choice of parameters in \S\ref{sec:linQ} are at most $\cQ^{7/9+O(\eps)}$, as in the $q$-aspect (Remark~\ref{rem:horocycleF}). As there, this is a sparse horocycle sum in the spirit of \cite[\S3.1]{Ven10}, now with points whose heights are tied to their denominators. It would be interesting to analyze $\sF$ directly from this point of view.
\end{remark}

\section{The adeles of \texorpdfstring{$\Q$}{Q}, level \texorpdfstring{$M$}{M}: Lin's estimates, the \texorpdfstring{$t$}{t}-aspect and moduli dividing the level}\label{sec:linQ}

In this section we prove Lin's estimates at level $M$ in their sharp form, also for the trivial character, and we obtain the following uniform bound over all Hecke characters of conductor $1$ or a prime not dividing the level.

\begin{theorem}[(All Hecke characters of conductor $1$ or a prime not dividing $M$)]\label{thm:allQ}
For every unitary Hecke character $\omega$ of $\Q^\times\backslash\A^\times$ whose conductor is $1$ or a prime not dividing $M$,
\[
L(\tfrac12,\pi\otimes\omega)\ll_{\pi,\eps}C(\omega)^{3/4-1/36+\eps},\qquad C(\omega)=q(1+|T|).
\]
\end{theorem}

The case of conductor $1$ is the $t$-aspect at arbitrary level.

\begin{theorem}[(The $t$-aspect at arbitrary level)]\label{thm:taspectM}
For every unitary cuspidal automorphic representation $\pi$ of $\GL_3(\A_\Q)$, of arbitrary conductor and central character, and every $T\in\R$,
\[
L(\tfrac12+iT,\pi)\ll_{\pi,\eps}(1+|T|)^{3/4-1/36+\eps}.
\]
\end{theorem}

For forms on $\SL_3(\Z)$ this is the bound of \cite{Sch22}, obtained by the same method (\S\ref{sec:taspect}), which is weaker than the bounds $(1+|T|)^{3/4-1/16+\eps}$ of Munshi \cite{Mun15a} and $(1+|T|)^{3/4-3/40+\eps}$ of Aggarwal \cite{Agg21}. For general level, subconvexity in the $t$-aspect for $\GL_n$ over $\Q$ is due to Nelson \cite{Nel21}, by a different method. Since $\pi_\infty$ and the level are arbitrary, Theorem~\ref{thm:allQ} also applies to $\pi\otimes\chi_1$ for a fixed Dirichlet character $\chi_1$, whose conductor may share primes with $M$.

\begin{corollary}[(A fixed part of the conductor)]\label{cor:fixed}
Let $\chi_1$ be a primitive Dirichlet character modulo $q_1\ge1$, whose conductor may share prime factors with $M$, and let $\chi_2$ be trivial or primitive modulo a prime $q_2\nmid q_1M$. Then for all $T\in\R$
\[
L(\tfrac12+iT,\pi\otimes\chi_1\chi_2)\ll_{\pi,\chi_1,\eps}\big(q_2(1+|T|)\big)^{3/4-1/36+\eps}.
\]
In particular $L(\frac12+iT,\pi\otimes\chi)\ll_{\pi,\eps}(1+|T|)^{3/4-1/36+\eps}$ for every prime $q\mid M$ and every $\chi$ primitive modulo $q$.
\end{corollary}

Thus $q\mid M$ is admissible, but only for a fixed part of the conductor of the twist: the varying prime must be coprime to $M$. If $\pi$ is allowed to vary with $q$, the problem with $q\mid M$ is a level aspect problem in which the relevant conductor is that of $\pi\otimes\chi$, which can be much smaller than $Mq^3$ (Remark~\ref{rem:drop}). The formal part of the method nevertheless extends to $q\mid M$: the local zeta integral at $q$ is still the Gauss sum (Lemma~\ref{lem:localfinite}~(iii)), the global zeta integral unfolds to the partial $L$-function, and the key identity of level $M$ holds with $M$ replaced by $Mq^{-v_q(M)}$ (Proposition~\ref{prop:qM}).

\subsection{Lin's estimates at level \texorpdfstring{$M$}{M}}

Let $q=1$ or $q$ a prime with $q\nmid M$, and let $\chi$ be primitive modulo $q$, with the conventions of Definition~\ref{def:q1} below for $q=1$. By Proposition~\ref{prop:decompM} and Lemma~\ref{lem:rational}, and by Proposition~\ref{prop:q1} below for $q=1$, the periods of the hybrid vector of \S\ref{sec:hybridQ} decompose exactly as $S_f(Y)=\sF-\sO$ with
\begin{gather}
\sF=\frac1{c_M}\sum_{k,l}c_{k,l}\,\bchi(k)\chi(l)\sum_{\substack{\beta\ge1\\(\beta,qM)=1}}\frac{\chi(\beta)}\beta\,\rho_Y(t_\beta)\,t_\beta^{iT}\,\varphi^\circ_1\Big(u_{12}\Big(-\frac{k\bar q}{l\beta}\Big)a_1(t_\beta)\Big),\label{eq:FintroQ}\\
\sO=\frac{N^{1/2}Y^{iT}}q\sum_{k,l}c_{k,l}\,\bchi(k)\chi(l)\sum_{d\mid M_0}\frac{\mu(d)}{d^\ast}\sum_{\substack{h\ne0\\(h,d)=1}}\sum_{n\ge1}\frac{a(1,n)}n\,\widehat{\psi_n}\Big(\frac{h\Lambda_{k,l}}{qd}\Big)S_\chi(h\bar d,kn\bar l;q),\label{eq:OintroQ}
\end{gather}
where $t_\beta:=(qT)^{1/2}k/(l\beta)$, $k$ and $l$ run over primes of sizes $K$ and $L$ not dividing $qM$, $c_{k,l}$ is Lin's amplifier, $\bar q$ is an inverse of $q$ modulo $l\beta$, $N=\cQ^{3/2}/Y$ with $\cQ=qT$ is the length of the sums, $\Lambda_{k,l}=kN/(lqT)$ is the forced mesh and $\psi_n$ is the inverted archimedean integrand of Lemma~\ref{lem:xformQ}. By \eqref{eq:FintroQ}, $\sF$ is a sum of values of the non-oscillating form $\varphi^\circ_1$ at rational points of horocycles, whose heights are tied to their denominators.

\begin{theorem}[(Lin's estimates at level $M$)]\label{thm:linQ}
Let $M\ge1$, let $q=1$ or $q$ a prime with $q\nmid M$, let $\delta\in(0,1)$ and $T\ge\max(2,q^\delta)$, and let $\sF$, $\sO$ be the sums \eqref{eq:FintroQ}, \eqref{eq:OintroQ} for $f\in\{h_1,\Psi\}$, $\cQ^{-\eps}/2\le Y\le2\cQ^\kappa$ with $0<\eps<\kappa\le\frac1{18}-2\eps$, $N=H/Y$, and $K$, $L$, $(c_{k,l})$ as in \S\ref{sec:ampQ}. Then, uniformly in $f$ and $Y$,
\[
|\sO|\ll\cQ^{O(\eps)}\Big(\frac{\cQ^{1/2}}K+\frac{\cQ L}{KN^{1/2}}\Big),\qquad|\sF|\ll\cQ^{O(\eps)}\Big(\frac{NK}{\cQ^{3/2}L^{1/2}}+\Big(\frac{NKL}\cQ\Big)^{1/4}\Big).
\]
More generally, the bound for $\sO$ holds for every $Y$ with $N\ge\cQ^{1+\eps}$, and the bound for $\sF$ for every $Y$ with $\cQ^{1+\eps}\le N\le\cQ^2$. The implied constants depend on $\pi$, $\delta$, $\kappa$ and $\eps$.
\end{theorem}

\begin{corollary}[(Level $M$, large $T$)]\label{cor:levelM}
For every $M\ge1$, every prime $q\nmid M$, every primitive character $\chi$ modulo $q$ and every $T\ge\max(2,q^\delta)$,
\[
L(\tfrac12+iT,\pi\otimes\chi)\ll_{\pi,\delta,\eps}(qT)^{3/4-1/36+\eps}.
\]
\end{corollary}

For $M=1$, Theorem~\ref{thm:linQ} is \cite[Propositions 5.3 and 6.2]{Lin21} in the normalization of Proposition~\ref{prop:Lincomp}, and the proof follows Lin; Remarks~\ref{rem:Ocompare} and~\ref{rem:Fcompare} list the changes. In contrast to Theorem~\ref{thm:linFO}, the bound for $\sO$ is exactly Lin's, without an additional term and without the condition $N\ge\cQ^{1+30\eps}L^2$: the dual frequencies are counted in the lattice $M_0^{-1}\Z$ directly, and the congruent off-diagonal terms are counted together with the others. Corollary~\ref{cor:levelM} is also the case $F=\Q$ of Corollary~\ref{cor:linF}. For $q$ prime and $|T|<q^\delta$ the hybrid vector is replaced by the twisted vector of Lemma~\ref{lem:twistedQ}, whose archimedean local integral does not depend on $T$ and whose reflection step is exact; this range is covered by Theorem~\ref{thm:explicitQ}, as in the proof of Theorem~\ref{thm:mainQ}. For $q=1$ and $|T|<2$ the bound is trivial.

\subsection{The two sums at level \texorpdfstring{$M$}{M} and the tools}\label{sec:settingQ}

\subsubsection{Notation and conventions}
We keep the notation of \S\ref{sec:hybridQ}. We write $e(x)=\exp(2\pi ix)$, so that $\psi_\infty(x)=e(x)$ and $\bpsi_\infty(x)=e(-x)$, and for $(r,q)=1$ we write $\bar r$ for an inverse of $r$ modulo $q$; an inverse modulo another number is indicated as such. We put
\[
\cQ:=qT,\qquad H:=\cQ^{3/2},\qquad N:=\frac HY,\qquad\Lambda_0:=\frac N{qT},\qquad\Lambda_{k,l}:=\frac kl\,\Lambda_0,
\]
$\rho_Y(r):=f(r)g(r/Y)r^{-1/2}$, and for $n\ge1$ and $x>0$
\[
\Omega(n,x):=f\Big(\frac Yx\Big)g\Big(\frac1x\Big)V_0\Big(\frac n{Nx}\Big),\qquad\psi_n(x):=x^{-1/2-iT}\,\Omega(n,x)\,\bpsi_\infty\Big(\frac{Tn}{Nx}\Big),
\]
with $\psi_n(x):=0$ for $x\le0$ and $\widehat{\psi_n}(\xi):=\int_\R\psi_n(x)e(-\xi x)\,dx$. Here $g\in C_c^\infty([1,2])$ and $V_0\in C_c^\infty([\frac1{4\pi},\frac1\pi])$ are the fixed functions of \S\ref{sec:hybridQ}; thus $\psi_n\in C_c^\infty([\frac12,1])$, and $\psi_n\ne0$ only for $\frac N{8\pi}\le n\le\frac N\pi$.

Throughout \S\S\ref{sec:settingQ}--\ref{sec:q1}, $\delta\in(0,1)$ is fixed, $T\ge2$ and $T\ge q^\delta$, so that $\cQ\le T^{1+1/\delta}$ and a quantity which is $O_A(T^{-A})$ for every $A$ is $O_A(\cQ^{-A})$ for every $A$; we call such quantities negligible. We fix $0<\eps<\kappa\le\frac1{18}-2\eps$, $f\in\{h_1,\Psi\}$, which belongs to the class $\sC$ of \S\ref{sec:hybrid}, so that $(y\partial_y)^jf\ll_j\log\cQ$, and $Y>0$; in Theorem~\ref{thm:linQ} we have $\cQ^{-\eps}/2\le Y\le2\cQ^\kappa$, and then $\cQ^{3/2-\kappa}/2\le N\le2\cQ^{3/2+\eps}$.

The amplifier is that of \S\ref{sec:ampQ}: $K,L$ satisfy $\cQ^\eps\le L$ and $\cQ^\eps L\le K\le\cQ^{1-\eps}$, $\cK$ (resp.\ $\cL$) is the set of primes in $[K,2K]$ (resp.\ $[L,2L]$) not dividing $qM$, so that $\cK\cap\cL=\emptyset$, and $c_{k,l}:=C_0k/l$ with $C_0^{-1}=\sum_{k\in\cK}k\sum_{l\in\cL}l^{-1}$. Then $\sum_{k,l}c_{k,l}=1$, $C_0K^2\ll(\log\cQ)^2$, and $c_{k,l}\le4C_0K/L\ll(\log\cQ)^2(KL)^{-1}$. We put
\[
R:=\frac{NK}{\cQ L},\qquad C:=LR=\frac{NK}\cQ,\qquad\widetilde R:=\frac{\cQ^2L}{NK};
\]
then $\Lambda_{k,l}\in[\frac R2,2R]$ for $k\in\cK$, $l\in\cL$, $R$ is the size of the sample points $\beta$, $C$ the size of the moduli $l\beta$, and $\widetilde R$ the length of the dual sums in $\sO$. We write $M_0$, $c_M$ and $d^\ast$ as in \S\ref{sec:heckeQ}, $\mu$ for the M\"obius function, $\omega(b)$ for the number of prime factors of $b$, and $\tau$ for the divisor function. For $m,n\in\Z$ and $b\ge1$, $S(m,n;b)=\sum_{x\in(\Z/b\Z)^\times}e((mx+n\bar x)/b)$ is the Kloosterman sum, $c_b(m)$ the Ramanujan sum, and
\[
S_\chi(m,n;q):=\sum_{x\bmod q}\chi(x)\,e\Big(\frac{mx+n\bar x}q\Big)
\]
the twisted Kloosterman sum, which depends on $m,n\in\Z_{(q)}$ only modulo $q$.

\begin{definition}[(The case $q=1$)]\label{def:q1}
For $q=1$ we let $\chi$ be the trivial character, $\bar q:=1$, $Z_1(\chi,n):=Z_1(\chi):=1$, $S_\chi(m,n;1):=1$, $c_1(m):=1$ and $e(m\bar\beta/q):=1$, and we omit the conditions $(\cdot,q)=1$.
\end{definition}

\subsubsection{The two sums}
By Proposition~\ref{prop:decompM}, and by Proposition~\ref{prop:q1} below for $q=1$, the sum $\sF$ of \eqref{eq:FintroQ} equals
\begin{equation}\label{eq:FQ8}
\sF=\frac{N^{1/2}Y^{iT}}{c_M}\sum_{k,l}\frac{c_{k,l}\,\bchi(k)\chi(l)}{\Lambda_{k,l}}\sum_{\substack{\beta\ge1\\(\beta,qM)=1}}\chi(\beta)\Big(\frac\beta{\Lambda_{k,l}}\Big)^{-1/2-iT}\cV(\beta;k,l),
\end{equation}
where
\[
\cV(\beta;k,l):=\sum_{n\ge1}\frac{a(1,n)}n\,\Omega\Big(n,\frac\beta{\Lambda_{k,l}}\Big)e\Big(-\frac{kn\bar q}{l\beta}\Big)
\]
with an inverse $\bar q$ of $q$ modulo $l\beta$, and $S_f(Y)=\sF-\sO$ with $\sO$ as in \eqref{eq:OintroQ}. All sums are finite or converge absolutely. The coefficients $a(1,n)$ are those of Definition~\ref{def:newform}, so that $L(s,\pi\otimes\chi)=\sum_na(1,n)\chi(n)n^{-s}$ for $q\nmid M$.

Table~\ref{tab:dict} compares the notation with that of \cite{Lin21}, where $M$ denotes the conductor of the character and the level is one.

\begin{table}[ht]
\centering
\small
\setlength{\tabcolsep}{4pt}
\renewcommand{\arraystretch}{1.2}
\begin{tabular}{@{}lccccccccc@{}}
\toprule
\cite{Lin21} & $M$ & $t$ & $P$, $p$ & $L$, $\ell$ & $r$ & $\ell r$ & $m$, $n$ in (24) & $r$ in (17) & level\\
here & $q$ & $T$ & $K$, $k$ & $L$, $l$ & $\beta\asymp R$ & $l\beta\asymp C$ & $n_1$, $n_2$ & $\nu=h/d$ & $M$\\
\bottomrule
\end{tabular}
\caption{Lin's notation and ours.}
\label{tab:dict}
\end{table}

\subsubsection{Tools}

\begin{lemma}[(Rankin--Selberg) {\cite[Lemma 3.1]{Lin21}}, {\cite[(2.5)]{HN18}}, {\cite[(27) and Lemma 8.5]{Ber26}}]\label{lem:RSQ}
This is the case $F=\Q$ of Lemma~\ref{lem:RS}.
\begin{enumerate}
\item[(i)] $\sum_{n\le X}|a(1,n)|^2\ll_\pi X$ for $X\ge1$.
\item[(ii)] Let $\widetilde a(n_2,n_1)$, $n_1,n_2\ge1$, be the Fourier--Whittaker coefficients of the new-vector of $\tpi$, normalized as in \cite[\S8.3]{Ber26}. Then $\sum_{n_1^2n_2\le X}|\widetilde a(n_2,n_1)|^2/(n_1n_2)\ll_{\pi,\eps}X^\eps$.
\end{enumerate}
\end{lemma}

We use the integration by parts Lemma~\ref{lem:ibp}.

\begin{lemma}[(Complete correlation of twisted Kloosterman sums) {\cite[\S5.2]{HN18}}]\label{lem:corrQ}
This is Lemma~\ref{lem:corr} for $F=\Q$, together with the trivial case $q=1$.
Let $q=1$ or $q$ prime. For $m_1,m_2\in\Z_{(q)}$ and $n_1,n_2\in\Z$ coprime to $q$,
\[
\sum_{\gamma\bmod q}S_\chi(m_1,n_1\gamma;q)\,\overline{S_\chi(m_2,n_2\gamma;q)}=q\,\bchi(n_2\bar n_1)\,c_q(m_1-m_2n_2\bar n_1).
\]
For $q$ prime, $|c_q(m)|=q-1$ if $q\mid m$ and $|c_q(m)|=1$ otherwise; in all cases $|c_q(m)|\le q\,\mathbf 1_{q\mid m}+\mathbf 1_{q\nmid m}$.
\end{lemma}

\begin{proof}
For $q$ prime this is Lemma~\ref{lem:corr}; for $q=1$ both sides equal $1$ by Definition~\ref{def:q1}.
\end{proof}

\subsubsection{The archimedean integrals of the dual sum}

The following lemma and proposition are the case $F=\Q$ of Lemma~\ref{lem:hatpsiF} and Proposition~\ref{prop:JF}; we include the short proofs over $\R$, since the normalization differs.

For $x,y>0$ we put $u(x,y):=x^{-1/2}f(Y/x)g(1/x)V_0(y/x)$, so that
\begin{equation}\label{eq:uQ8}
\psi_{Ny}(x)=u(x,y)\,x^{-iT}\,e\Big(-\frac{Ty}x\Big),
\end{equation}
where $\psi_{Ny}$ denotes the function $\psi_n$ with $n$ replaced by the real number $Ny$. The function $u$ is smooth and supported in $\cK_0:=[\frac12,1]\times[\frac1{8\pi},\frac1\pi]$, and $\partial_x^\mu\partial_y^\nu u\ll_{\mu,\nu}\log\cQ$ uniformly in $q$, $\chi$, $T$, $N$ and $Y$, by the bounds for $f\in\sC$. For $\zeta\in\R$ we put
\[
\cI(y,\zeta):=\widehat{\psi_{Ny}}(\zeta)=\int_\R u(x,y)\,x^{-iT}\,e\Big(-\frac{Ty}x-\zeta x\Big)dx,
\]
so that $\widehat{\psi_n}(\zeta)=\cI(n/N,\zeta)$. The phase is $2\pi\phi(x)$ with $\phi(x):=-\frac T{2\pi}\log x-\frac{Ty}x-\zeta x$, and
\[
\phi'(x)=-\frac T{2\pi x}+\frac{Ty}{x^2}-\zeta.
\]

\begin{lemma}[(The Fourier transforms)]\label{lem:hatpsiQ}
Uniformly in all parameters:
\begin{enumerate}
\item[(i)] $|\cI(y,\zeta)|\ll\log\cQ$, and $\partial_y^\nu\cI(y,\zeta)\ll_\nu T^\nu\log\cQ$;
\item[(ii)] if $|\zeta|\ge4T$, then $\cI(y,\zeta)\ll_AT^{-A}(|\zeta|/T)^{-2A}\log\cQ$ for every $A\ge0$.
\end{enumerate}
\end{lemma}

\begin{proof}
(i) The first bound is trivial. A derivative $\partial_y$ falls on $u$, which costs $O(\log\cQ)$, or on the phase, which produces a factor $-2\pi iT/x\ll T$. (ii) On $\cK_0$ we have $T/(2\pi x)\le T/\pi$ and $Ty/x^2\le4T/\pi$, so that $|\phi'(x)|\ge|\zeta|-5T/\pi\ge\frac12|\zeta|$ for $|\zeta|\ge4T$, while $\phi^{(j)}\ll_jT$ for $j\ge2$. Lemma~\ref{lem:ibp} with $R_0=\pi|\zeta|$, $Y_0=T$, $Q_0=U_0=1$, $X_0=\log\cQ$ and $2A$ in place of $A$ gives the bound $(|\zeta|/\sqrt T)^{-2A}\log\cQ$.
\end{proof}

\begin{proposition}[(Archimedean correlation)]\label{prop:JQ}
Let $w\in C_c^\infty(\Rp)$ be fixed, and for $\zeta_1,\zeta_2\in\R$ let
\[
J(\zeta_1,\zeta_2):=\int_\R w(y)\,\cI(y,\zeta_1)\,\overline{\cI(y,\zeta_2)}\,dy.
\]
Then $|J(\zeta_1,\zeta_2)|\ll(\log\cQ)^2T^{-1}$, and for every $\eps'>0$ and $A\ge0$ we have $J(\zeta_1,\zeta_2)\ll_{\eps',A}T^{-A}$ unless $|\zeta_1-\zeta_2|\le T^{\eps'}$.
\end{proposition}

\begin{proof}
Interchanging the integrations,
\begin{gather*}
J=\iint x_1^{-iT}x_2^{iT}\,e(-\zeta_1x_1+\zeta_2x_2)\,E(x_1,x_2)\,dx_1\,dx_2,\\
E(x_1,x_2):=\int_\R w(y)\,u(x_1,y)\overline{u(x_2,y)}\,e\big(-TyD\big)\,dy,
\end{gather*}
with $D:=x_1^{-1}-x_2^{-1}$ and $x_1,x_2\in[\frac12,1]$. Integrating by parts in $y$ gives $E(x_1,x_2)\ll_A(\log\cQ)^2(1+T|D|)^{-A}$, and $|D|\asymp|x_1-x_2|$; integrating over $x_1-x_2$ gives the first bound. For the second, let $\varrho_0\in C_c^\infty([-1,1])$ be equal to $1$ on $[-\frac12,\frac12]$ and insert $1=\varrho_0(T^{1-\eps'/2}(x_1-x_2))+(1-\varrho_0(\dots))$. The part with the second factor is $\ll_AT^{-A}$ by the bound for $E$. In the first part we substitute $x_1=x_2+h$ with $|h|\le T^{-1+\eps'/2}$ and integrate first over $x_2$, keeping $y$ and $h$ fixed. The phase in $x_2$ is
\[
-\frac T{2\pi}\log\frac{x_2+h}{x_2}-Ty\Big(\frac1{x_2+h}-\frac1{x_2}\Big)-\zeta_1h-(\zeta_1-\zeta_2)x_2,
\]
whose first two terms and their $x_2$-derivatives are $\ll T|h|\ll T^{\eps'/2}$. If $|\zeta_1-\zeta_2|>T^{\eps'}$, the derivative of the phase is $\ge\frac12|\zeta_1-\zeta_2|$ for $T$ large, its higher derivatives are $\ll T^{\eps'/2}$, and Lemma~\ref{lem:ibp} with $R_0=\pi|\zeta_1-\zeta_2|$, $Y_0=T^{\eps'/2}$, $Q_0=U_0=1$ gives $\ll_A(T^{3\eps'/4})^{-A}(\log\cQ)^2$ for the $x_2$-integral; the remaining integrals are over sets of bounded measure.
\end{proof}

\subsection{The dual sum: proof of the bound for \texorpdfstring{$\sO$}{O}}\label{sec:OQ}

We follow \cite[\S5]{Lin21}. Let $q=1$ or $q$ prime with $q\nmid M$, and assume $N\ge\cQ^{1+\eps}$. Put
\[
B:=\frac{\cQ qL^2T^\eps}N,
\]
the size of the differences of dual frequencies for which the archimedean correlation is not negligible.

\subsubsection{The lattice of dual frequencies}
Every nonzero $\nu\in M_0^{-1}\Z$ can be written uniquely as $\nu=h/d$ with $d\mid M_0$, $h\in\Z\smallsetminus\{0\}$ and $(h,d)=1$; we put $w_\nu:=\mu(d)/d^\ast$, so that $|w_\nu|\le1$. Since $q\nmid d$, $\nu$ lies in $\Z_{(q)}$, and $S_\chi(h\bar d,m;q)=S_\chi(\nu,m;q)$. Hence
\begin{gather*}
\sO=\frac{N^{1/2}Y^{iT}}q\sum_{n\ge1}\frac{a(1,n)}n\,\cS(n),\\
\cS(n):=\sum_{k,l}c_{k,l}\,\bchi(k)\chi(l)\sum_{\nu\in M_0^{-1}\Z\smallsetminus\{0\}}w_\nu\,\widehat{\psi_n}(\zeta_{k,l}(\nu))\,S_\chi(\nu,kn\bar l;q),\qquad\zeta_{k,l}(\nu):=\frac{\nu\Lambda_{k,l}}q=\frac{\nu kN}{lq^2T}.
\end{gather*}
This is the form of Proposition~\ref{prop:decompM} in which the M\"obius inversion of the coprimality condition is hidden in the lattice $M_0^{-1}\Z$ and the bounded weights $w_\nu$; the corresponding sum in \cite[(17)]{Lin21} is over $r\in\Z\smallsetminus\{0\}$.

\subsubsection{Cauchy--Schwarz}
By \eqref{eq:uQ8}, $\cS(n)\ne0$ only for $\frac N{8\pi}\le n\le\frac N\pi$. Let $w\in C_c^\infty(\Rp)$ with $0\le w\le1$ and $w=1$ on $[\frac1{8\pi},\frac1\pi]$. By Cauchy--Schwarz and Lemma~\ref{lem:RSQ}~(i), $\sum_{n\asymp N}|a(1,n)|^2n^{-2}\ll N^{-1}$, and
\begin{equation}\label{eq:CS-OQ8}
|\sO|\ll q^{-1}\,\Sigma^{1/2},\qquad\Sigma:=\sum_{n\ge1}w\Big(\frac nN\Big)|\cS(n)|^2.
\end{equation}

\subsubsection{Truncation and opening the square}
Let $\cN(k,l)$ be the set of $\nu\in M_0^{-1}\Z\smallsetminus\{0\}$ with $|\zeta_{k,l}(\nu)|\le4T$, that is, $|\nu|\le\widetilde R(k,l):=4q^2T^2l/(kN)\le8\widetilde R$. Then
\begin{equation}\label{eq:countnuQ8}
\#\cN(k,l)\le2M_0\widetilde R(k,l)\le16M_0\widetilde R,\qquad\text{and }\cN(k,l)=\emptyset\text{ if }\widetilde R(k,l)<M_0^{-1}.
\end{equation}
By Lemma~\ref{lem:hatpsiQ}~(ii), $|S_\chi|\le q$, $|w_\nu|\le1$ and $\sum c_{k,l}=1$, the terms with $\nu\notin\cN(k,l)$ contribute a negligible amount to $\cS(n)$, uniformly in $n$. Opening the square, we obtain
\begin{equation}\label{eq:Sigma-openQ8}
\Sigma\le2\sum_{k_1,l_1}\sum_{k_2,l_2}c_{k_1,l_1}c_{k_2,l_2}\sum_{\nu_1\in\cN(k_1,l_1)}\sum_{\nu_2\in\cN(k_2,l_2)}|\cG(\nu_1,\nu_2)|+O(\cQ^{-A}),
\end{equation}
where, with $\zeta_i:=\zeta_{k_i,l_i}(\nu_i)$,
\[
\cG(\nu_1,\nu_2):=\sum_{n\ge1}w\Big(\frac nN\Big)\widehat{\psi_n}(\zeta_1)\,\overline{\widehat{\psi_n}(\zeta_2)}\,S_\chi(\nu_1,k_1n\bar l_1;q)\,\overline{S_\chi(\nu_2,k_2n\bar l_2;q)}.
\]

\subsubsection{Poisson summation in the Fourier terms}
The Kloosterman sums in $\cG$ depend on $n$ only modulo $q$. For $v>0$ let
\[
G(v):=w(v/N)\,\cI(v/N,\zeta_1)\,\overline{\cI(v/N,\zeta_2)}.
\]
The Poisson summation formula in the classes $n\equiv a\bmod q$ gives
\[
\cG(\nu_1,\nu_2)=\frac1q\sum_{\eta\in\Z}\widehat G\Big(\frac\eta q\Big)\sum_{a\bmod q}e\Big(\frac{\eta a}q\Big)S_\chi(\nu_1,k_1a\bar l_1;q)\,\overline{S_\chi(\nu_2,k_2a\bar l_2;q)},
\]
with $\widehat G(\xi)=N\int w(y)\cI(y,\zeta_1)\overline{\cI(y,\zeta_2)}e(-\xi Ny)\,dy$. For $\eta=0$ this is $N\,J(\zeta_1,\zeta_2)$. For $\eta\ne0$ we integrate by parts in $y$; by Lemma~\ref{lem:hatpsiQ}~(i) each step gains a factor $\ll qT/(N|\eta|)=\cQ/(N|\eta|)\le\cQ^{-\eps}|\eta|^{-1}$, so that the terms $\eta\ne0$ are negligible. For $\eta=0$ the sum over $a$ is evaluated by Lemma~\ref{lem:corrQ} with $m_i=\nu_i$ and $n_i=k_i\bar l_i$:
\begin{equation}\label{eq:G-zeroQ8}
\cG(\nu_1,\nu_2)=N\,\bchi\big(k_2\bar l_2\,l_1\bar k_1\big)\,c_q\big(\nu_1-\nu_2k_2\bar l_2l_1\bar k_1\big)\,J(\zeta_1,\zeta_2)+O(\cQ^{-A}).
\end{equation}
This is \cite[(19)]{Lin21}: only the zero frequency survives, and it carries the complete correlation sum and the archimedean correlation integral. For $q=1$ the same holds with the Poisson summation formula over $\Z$.

\subsubsection{The congruence and the archimedean condition}
Put $\delta:=\nu_1k_1l_2-\nu_2k_2l_1\in M_0^{-1}\Z$. Since $k_1l_2$ is a unit modulo $q$, $\nu_1-\nu_2k_2\bar l_2l_1\bar k_1\equiv\delta\,\overline{k_1l_2}\bmod q$, and by Lemma~\ref{lem:corrQ}
\begin{equation}\label{eq:cqQ8}
|c_q(\nu_1-\nu_2k_2\bar l_2l_1\bar k_1)|\le q\,\mathbf 1_{q\mid M_0\delta}+\mathbf 1_{q\nmid M_0\delta}.
\end{equation}
Moreover $\zeta_1-\zeta_2=N\delta/(q^2Tl_1l_2)$. By Proposition~\ref{prop:JQ} with $\eps'=\eps$, $J(\zeta_1,\zeta_2)$ is negligible unless
\begin{equation}\label{eq:delta-boxQ8}
|\delta|\le\frac{q^2T^{1+\eps}l_1l_2}N\le4B,
\end{equation}
and in that case $|J|\ll(\log\cQ)^2T^{-1}$. In \cite[(23)]{Lin21} the corresponding quantity is $|X|=N|\ell_2r_1p_1-\ell_1r_2p_2|/(M^2\ell_1\ell_2)$, and Lin uses the bound $J\ll t^\eps\max(t,|X|)^{-1}$ instead of the localization \eqref{eq:delta-boxQ8}.

\subsubsection{The diagonal}
Let $\delta=0$, that is, $\nu_1k_1l_2=\nu_2k_2l_1=:m$. Given $(k_1,l_2,\nu_1)$, with $|\nu_1|\le8\widetilde R$, the primes $k_2$ and $l_1$ divide the nonzero integer $M_0m$, whose absolute value is $\cQ^{O(1)}$, so that there are $\ll(\log\cQ)^2$ choices, and then $\nu_2=m/(k_2l_1)$ is determined. By \eqref{eq:countnuQ8} the number of diagonal tuples is $\ll(\log\cQ)^2M_0\widetilde RKL$. By \eqref{eq:G-zeroQ8}, \eqref{eq:cqQ8}, $|J|\ll(\log\cQ)^2T^{-1}$ and $c_{k,l}\ll(\log\cQ)^2(KL)^{-1}$, the diagonal contributes to \eqref{eq:Sigma-openQ8}
\[
\ll\cQ^{O(\eps)}\frac1{K^2L^2}\cdot N\cdot q\cdot T^{-1}\cdot\widetilde RKL=\cQ^{O(\eps)}\frac{Nq\widetilde R}{TKL}.
\]

\subsubsection{The off-diagonal}
Let $\delta\ne0$ with \eqref{eq:delta-boxQ8}. We count the tuples through $m_1:=\nu_1k_1l_2$ and $m_2:=\nu_2k_2l_1=m_1-\delta$, both nonzero elements of $M_0^{-1}\Z$: as in the diagonal case, $m_1$ determines $(\nu_1,k_1,l_2)$ and $m_2$ determines $(\nu_2,k_2,l_1)$ up to $\ll(\log\cQ)^2$ choices. Since $|m_1|\le8\widetilde R\cdot2K\cdot2L$, there are at most $64M_0\widetilde RKL$ choices for $m_1$. The number of $\delta\in M_0^{-1}\Z\smallsetminus\{0\}$ with $|\delta|\le4B$ is at most $8M_0B$, and the number of those with $q\mid M_0\delta$ is at most $8M_0B/q$; in particular there are none if $4M_0B<1$. By \eqref{eq:cqQ8},
\[
\sum_{0<|\delta|\le4B}|c_q(\dots)|\le8M_0B+q\cdot\frac{8M_0B}q=16M_0B.
\]
The congruent terms, with $q\mid M_0\delta$, are thus counted together with the others, as in the second sum of \cite[(23)]{Lin21}, where Lin uses \cite[Lemma 3.11]{Lin21}. The off-diagonal terms contribute to \eqref{eq:Sigma-openQ8}
\[
\ll\cQ^{O(\eps)}\frac1{K^2L^2}\cdot N\cdot T^{-1}\cdot\widetilde RKL\cdot B=\cQ^{O(\eps)}\frac{N\widetilde RB}{TKL}.
\]

\subsubsection{Conclusion}
By \eqref{eq:CS-OQ8} and the two estimates,
\[
|\sO|^2\ll\cQ^{O(\eps)}q^{-2}\Big(\frac{Nq\widetilde R}{TKL}+\frac{N\widetilde RB}{TKL}\Big)=\cQ^{O(\eps)}\Big(\frac\cQ{K^2}+\frac{\cQ^2L^2}{NK^2}\Big),
\]
since $Nq\widetilde R/(q^2TKL)=\cQ/K^2$ and $N\widetilde RB/(q^2TKL)=\cQ^2L^2T^\eps/(NK^2)$. This is the bound for $\sO$ in Theorem~\ref{thm:linQ}, for every $N\ge\cQ^{1+\eps}$ and every $K\ge L\ge\cQ^\eps$. \qed

\begin{remark}\label{rem:Ocompare}
(a) For $M=1$ and $q$ prime, $|\sO|=C_0K^2\cQ^{-1/2}N^{-1/2}|\sO^{\mathrm{Lin}}|$ by Proposition~\ref{prop:Lincomp}, with $1\ll C_0K^2\ll(\log\cQ)^{2}$, and the bound just proved is \cite[Proposition 5.3]{Lin21}, $\sO^{\mathrm{Lin}}\ll N^{1/2+\eps}Mt/P+N^\eps(Mt)^{3/2}L/P$ in Lin's notation. The proof is Lin's, with two changes: the exact evaluation \eqref{eq:G-zeroQ8}, which replaces the case distinction \cite[(21)]{Lin21}, and the localization \eqref{eq:delta-boxQ8}, which replaces the first derivative bound of \cite[Lemma 5.1]{Lin21}.

(b) The level enters only through the lattice $M_0^{-1}\Z$: through the factor $M_0$ in \eqref{eq:countnuQ8} and in the counts of $m_1$ and $\delta$, and through the bounded weights $w_\nu=\mu(d)/d^\ast$, which are not used beyond $|w_\nu|\le1$. In particular the bound is uniform in $M$ up to a factor $M_0^{O(1)}$ and the dependence of the Rankin--Selberg constant on $\pi$.

(c) Compared with Theorem~\ref{thm:linFO} for $F=\Q$, the term $(N/(\cQ KL))^{1/2}$ and the condition $N\ge\cQ^{1+30\eps}L^2$ have disappeared. The first came from the bound $\#\cN(k,l)\ll1+\widetilde R$, the second from excluding the congruent off-diagonal terms instead of counting them. Over a number field the additional term of Theorem~\ref{thm:linFO} is dominated by the first one in the range in which the dual sum is non-empty (Remark~\ref{rem:O-LinF7}), so that it does not affect Corollary~\ref{cor:linF}.
\end{remark}

\subsection{The sum over the sample points: proof of the bound for \texorpdfstring{$\sF$}{F}}\label{sec:FQ}

We follow \cite[\S6]{Lin21}. Let $q=1$ or $q$ prime with $q\nmid M$, and assume $\cQ^{1+\eps}\le N\le\cQ^2$.

\subsubsection{The structure of \texorpdfstring{$\sF$}{F}}
For $k\in\cK$, $l\in\cL$ and $\beta\ge1$ with $(\beta,qM)=1$ we put $x_\beta:=\beta/\Lambda_{k,l}$ (suppressing $k$ and $l$),
\begin{gather*}
c(\beta):=f\Big(\frac Y{x_\beta}\Big)g\Big(\frac1{x_\beta}\Big),\qquad w_\beta(y):=y^{-1}V_0\Big(\frac y{x_\beta}\Big),\\
\cW(\beta;k,l):=c(\beta)\sum_{n\ge1}a(1,n)\,w_\beta\Big(\frac nN\Big)e\Big(-\frac{kn\bar q}{l\beta}\Big),
\end{gather*}
and $\vt_{k,l}:=\bchi(k)\chi(l)\Lambda_{k,l}^{iT}$.

\begin{lemma}[(The weights are inert)]\label{lem:inertQ}
We have
\[
\sF=P\,Y^{iT}\sum_{k,l}\vt_{k,l}\sum_{\substack{\beta\ge1\\(\beta,qM)=1}}\chi(\beta)\,\beta^{-iT}x_\beta^{-1/2}\,\cW(\beta;k,l),\qquad P:=\frac{C_0\cQ}{c_MN^{3/2}}\ll\frac{(\log\cQ)^2\cQ}{K^2N^{3/2}},
\]
where only $\beta$ with $x_\beta\in[\frac12,1]$ contribute, so that $\beta\in[\frac R4,2R]$. Moreover $|\vt_{k,l}|=1$, $c(\beta)\ll\log\cQ$, and the functions $w_\beta$ are supported in $[\frac1{8\pi},\frac1\pi]$ and satisfy $y^jw_\beta^{(j)}(y)\ll_j1$, uniformly in $k$, $l$ and $\beta$.
\end{lemma}

\begin{proof}
We have $c_{k,l}/\Lambda_{k,l}=C_0/\Lambda_0$, $\Omega(n,x_\beta)/n=N^{-1}c(\beta)w_\beta(n/N)$ and
\[
\Big(\frac\beta{\Lambda_{k,l}}\Big)^{-1/2-iT}=x_\beta^{-1/2}\,\beta^{-iT}\,\Lambda_{k,l}^{iT}.
\] Hence the prefactor is $N^{1/2}C_0/(c_M\Lambda_0N)=C_0qT/(c_MN^{3/2})$. The support of $g$ gives $x_\beta\in[\frac12,1]$, and $\Lambda_{k,l}\in[\frac R2,2R]$. The bounds follow from $f\in\sC$ and the support of $V_0$.
\end{proof}

This is where the forced mesh enters: the archimedean phase of the samples has been cancelled by the product formula Corollary~\ref{cor:forcedQ}, the weights $w_\beta$ are inert, and the $T$-dependence of $\sF$ is contained in the unimodular factors $\vt_{k,l}$ and $\chi(\beta)\beta^{-iT}$. For $q=1$ the additive character is $e(-kn/(l\beta))$, and no reciprocity step is needed.

We call $\beta$ \emph{generic} if $k\nmid\beta$; then $(k\bar q,l\beta)=1$, since $k\ne l$ and $k\nmid\beta$, and the modulus $l\beta$ is coprime to $M$. If $k\mid\beta$, we write $\beta=k\beta'$; then $e(-kn\bar q/(l\beta))=e(-n\bar q/(l\beta'))$, with an inverse of $q$ modulo $l\beta'$, and the modulus $l\beta'\asymp C/K=N/\cQ$ is coprime to $M$. We write $\sF=\sF^\flat+\sF^\sharp$ accordingly.

\subsubsection{The Voronoi summation formula at level \texorpdfstring{$M$}{M}}

\begin{lemma}[(Voronoi summation for level $M$ and moduli coprime to $M$) {\cite[Lemma 3.5]{Lin21}} ($M=1$), \cite{IT13}, {\cite[Corollary 6.2 and Proposition 12.1]{Ber26}}, \cite{Cor18}]\label{lem:voronoiQ}
Let $c\ge1$ with $(c,M)=1$, let $a\in\Z$ with $(a,c)=1$, let $N\ge1$ and $w\in C_c^\infty(\Rp)$, and put
\[
\Sigma_w\Big(\frac ac\Big):=\sum_{n\ge1}a(1,n)\,e\Big(\frac{an}c\Big)w\Big(\frac nN\Big).
\]
Then
\begin{equation}\label{eq:voronoiQ8}
\Sigma_w\Big(\frac ac\Big)=c\sum_\pm\vt_\pm(c)\sum_{n_1\mid c}\sum_{n_2\ge1}\frac{\widetilde a(n_2,n_1)}{n_1n_2}\,S\Big(\overline{aM},\pm n_2;\frac c{n_1}\Big)\,U_w^\pm\Big(\frac{n_1^2n_2N}{c^3M}\Big),
\end{equation}
where $\overline{aM}$ is an inverse of $aM$ modulo $c$, and:
\begin{enumerate}
\item[(V1)] $\widetilde a(n_2,n_1)$ are the coefficients of Lemma~\ref{lem:RSQ}~(ii);
\item[(V2)] $\vt_\pm(c)\in\C$ depends only on $\pi$, the sign and $c$, and $|\vt_\pm(c)|\asymp_\pi1$;
\item[(V3)] $U_w^\pm(x)=x\int_0^\infty w(y)\,J_{\pi,\mp}(xy)\,dy$, where $J_{\pi,\pm}$ are the Bessel functions of \cite[\S3]{Lin21} attached to the archimedean parameters of $\pi$.
\end{enumerate}
\end{lemma}

For $M=1$ this is \cite[Lemma 3.5]{Lin21}, in the normalization of the displayed formula after (8) there, with $\vt_\pm=1$. For general $M$ it is the case $F=\Q$, with trivial different and class group, of the Voronoi formula of Ichino and Templier \cite{IT13} in the form \cite[Corollary 6.2]{Ber26}, written classically. By \cite[Proposition 12.1]{Ber26}, at a prime $p\mid M$, where the additive twist is unramified, the Hankel transform of the new-vector is $\eps(\pi_p,\bpsi_p)p^{a(\pi_p)/2}$ times the new-vector of $\tpi_p$ translated by $p^{a(\pi_p)}$; this produces the coefficients of $\tpi$, the factor $M$ in the argument of $U^\pm_w$ and the inverse of $M$ in the Kloosterman sums, while the root number, the central character at the primes dividing $c$ and the normalizing constants produce $\vt_\pm(c)$. For classical formulations at arbitrary level, including moduli which share primes with the level, see \cite{Cor18}. The proof below uses only (V1)--(V3), the Weil bound $|S(x,n;b)|\le\tau(b)(n,b)^{1/2}b^{1/2}$ for $(x,b)=1$, and the following bounds, which for $\pi_\infty$ a principal series are those of \cite[\S6]{Lin21}, following from \cite[Lemma 3.4]{Lin21}, and which for every $\pi_\infty$ and every level are the case $F=\Q$, $\omega_\infty=1$ of Corollary~\ref{cor:inert}: if $w$ is supported in $[\frac1{8\pi},\frac1\pi]$ and $y^jw^{(j)}(y)\ll_j1$, then
\begin{equation}\label{eq:V3Q8}
U^\pm_w(x)\ll_A\cQ^{-A}\quad(x\ge\cQ^\eps),\qquad x^j\partial_x^jU^\pm_w(x)\ll_j\cQ^{O(\eps)}x^{1/2}\quad(0<x\le\cQ^\eps),
\end{equation}
uniformly in $w$. Only the following features of the shape of \eqref{eq:voronoiQ8} matter: the dual sum has the length $n_1^2n_2\le\cQ^\eps c^3M/N$, the arithmetic factor is a Kloosterman sum of modulus $c/n_1$ whose first argument is $\bar a$ times a unit which depends only on $M$, and the remaining factors have absolute value $\asymp_\pi1$ and do not depend on $n_2$. Any other fixed unit in place of $\overline M$ would do.

\begin{lemma}[(Individual bound)]\label{lem:individualQ}
Let $c\ge1$ with $(c,M)=1$, $a$ coprime to $c$, and $w$ as in \eqref{eq:V3Q8}. Then $\sum_na(1,n)e(an/c)w(n/N)\ll\cQ^{O(\eps)}c^{3/2}+O(\cQ^{-A})$.
\end{lemma}

\begin{proof}
Put $X:=\cQ^\eps c^3M/N$. By \eqref{eq:voronoiQ8}, \eqref{eq:V3Q8} and the Weil bound, the left-hand side is
\[
\ll\cQ^{O(\eps)}c\sum_{n_1\mid c}\sum_{n_1^2n_2\le X}\frac{|\widetilde a(n_2,n_1)|}{n_1n_2}\Big(\frac c{n_1}\Big)^{1/2}\Big(n_2,\frac c{n_1}\Big)^{1/2}\Big(\frac{n_1^2n_2N}{c^3M}\Big)^{1/2}+O(\cQ^{-A}),
\]
which is $\ll\cQ^{O(\eps)}N^{1/2}\sum|\widetilde a(n_2,n_1)|(n_2,c/n_1)^{1/2}(n_1n_2)^{-1/2}$. By Cauchy--Schwarz and Lemma~\ref{lem:RSQ}~(ii) the last sum is $\ll\cQ^{O(\eps)}(\sum_{n_1\mid c}\sum_{n_1^2n_2\le X}(n_2,c/n_1))^{1/2}\ll\cQ^{O(\eps)}X^{1/2}$, and $N^{1/2}X^{1/2}\ll\cQ^\eps c^{3/2}$. If $X<1$, no term survives.
\end{proof}

This is the bound used for the terms $p\mid r$ in \cite[\S6]{Lin21}.

\subsubsection{The non-generic sample points}
The number of triples $(k,l,\beta')$ with $k\beta'\in[\frac R4,2R]$ is $\ll KL(1+R/K)$ if $2R\ge K$, and zero otherwise; in both cases it is $\ll LR=C$. Lemma~\ref{lem:individualQ} with $c=l\beta'\asymp N/\cQ$ and Lemma~\ref{lem:inertQ} give
\[
|\sF^\sharp|\ll\cQ^{O(\eps)}\frac\cQ{K^2N^{3/2}}\cdot C\cdot\Big(\frac N\cQ\Big)^{3/2}=\cQ^{O(\eps)}\frac N{\cQ^{3/2}K},
\]
which corresponds to $F_1^\sharp\ll N^{3/2+\eps}/(PMt)$ in \cite[\S6]{Lin21}. Since $L\le K^4$, this is at most the first term of the bound for $\sF$ in Theorem~\ref{thm:linQ}.

\subsubsection{Cauchy--Schwarz}
For generic $\beta$ we apply Lemma~\ref{lem:voronoiQ} with $c=l\beta$, $a=-k\bar q$ and $w=w_\beta$; then $\overline{aM}\equiv-\bar kq\overline M$ modulo $l\beta$, with inverses modulo $l\beta$. By \eqref{eq:V3Q8} the terms with $n_1^2n_2>\cQ^\eps(l\beta)^3M/N$ are negligible. We insert the result into $\sF^\flat$ and interchange the summations, so that the sums over $\beta$ and over the dual variables $(n_1,n_2)$ are outside and the amplifier is inside, the conditions $k\nmid\beta$ and $n_1\mid l\beta$ being inserted as indicator functions:
\[
\sF^\flat=P\,Y^{iT}\sum_\pm\sum_\beta\chi(\beta)\beta^{-iT}\sum_{n_1,n_2}\frac{\widetilde a(n_2,n_1)}{n_1n_2}\,\cA_\pm(\beta;n_1,n_2)+O(\cQ^{-A}),
\]
\[
\cA_\pm(\beta;n_1,n_2):=\sum_{\substack{k,l:\ k\nmid\beta\\n_1\mid l\beta}}\vt_{k,l}\,x_\beta^{-1/2}c(\beta)\,l\beta\,\vt_\pm(l\beta)\,S\Big(-\bar kq\overline M,\pm n_2;\frac{l\beta}{n_1}\Big)U^\pm_{w_\beta}\Big(\frac{n_1^2n_2N}{(l\beta)^3M}\Big).
\]
Since $\beta\in[\frac R4,2R]$, $l\beta\le4C$ and $n_1^2n_2\ll\cQ^\eps C^3/N$, Cauchy--Schwarz with $|\widetilde a(n_2,n_1)|^2/(n_1n_2)$ outside and Lemma~\ref{lem:RSQ}~(ii) give, as in \cite[(24)]{Lin21},
\begin{equation}\label{eq:CS-FQ8}
|\sF^\flat|\ll\cQ^{O(\eps)}\frac\cQ{K^2N^{3/2}}\,C\,R^{1/2}\,\Omega^{1/2},
\end{equation}
where
\[
\Omega:=\max_\pm\sum_\beta\sum_{n_1,n_2}\frac1{n_1n_2}\Big|\sum_{\substack{k,l:\ k\nmid\beta\\n_1\mid l\beta}}\vt'_{k,l,\beta}\,S\Big(-\bar kq\overline M,\pm n_2;\frac{l\beta}{n_1}\Big)U^\pm_{w_\beta}\Big(\frac{n_1^2n_2N}{(l\beta)^3M}\Big)\Big|^2,
\]
with coefficients $\vt'_{k,l,\beta}:=\vt_{k,l}x_\beta^{-1/2}c(\beta)(l\beta/C)\vt_\pm(l\beta)(\log\cQ)^{-1}$ of absolute value $\ll_\pi1$. The factor $\chi(\beta)\beta^{-iT}$ has disappeared, and with it the $T$-aspect, as in \cite[\S6]{Lin21}: what remains of $T$ are the unimodular coefficients $\vt_{k,l}$ of the amplifier and the sizes $R$ and $C$. The factor $\vt_\pm(l\beta)$ of the Voronoi formula, which depends on the modulus, has become a coefficient of absolute value $\asymp1$ attached to $(k,l,\beta)$.

\subsubsection{The correlation sums: the level as a unit}
After opening the square in $\Omega$ and applying the Poisson summation formula in $n_2$, the following complete sums occur.

\begin{lemma}[(Correlation sums of Kloosterman sums)]\label{lem:corrsumsQ}
Let $s_1,s_2\ge1$, $\fb:=\lcm(s_1,s_2)$, let $t_1,t_2\in\Z$ with $(t_i,s_i)=1$, let $u\in\Z$ with $(u,\fb)=1$, and for $\eta\in\Z$ put
\[
\cC_u(\eta):=\sum_{a\bmod\fb}S(ut_1a,1;s_1)\,S(ut_2a,1;s_2)\,e\Big(\frac{\eta a}\fb\Big).
\]
\begin{enumerate}
\item[(i)] $\cC_u(\eta)=\cC_1(\bar u\eta)$, where $\bar u$ is an inverse of $u$ modulo $\fb$.
\item[(ii)] $|\cC_u(\eta)|\le2^{O(\omega(\fb))}(s_1s_2\fb)^{1/2}(\eta,s_1,s_2)^{1/2}$.
\item[(iii)] $\cC_u(0)=0$ if $s_1\ne s_2$, and $\cC_u(0)=s\,c_s(t_1-t_2)$ if $s_1=s_2=s$.
\end{enumerate}
\end{lemma}

\begin{proof}
(i) Substitute $a\mapsto\bar ua$. (ii) By \cite[Lemma 2]{HN18}, in the form \cite[Lemma 3.8]{Lin21}, applied to the integers $ut_1$ and $ut_2$, we have $|\cC_u(\eta)|\le2^{O(\omega(\fb))}(s_1s_2\fb)^{1/2}(\Delta,\eta,s_1,s_2)(\eta,s_1,s_2)^{-1/2}$ for a certain integer $\Delta$, and $(\Delta,\eta,s_1,s_2)\le(\eta,s_1,s_2)$. (iii) Opening the Kloosterman sums and executing the sum over $a$,
\[
\cC_u(0)=\fb\sum_{x\in(\Z/s_1\Z)^\times}\sum_{\substack{y\in(\Z/s_2\Z)^\times\\ut_1x/s_1+ut_2y/s_2\in\Z}}e\Big(\frac{\bar x}{s_1}+\frac{\bar y}{s_2}\Big).
\]
Write $s_i=gr_i$ with $g=(s_1,s_2)$. The condition reads $ut_1xr_2+ut_2yr_1\equiv0\bmod gr_1r_2$; reducing modulo $r_1$ gives $r_1\mid ut_1xr_2$, hence $r_1=1$, and similarly $r_2=1$. Thus $\cC_u(0)=0$ unless $s_1=s_2=s$. In that case $y\equiv-t_1\bar t_2x$, $\bar x+\bar y\equiv\bar x(1-t_2\bar t_1)$, and the sum over $x$ is the Ramanujan sum $c_s(1-t_2\bar t_1)=c_s(t_1-t_2)$.
\end{proof}

In $\Omega$ we have, by $S(x,\pm n_2;b)=S(\pm xn_2,1;b)$ for $(x,b)=1$, the sums of Lemma~\ref{lem:corrsumsQ} with $s_i=l_i\beta/n_1$, $u=\overline M$ (modulo $\fb$) and $t_i=\mp\bar k_iq$ (inverses modulo $s_i$). By (i), the level only permutes the dual frequencies $\eta$, which does not change $(\eta,s_1,s_2)$; by (iii) and $t_1-t_2\equiv\pm q(k_1-k_2)\overline{k_1k_2}\bmod s$, the zero frequency is
\begin{equation}\label{eq:C0Q8}
\cC(0)=0\quad(l_1\ne l_2),\qquad|\cC(0)|=s\,|c_s(k_1-k_2)|\le s\sum_{h\mid(s,k_1-k_2)}h\quad(l_1=l_2=l,\ s=l\beta/n_1).
\end{equation}
In \cite[\S6]{Lin21} the corresponding statements are \cite[(29)]{Lin21}, obtained from \cite[Lemma 3.8]{Lin21}, and the direct evaluation of $C_{\ell,\ell}(0)$ there; the unit $M$ of loc.\ cit., the conductor of the character, plays the role of our unit $q\overline M$.

\subsubsection{Poisson summation in the dual variable}
We open the square in $\Omega$ and fix $\beta$, $n_1$ and pairs $(k_1,l_1)$, $(k_2,l_2)$ with $n_1\mid(l_1\beta,l_2\beta)$; let $s_i:=l_i\beta/n_1$ and $\fb:=\lcm(s_1,s_2)$. After a smooth dyadic partition of unity $F(n_2/N_1)$ in $n_2$, with $N_1\le\cQ^\eps(l\beta)^3M/(n_1^2N)$, the Poisson summation formula modulo $\fb$ gives
\[
\sum_{n_2\ge1}\frac1{n_2}F\Big(\frac{n_2}{N_1}\Big)S\Big(x_1,\pm n_2;s_1\Big)S\Big(x_2,\pm n_2;s_2\Big)U_1(\dots)\overline{U_2(\dots)}=\frac1\fb\sum_{\eta\in\Z}\cC(\eta)\,\cT(\eta),
\]
the analogue of \cite[(26)]{Lin21}, with $x_i=-\bar k_iq\overline M$, $\cC(\eta)$ as in Lemma~\ref{lem:corrsumsQ}, and
\[
\cT(\eta):=\int_0^\infty F(y)\,U^\pm_{w_\beta,1}(\gamma_1N_1y)\,\overline{U^\pm_{w_\beta,2}(\gamma_2N_1y)}\,e\Big(-\frac{\eta N_1y}\fb\Big)\frac{dy}y,\qquad\gamma_i:=\frac{n_1^2N}{(l_i\beta)^3M},
\]
where $U^\pm_{w_\beta,i}$ is the transform for the pair $(k_i,l_i)$. By \eqref{eq:V3Q8}, integration by parts shows that $\cT(\eta)$ is negligible unless $|\eta|\le\cQ^\eps\fb/N_1$, and
\begin{equation}\label{eq:TboundQ8}
|\cT(\eta)|\ll\cQ^{O(\eps)}\min\big(1,N_1(\gamma_1\gamma_2)^{1/2}\big),\qquad(\gamma_1\gamma_2)^{1/2}=\frac{n_1^2N}{(l_1l_2)^{3/2}\beta^3M},
\end{equation}
the analogue of \cite[(27)]{Lin21}. We split $\Omega=\Omega_0+\Omega_{1a}+\Omega_{1b}$ as in \cite[(30)--(31)]{Lin21}: $\Omega_0$ is the contribution of $\eta=0$ and $(k_1,l_1)=(k_2,l_2)$, $\Omega_{1a}$ that of $\eta\ne0$, and $\Omega_{1b}$ that of $\eta=0$ and $(k_1,l_1)\ne(k_2,l_2)$, which by \eqref{eq:C0Q8} forces $l_1=l_2$ and $k_1\ne k_2$.

\emph{The diagonal $\Omega_0$.} Here $|\cC(0)|=s\varphi(s)\le s^2$ with $s=\fb=l\beta/n_1$, and $|\cT(0)|\ll\cQ^{O(\eps)}$. With the factor $n_1^{-1}$ of $\Omega$, the factor $\fb^{-1}$ of the Poisson formula and the $O(\log\cQ)$ dyadic values of $N_1$, the contribution of $(\beta,n_1,k,l)$ is $\ll\cQ^{O(\eps)}l\beta/n_1^2$. Summing over $n_1\mid l\beta$, $k$, $l$ and $\beta$,
\[
\Omega_0\ll\cQ^{O(\eps)}R\cdot KL\cdot LR=\cQ^{O(\eps)}KC^2,
\]
which is \cite[(30)]{Lin21}.

\emph{The nonzero frequencies $\Omega_{1a}$.} Let first $l_1\ne l_2$. Then $(s_1,s_2)=\beta/n_1$, $\fb=l_1l_2\beta/n_1$ and $(s_1s_2\fb)^{1/2}=l_1l_2\beta^{3/2}n_1^{-3/2}$. By Lemma~\ref{lem:corrsumsQ}~(ii), the elementary bound $\sum_{0<|\eta|\le X}(\eta,s_1,s_2)^{1/2}\le2X\tau(\beta)$ for $X=\cQ^\eps\fb/N_1$, and \eqref{eq:TboundQ8}, the contribution of $(\beta,n_1,k_1,l_1,k_2,l_2)$ and one value of $N_1$ is
\[
\ll\cQ^{O(\eps)}\frac1{n_1}\cdot\frac{(s_1s_2\fb)^{1/2}}\fb\cdot\frac\fb{N_1}\cdot N_1\frac{n_1^2N}{(l_1l_2)^{3/2}\beta^3M}=\cQ^{O(\eps)}\frac N{n_1^{1/2}(l_1l_2)^{1/2}\beta^{3/2}M}.
\]
Summing over $n_1\mid\beta$, $k_1,k_2$, $l_1\ne l_2$ and $\beta$ gives $\ll\cQ^{O(\eps)}R\cdot K^2\cdot L^2\cdot N/(LR^{3/2})$. For $l_1=l_2=l$ we have $s_1=s_2=\fb=l\beta/n_1$, and the same computation gives $N/(n_1^{1/2}l^{3/2}\beta^{3/2}M)$ for each tuple, with $L$ instead of $L^2$ pairs, which is smaller by a factor $L^{-3/2}$. Hence
\[
\Omega_{1a}\ll\cQ^{O(\eps)}\frac{K^2LN}{R^{1/2}}=\cQ^{O(\eps)}(N\cQ)^{1/2}(KL)^{3/2},
\]
which is the estimate of $\Omega_{1a}$ in \cite[\S6]{Lin21}.

\emph{The zero frequency off the diagonal, $\Omega_{1b}$.} Here $l_1=l_2=l$ and $k_1\ne k_2$, and by \eqref{eq:C0Q8} the contribution of $(\beta,n_1,l,k_1,k_2)$ and one $N_1$ is $\ll\cQ^{O(\eps)}n_1^{-1}\sum_{h\mid(s,k_1-k_2)}h$, where $h\le K$ since $0<|k_1-k_2|\le K$. Summing first over the pairs $k_1\ne k_2$ with $k_1\equiv k_2\bmod h$, whose number is $\le2K(2K/h+1)$, we get
\[
\Omega_{1b}\ll\cQ^{O(\eps)}\sum_\beta\sum_l\sum_{n_1\mid l\beta}\frac1{n_1}\sum_{h\mid l\beta,\,h\le K}h\Big(\frac{K^2}h+K\Big)\ll\cQ^{O(\eps)}RLK^2=\cQ^{O(\eps)}CK^2,
\]
which is dominated by $\Omega_0$ since $C=NK/\cQ\ge K$.

\subsubsection{Conclusion}
Altogether $\Omega\ll\cQ^{O(\eps)}(KC^2+(N\cQ)^{1/2}(KL)^{3/2})$, and \eqref{eq:CS-FQ8} gives
\[
|\sF^\flat|\ll\cQ^{O(\eps)}\frac{\cQ CR^{1/2}}{K^2N^{3/2}}\Big(K^{1/2}C+(N\cQ)^{1/4}(KL)^{3/4}\Big)=\cQ^{O(\eps)}\Big(\frac{NK}{\cQ^{3/2}L^{1/2}}+\Big(\frac{NKL}\cQ\Big)^{1/4}\Big),
\]
by $C=NK/\cQ$ and $R=NK/(\cQ L)$. Together with the bound for $\sF^\sharp$ this proves the bound for $\sF$ in Theorem~\ref{thm:linQ}, for every $N$ with $\cQ^{1+\eps}\le N\le\cQ^2$. This completes the proof of Theorem~\ref{thm:linQ}. \qed

\begin{remark}\label{rem:Fcompare}
(a) For $M=1$ and $q$ prime, $|\sF|=C_0K^2\cQ^{-1/2}N^{-1/2}|\sF^{\mathrm{Lin}}|$ by Proposition~\ref{prop:Lincomp}, and the bound just proved is \cite[Proposition 6.2]{Lin21}, $\sF^{\mathrm{Lin}}\ll N^{3/2+\eps}P/(MtL^{1/2})+N^{3/4+\eps}(MtPL)^{1/4}$, together with Lin's bound for the terms $p\mid r$.

(b) The level enters the proof at four places: the moduli $l\beta$ are coprime to $M$, because the sampling functions $\mathbf 1_{\Z_p^\times}$ at $p\mid M$ exclude the sample points divisible by $p$ and the amplifier avoids the primes dividing $M$; the factor $\vt_\pm(l\beta)$ becomes a bounded coefficient after the first Cauchy--Schwarz; the unit $\overline M$ in the Kloosterman sums is removed by Lemma~\ref{lem:corrsumsQ}~(i); and the factor $M$ in the argument of the Hankel transforms changes the lengths of the dual sums by a bounded factor. The archimedean analysis is that of \cite[\S6]{Lin21}, which depends only on $\pi_\infty$.

(c) In \S\ref{sec:FF} the same argument was transferred to a number field $F$, with the local correlation sums of \cite[Lemmas 4.3--4.5]{Ber26}. Over $\Q$ the statement (C2) of loc.\ cit.\ is the elementary evaluation \eqref{eq:C0Q8}, and (C1) is \cite[Lemma 2]{HN18}.
\end{remark}

\subsection{The case \texorpdfstring{$q=1$}{q=1} and the \texorpdfstring{$t$}{t}-aspect at arbitrary level}\label{sec:q1}

\begin{proposition}[(The reduction for $q=1$)]\label{prop:q1}
Let $q=1$, with the conventions of Definition~\ref{def:q1}, so that $\cQ=T\ge2$ and $H=T^{3/2}$. Then the statements of \S\ref{sec:hybridQ} hold for $\pi$, with $L(\frac12+iT,\pi)$ in place of $L(\frac12+iT,\pi\otimes\chi)$. In particular:
\begin{enumerate}
\item[(a)] for the test vector $\varphi=\pi(u_{12}(-c))\varphi^\circ$ of \S\ref{sec:choiceQ} at the height $H=T^{3/2}$ we have $|Z_\infty(W_\infty,\frac12+iT)|=2\pi V_0(\frac1{2\pi})T^{-1/2}(1+O(T^{-1}))$, and
\[
L(\tfrac12+iT,\pi)\ll T^{1/2}\log T\,\sup\big(|\sF|+|\sO|\big)+T^{3/4-\kappa/2+\eps},
\]
with the supremum over $f\in\{h_1,\Psi\}$ and $T^{-\eps}/2\le Y\le2T^\kappa$;
\item[(b)] $S_f(Y)=\sF-\sO$ exactly, with $\sF$ and $\sO$ as in \eqref{eq:FintroQ} and \eqref{eq:OintroQ} for $q=1$; explicitly
\[
\sF=\frac1{c_M}\sum_{k,l}c_{k,l}\sum_{\substack{\beta\ge1\\(\beta,M)=1}}\frac1\beta\,\rho_Y(t_\beta)\,t_\beta^{iT}\,\varphi^\circ_1\Big(u_{12}\Big(-\frac k{l\beta}\Big)a_1(t_\beta)\Big),\qquad t_\beta=\frac{T^{1/2}k}{l\beta},
\]
and
\[
\sO=N^{1/2}Y^{iT}\sum_{k,l}c_{k,l}\sum_{d\mid M_0}\frac{\mu(d)}{d^\ast}\sum_{\substack{h\ne0\\(h,d)=1}}\sum_{n\ge1}\frac{a(1,n)}n\,\widehat{\psi_n}\Big(\frac{h\Lambda_{k,l}}d\Big),
\]
with $\Lambda_{k,l}=kN/(lT)$;
\item[(c)] for fixed $\kappa>0$ and $0<\eps<\kappa$ we have the geometric approximate functional equation
\[
Z(\varphi,\tfrac12+iT)=\int_{\Rp}\varphi_1\big(a_1(t)\big)\Big(h\Big(\frac t{T^\kappa}\Big)-h\Big(\frac t{T^{-\kappa}}\Big)\Big)t^{iT-1/2}\dx t+O\big(T^{1/4-\kappa/2+\eps}\big),
\]
and, with $h_0$, $h_1$ and $\widetilde h_0$ as in Lemma~\ref{lem:dualweight} for $\cQ=T$, the dual weight
\[
G(x):=\frac1{2\pi i}\int_{(c)}\widetilde h_0(-s)\,\gamma_\infty(\tfrac12+iT+s)\Big(\frac{T^3}{4\pi^2Mx}\Big)^s\,ds\qquad(x>0,\ c\le0),
\]
where $\gamma_\infty(s)=L(1-s,\tpi_\infty)/L(s,\pi_\infty)$, and with $A\ge10$, $\Phi:=\overline{\cT_A^-G}$ and $\Psi:=\sum_{k<A}(\mathrm{id}-\cT_A)^k\Phi$, the reflection step
\[
\Big|\int_{\Rp}\varphi_1\big(a_1(t)\big)\,h_0(t)\,t^{iT-1/2}\dx t\Big|\le\Big|\int_{\Rp}\varphi_1\big(a_1(t)\big)\,\Psi(t)\,t^{iT-1/2}\dx t\Big|+O\big(T^{-8}\big).
\]
\end{enumerate}
\end{proposition}

\begin{proof}
We go through \S\ref{sec:hybridQ}. Without the place $q$ the twisted first projection is the first projection, and Lemma~\ref{lem:twistexp} becomes the Fourier--Whittaker expansion
\[
\varphi_1\big(a_1(y)\big)=\sum_{n\ne0}\frac{a(1,|n|)}{|n|}\,W_\infty\big(a_1(ny)\big),
\]
so that the unfolding Theorem~\ref{thm:unfold} gives $Z(\varphi,s)=L(s,\pi)Z_\infty(W_\infty,s)$. The functional equation Theorem~\ref{thm:FE} holds with the conductor $M$ in place of $Mq^3$. The lines of Lemma~\ref{lem:horocycles} reduce to the single line $x=-ct$, $\varphi_1(a_1(t))=\varphi_1^\circ(u_{12}(-ct)a_1(t))$. The local integral Proposition~\ref{prop:SP} is unchanged, and (a) follows as in Theorem~\ref{thm:hybridreduction}~(a), without the Gauss sum. The geometric approximate functional equation, the periods and the reflection step Theorems~\ref{thm:gafehyb} and~\ref{thm:AFEhyb} use only these statements and the convexity bound, with $\cQ=T$; in Lemma~\ref{lem:dualweighthyb} the factor is $(T^3/(4\pi^2Mx))^s$, since $H^2=T^3$, and the error term of the reflection step is $\cQ^{3/2}T^{-A}=T^{3/2-A}\le T^{-8}$ for $A\ge10$. This gives (c). Lemma~\ref{lem:xformQ} holds verbatim. The key identity Lemma~\ref{lem:keyidQ} and Corollary~\ref{cor:keyidM} is the Poisson summation formula for $\psi_n(\cdot/\Lambda)\otimes\Phi_\fin$, without the factor $\Phi_q$:
\[
\int_\R\psi_n(x)\,dx=\frac1{c_M\Lambda}\sum_{\substack{\beta\ge1\\(\beta,M)=1}}\psi_n\Big(\frac\beta\Lambda\Big)-\sum_{d\mid M_0}\frac{\mu(d)}{d^\ast}\sum_{\substack{h\ne0\\(h,d)=1}}\widehat{\psi_n}\Big(\frac{h\Lambda}d\Big).
\]
For $\Lambda=\Lambda_{k,l}=kN/(lT)$ the archimedean phase of the sample at $\beta$ is
\[
\bpsi_\infty\big(Tn\Lambda_{k,l}/(N\beta)\big)=e\big(-kn/(l\beta)\big),
\]
an additive character of modulus $l\beta$, without a reciprocity step; this is Corollary~\ref{cor:forcedQ} for $q=1$, and the mesh is forced in the sense of Remark~\ref{rem:forcedQ}. Lemma~\ref{lem:rational} holds with $\bar q=1$, the samples being the points $u_{12}(-k/(l\beta))a_1(T^{1/2}k/(l\beta))$. The amplified identity Lemma~\ref{lem:ampQ} reduces to $\sum c_{k,l}=1$: for $q=1$ the amplifier is an average over the meshes $\Lambda_{k,l}$. Inserting it into Lemma~\ref{lem:xformQ} gives (b), as in the proof of Proposition~\ref{prop:decompM}.
\end{proof}

For $M=1$, Proposition~\ref{prop:q1} is the key identity of Schumacher \cite{Sch22}, amplified as in \cite{Lin21}.

\begin{proof}[Proof of Corollary~\ref{cor:levelM}]
For $\kappa=\frac1{18}-2\eps$, $K=\cQ^{5/18}$ and $L=\cQ^{1/9}$ we have $\cQ^{13/9}\le N\le2\cQ^{3/2+\eps}$, and Theorem~\ref{thm:linQ} gives $|S_f(Y)|\le|\sF|+|\sO|\ll\cQ^{2/9+O(\eps)}$. Theorem~\ref{thm:hybridreduction}~(b) for $F=\Q$ gives $L(\frac12+iT,\pi\otimes\chi)\ll\cQ^{1/2+2/9+O(\eps)}+\cQ^{3/4-\kappa/2+\eps}\ll\cQ^{3/4-1/36+O(\eps)}$.
\end{proof}

\begin{proof}[Proof of Theorem~\ref{thm:taspectM}]
Since $\pi$ is unitary, $L(\frac12-iT,\pi)=\overline{L(\frac12+iT,\tpi)}$, and $\tpi$ satisfies the same assumptions; we may therefore assume $T\ge2$, the range $|T|\le2$ being trivial. By Proposition~\ref{prop:q1} (a) and Theorem~\ref{thm:linQ} with $q=1$, the computation in the proof of Corollary~\ref{cor:levelM}, with $\cQ=T$, gives $L(\frac12+iT,\pi)\ll T^{3/4-1/36+O(\eps)}$.
\end{proof}

\subsection{Characters whose conductor divides the level}\label{sec:qMQ}

In this section $q$ is a prime with $q\mid M$ and $\chi$ is primitive modulo $q$. The component $\pi_q$ is ramified, and $W_q$ is its new-vector \cite{JPSS81}, normalized by $W_q(1)=1$. We put $M^{(q)}:=Mq^{-v_q(M)}$ and $L^{(q)}(s,\pi\otimes\chi):=\sum_{(n,q)=1}a(1,n)\chi(n)n^{-s}$.

\begin{proposition}[(The integral representation and the key identity when $q\mid M$)]\label{prop:qM}
Let $\varphi$, $\varphi_1^\chi$ and $Z_q(\chi,n)$ be defined as in \S\ref{sec:hybridQ}.
\begin{enumerate}
\item[(i)] Lemma~\ref{lem:twistexp} and Lemma~\ref{lem:horocycles} hold verbatim: for $t>0$
\[
\varphi_1^\chi\big(a_1(t)\big)=\frac1q\sum_{u\bmod q}\bchi(u)\,\varphi^\circ_1\Big(u_{12}\Big(\frac uq-ct\Big)a_1(t)\Big)
\]
and
\[
\varphi_1^\chi\big(a_1(t)\big)=Z_q(\chi)\sum_{n\ge1}\chi(n)\,\frac{a(1,n)}n\,W_\infty\big(a_1(nt)\big).
\]
\item[(ii)] We have
\[
Z(\varphi,\chi,s)=Z_q(\chi)\,L^{(q)}(s,\pi\otimes\chi)\,Z_\infty(W_\infty,\chi_\infty,s),
\]
where $L^{(q)}(s,\pi\otimes\chi)=L(s,\pi\otimes\chi)\,L(s,\pi_q\otimes\chi_q)^{-1}$, and $|L(\frac12+iT,\pi_q\otimes\chi_q)|^{\pm1}\ll_\pi1$ for all $T\in\R$.
\item[(iii)] The key identity of level $M$ Corollary~\ref{cor:keyidM} holds with $c_M$ and $M_0$ replaced by $c_{M^{(q)}}$ and $M_0/q$; the condition $(\beta,M)=1$ on the sample points is unchanged.
\end{enumerate}
\end{proposition}

\begin{proof}
(i) The first equality is Lemma~\ref{lem:horocycles}, whose proof uses only Lemma~\ref{lem:exchange}, that is, the invariance of the new-vectors at the primes $p\ne q$ under $u_{12}(\Z_p)$. For the second, Lemma~\ref{lem:addtwist} gives $\varphi_1(a_1(y)u_{12}([-u/q]_q))=\sum_{\gamma\in\Q^\times}\bpsi_q(\gamma u/q)W_\varphi(a_1(\gamma y))$ for $y\in\R^\times$, and integrating against $\chi_q(u)$ gives $\sum_\gamma Z_q(\chi,\gamma)W_\varphi(a_1(\gamma y))$. The local statement Lemma~\ref{lem:gauss}~(i), that $Z_q(\chi,\gamma)=\chi(\gamma)Z_q(\chi)$ for $\gamma\in\Z_q^\times$ and $Z_q(\chi,\gamma)=0$ otherwise, does not involve $\pi$. For $\gamma\in\Z_q^\times$ we have $W_q(a_1(\gamma))=W_q(1)=1$, since $a_1(\Z_q^\times)$ is contained in the group $K_1(q^{a(\pi_q)})$ under which the new-vector is invariant \cite{JPSS81}. Hence $W_\varphi(a_1(\gamma y))=W_\infty(a_1(\gamma y))a(1,|\gamma|)/|\gamma|$ for $\gamma\in\Z\smallsetminus\{0\}$ coprime to $q$, by the definition of the coefficients $a(1,n)$, and the new-vectors at $p\ne q$ vanish unless $\gamma\in\Z_p$. (ii) The unfolding of Theorem~\ref{thm:unfold} with (i) gives $Z(\varphi,\chi,s)=Z_q(\chi)\sum_{(n,q)=1}a(1,n)\chi(n)n^{-s}Z_\infty(\dots)$, and the Dirichlet series is $\prod_{p\ne q}L(s,\pi_p\otimes\chi_p)$, since $\chi_p$ is unramified and $a(1,p^j)$ are the coefficients of $L(s,\pi_p)$ for $p\ne q$. The local factor $L(s,\pi_q\otimes\chi_q)$ is $\prod_j(1-\alpha_jq^{-s})^{-1}$ with at most three $\alpha_j$, and $|\alpha_j|<q^{1/2}$ by \cite{JS81}, which gives the bound, since there are only finitely many $q\mid M$ and $\chi$. (iii) In the proof of Lemma~\ref{lem:keyidQ} the function $\Phi_q(x)=\bchi_q(x)\bpsi_q(m\bar x/q)$ is supported on $\Z_q^\times$, so that the sampling function of the level at $q$ is already built in; we apply the Poisson summation formula to $\psi_n(\cdot/\Lambda)\otimes\bigotimes_{p\ne q}\Phi_p\otimes\Phi_q$ with $\Phi_p=\mathbf 1_{\Z_p^\times}$ for $p\mid M^{(q)}$ and $\Phi_p=\mathbf 1_{\Z_p}$ otherwise, and the computation of Corollary~\ref{cor:keyidM} applies with $M^{(q)}$ in place of $M$. The sample points are the $\beta$ coprime to $M^{(q)}$ with $\chi(\beta)\ne0$, that is, coprime to $M$.
\end{proof}

\begin{remark}[(The functional equation when $q\mid M$)]\label{rem:FEqM}
By Proposition~\ref{prop:qM}~(ii), $Z(\varphi,\chi,s)=Z_q(\chi)P_q(q^{-s})L(s,\pi\otimes\chi)Z_\infty(W_\infty,\chi_\infty,s)$ with a polynomial $P_q$ of degree at most $3$, and $L(s,\pi\otimes\chi)$ satisfies the functional equation with the conductor $C(\pi\otimes\chi)$ and the gamma factor of $\pi_\infty\otimes\chi_\infty$. The reflection step of Theorem~\ref{thm:AFEhyb} therefore goes through with the dual sum over all $n\ge1$, including the powers of $q$, with $Mq^3$ replaced by $C(\pi\otimes\chi)$, and with the dual weight replaced by a linear combination of at most four of its dilates by powers of $q$. For fixed $\pi$ these are bounded modifications, and $C(\pi\otimes\chi)$ may be smaller than $Mq^3$; this is the phenomenon of conductor dropping. Since the case $q\mid M$ of Corollary~\ref{cor:fixed} follows more directly from Theorem~\ref{thm:taspectM}, we do not carry this out.
\end{remark}

\begin{remark}[(Why $q\mid M$ is not a hybrid aspect)]\label{rem:drop}
For fixed $\pi$, $q\mid M$ implies $q\le M$, so that only finitely many pairs $(q,\chi)$ occur. If $\pi$ varies with $q$, the relevant conductor is that of $\pi\otimes\chi$. For instance, let $\pi_0$ be a cuspidal representation of conductor one, $\eta$ a primitive character modulo $q$ and $\pi:=\pi_0\otimes\eta$. Then $\pi_q=\pi_{0,q}\otimes\eta_q$ is a principal series of three characters of conductor $q$, so that $M=q^3$, and $\pi\otimes\bar\eta=\pi_0$; thus $L(\frac12+iT,\pi\otimes\bar\eta)=L(\frac12+iT,\pi_0)$ is of conductor one, and no bound in terms of $Mq^3T^3=q^6T^3$ can be subconvex. A subconvexity problem with $q\mid M$ and $M\to\infty$ is a problem in the level aspect, which requires bounds uniform in $M$ and measured by $C(\pi\otimes\chi)$. We have not computed the dependence of the implied constants of Theorem~\ref{thm:linQ} on $M$ (Remark~\ref{rem:uniformM}); since $M\ge q$ in this situation, even a polynomial dependence on $M$ would not suffice for this purpose.
\end{remark}

\begin{remark}[(No collusion between level and modulus)]\label{rem:collusion}
The Voronoi summation formula is applied in \S\ref{sec:FQ} only to moduli $l\beta$ coprime to $qM$, for every $M$: the sampling functions $\mathbf 1_{\Z_p^\times}$ at $p\mid M$ remove the sample points divisible by $p$, the character $\chi$ removes those divisible by $q$, and the amplifier avoids the primes dividing $qM$. By Proposition~\ref{prop:qM}~(iii) this remains true for $q\mid M$. Hence the general Voronoi formula in which level and modulus collude \cite{Cor18}, or the formula for moduli divisible by the level \cite{Zho18}, is not needed in the method of integral representations: the adelic key identity selects the moduli coprime to the level by itself.
\end{remark}

\subsection{Proofs of Theorem~\ref{thm:allQ} and Corollary~\ref{cor:fixed}}

\begin{proof}[Proof of Theorem~\ref{thm:allQ}]
By Lemma~\ref{lem:heckeQ}, $\omega=\chi|\cdot|^{iT}$ and $L(\frac12,\pi\otimes\omega)=L(\frac12+iT,\pi\otimes\chi)$ with $\chi$ of conductor $q$, and $C(\omega)=q(1+|T|)$. If $q=1$, this is Theorem~\ref{thm:taspectM}, proved in \S\ref{sec:q1}; its archimedean input \eqref{eq:V3Q8} holds for every $\pi_\infty$ by Corollary~\ref{cor:inert}. If $q$ is a prime not dividing $M$, this is Theorem~\ref{thm:mainQ}.
\end{proof}

\begin{proof}[Proof of Corollary~\ref{cor:fixed}]
Let $\pi':=\pi\otimes(\chi_1\circ\det)$. It is a unitary cuspidal automorphic representation of $\GL_3(\A)$, its archimedean component is $\pi_\infty\otimes\sgn^{a_1}$ with $\chi_1(-1)=(-1)^{a_1}$, and its component at $q_2$ is unramified, since those of $\pi$ and $\chi_1$ are; thus $q_2$ does not divide the conductor of $\pi'$. Since $L(s,\pi\otimes\chi_1\chi_2)=L(s,\pi'\otimes\chi_2)$, Theorem~\ref{thm:allQ} for $\pi'$ and $\omega=\chi_2|\cdot|^{iT}$, of conductor $q_2$ or $1$, gives the claim, with a constant depending on $\pi'$, that is, on $\pi$ and $\chi_1$. The last statement is the case $\chi_1=\chi$, $\chi_2=1$; since $q\mid M$, there are only finitely many such $\chi$, and the constant depends only on $\pi$.
\end{proof}

\subsection{Concluding remarks}

\begin{remark}[(Uniformity in the level)]\label{rem:uniformM}
The implied constants in Theorems~\ref{thm:allQ}, \ref{thm:taspectM} and~\ref{thm:linQ} depend on $\pi$ through the Rankin--Selberg constants, the constants in the Voronoi formula and its archimedean transforms, the convexity bound and the reflection step. In the counting arguments of \S\S\ref{sec:OQ}--\ref{sec:FQ} the level enters only through factors $M_0^{O(1)}$ and the unit $\overline M$. We have not tracked the dependence on $M$ of the remaining constants; a polynomial dependence would give a hybrid bound in $M$ and $qT$ with a small power of $M$, but it would not address the problem of Remark~\ref{rem:drop}.
\end{remark}
\begin{remark}[(The rational horocycle points for $q=1$)]\label{rem:horocycleq1}
By Proposition~\ref{prop:q1}~(b), for $q=1$ the sum $\sF$ is a weighted sum of the values of the non-oscillating form $\varphi^\circ_1$ at the points $u_{12}(-k/(l\beta))a_1(T^{1/2}k/(l\beta))$, with $\beta$ coprime to $M$. These are the points $k(-1+iT^{1/2})/(l\beta)$ of the upper half plane, on the ray from the origin through $-1+iT^{1/2}$, at the rational abscissae $-k/(l\beta)$; the $T$-aspect is carried by the factor $t_\beta^{iT}$. In the hybrid aspect the abscissae are $-k\bar q/(l\beta)$ modulo one (Remark~\ref{rem:rational}).
\end{remark}

\section{The adeles of \texorpdfstring{$\Q$}{Q}, level \texorpdfstring{$M$}{M}: the \texorpdfstring{$q$}{q}-aspect}\label{sec:qaspQ}

In this section the archimedean twist is trivial: $q\nmid M$ is a prime, $\chi$ is a primitive Dirichlet character modulo $q$, regarded as an adelic character as in Lemma~\ref{lem:heckeQ}, and $T=0$. We prove the bound of Holowinsky and Nelson \cite{HN18} for $M=1$, and of Berta \cite[Theorem 1.1]{Ber26} for $F=\Q$, at every level, in the form of bounds for the global and the local zeta integrals.

\begin{theorem}[(Bounds for the global and the local zeta integrals on the adeles of $\Q$)]\label{thm:qaspQ}
Let $\varphi\in\pi$ be the vector of \S\ref{sec:choiceqQ} and $\varphi_1^\chi$ its twisted first projection. Then
\[
Z(\varphi,\chi,\tfrac12)=\int_{\Q^\times\backslash\A^\times}\varphi_1^\chi\big(a_1(y)\big)\chi(y)\,|y|^{-1/2}\dx y=\int_{\Rp}\varphi_1^\chi\big(a_1(t)\big)\,t^{-1/2}\dx t\ll_{\pi,\eps}q^{1/4-1/36+\eps},
\]
and the local zeta integrals at $q$ and at the real place satisfy
\[
Z_q(\chi)\,Z_\infty(W_\infty,\chi_\infty,\tfrac12)=\Ut(0)\,\frac{\tau(\bchi)}{q},\qquad\big|Z_q(\chi)\,Z_\infty(W_\infty,\chi_\infty,\tfrac12)\big|=\Ut(0)\,q^{-1/2},
\]
with a constant $\Ut(0)>0$ independent of $q$ and $\chi$. Consequently, for every $M\ge1$,
\[
L(\tfrac12,\pi\otimes\chi)\ll_{\pi,\eps}q^{3/4-1/36+\eps}.
\]
\end{theorem}

This is the case $T=0$ of Theorem~\ref{thm:explicitQ}~(a) and the case $F=\Q$ of Theorem~\ref{thm:qaspF}. We give the specialized argument, because over $\Q$ every step becomes a statement about sums over integers: the torus periods are point values \eqref{eq:pointvalue}, the periods of the vector are averages of horocycle periods over the residues modulo $q$ (Lemma~\ref{lem:horocycleQ}), the key identity of level $M$ is the Poisson summation formula with the M\"obius inversion of the coprimality condition built into the dual lattice (Corollary~\ref{cor:keyidqQ}), and for $M=1$ all of this reduces to the classical computation of Holowinsky and Nelson (\S\ref{sec:qaspone}).

\subsection{The symmetric vector over \texorpdfstring{$\Q$}{Q} and its local zeta integrals}\label{sec:choiceqQ}

Let $u_0$, $U$, $V_0$ and $V_1$ be the functions fixed in \S\ref{sec:choice}, so that $U,V_0\in C_c^\infty([\frac12,2])$, $V_0\ge0$, $U(1/z)=U(z)$ and $V_1(1)=1$, and put $H:=q^{3/2}$. The archimedean component of the vector is the Whittaker function $W_\infty\in\mathcal W(\pi_\infty,\psi_\infty)$ with
\[
W_\infty\left[\begin{pmatrix}\begin{pmatrix}y&x\\0&1\end{pmatrix}k\begin{pmatrix}z&0\\0&z\end{pmatrix}&0\\0&1\end{pmatrix}\right]=H^{1/2}\,V_0\Big(\frac yH\Big)V_1(z)\,\psi_\infty(x)
\]
for $y,z>0$, $x\in\R$ and $k\in\SO_2(\R)$, which vanishes on the matrices of negative determinant and exists and is unique by Theorem~\ref{thm:kirillov}; this is Definition~\ref{def:twistedvector} for $F=\Q$ and $\omega=\chi$. At the primes $p\ne q$ the vector is the new-vector of Definition~\ref{def:newform}, and at $q$ it is the spherical vector, since $q\nmid M$. We let $\varphi\in\pi$ be the vector with $W_\varphi=W_\infty\otimes\bigotimes_pW_p$. Then
\begin{equation}\label{eq:testvectorqQ}
W_\infty\big(a_1(y)\big)=H^{1/2}\,V_0\Big(\frac yH\Big)=y^{1/2}\,U\Big(\frac yH\Big)\quad(y>0),\qquad W_\infty\big(a_1(y)\big)=0\quad(y<0).
\end{equation}
By Lemma~\ref{lem:twistexp}, Lemma~\ref{lem:gauss}~(i) and \eqref{eq:Wfin}, the Fourier terms with $\gamma\notin\Z$ or $\gamma<0$ vanish, and for $t>0$
\begin{equation}\label{eq:twistexp-tQ}
\varphi_1^\chi\big(a_1(t)\big)=Z_q(\chi)\sum_{n\ge1}\chi(n)\,\frac{a(1,n)}{n}\,W_\infty\big(a_1(nt)\big)=Z_q(\chi)\,t^{1/2}\sum_{n\ge1}\frac{\chi(n)a(1,n)}{n^{1/2}}\,U\Big(\frac{nt}{H}\Big);
\end{equation}
in particular $\varphi_1^\chi(a_1(t))=0$ for $t>2H$.

\begin{lemma}[(The local zeta integrals of the symmetric vector)]\label{lem:localqQ}
For every continuous function $\mathsf F$ on $\Rp$ such that the integrals converge absolutely,
\[
\int_{\R^\times}W_\infty\big(a_1(y)\big)\chi_\infty(y)\,\mathsf F\big(|y|\big)|y|^{-1/2}\dx y=\int_{\Rp}U(z)\,\mathsf F(Hz)\dx z.
\]
The Mellin transform $\Ut(s):=\int_{\Rp}U(z)z^s\dx z$ is entire and even, $\Ut(0)>0$, and $\Ut(\sigma+it)\ll_{A,\mathsf K}(1+|t|)^{-A}$ for $\sigma$ in a compact set $\mathsf K\subset\R$. For all $s\in\C$,
\[
Z_\infty(W_\infty,\chi_\infty,\tfrac12+s)=q^{3s/2}\,\Ut(s),\qquad Z(\varphi,\chi,\tfrac12+s)=\frac{\tau(\bchi)}{q}\,q^{3s/2}\,\Ut(s)\,L(\tfrac12+s,\pi\otimes\chi).
\]
\end{lemma}

\begin{proof}
By \eqref{eq:testvectorqQ}, $W_\infty(a_1(y))$ vanishes for $y<0$, so that $\chi_\infty$ plays no role, and the substitution $y=Hz$ together with $V_0(z)z^{-1/2}=U(z)$ gives the first identity. With $\mathsf F(r)=r^s$ we obtain $Z_\infty(W_\infty,\chi_\infty,\frac12+s)=H^s\Ut(s)=q^{3s/2}\Ut(s)$. The function $\Ut$ is entire since $U$ has compact support in $\Rp$; it is even since $U(1/z)=U(z)$ and $\dx z$ is invariant under $z\mapsto1/z$; $\Ut(0)=\int U\dx z>0$; and it decays rapidly in vertical strips by repeated integration by parts with $z\partial_z$. By Lemma~\ref{lem:localfinite} the local zeta integrals at the primes $p\ne q$ are the local $L$-factors $L(s,\pi_p\otimes\chi_p)$, and at $q$ the local zeta integral is the Gauss sum $Z_q(\chi)=\tau(\bchi)/q$ of Lemma~\ref{lem:gauss}~(ii), the $L$-factor of $\pi_q\otimes\chi_q$ being $1$. Theorem~\ref{thm:unfold} gives the last identity.
\end{proof}

Thus the oscillation of the local zeta integrals is contained in the Gauss sum, and the archimedean part is evaluated exactly, in analogy with the stationary phase evaluation of \cite[Lemma 14]{Sch22} in the $t$-aspect (Lemma~\ref{lem:localT}); this is Lemma~\ref{lem:local} for $F=\Q$, where $c_\infty=1$, $\hw=1$ and $U_\infty=U$. As in Remark~\ref{rem:choice}~(b), the bump sits at the height $H=q^{3/2}$, the square root of the analytic conductor of $\pi\otimes\chi$ up to the fixed factor $M^{1/2}$; the periods of $\varphi$ at $|y|\asymp Y$ are those of the vector of \cite[\S8]{Ber26} at the height $Y/H$.

By Lemma~\ref{lem:localqQ}, $Z(\varphi,\chi,s)$ is entire and decays rapidly in vertical strips, so that $\varphi_1^\chi(a_1(t))$ decays faster than any power of $t$ as $t\to0$; with \eqref{eq:pointvalue} and \eqref{eq:twistexp-tQ}, $Z(\varphi,\chi,s)=\int_{\Rp}\varphi_1^\chi(a_1(t))t^{s-1}\dx t$ for all $s\in\C$. For $F=\Q$ and $\omega=\chi$ we have $\cQ=Q=q$, $\cC=M$ and $\hw=1$, and the results of \S\ref{sec:gafe} take the following form.

\begin{theorem}[(The geometric approximate functional equation and the reflection formula over $\Q$)]\label{thm:gafeqQ}
Let $0<\eps<\kappa$.
\begin{enumerate}
\item[(i)] We have
\[
Z(\varphi,\chi,\tfrac12)=\int_{\Rp}\varphi_1^\chi\big(a_1(t)\big)\Big(h\Big(\frac{t}{q^\kappa}\Big)-h\Big(\frac{t}{q^{-\kappa}}\Big)\Big)t^{-1/2}\dx t+O\big(q^{1/4-\kappa/2+\eps}\big).
\]
\item[(ii)] Let $h_0,\dots,h_3$ be as in Lemma~\ref{lem:dualweight} with $\cQ=q$, so that $h_2+ih_3=G^\flat$ with
\[
G^\flat(x)=\frac1{2\pi i}\int_{(c)}\widetilde h_0(-s)\,\gamma_\infty(\tfrac12+s)\,(Mx)^{-s}\,ds\qquad(x>0,\ c\le0),
\]
and put $J_m:=\int_{\Rp}\varphi_1^\chi(a_1(t))h_m(t)t^{-1/2}\dx t$ for $m=0,1,2,3$. Then
\[
J_0=\eps(\pi\otimes\chi)\,\frac{Z_q(\chi)}{\overline{Z_q(\chi)}}\,\big(\overline{J_2}+i\,\overline{J_3}\big).
\]
\item[(iii)] Consequently
\begin{equation}\label{eq:AFEqQ}
Z(\varphi,\chi,\tfrac12)\ll\log q\sum_{f\in\{h_1,h_2,h_3\}}\ \sup_{q^{-\eps}/2\le Y\le2q^\kappa}|S_f(Y)|+O\big(q^{1/4-\kappa/2+\eps}\big),
\end{equation}
where, with $N:=H/Y$, $\rho_Y(t):=f(t)g(t/Y)t^{-1/2}$ and the weight $w$ of Lemma~\ref{lem:int2sum},
\begin{equation}\label{eq:SfYqQ}
\begin{gathered}
S_f(Y)=\int_{\Rp}\varphi_1^\chi\big(a_1(t)\big)\rho_Y(t)\dx t=\frac1{\sqrt N}\sum_{n\ge1}a(1,n)\,w\Big(\frac nN\Big)Z_q(\chi,n),\\
Z_q(\chi,n)=\frac1q\sum_{u\bmod q}\bchi(u)\,e\Big(\frac{nu}q\Big).
\end{gathered}
\end{equation}
\end{enumerate}
\end{theorem}

\begin{proof}
These are Theorems~\ref{thm:gafe} and~\ref{thm:reflect}, Lemma~\ref{lem:dualweight} and Lemma~\ref{lem:int2sum} for $F=\Q$ and $\omega=\chi$, together with \eqref{eq:pointvalue}: the periods are $P_f=\int_{\Rp}\varphi^\chi_1(a_1(t))f(t)t^{-1/2}\dx t$, $J_m=P_{h_m}$, $\theta=\eps(\pi\otimes\chi)Z_q(\chi)/\overline{Z_q(\chi)}$ and $(\cC x/\cX^3)^{-s}=(Mx)^{-s}$. In \eqref{eq:SfYqQ} we used $Z_q(\chi,n)=\chi(n)Z_q(\chi)$ for $(n,q)=1$ and $Z_q(\chi,n)=0$ for $q\mid n$, by Lemma~\ref{lem:gauss}~(i).
\end{proof}

The reflection formula (ii) is exact: the long part of the truncated period is, up to a constant of absolute value one, the complex conjugate of short periods of the same vector.

\subsection{The periods as averages of horocycle periods}

For $x\in\Z_q$ we define the period of $\varphi_1$ at the rational horocycle point $u_{12}([-x/q]_q)$:
\[
\cP_Y(x):=\int_{\Rp}\rho_Y(t)\,\varphi_1\Big(a_1(t)\,u_{12}\Big(\Big[-\frac xq\Big]_q\Big)\Big)\dx t.
\]

\begin{lemma}[(The horocycle periods)]\label{lem:horocycleQ}
The function $\cP_Y$ depends only on $x\bmod q$. For $x\in\Z$,
\begin{equation}\label{eq:horocycleQ}
\cP_Y(x)=\frac1{\sqrt N}\sum_{n\ge1}a(1,n)\,w\Big(\frac nN\Big)e\Big(\frac{nx}{q}\Big)=\int_{\Rp}\rho_Y(t)\,\varphi_1\Big(u_{12}\Big(\frac xq\Big)a_1(t)\Big)\dx t,
\end{equation}
with $u_{12}(x/q)\in\GL_3(\R)$, and
\begin{equation}\label{eq:SfY-average}
S_f(Y)=\int_{\Z_q}\chi_q(u)\,\cP_Y(u)\,du=\frac1q\sum_{u\bmod q}\bchi(u)\,\cP_Y(u).
\end{equation}
\end{lemma}

\begin{proof}
By \eqref{eq:addtwist} with $y=t$, regarded as an idele with finite components one, and $z=[-x/q]_q$, the adele $\delta t[-x/q]_q$ has the single nonzero component $-\delta x/q$ at $q$, and by \eqref{eq:Wfin} and \eqref{eq:testvectorqQ}, since $\psi_q(-nx/q)=\bpsi_q(nx/q)$,
\[
\varphi_1\Big(a_1(t)\,u_{12}\Big(\Big[-\frac xq\Big]_q\Big)\Big)=\sum_{n\ge1}\frac{a(1,n)}{n}\,\bpsi_q\Big(\frac{nx}{q}\Big)W_\infty\big(a_1(nt)\big).
\]
Since $n\in\Z\subset\Z_q$, the right-hand side depends only on $x\bmod q$, and $\bpsi_q(nx/q)=e(nx/q)$ for $x\in\Z$. As in the proof of Lemma~\ref{lem:int2sum}, the substitution $z=nt/H$ gives
\[
\int_{\Rp}\rho_Y(t)\,\frac1n\,W_\infty\big(a_1(nt)\big)\dx t=n^{-1/2}\int_{\Rp}U(z)\,f\Big(\frac{Hz}n\Big)g\Big(\frac{Hz}{nY}\Big)\dx z=\frac1{\sqrt N}\,w\Big(\frac nN\Big),
\]
since $Hz/n=Yz/x$ and $Hz/(nY)=z/x$ with $x=n/N$, which proves the first formula in \eqref{eq:horocycleQ}. The second is Lemma~\ref{lem:exchange} with $g=a_1(t)$, since the new-vectors are right invariant under $u_{12}(\Z_p)$ for $p\ne q$. Finally, \eqref{eq:SfY-average} follows from Definition~\ref{def:twistproj}, Fubini's theorem and $\chi_q(u)=\bchi(u)$ for $u\in\Z_q^\times$.
\end{proof}

In the classical coordinates of the horocycle, $\cP_Y(x)$ is the period of the first projection along the segment $\{u_{12}(x/q)a_1(t):t\in[Y,2Y]\}$ of the horocycle through the rational point $x/q$, and by \eqref{eq:SfY-average} the period $S_f(Y)$ is the average of these horocycle periods over the $q$ rational points $u/q$, weighted by $\bchi(u)$. In the language of \cite[\S3.1]{Ven10} this is the average over the $q$-adic torus; the key identity replaces it by a sparse sum over rational points of smaller denominators.

\subsection{The key identity of level \texorpdfstring{$M$}{M}}

Let $\Phi_\infty\in C_c^\infty([1,2])$ be nonnegative with $\int\Phi_\infty=1$, and let $\Phi_\fin=\bigotimes_{p\ne q}\Phi_p$ with $\Phi_p=\mathbf 1_{\Z_p}$ for $p\nmid qM$ and $\Phi_p=\mathbf 1_{\Z_p^\times}$ for $p\mid M$, as in \S\ref{sec:keyid}.

\begin{corollary}[(The key identity of level $M$) {\cite[(3.4)--(3.5)]{HN18}}, {\cite[(21)--(23)]{Ber26}}]\label{cor:keyidqQ}
For every $n\in\Z$ and every $\Lambda>0$,
\begin{equation}\label{eq:keyidqQ}
Z_q(\chi,n)=\sR_\Lambda(n)-\sD_\Lambda(n),
\end{equation}
where, with inverses $\bar\beta$ and $\bar d$ modulo $q$,
\begin{gather*}
\sR_\Lambda(n)=\frac1{c_M\Lambda}\sum_{\substack{\beta\in\Z\\(\beta,M)=1}}\Phi_\infty\Big(\frac\beta\Lambda\Big)\chi(\beta)\,e\Big(\frac{n\bar\beta}{q}\Big),\\
\sD_\Lambda(n)=\frac1q\sum_{d\mid M_0}\frac{\mu(d)}{d^\ast}\sum_{\substack{h\ne0\\(h,d)=1}}\widehat\Phi_\infty\Big(\frac{h\Lambda}{qd}\Big)S_\chi(h\bar d,n;q)
\end{gather*}
are the Riemann sum and the dual sum of Lemma~\ref{lem:keyid} for $F=\Q$.
\end{corollary}

\begin{proof}
This is Lemma~\ref{lem:keyid} for $F=\Q$, $\alpha=q$ and $\ff=(qM_0)^{-1}\Z$: for $\beta\in\Z$ prime to $q$ we have $\bom_q(\beta)=\chi(\beta)$, $\bpsi_q(n\bar\beta/q)=e(n\bar\beta/q)$ and $\Phi_\fin(\beta)=\mathbf 1_{(\beta,M)=1}$, and the dual terms are given by \eqref{eq:mobius}.

We also give the classical derivation, which shows where the M\"obius function comes from. By M\"obius inversion, $\mathbf 1_{(\beta,M)=1}=\sum_{d\mid(\beta,M_0)}\mu(d)$, and the Riemann sum is $\sum_{d\mid M_0}\mu(d)\Sigma_d$ with $\Sigma_d:=\sum_{\beta'\in\Z}\Phi_\infty(d\beta'/\Lambda)G_d(\beta')$, where $G_d(\beta'):=\chi(d\beta')e(n\overline{d\beta'}/q)$ is periodic modulo $q$. By the Poisson summation formula modulo $q$,
\[
\Sigma_d=\sum_{a\bmod q}G_d(a)\sum_{m\in\Z}\Phi_\infty\Big(\frac{d(a+qm)}\Lambda\Big)=\frac\Lambda{qd}\sum_{h\in\Z}\widehat\Phi_\infty\Big(\frac{h\Lambda}{qd}\Big)\sum_{a\bmod q}G_d(a)\,e\Big(\frac{ah}q\Big),
\]
and with $x=da$ the inner sum is $\sum_x\chi(x)e((h\bar dx+n\bar x)/q)=S_\chi(h\bar d,n;q)$. The term $h=0$ is $\frac\Lambda{qd}S_\chi(0,n;q)=\frac\Lambda dZ_q(\chi,n)$, by the substitution $u=\bar x$ in \eqref{eq:SfYqQ}, and $\sum_{d\mid M_0}\mu(d)/d=c_M$; this gives the main term $c_M\Lambda Z_q(\chi,n)$. In the terms $h\ne0$ we write $h/(qd)=h'/(qd')$ in lowest terms with respect to $d$, that is, $d=d'e$, $h=h'e$ and $(h',d')=1$. Since $(e,q)=1$, $S_\chi(h'e\,\overline{d'e},n;q)=S_\chi(h'\bar d',n;q)$, and the coefficient of the reduced frequency $h'/(qd')$ is
\[
\frac\Lambda{qd'}\sum_{e\mid M_0/d'}\frac{\mu(d'e)}e=\frac{\Lambda\mu(d')}{qd'}\prod_{p\mid M_0/d'}\Big(1-\frac1p\Big)=\frac{c_M\Lambda}q\,\frac{\mu(d')}{d'^\ast}.
\]
Dividing by $c_M\Lambda$ gives \eqref{eq:keyidqQ}.
\end{proof}

As in the number field case, the left-hand side of \eqref{eq:keyidqQ} is the integral of the $q$-adic integrand $x\mapsto\chi(x)e(n\bar x/q)$ with respect to the Haar measure of $\Z_q$, the first term on the right is its Riemann sum over the sample points $\beta\in[\Lambda,2\Lambda]$ coprime to $M$, and the second term records the oscillation of the Riemann sum around the exact value. The dual lattice is $(qM_0)^{-1}\Z$, and the local transforms $\widehat\Phi_p=\mathbf 1_{\Z_p}-p^{-1}\mathbf 1_{p^{-1}\Z_p}$, $p\mid M$, are the local factors of the M\"obius inversion. The coprimality of the sample points to the level makes the Voronoi summation formula applicable after the reciprocity step, since the moduli that arise are coprime to $M$. For $M=1$, \eqref{eq:keyidqQ} is the key identity of Holowinsky and Nelson in the form of Lemma~\ref{lem:HNkeyid}.

\subsection{Amplification and the exact decomposition}

Let $K\ge4L$ and $L\ge q^\eps$, let $\cK$ (resp.\ $\cL$) be the set of primes in $[K,2K]$ (resp.\ $[L,2L]$) not dividing $qM$, and let $b_k:=\bchi(k)/|\cK|$ and $c_l:=\chi(l)/|\cL|$, which is Definition~\ref{def:amplifier} for $F=\Q$. By the substitution $u=k\overline{lx}$, $x\in\Z_q^\times$, in \eqref{eq:SfY-average}, for which $\chi_q(u)=\bchi(k)\chi(l)\bchi_q(x)$, and since $\sum_kb_k\chi(k)=\sum_lc_l\bchi(l)=1$,
\begin{equation}\label{eq:SfY-torus}
S_f(Y)=\sum_{k,l}b_kc_l\int_{\Z_q^\times}\bchi_q(x)\,\cP_Y\big(k\,\overline{lx}\big)\,dx.
\end{equation}

\begin{proposition}[(The exact decomposition of the periods)]\label{prop:decompqQ}
With $(b_k)$ and $(c_l)$ as above and $\Lambda>0$ we have $S_f(Y)=\sF-\sO$, where
\begin{align*}
\sF&:=\frac1{c_M\Lambda}\sum_{k,l}b_kc_l\sum_{\substack{\beta\in\Z\\(\beta,M)=1}}\Phi_\infty\Big(\frac\beta\Lambda\Big)\chi(\beta)\,\cP_Y\big(k\,\overline{l\beta}\big),\\
\sO&:=\frac1{c_Mq}\sum_{k,l}b_kc_l\sum_{\xi\in\Q^\times}\widehat\Phi_\infty(\xi\Lambda)\,\widehat\Phi_\fin(\xi)\sum_{x\in(\Z/q\Z)^\times}\chi(x)\,\bpsi_q(\xi x)\,\cP_Y\big(k\,\overline{lx}\big).
\end{align*}
Explicitly, $\sF$ and $\sO$ are the sums $\sF^T$ and $\sO^T$ of \eqref{eq:FQ} and \eqref{eq:OQ} for $T=0$:
\begin{align}
\sF&=\frac1{c_M\Lambda\sqrt N}\sum_{k,l}b_kc_l\sum_{\substack{\beta\in\Z\\(\beta,M)=1}}\Phi_\infty\Big(\frac\beta\Lambda\Big)\chi(\beta)\sum_{n\ge1}a(1,n)\,w\Big(\frac nN\Big)e\Big(\frac{kn\,\overline{l\beta}}{q}\Big),\label{eq:FqQ}\\
\sO&=\frac1{q\sqrt N}\sum_{k,l}b_kc_l\sum_{d\mid M_0}\frac{\mu(d)}{d^\ast}\sum_{\substack{h\ne0\\(h,d)=1}}\widehat\Phi_\infty\Big(\frac{h\Lambda}{qd}\Big)\sum_{n\ge1}a(1,n)\,w\Big(\frac nN\Big)S_\chi(h\bar d,kn\bar l;q).\label{eq:OqQ}
\end{align}
\end{proposition}

\begin{proof}
We apply the Poisson summation formula \eqref{eq:Poisson} to $\Phi_\infty(\cdot/\Lambda)\otimes\Phi_\fin\otimes\Phi_q$, where $\Phi_q(x):=\bchi_q(x)\cP_Y(k\overline{lx})$ for $x\in\Z_q^\times$ and $\Phi_q(x):=0$ otherwise. By Lemma~\ref{lem:horocycleQ}, $\Phi_q$ is invariant under $q\Z_q$, and for $\xi\in q^{-1}\Z_q$ its Fourier transform is $q^{-1}\sum_{x\in(\Z/q\Z)^\times}\chi(x)\bpsi_q(\xi x)\cP_Y(k\overline{lx})$, while it vanishes for $v_q(\xi)\le-2$. The term $\xi=0$ is $c_M\Lambda$ times the integral in \eqref{eq:SfY-torus}, and dividing by $c_M\Lambda$ and summing over $k,l$ gives $S_f(Y)=\sF-\sO$. The explicit forms follow from \eqref{eq:horocycleQ}, by opening $\cP_Y$ and, in $\sO$, by $\sum_x\chi(x)\bpsi_q(\xi x)e(kn\overline{lx}/q)=S_\chi(\xi q,kn\bar l;q)$ and \eqref{eq:mobius}; equivalently, they follow from Proposition~\ref{prop:decompQ} for $T=0$. All sums are finite or converge absolutely.
\end{proof}

Proposition~\ref{prop:decompqQ} is the Poisson summation formula applied to the periods themselves, before they are expanded into Fourier terms: the sample at $\beta$ is the horocycle period $\cP_Y(k\overline{l\beta})$. The following remark explains why these samples are easier to handle than the original average.

\begin{remark}[(The conductor lowering mechanism)]\label{rem:conductorQ}
By Lemma~\ref{lem:recipQ} with $kn$ in place of $n$ and $l\beta$ in place of $b$, the phase of the Fourier term $n$ in $\cP_Y(k\overline{l\beta})$ is
\[
e\Big(\frac{kn\,\overline{l\beta}}{q}\Big)=\bpsi_\infty\Big(-\frac{kn}{ql\beta}\Big)\prod_{p\mid l\beta}\bpsi_p\Big(-\frac{kn}{ql\beta}\Big)=e\Big(\frac{kn}{ql\beta}\Big)\,e\Big(-\frac{kn\,\bar q}{l\beta}\Big),
\]
where $\bar q$ is an inverse of $q$ modulo $l\beta$. For the contributing terms $kn/(ql\beta)\asymp KN/(qL\Lambda)$, so that the archimedean phase does not oscillate if $KN\le q^{1-\eps}\Lambda L$, which is the condition \cite[(3.8)]{HN18} and \cite[(32)]{Ber26}. The finite factor is an additive character of modulus $l\beta\asymp L\Lambda$, which is much smaller than $q$ and coprime to $M$. Geometrically, by Lemma~\ref{lem:horocycleQ} and the congruence $k\overline{l\beta}/q\equiv k/(ql\beta)-k\bar q/(l\beta)\bmod1$ of Lemma~\ref{lem:rational}~(i),
\[
\cP_Y\big(k\,\overline{l\beta}\big)=\int_{\Rp}\rho_Y(t)\,\varphi_1\Big(u_{12}\Big(\frac k{ql\beta}-\frac{k\bar q}{l\beta}\Big)a_1(t)\Big)\dx t,
\]
the period along the horocycle through the rational point $-k\bar q/(l\beta)$ of denominator $l\beta$, shifted by the small amount $k/(ql\beta)$; here we used that $\varphi_1(u_{12}(z)a_1(t))$ depends only on $z\bmod1$. Thus $\sF$ consists of periods at rational horocycle points of modulus $l\beta$ with non-oscillating archimedean weights, to which the Voronoi summation formula for level $M$ and moduli coprime to $M$ \cite{IT13}, \cite[Corollary 6.2]{Ber26} is applied. In the hybrid aspect the shift $k/(ql\beta)$ would oscillate, and it is cancelled by the archimedean translation of the vector (Remark~\ref{rem:rational}).
\end{remark}

\subsection{The estimates and the proof of Theorem~\ref{thm:qaspQ}}

\begin{theorem}[(The estimates of Holowinsky--Nelson and Berta at level $M$) {\cite[Propositions 1 and 2]{HN18}}, {\cite[Propositions 9.1 and 9.2]{Ber26}}]\label{thm:estqQ}
Let $0<\eps<\frac1{100}$ and $K,L,\Lambda,N>0$ with $q^\eps\le L$, $4L\le K\le\min(\Lambda,q^{1-\eps})$, $q^{1+\eps}\le N$ and $\Lambda,N\le q^2$. Then, uniformly in $f\in\{h_1,h_2,h_3\}$ and $Y=H/N$:
\begin{enumerate}
\item[(i)] if $KN\le q^{1-\eps}\Lambda L$, then $|\sF|\ll q^{O(\eps)}\big(L\Lambda^{3/2}K^{-1/2}N^{-1/2}+L^{1/2}\Lambda^{1/4}\big)$;
\item[(ii)] if $KL\le q^{-2\eps}\Lambda$, then $|\sO|^2\ll q^{O(\eps)}N/(\Lambda KL)$.
\end{enumerate}
The implied constants depend only on $\pi$ and $\eps$.
\end{theorem}

\begin{proof}
This is Theorem~\ref{thm:estQ} for $T=0$.
\end{proof}

\begin{remark}[(On Theorem~\ref{thm:estqQ})]\label{rem:estqQ}
(a) For $M=1$, by Proposition~\ref{prop:HN} and $|Z_q(\chi)|^2=q^{-1}$, (i) and (ii) correspond to the bounds \cite[(3.9)]{HN18} and \cite[(3.11)]{HN18}, multiplied by $N/q$, with $(R,S,T)=(\Lambda,L,K)$ in the notation of \cite{HN18}. Indeed
\[
\frac Nq\cdot q\,\frac{(RS)^3}{N^2}\Big(\frac1{ST}+\frac{1+N/(R^2S)}{R^{1/2}S}\Big)=\frac{L^2\Lambda^3}{KN}+\frac{L^2\Lambda^{5/2}}N+L\Lambda^{1/2},
\]
whose first and last terms are the squares of the two terms in (i); the middle term is not needed, by the exact evaluation (C2) of the zero frequency in Lemma~\ref{lem:corrsums}, and the first term of \cite[(3.9)]{HN18} is unnecessary by the remark after \cite[Proposition 1]{HN18}. Likewise $\frac Nq\cdot\frac{H'^2}{STH'}=\frac N{\Lambda KL}$ with $H'=q/R$ is the right-hand side of (ii).

(b) For general $M$, the sums $\sF$ and $\sO$ differ from those of \cite{HN18} by the condition $(\beta,M)=1$ and the normalization $c_M^{-1}$ in the Riemann sum, and by the factors $\mu(d)/d^\ast$ and the moduli $qd$, $d\mid M_0$, in the dual sum; the latter change the length of the sum over $h$ by the bounded factor $d\le M_0$. They are the sums of \cite[(30)--(31)]{Ber26} for $F=\Q$, and (i) and (ii) are \cite[Propositions 9.1 and 9.2]{Ber26} for $F=\Q$, in the normalization of Remark~\ref{rem:Berta}~(a). Over $\Q$ our vector and the vector of \cite{Ber26} differ only by the archimedean torus translation of Remark~\ref{rem:choice}~(b), since the different is trivial.

(c) The bound (ii) rests on the exact evaluation of the complete correlation sums of twisted Kloosterman sums in Lemma~\ref{lem:corr}, which over $\Q$ is due to Holowinsky and Nelson \cite[\S5.2]{HN18}. In residue characteristic $2$ the argument of \cite[Appendix A, (A.2)]{HN18} replaces the last step of the proof of \cite[Lemma 4.3]{Ber26}.

(d) The estimates use the vector only through its Fourier--Whittaker coefficients $a(1,n)/n$ along $a_1$, the Rankin--Selberg bound of Lemma~\ref{lem:RS}, the Voronoi summation formula for moduli coprime to $M$, and the inertness of the weights $w$, which satisfy $x^jw^{(j)}(x)\ll_jq^\eps$ by Lemma~\ref{lem:int2sum}.
\end{remark}

\begin{proof}[Proof of Theorem~\ref{thm:qaspQ}]
Let $\kappa:=\frac1{18}-\eps$ in \eqref{eq:AFEqQ}, and as in \cite[\S3.6]{HN18},
\[
L:=q^{1/9},\qquad K:=q^{5/18},\qquad\Lambda:=q^\eps\,\frac{KN}{qL}.
\]
Then $KN=q^{1-\eps}\Lambda L$, so that the condition of (i) holds. Since $N\ge q^{3/2-\kappa}/2\ge q^{13/9}/2$, we have $\Lambda\ge q^{11/18}/2$ and $KL=q^{7/18}\le q^{-2\eps}\Lambda$, so that the condition of (ii) holds; moreover $\Lambda\le q^{2/3+3\eps}$. Inserting the parameters into Theorem~\ref{thm:estqQ} we obtain
\[
|S_f(Y)|\le|\sF|+|\sO|\ll q^{O(\eps)}\left(\frac{KN}{q^{3/2}L^{1/2}}+\Big(\frac{KLN}{q}\Big)^{1/4}+\frac{q^{1/2}}{K}\right),
\]
and for $N\le2q^{3/2+\eps}$ the three terms are at most $q^{2/9+O(\eps)}$. Using \eqref{eq:AFEqQ}, and that this bound is uniform in $f\in\{h_1,h_2,h_3\}$ and in $Y$, we conclude that
\[
Z(\varphi,\chi,\tfrac12)\ll q^{O(\eps)}\sup_{q^{13/9}/2\le N\le2q^{3/2+\eps}}|S_f(Y)|+q^{1/4-\kappa/2+\eps}\ll q^{2/9+O(\eps)}=q^{1/4-1/36+O(\eps)}.
\]
Since $\eps>0$ is arbitrary, this proves the first estimate. The evaluation of the local zeta integrals is Lemma~\ref{lem:localqQ} with $s=0$, and by that lemma
\[
L(\tfrac12,\pi\otimes\chi)=\frac{Z(\varphi,\chi,\frac12)}{Z_q(\chi)\,Z_\infty(W_\infty,\chi_\infty,\frac12)}\ll q^{1/2}\,|Z(\varphi,\chi,\tfrac12)|\ll q^{3/4-1/36+\eps}.\qedhere
\]
\end{proof}

\begin{remark}[(Sparse horocycle sums)]\label{rem:horocycleqQ}
By Remark~\ref{rem:conductorQ} and \eqref{eq:SfY-average}, the discretization of the $q$-adic integral replaces the average of the horocycle periods $\cP_Y$ over the $q$ rational points $u/q$ by an average over the rational points $-k\bar q/(l\beta)$, shifted by $k/(ql\beta)$, with denominators $l\beta\asymp L\Lambda=q^{\eps-1}KN\le q^{7/9+O(\eps)}$ coprime to $qM$. This is the case $F=\Q$ of Remark~\ref{rem:horocycleF}; in the hybrid aspect the heights of the sample points are, in addition, tied to their denominators (Remark~\ref{rem:sparse}).
\end{remark}
\section{Level one: the hybrid aspect}\label{sec:hybridone}

In this section and the next two the level is one: $\pi$ is unramified at every prime, that is, $\pi$ corresponds to a cusp form on $\GL_3(\Z)\backslash\GL_3(\R)$. In this section $q$ is a prime, $\chi$ is a primitive Dirichlet character modulo $q$, $\delta\in(0,1)$ is fixed, $T\ge\max(2,q^\delta)$ and $\cQ:=qT$. We recover Lin's theorem \cite[Theorem 1.1]{Lin21},
\[
L(\tfrac12+iT,\pi\otimes\chi)\ll_{\pi,\delta,\eps}(qT)^{3/4-1/36+\eps},
\]
which by Theorem~\ref{thm:allQ} holds for all $T\in\R$. Here we write the hybrid construction in the classical language of \cite{Lin21} and \cite{Sch22}: Lin's key identity \cite[Lemma 3.9]{Lin21} is the discretization of the product of the archimedean and the $q$-adic local integrals of the Fourier terms (Lemma~\ref{lem:Linkeyid}), and the two sums of the exact decomposition of \S\ref{sec:hybridQ} are Lin's sums (Proposition~\ref{prop:Lincomp}).

\begin{theorem}[(Bounds for the global and the local zeta integrals in the hybrid aspect) {\cite[Theorem 1.1]{Lin21}}]\label{thm:hybridone}
Let $\varphi\in\pi$ be the vector of \S\ref{sec:choiceQ} for $M=1$. Then
\[
Z(\varphi,\chi,\tfrac12+iT)=\int_{\Rp}\varphi_1^\chi\big(a_1(t)\big)\,t^{iT-1/2}\dx t\ll_{\pi,\delta,\eps}\cQ^{1/4-1/36+\eps},
\]
and the local zeta integrals at $q$ and at the real place satisfy
\begin{gather*}
Z_q(\chi)\,Z_\infty(W_\infty,\chi_\infty,\tfrac12+iT)=\frac{\tau(\bchi)}{q}\,\cQ^{3iT/2}\Big(c_T\,T^{-1/2}+O\big(T^{-3/2}\big)\Big),\\
c_T=2\pi\,e^{-\pi i/4}(2\pi e)^{-iT}\,V_0\Big(\frac1{2\pi}\Big).
\end{gather*}
Consequently $L(\frac12+iT,\pi\otimes\chi)\ll(qT)^{3/4-1/36+\eps}$.
\end{theorem}

Table~\ref{tab:aspects} compares the three aspects over $\Q$ at level one; the hybrid aspect is the product of the other two, coupled by the product formula.

\begin{table}[ht]
\centering
\small
\setlength{\tabcolsep}{4pt}
\renewcommand{\arraystretch}{1.3}
\begin{tabular}{@{}L{2.5cm}L{3.75cm}L{3.75cm}L{4.3cm}@{}}
\toprule
 & $t$-aspect (\S\ref{sec:taspect}) & $q$-aspect (\S\ref{sec:qaspone}) & hybrid aspect (this section)\\
\midrule
analytic conductor & $T^3$ & $q^3$ & $\cQ^3=(qT)^3$\\
$W_\infty(a_1(y))$, $y>0$ & $T^{3/4}V_0(\frac y{T^{3/2}})e(-\frac y{\sqrt T})$ & $q^{3/4}V_0(\frac y{q^{3/2}})$ & $\cQ^{3/4}V_0(\frac y{\cQ^{3/2}})e(-\frac{y}{q^{3/2}\sqrt T})$\\
oscillating translation & $u_{12}(-T^{-1/2})$ at $\infty$ & $u_{12}([-\frac uq]_q)$, against $\bchi(u)$ & both\\
local zeta integral & $\asymp T^{-1/2}$, stationary phase & $\Ut(0)\tau(\bchi)/q$, Gauss sum & $\asymp\cQ^{-1/2}$, product of the two\\
main local object & $\int x^{-iT}e(-\frac{nT}{Nx})V(x)dx$ & $\frac1q\sum_{r\bmod q}\chi(r)e(\frac{n\bar r}{q})$ & product of the two\\
sample points & $x=rh$, mesh $h=\frac T{Np}$ & $r\in[R,2R]$, $R$ free & $(\frac r{R_0},r\bmod q)$, $R_0=\frac N{qT}$ forced\\
phase at $r$ & $r^{-iT}e(-\frac{np}{r})$ & $\chi(r)e(\frac{n\bar r}q)$ & $\chi(r)r^{-iT}e(-\frac{n\bar q}{r})$\\
key identity & \cite[Lemma 18]{Sch22} & \cite[(3.5)]{HN18} & \cite[Lemma 3.9, (12)]{Lin21}\\
\bottomrule
\end{tabular}
\caption{The three aspects over $\Q$ at level one.}
\label{tab:aspects}
\end{table}

\subsection{The classical setting}

For $M=1$ the new-vectors at all primes are spherical, and $\varphi$ is right invariant under $\GL_3(\widehat\Z)$. By strong approximation for $\SL_3$ and $\det\GL_3(\widehat\Z)=\widehat\Z^\times$, we have $\GL_3(\A)=\GL_3(\Q)\,\GL_3(\R)\,\GL_3(\widehat\Z)$ and $\GL_3(\Q)\cap\GL_3(\R)\GL_3(\widehat\Z)=\GL_3(\Z)$, so that $\varphi$ is determined by its restriction to $\GL_3(\R)$, a cusp form on $\GL_3(\Z)\backslash\GL_3(\R)$, and the first projection of Definition~\ref{def:firstproj} restricts to
\[
\varphi_1(g)=\int_0^1\!\!\int_0^1\varphi\left(\begin{pmatrix}1&0&u\\0&1&v\\0&0&1\end{pmatrix}g\right)e(-v)\,du\,dv\qquad(g\in\GL_3(\R)).
\]
By \eqref{eq:FW} and \eqref{eq:Wfin}, for $x\in\R$ and $t>0$,
\[
\varphi_1\big(u_{12}(x)a_1(t)\big)=\sum_{n\ne0}\frac{a(1,|n|)}{|n|}\,e(nx)\,W_\infty\big(a_1(nt)\big),
\]
where $a(1,n)$, denoted $A(1,n)$ in \cite{Lin21}, are the Fourier--Whittaker coefficients of $\varphi$ and the Dirichlet coefficients of $L(s,\pi)=\sum_na(1,n)n^{-s}$. As in \cite{Lin21,Sch22}, the Whittaker functions are taken with respect to the character $\psi_\infty(x)=e(x)$. The vector of \S\ref{sec:choiceQ} for $M=1$ satisfies
\begin{gather}
W_\infty\big(a_1(y)\big)=\cQ^{3/4}\,V_0\Big(\frac y{\cQ^{3/2}}\Big)e\Big(-\frac{y}{q^{3/2}T^{1/2}}\Big)\quad(y>0),\label{eq:testvectorone}\\
W_\infty\big(a_1(Hz)\big)=H^{1/2}\,V_0(z)\,e(-Tz),\notag
\end{gather}
since $cH=T$. Up to the support of $V_0$ this is Schumacher's vector \cite[\S3.1]{Sch22} with the bump moved from $T^{3/2}$ to $\cQ^{3/2}$, and by Lemma~\ref{lem:horocycles} its twisted first projection
\[
\varphi_1^\chi\big(a_1(t)\big)=\frac1q\sum_{u\bmod q}\bchi(u)\,\varphi^\circ_1\Big(u_{12}\Big(\frac uq-ct\Big)a_1(t)\Big)
\]
is the average of the $q$ additive twists of the non-oscillating vector along lines of slope $-c$, where $c=q^{-3/2}T^{-1/2}$: the $q$-adic average of \S\ref{sec:qaspone} times the archimedean translation of \S\ref{sec:taspect}. The local zeta integrals are given by Theorem~\ref{thm:hybridreduction}~(a) for $F=\Q$, which is the second statement of Theorem~\ref{thm:hybridone}.

\subsection{The geometric approximate functional equation at level one}\label{sec:gafeone}

For $M=1$ the conductor of $\pi\otimes\chi$ is $q^3$, and Theorem~\ref{thm:gafeQ} takes the following form, in which the reflection step is written out with the dual coefficients $a(n,1)=\overline{a(1,n)}$. Let $0<\eps<\kappa$, let $h_0$, $h_1$ and $\widetilde h_0$ be as in Lemma~\ref{lem:dualweight} with $\cQ=qT$, let $\cT_A$, $\cT_A^-$ and the periods $P_f$, $S_f(Y)$ be as in \S\ref{sec:gafeQ}, and put
\[
I_0:=\int_{\Rp}\varphi_1^\chi\big(a_1(t)\big)\,h_0(t)\,t^{iT-1/2}\dx t.
\]

\begin{theorem}[(The geometric approximate functional equation in the hybrid aspect at level one)]\label{thm:gafeone}
Let $\varphi$ be the vector of \S\ref{sec:choiceQ} for $M=1$.
\begin{enumerate}
\item[(i)] For fixed $\kappa>0$,
\[
Z(\varphi,\chi,\tfrac12+iT)=\int_{\Rp}\varphi_1^\chi\big(a_1(t)\big)\Big(h\Big(\frac t{\cQ^\kappa}\Big)-h\Big(\frac t{\cQ^{-\kappa}}\Big)\Big)t^{iT-1/2}\dx t+O\big(\cQ^{1/4-\kappa/2+\eps}\big).
\]
\item[(ii)] The dual weight
\[
G(x):=\frac1{2\pi i}\int_{(c)}\widetilde h_0(-s)\,\gamma_\infty(\tfrac12+iT+s)\Big(\frac{T^3}{4\pi^2x}\Big)^s\,ds\qquad(x>0,\ c\le0)
\]
does not depend on $c\le0$, and for all $j,B\ge0$
\[
(x\partial_x)^jG(x)\ll_j\log\cQ\quad(x>0),\qquad(x\partial_x)^jG(x)\ll_{j,B}\big(64\pi^2x\cQ^{-\eps}\big)^B\log\cQ\quad(0<x\le1).
\]
\item[(iii)] For every $A\ge1$, with $c_T$ as in Theorem~\ref{thm:hybridone} and
\[
\varkappa:=Z_q(\chi)\,\eps(\pi\otimes\chi)\,q^{-3iT}\,\cQ^{3iT/2}\,c_T\,T^{-1/2},
\]
we have
\[
I_0=\varkappa\sum_{n\ge1}\frac{a(n,1)\,\bchi(n)}{n^{1/2-iT}}\,(\cT_A^-G)\Big(\frac{\cQ^{3/2}}{2\pi n}\Big)+O\big(\cQ\,T^{-A}\big).
\]
\item[(iv)] Let $A\ge11(1+\delta)/\delta$, $\Phi:=\overline{\cT_A^-G}$ and $\Psi:=\sum_{k<A}(\mathrm{id}-\cT_A)^k\Phi$. Then
\[
|I_0|\le\Big|\int_{\Rp}\varphi_1^\chi\big(a_1(t)\big)\,\Psi(t)\,t^{iT-1/2}\dx t\Big|+O\big(\cQ^{-9}\big),
\]
and
\[
Z(\varphi,\chi,\tfrac12+iT)\ll\log\cQ\sum_{f\in\{h_1,\Psi\}}\ \sup_{\cQ^{-\eps}/2\le Y\le2\cQ^\kappa}|S_f(Y)|+O\big(\cQ^{1/4-\kappa/2+\eps}\big).
\]
\end{enumerate}
\end{theorem}

\begin{proof}
(i) and (ii) are Theorem~\ref{thm:gafeQ}~(iii) and~(iv) for $M=1$, where $C_M=64\pi^2$; the second bound in (ii) is the case $x\le1$ of the bound there, and the first is its case $B=0$. (iii) is the first part of the proof of Theorem~\ref{thm:AFEhyb} for $F=\Q$ and $\cC=1$: there $(\cC Q^3)^{-iT}=q^{-3iT}$, $H=\cQ^{3/2}$ and $\overline{a(1,n)}=a(n,1)$, and by Proposition~\ref{prop:SP} the archimedean integral is
\[
\cG(n)=\cQ^{3iT/2}c_T\,T^{-1/2}\,(\cT_A^-G)\Big(\frac{\cQ^{3/2}}{2\pi n}\Big)+O\big(T^{-A}\log\cQ\big)\qquad(n\le\cQ^{3/2+3\eps}),
\]
while for $n>\cQ^{3/2+3\eps}$ both sides are $\ll_B(\cQ^{3/2}/n)^B\cQ^{-\eps B}$. (iv) follows from (iii) as in that proof. Taking complex conjugates and applying Corollary~\ref{cor:inverse} gives $\overline{I_0}=\theta P_\Psi+O(\cQ^{3/2}T^{-A})$ with $|\theta|=1$. Since $\cQ\le T^{(1+\delta)/\delta}$ and $A\ge11(1+\delta)/\delta$, we have $\cQ^{3/2}T^{-A}\le\cQ^{-9}$. The bound for $Z$ is Theorem~\ref{thm:gafeQ}~(iv), since $11(1+\delta)/\delta\ge10(1+1/\delta)+2$ for $\delta\le1$.
\end{proof}

To leading order $\Psi=\overline G+O(T^{-1})$, and (iv) has the shape of \cite[Theorem 16]{Sch22}: the long part $I_0$ of the truncated period is reflected to periods of the same vector with the conjugate dual weight. Here $T$ may be as small as $q^\delta$, so that the full stationary phase expansion of Theorem~\ref{thm:gafeQ}~(ii), inverted in Corollary~\ref{cor:inverse}, is needed, whereas in the $t$-aspect of \S\ref{sec:taspect} the leading term suffices.

\subsection{The period as a sum of products of local integrals}

Let $f\in\{h_1,\Psi\}$, $\cQ^{-\eps}/2\le Y\le2\cQ^\kappa$, $N:=H/Y$, and
\[
\Omega^{\mathrm{Lin}}(u,x):=\frac{V_0(u/x)\,f(Y/x)\,g(1/x)}{u\,x^{1/2}},\qquad\cM_\Omega(n):=\int_{\Rp}x^{-iT}e\Big(-\frac{nT}{Nx}\Big)\Omega^{\mathrm{Lin}}\Big(\frac nN,x\Big)dx.
\]
The function $\Omega^{\mathrm{Lin}}$ is smooth, and its support lies in the rectangle $[\frac1{8\pi},\frac1\pi]\times[\frac12,1]$. Its derivatives satisfy $(u\partial_u)^i(x\partial_x)^j\Omega^{\mathrm{Lin}}\ll_{i,j}\log\cQ$ for all $i,j\ge0$.

\begin{lemma}[(The period as a sum of products of local integrals)]\label{lem:xformone}
We have
\begin{equation}\label{eq:xformone}
S_f(Y)=\frac{\cQ^{3iT/2}}{N^{1/2+iT}}\sum_{n\ge1}a(1,n)\,Z_q(\chi,n)\,\cM_\Omega(n).
\end{equation}
\end{lemma}

\begin{proof}
With the notation of \S\ref{sec:hybridQ},
\[
\Omega(n,x)=f(Y/x)\,g(1/x)\,V_0\big(n/(Nx)\big)=(n/N)\,x^{1/2}\,\Omega^{\mathrm{Lin}}(n/N,x),
\]
hence $\psi_n(x)=(n/N)x^{-iT}e(-nT/(Nx))\Omega^{\mathrm{Lin}}(n/N,x)$ and $\int\psi_n=(n/N)\cM_\Omega(n)$. Inserting this into Lemma~\ref{lem:xformQ} and using $Y^{iT}=\cQ^{3iT/2}N^{-iT}$ gives \eqref{eq:xformone}.
\end{proof}

In the variable $x$, $\cM_\Omega(n)$ is the main integral of \cite[\S4.1]{Sch22} and of \cite[pp.~1908--1909]{Lin21}, now with a weight depending smoothly on $n/N$. We have therefore to study the product
\[
Z_q(\chi,n)\,\cM_\Omega(n)=\int_{\Rp}\Big(\frac1q\sum_{a\bmod q}\chi(a)\,e\Big(\frac{n\bar a}q\Big)\Big)\,x^{-iT}e\Big(-\frac{nT}{Nx}\Big)\Omega^{\mathrm{Lin}}\Big(\frac nN,x\Big)dx
\]
of the $q$-adic local integral of \S\ref{sec:qaspone}, after the inversion $u\mapsto\bar u$, and the archimedean one of \S\ref{sec:taspect}, after the inversion $y\mapsto1/x$. Lin's key identity replaces this integral over $\R\times\Z/q\Z$ by its Riemann sum over the image of the lattice $\Z$, and it records the oscillation of the Riemann sum around the exact value as an error term. This explains the two sums $\cF_1$ and $\cO$ of \cite{Lin21}.

\subsection{Lin's key identity as a discretization}

For $n\ge1$ we put $\psi_n^{\mathrm{Lin}}(x):=x^{-iT}e(-nT/(Nx))\Omega^{\mathrm{Lin}}(n/N,x)$ for $x>0$ and $\psi_n^{\mathrm{Lin}}(x):=0$ for $x\le0$, so that $\psi_n^{\mathrm{Lin}}\in C_c^\infty([\frac12,1])$ and $\widehat{\psi_n^{\mathrm{Lin}}}(0)=\cM_\Omega(n)$, and
\[
\cJ_\Omega(n,\xi):=\widehat{\psi_n^{\mathrm{Lin}}}(\xi)=\int_{\Rp}x^{-iT}e\Big(-\frac{nT}{Nx}\Big)\Omega^{\mathrm{Lin}}\Big(\frac nN,x\Big)e(-\xi x)\,dx.
\]

\begin{lemma}[(Lin's key identity as a discretization) {\cite[Lemma 3.9]{Lin21}}]\label{lem:Linkeyid}
For every $m\in\Z$, $n\ge1$ and $R>0$,
\begin{equation}\label{eq:Linkeyid-general}
Z_q(\chi,m)\,\cM_\Omega(n)=\frac1R\sum_{r=1}^\infty\chi(r)\,e\Big(\frac{m\bar r}q\Big)\psi^{\mathrm{Lin}}_n\Big(\frac rR\Big)-\frac1q\sum_{h\ne0}S_\chi(h,m;q)\,\cJ_\Omega\Big(n,\frac{hR}q\Big).
\end{equation}
In particular, for $m=n$ and $R=R_0:=N/(qT)$,
\begin{equation}\label{eq:Linkeyid}
Z_q(\chi,n)\,\cM_\Omega(n)=R_0^{-1+iT}\,\sR^{\mathrm{Lin}}(n)-\frac1q\,\sD^{\mathrm{Lin}}(n),
\end{equation}
where, with an inverse $\bar q$ of $q$ modulo $r$,
\begin{gather*}
\sR^{\mathrm{Lin}}(n):=\sum_{r=1}^\infty\chi(r)\,r^{-iT}e\Big(-\frac{n\bar q}{r}\Big)\Omega^{\mathrm{Lin}}\Big(\frac nN,\frac r{R_0}\Big),\\
\sD^{\mathrm{Lin}}(n):=\sum_{h\ne0}S_\chi(h,n;q)\,\cJ_\Omega\Big(n,\frac{hN}{q^2T}\Big).
\end{gather*}
\end{lemma}

\begin{proof}
The function $r\mapsto\chi(r)e(m\bar r/q)$ is periodic modulo $q$. By the Poisson summation formula in each residue class $a\bmod q$,
\[
\sum_{k\in\Z}\psi^{\mathrm{Lin}}_n\Big(\frac{a+kq}R\Big)=\frac Rq\sum_{h\in\Z}e\Big(\frac{ah}q\Big)\,\widehat{\psi^{\mathrm{Lin}}_n}\Big(\frac{hR}q\Big),
\]
and summing over $a$ against $\chi(a)e(m\bar a/q)$ gives
\[
\sum_{r\in\Z}\chi(r)\,e\Big(\frac{m\bar r}q\Big)\psi^{\mathrm{Lin}}_n\Big(\frac rR\Big)=\frac Rq\sum_{h\in\Z}S_\chi(h,m;q)\,\widehat{\psi^{\mathrm{Lin}}_n}\Big(\frac{hR}q\Big).
\]
The term $h=0$ equals $R\,Z_q(\chi,m)\cM_\Omega(n)$, by the substitution $u=\bar a$ in \eqref{eq:SfYqQ}; the terms $r\le0$ vanish. This proves \eqref{eq:Linkeyid-general}. For $m=n$, $R=R_0$ and $(r,q)=1$ we have $nTR_0/(Nr)=n/(qr)$, hence
\[
\psi^{\mathrm{Lin}}_n\Big(\frac r{R_0}\Big)=R_0^{iT}r^{-iT}e\Big(-\frac n{qr}\Big)\Omega^{\mathrm{Lin}}\Big(\frac nN,\frac r{R_0}\Big),
\]
and by the reciprocity law of Lemma~\ref{lem:recipQ}, $e(n\bar r/q)e(-n/(qr))=e(-n\bar q/r)$.
\end{proof}

In the original form \cite[Lemma 3.9]{Lin21}, \eqref{eq:Linkeyid} is written as
\[
\sum_{r=1}^\infty\chi(r)\,r^{-iT}e\Big(-\frac{n\bar q}{r}\Big)V\Big(\frac r{R_0}\Big)=\frac{R_0^{1-iT}}{q}\sum_{h\in\Z}S_\chi(h,n;q)\int_{\Rp}x^{-iT}e\Big(-\frac{nT}{Nx}\Big)V(x)\,e\Big(-\frac{hR_0x}{q}\Big)dx,
\]
with $V=\Omega^{\mathrm{Lin}}(n/N,\cdot)$, and the term $h=0$, which is $R_0^{1-iT}\tau(\bchi)\chi(n)q^{-1}\cM_\Omega(n)$, is evaluated by stationary phase, which produces an error term $O(NT^{1/2-A})$ in \cite[(16)]{Lin21}. Here the term $h=0$ is the product of the two local integrals, and no evaluation is necessary. By Lemma~\ref{lem:keyidQ}, \eqref{eq:Linkeyid-general} is the Poisson summation formula for $\Q\subset\A_\Q$ applied to $\psi^{\mathrm{Lin}}_n(\cdot/R)\otimes\Phi_q$, and \eqref{eq:Linkeyid} is the case $M=1$, $k=l=1$ of Corollary~\ref{cor:forcedQ}.

\begin{remark}[(The mesh is forced by the product formula)]\label{rem:meshone}
For a general mesh $1/R$ the sample at $r$ in \eqref{eq:Linkeyid-general} with $m=n$ carries the phase $e(n\bar r/q)$, an additive character of modulus $q$, times the archimedean phase $e(-nTR/(Nr))$. The reciprocity law combines them into an additive character of modulus $r$, which is what the subsequent Voronoi summation needs, if and only if $nTR/(Nr)=n/(qr)$, that is, $R=N/(qT)$. In the $q$-aspect (\S\ref{sec:qaspone}) there is no archimedean phase: the leftover $e(n/(qr))$ is non-oscillatory for $qr\gg N$, and $R$ is a free parameter, chosen in \cite[\S3.6]{HN18}. In the $t$-aspect (\S\ref{sec:taspect}) the modulus is $1$, and the archimedean phase alone must be an additive character of modulus $r$, which happens for the meshes $T/(Np)$ with $p\in\N$. In the hybrid aspect the two places are coupled by the product formula; this is the case $F=\Q$ of Remark~\ref{rem:forced}.
\end{remark}

\subsection{Amplification and Lin's sums}

Let $K,L\ge2$ with $[K,2K]\cap[L,2L]=\emptyset$, let $\cK$ and $\cL$ be the sets of primes in $[K,2K]$ and $[L,2L]$ different from $q$, and let $c_{k,l}:=C_0k/l$ with $C_0^{-1}=\sum_{k\in\cK}k\sum_{l\in\cL}l^{-1}$, as in \S\ref{sec:ampQ}. By the prime number theorem $C_0K^2\ll\log K\log L$. In Lin's notation $(p,\ell,P,M,t)=(k,l,K,q,T)$.

\begin{lemma}[(The amplified key identity) {\cite[(12)]{Lin21}}]\label{lem:Linamp}
Put $R_{k,l}:=Nk/(qTl)$. Then for every $n\ge1$
\[
Z_q(\chi,n)\,\cM_\Omega(n)=\sum_{k,l}c_{k,l}\,\bchi(k)\chi(l)\,R_{k,l}^{-1+iT}\,\sR^{\mathrm{Lin}}_{k,l}(n)-\frac1q\sum_{k,l}c_{k,l}\,\sD^{\mathrm{Lin}}_{k,l}(n),
\]
where, with an inverse $\bar q$ of $q$ modulo $lr$,
\begin{gather*}
\sR^{\mathrm{Lin}}_{k,l}(n):=\sum_{r=1}^\infty\chi(r)\,r^{-iT}e\Big(-\frac{kn\bar q}{lr}\Big)\Omega^{\mathrm{Lin}}\Big(\frac nN,\frac r{R_{k,l}}\Big),\\
\sD^{\mathrm{Lin}}_{k,l}(n):=\sum_{h\ne0}S_\chi(hk\bar l,n;q)\,\cJ_\Omega\Big(n,\frac{hNk}{q^2Tl}\Big).
\end{gather*}
\end{lemma}

\begin{proof}
By Lemma~\ref{lem:gauss}~(i), $Z_q(\chi,n)=\bchi(k)\chi(l)Z_q(\chi,kn\bar l)$, and $\sum c_{k,l}=1$. We apply \eqref{eq:Linkeyid-general} with $m=kn\bar l$ and $R=R_{k,l}$. Since $nTR_{k,l}/(Nr)=kn/(qlr)$, the sample at $r$ carries the phase $e(kn\bar l\bar r/q)e(-kn/(qlr))=e(-kn\bar q/(lr))$, by the reciprocity law for the coprime moduli $q$ and $lr$. Finally, the substitution $x\mapsto k\bar lx$ shows $\bchi(k)\chi(l)S_\chi(h,kn\bar l;q)=S_\chi(hk\bar l,n;q)$.
\end{proof}

The rational number $k/l$ acts on the integrand at both places: at $q$ by the torus translation $u\mapsto uk\bar l$, which multiplies $Z_q(\chi,\cdot)$ by $\chi(k)\bchi(l)$, and at $\infty$ by rescaling the sampling lattice, which turns the mesh $qT/N$ into $qTl/(Nk)$ (Remark~\ref{rem:ampQ}). Since $c_{k,l}R_{k,l}^{-1+iT}=C_0(k/l)^{iT}R_0^{-1+iT}$, Lemmas~\ref{lem:xformone} and~\ref{lem:Linamp} give the exact decomposition
\begin{equation}\label{eq:Lindecomp}
S_f(Y)=\frac{\cQ^{3iT/2}}{N^{1/2+iT}}\,\frac{C_0K^2}{\cQ^{1/2}}\Big(\Big(\frac\cQ N\Big)^{-iT}\sF^{\mathrm{Lin}}-\sO^{\mathrm{Lin}}\Big),
\end{equation}
where
\begin{align*}
\sF^{\mathrm{Lin}}&:=\frac{\cQ^{3/2}}{NK^2}\sum_{k\in\cK}\bchi(k)k^{iT}\sum_{l\in\cL}\chi(l)l^{-iT}\sum_{r=1}^\infty\chi(r)r^{-iT}\sum_{n=1}^\infty a(1,n)\,e\Big(-\frac{kn\bar q}{lr}\Big)\Omega^{\mathrm{Lin}}\Big(\frac nN,\frac r{R_{k,l}}\Big),\\
\sO^{\mathrm{Lin}}&:=\frac{T^{1/2}}{q^{1/2}KL}\sum_{n=1}^\infty a(1,n)\sum_{k\in\cK}\sum_{l\in\cL}\theta_{k,l}\sum_{h\ne0}S_\chi(hk\bar l,n;q)\,\cJ_\Omega\Big(n,\frac{hNk}{q^2Tl}\Big),
\end{align*}
and $\theta_{k,l}:=\frac kK\cdot\frac Ll\in[\frac12,2]$. Indeed, $R_0=N/\cQ$, the first sum in Lemma~\ref{lem:Linamp}, summed against $a(1,n)$, equals $C_0(\cQ/N)^{1-iT}NK^2\cQ^{-3/2}\sF^{\mathrm{Lin}}$, and the second equals $C_0Kq^{-1}L^{-1}\cdot q^{1/2}KLT^{-1/2}\sO^{\mathrm{Lin}}$. With $\Omega^{\mathrm{Lin}}(u,x)=w(u)V(x)$ the sums $\sF^{\mathrm{Lin}}$ and $\sO^{\mathrm{Lin}}$ are Lin's sums $\cF_1$ \cite[(15)]{Lin21} and $\cO$ \cite[(17)]{Lin21}, with the coefficients $\theta_{k,l}$ inserted in $\cO$; recall that $S_\chi(hk\bar l,n;q)=S_{\bchi}(n,hk\bar l;q)$ in the notation of \cite{Lin21}. The weights $\theta_{k,l}$ also appear in \cite[p.~1911]{Lin21} when \cite[(12)]{Lin21} is inserted into $\cF_1$.

\begin{proposition}[(Lin's sums and the adelic sums)]\label{prop:Lincomp}
Let $\sF$ and $\sO$ be the sums of Proposition~\ref{prop:decompM} for $M=1$. Then
\[
\sF=C_0K^2\,\cQ^{-1/2}N^{-1/2}\,\cQ^{iT/2}\,\sF^{\mathrm{Lin}},\qquad\sO=C_0K^2\,\cQ^{-1/2}N^{-1/2}\,Y^{iT}\,\sO^{\mathrm{Lin}}.
\]
In particular $|\sF|=C_0K^2\cQ^{-1/2}N^{-1/2}|\sF^{\mathrm{Lin}}|$ and $|\sO|=C_0K^2\cQ^{-1/2}N^{-1/2}|\sO^{\mathrm{Lin}}|$, and \eqref{eq:Lindecomp} is the decomposition $S_f(Y)=\sF-\sO$ of Proposition~\ref{prop:decompM}.
\end{proposition}

\begin{proof}
For $M=1$ we have $c_M=1$, $M_0=1$ and $\Lambda_{k,l}=R_{k,l}$. In $\sF$ we use
\[
\frac{a(1,n)}n\Big(\frac\beta{\Lambda_{k,l}}\Big)^{-1/2}\Omega\Big(n,\frac\beta{\Lambda_{k,l}}\Big)=\frac{a(1,n)}N\,\Omega^{\mathrm{Lin}}\Big(\frac nN,\frac\beta{\Lambda_{k,l}}\Big),\qquad c_{k,l}\Lambda_{k,l}^{-1+iT}=C_0\Big(\frac kl\Big)^{iT}\Lambda_0^{-1+iT},
\]
with $\Lambda_0=N/\cQ$; comparing with the definition of $\sF^{\mathrm{Lin}}$, with $r=\beta$, gives the prefactor
\[
N^{-1/2}Y^{iT}C_0\Big(\frac\cQ N\Big)^{1-iT}\frac{NK^2}{\cQ^{3/2}}=C_0K^2\cQ^{-1/2}N^{-1/2}\cQ^{iT/2},
\]
since $Y=\cQ^{3/2}/N$. In $\sO$ we use $\bchi(k)\chi(l)S_\chi(h,kn\bar l;q)=S_\chi(hk\bar l,n;q)$, $\widehat{\psi_n}=(n/N)\cJ_\Omega(n,\cdot)$ and $c_{k,l}=C_0(K/L)\theta_{k,l}$, which gives the prefactor
\[
N^{-1/2}Y^{iT}q^{-1}C_0\,\frac KL\cdot q^{1/2}KLT^{-1/2}=C_0K^2\cQ^{-1/2}N^{-1/2}Y^{iT}.
\]
\end{proof}

The weight $\Omega^{\mathrm{Lin}}$ does not split as a product. Lin's bounds apply to it nevertheless: fixing $w_0\in C_c^\infty((\frac1{16\pi},\frac2\pi))$ with $w_0=1$ on $[\frac1{8\pi},\frac1\pi]$, Mellin inversion in $u$ gives $\Omega^{\mathrm{Lin}}(u,x)=\frac1{2\pi}\int_\R w_\xi(u)V_\xi(x)\,d\xi$ with $w_\xi(u):=w_0(u)u^{-i\xi}$ and $V_\xi(x):=\int_{\Rp}\Omega^{\mathrm{Lin}}(u,x)u^{i\xi}\dx u$, where $w_\xi^{(j)}\ll_j(1+|\xi|)^j$ and $V_\xi^{(j)}\ll_{j,B}(1+|\xi|)^{-B}\log\cQ$; the range $|\xi|>\cQ^\eps$ contributes $O(\cQ^{-10})$, and for $|\xi|\le\cQ^\eps$ the product weights are inert up to factors $\cQ^{O(\eps)}$. In \S\ref{sec:linQ} the estimates were instead proved directly for the weights $\Omega$, at every level.

\subsection{Lin's estimates and the proof of Theorem~\ref{thm:hybridone}}

By Proposition~\ref{prop:Lincomp}, Theorem~\ref{thm:linQ} for $M=1$ is the following statement.

\begin{corollary}[(Lin's estimates) {\cite[Propositions 5.3 and 6.2]{Lin21}}]\label{cor:Lin}
Let $\cQ^{3/2-1/18}<N<\cQ^{3/2+2\eps}$, $\cQ^\eps\le L$ and $\cQ^\eps L\le K\le\cQ^{1-\eps}$. Then
\[
\sF^{\mathrm{Lin}}\ll\cQ^{O(\eps)}\Big(\frac{N^{3/2}K}{\cQ L^{1/2}}+N^{3/4}(\cQ KL)^{1/4}\Big),\qquad\sO^{\mathrm{Lin}}\ll\cQ^{O(\eps)}\Big(\frac{N^{1/2}\cQ}K+\frac{\cQ^{3/2}L}K\Big).
\]
\end{corollary}

\begin{proof}
Multiply the bounds of Theorem~\ref{thm:linQ} by $\cQ^{1/2}N^{1/2}/(C_0K^2)$ and use $C_0K^2\gg1$.
\end{proof}

\begin{proof}[Proof of Theorem~\ref{thm:hybridone}]
We choose, as in \cite[\S7]{Lin21},
\[
\kappa:=\tfrac1{18}-2\eps,\qquad K:=\cQ^{5/18},\qquad L:=\cQ^{1/9}.
\]
For $f\in\{h_1,\Psi\}$ and $\cQ^{-\eps}/2\le Y\le2\cQ^\kappa$ we have $N=\cQ^{3/2}/Y\in[\cQ^{3/2-1/18+2\eps}/2,\,2\cQ^{3/2+\eps}]$, so that Corollary~\ref{cor:Lin} applies for $\cQ$ large. By \eqref{eq:Lindecomp}, $C_0K^2\ll(\log\cQ)^2$ and Corollary~\ref{cor:Lin},
\[
|S_f(Y)|\ll\frac{\cQ^{O(\eps)}}{\cQ^{1/2}N^{1/2}}\Big(\frac{N^{3/2}K}{\cQ L^{1/2}}+N^{3/4}(\cQ KL)^{1/4}+\frac{N^{1/2}\cQ}K+\frac{\cQ^{3/2}L}K\Big),
\]
and hence
\[
|S_f(Y)|\ll\cQ^{O(\eps)}\Big(\frac K{L^{1/2}}+\cQ^{1/8}(KL)^{1/4}+\frac{\cQ^{1/2}}K+\frac{\cQ^{5/18}L}K\Big),
\]
where we used $N\le2\cQ^{3/2+\eps}$ in the first two terms and $N\ge\cQ^{13/9}$ in the last one. With the above choices the first three terms equal $\cQ^{2/9}$ and the last one equals $\cQ^{1/9}$. By Theorem~\ref{thm:AFEhyb},
\[
Z(\varphi,\chi,\tfrac12+iT)\ll\cQ^{2/9+O(\eps)}+\cQ^{1/4-\kappa/2+\eps}\ll\cQ^{2/9+O(\eps)}=\cQ^{1/4-1/36+O(\eps)}.
\]
The second statement is Theorem~\ref{thm:hybridreduction}~(a) for $F=\Q$, $d=1$, $r_1=1$ and $H^{iT}=\cQ^{3iT/2}$. Finally, by Theorem~\ref{thm:unfold},
\[
L(\tfrac12+iT,\pi\otimes\chi)=\frac{Z(\varphi,\chi,\frac12+iT)}{Z_q(\chi)\,Z_\infty(W_\infty,\chi_\infty,\frac12+iT)}\ll\cQ^{1/2}\,|Z(\varphi,\chi,\tfrac12+iT)|\ll(qT)^{3/4-1/36+\eps}.\qedhere
\]
\end{proof}

\begin{remark}[(Where stationary phase enters)]\label{rem:SPone}
In \cite{Lin21} stationary phase is used in the key identity itself: the zero frequency of the original form of \eqref{eq:Linkeyid} is evaluated asymptotically, which produces the error term $O(NT^{1/2-A})$ in \cite[(16)]{Lin21} and the restriction $|T|>q^\eps$. In the integral representation the key identity \eqref{eq:Linkeyid} and the decomposition \eqref{eq:Lindecomp} are exact, because the unfolded period already contains the archimedean local integral $\cM_\Omega(n)$ rather than its asymptotic value $n^{-iT}$. Stationary phase enters only in the evaluation of the local zeta integral at $\frac12+iT$ and in the reflection step (Theorem~\ref{thm:AFEhyb}), and the restriction $T\ge q^\delta$ comes from there. For $q=1$ the construction is that of \cite{Sch22} (\S\ref{sec:taspect}), and for bounded $T$ the archimedean integral is not oscillatory, the leftover phase in Remark~\ref{rem:meshone} is harmless for every mesh, and the symmetry of the archimedean vector makes the reflection exact (\S\ref{sec:qaspone}).
\end{remark}

\begin{remark}[(The lattice and the adelic picture)]\label{rem:adelicone}
The sample points $(r/R,r\bmod q)$ form the image of the lattice $\Z\subset\R\times\Z_q$ under the archimedean rescaling by $R$, and the Poisson summation formula modulo $q$ in Lemma~\ref{lem:Linkeyid} is the Poisson summation formula for this lattice, applied to a function of level $q$; the dual frequency $h$ appears as $hR/q$ at the archimedean place and as $h\bmod q$ at the place $q$. In adelic terms the Riemann sum is a sum over the rational points of the integration domain of the local integrals at $\infty$ and $q$, and the reciprocity law $e(n\bar r/q)e(n\bar q/r)=e(n/(qr))$ is the statement that the standard additive character of $\A_\Q$ is trivial on $n/(qr)\in\Q$. Over a number field the same construction, with the lattice $\OF\subset F_\infty\times\cO_\fq$ and the forced boxes at all archimedean places, is the hybrid key identity of \S\ref{sec:hybrid}, and at level $M$ the coprimality to the level enters through the M\"obius factors of Corollary~\ref{cor:keyidM}.
\end{remark}
\section{Level one: the \texorpdfstring{$q$}{q}-aspect}\label{sec:qaspone}

In this section $\pi$ is of level one, $q$ is a prime and $\chi$ is a primitive Dirichlet character modulo $q$. The bound of Holowinsky and Nelson \cite[Theorem 1]{HN18},
\[
L(\tfrac12,\pi\otimes\chi)\ll_{\pi,\eps}q^{3/4-1/36+\eps},
\]
is the case $M=1$ of Theorem~\ref{thm:qaspQ}. For self-dual $\pi$ and quadratic $\chi$ a subconvex bound was first obtained by Blomer \cite{Blo12}, and for general $\pi$ by Munshi \cite{Mun15b}, with a $\GL_2$ version of the $\delta$-method; Holowinsky and Nelson discovered, through a careful study of Munshi's argument \cite[App.~B]{HN18}, the identity underlying its success. Here we show, in the classical language of \cite{HN18} and \cite{Sch22}, that this identity is the discretization of the $q$-adic local zeta integral of the Fourier terms of the test vector (Lemma~\ref{lem:HNkeyid}), and that the two sums of Proposition~\ref{prop:decompqQ} are the sums of Holowinsky and Nelson (Proposition~\ref{prop:HN}).

\begin{theorem}[(Bounds for the global and the local zeta integrals in the $q$-aspect) {\cite[Theorem 1]{HN18}}]\label{thm:qaspone}
Let $\varphi\in\pi$ be the vector of \S\ref{sec:choiceqQ} for $M=1$. Then
\[
Z(\varphi,\chi,\tfrac12)=\int_{\Rp}\varphi_1^\chi\big(a_1(t)\big)t^{-1/2}\dx t\ll q^{1/4-1/36+\eps}
\]
and $Z_q(\chi)Z_\infty(W_\infty,\chi_\infty,\frac12)=\Ut(0)\tau(\bchi)/q$; consequently $L(\frac12,\pi\otimes\chi)\ll q^{3/4-1/36+\eps}$.
\end{theorem}

\subsection{The classical twisted first projection}

For $M=1$ the vector of \S\ref{sec:choiceqQ} satisfies $W_\infty(a_1(y))=q^{3/4}V_0(y/q^{3/2})$ for $y>0$ and $W_\infty(a_1(y))=0$ for $y<0$. In contrast to the $t$-aspect, there is no archimedean oscillation: the bump sits at the height $q^{3/2}$, the square root of the analytic conductor, and the oscillation is placed at $q$. By Lemma~\ref{lem:horocycleQ} and Lemma~\ref{lem:exchange}, the twisted first projection is the average of the additive twists of the first projection,
\[
\varphi_1^\chi\big(a_1(t)\big)=\frac1q\sum_{u\bmod q}\bchi(u)\,\varphi_1\Big(u_{12}\Big(\frac uq\Big)a_1(t)\Big),
\]
the average of $\varphi_1$ over the horocycles through the $q$ rational points $u/q$, weighted by $\bchi(u)$. The motivation for this choice is that the local zeta integral at $q$ of this vector is the Gauss sum
\[
Z_q(\chi)=\frac1q\sum_{u\bmod q}\bchi(u)\,e\Big(\frac uq\Big)=\frac{\tau(\bchi)}q=\frac{\eps(\bchi)}{q^{1/2}},
\]
where $\eps(\bchi)=\tau(\bchi)q^{-1/2}$ is the normalized Gauss sum; it arises from the interaction between the additive character $u\mapsto e(u/q)$ and the multiplicative character $\bchi$, just as the archimedean local zeta integral in the $t$-aspect arises from the interaction between $e(-y/\sqrt T)$ and $y^{iT}$ (Lemma~\ref{lem:localT}). The archimedean local zeta integral, on the other hand, is non-oscillatory and equals $q^{3s/2}\Ut(s)$ (Lemma~\ref{lem:localqQ}). By \eqref{eq:AFEqQ} and \eqref{eq:SfYqQ} we are reduced to the sums
\begin{equation}\label{eq:SNone}
S(N):=S_f(Y)=\frac1{\sqrt N}\sum_{n\ge1}a(1,n)\,w\Big(\frac nN\Big)Z_q(\chi,n),\qquad Z_q(\chi,n)=\frac1q\sum_{u\bmod q}\bchi(u)\,e\Big(\frac{nu}q\Big),
\end{equation}
with $N=q^{3/2}/Y\in[q^{3/2-\kappa}/2,2q^{3/2+\eps}]$, $f\in\{h_1,h_2,h_3\}$ and a weight $w\in C_c^\infty([\frac14,2])$ with $x^jw^{(j)}(x)\ll_jq^\eps$.

The $q$-adic integral $Z_q(\chi,n)$ is exactly the complete sum that appears as the zero frequency in the Poisson summation step \cite[(3.4)]{HN18}. Before discretizing, we perform the change of variables $u\mapsto\bar u$, the $q$-adic analogue of the change of variables $y\mapsto1/x$ in the $t$-aspect:
\begin{equation}\label{eq:invertedone}
Z_q(\chi,n)=\frac1q\sum_{r\bmod q}\chi(r)\,e\Big(\frac{n\bar r}{q}\Big).
\end{equation}
Exactly this change of variables makes the discretization useful. If $r$ is a sample point with $(r,q)=1$ and $\bar q$ is an inverse of $q$ modulo $r$, then $r\bar r+q\bar q\equiv1\bmod qr$, so that $\bar r/q+\bar q/r\equiv1/(qr)\bmod1$ and
\[
e\Big(\frac{n\bar r}{q}\Big)=e\Big(-\frac{n\bar q}{r}\Big)\,e\Big(\frac{n}{qr}\Big),
\]
which is Lemma~\ref{lem:recipQ}: the oscillation is moved from the modulus $q$ to the modulus $r$. Sampling the sum \eqref{eq:SNone} directly at integers $u$ would produce the additive twists $e(nu/q)$ of modulus $q$, for which no such reduction is available.

\subsection{The geometric approximate functional equation at level one}\label{sec:gafeqone}

For $M=1$ the conductor of $\pi\otimes\chi$ is $q^3$, the factor $M$ disappears from the dual weight, and the constant of the reflection formula is a square of the normalized Gauss sum. As in \cite[Lemma 5.1.4]{MV10} and \cite[Theorem 13]{Sch22}, Theorem~\ref{thm:gafeqQ} takes the following form.

\begin{theorem}[(The geometric approximate functional equation in the $q$-aspect at level one)]\label{thm:gafeqone}
Let $\varphi$ be the vector of \S\ref{sec:choiceqQ} for $M=1$, and let $0<\eps<\kappa$.
\begin{enumerate}
\item[(i)] We have
\[
Z(\varphi,\chi,\tfrac12)=\int_{\Rp}\varphi_1^\chi\big(a_1(t)\big)\Big(h\Big(\frac t{q^\kappa}\Big)-h\Big(\frac t{q^{-\kappa}}\Big)\Big)t^{-1/2}\dx t+O\big(q^{1/4-\kappa/2+\eps}\big).
\]
\item[(ii)] Let $h_0$, $h_1$ and $\widetilde h_0$ be as in Lemma~\ref{lem:dualweight} with $\cQ=q$, and put
\[
G^\flat(x):=\frac1{2\pi i}\int_{(c)}\widetilde h_0(-s)\,\gamma_\infty(\tfrac12+s)\,x^{-s}\,ds\qquad(x>0,\ c\le0),
\]
$h_2:=\mathrm{Re}(G^\flat)$ and $h_3:=\mathrm{Im}(G^\flat)$. Then $G^\flat$ does not depend on $c\le0$, and for $m\in\{2,3\}$, all $x>0$ and all $j,B\ge0$,
\[
x^jh_m^{(j)}(x)\ll_j\log q,\qquad h_m(x)\ll_B\big(2xq^{-\eps}\big)^B\log q.
\]
\item[(iii)] With $I_m:=\int_{\Rp}\varphi_1^\chi(a_1(t))h_m(t)t^{-1/2}\dx t$ for $m=0,1,2,3$ and $\eps(\bchi)=\tau(\bchi)q^{-1/2}$,
\[
I_0=\eps(\pi\otimes\chi)\,\eps(\bchi)^2\,\big(\overline{I_2}+i\,\overline{I_3}\big).
\]
\item[(iv)] Consequently, with the sums $S(N)=S_f(Y)$ of \eqref{eq:SNone},
\[
Z(\varphi,\chi,\tfrac12)\ll\log q\sum_{f\in\{h_1,h_2,h_3\}}\ \sup_{q^{-\eps}/2\le Y\le2q^\kappa}|S_f(Y)|+O\big(q^{1/4-\kappa/2+\eps}\big),
\]
and $L(\frac12,\pi\otimes\chi)=q^{1/2}Z(\varphi,\chi,\frac12)/(\eps(\bchi)\Ut(0))$.
\end{enumerate}
\end{theorem}

\begin{proof}
(i), (iii) and (iv) are Theorem~\ref{thm:gafeqQ} for $M=1$, together with Lemma~\ref{lem:gauss}~(ii): since $Z_q(\chi)=\tau(\bchi)/q$ and $|\tau(\bchi)|^2=q$, we have $Z_q(\chi)/\overline{Z_q(\chi)}=\tau(\bchi)^2/q=\eps(\bchi)^2$, and the last formula is \eqref{eq:L-from-Z} with $c_\infty=\hw=1$. (ii) is Lemma~\ref{lem:dualweight} with $\cC=1$ and $\cX=1$, so that $(\cC x/\cX^3)^{-s}=x^{-s}$. For the constant $2$ we take $c=-B$: then $|x^{-s}|=x^B$, $|\gamma_\infty(\frac12-B+iv)|\ll_B(1+|v|)^{3B}$ by \eqref{eq:gammabound}, and $|\widetilde h_0(B-iv)|\ll_j(2q^{-\eps})^B(1+|v|)^{-j}\log q$, since $h_0$ is supported in $[q^{-\kappa},2q^{-\eps}]$.
\end{proof}

The reflection formula (iii) is exact because the archimedean vector is symmetric (Lemma~\ref{lem:sym}); in the $t$-aspect (\S\ref{sec:taspect}) and in the hybrid aspect (\S\ref{sec:gafeone}) it holds only up to the stationary phase error.

\subsection{The key identity of Holowinsky and Nelson}

We fix $W\in C_c^\infty([1,2])$ with $\int_\R W=1$, so that $\widehat W(0)=1$, and we let $1\le R<q/2$ and $H':=q/R$.

\begin{lemma}[(Another form of the key identity of Holowinsky--Nelson) {\cite[(3.4)--(3.5)]{HN18}}]\label{lem:HNkeyid}
For every $n\in\Z$,
\begin{equation}\label{eq:HNkeyid}
Z_q(\chi,n)=\frac1R\sum_{r\in\Z}W\Big(\frac rR\Big)\chi(r)\,e\Big(\frac{n\bar r}{q}\Big)-\frac1q\sum_{h\ne0}\widehat W\Big(\frac h{H'}\Big)S_\chi(h,n;q).
\end{equation}
Equivalently, for $(u,q)=1$,
\begin{equation}\label{eq:HN}
\chi(u)=\frac{q^{1/2}}{\eps(\bchi)}\,\frac1R\sum_{r\in\Z}W\Big(\frac rR\Big)\chi(r)\,e\Big(\frac{u\bar r}{q}\Big)-\frac1{\eps(\bchi)}\sum_{h\ne0}\widehat W\Big(\frac h{H'}\Big)\frac{S_\chi(h,u;q)}{\sqrt q},
\end{equation}
which is \cite[(3.5)]{HN18}.
\end{lemma}

\begin{proof}
The function $r\mapsto\chi(r)e(n\bar r/q)$ is periodic modulo $q$. By the Poisson summation formula in each residue class $x\bmod q$,
\[
\sum_{m\in\Z}W\Big(\frac{x+mq}{R}\Big)=\frac Rq\sum_{h\in\Z}\widehat W\Big(\frac h{H'}\Big)e\Big(\frac{hx}q\Big),
\]
and summing over $x$ against $\chi(x)e(n\bar x/q)$ gives
\[
\sum_{r\in\Z}W\Big(\frac rR\Big)\chi(r)\,e\Big(\frac{n\bar r}{q}\Big)=\frac Rq\sum_{h\in\Z}\widehat W\Big(\frac h{H'}\Big)S_\chi(h,n;q).
\]
The term $h=0$ equals $\frac RqS_\chi(0,n;q)=R\,Z_q(\chi,n)$ by \eqref{eq:invertedone}. Solving for $Z_q(\chi,n)$ gives \eqref{eq:HNkeyid}. By Lemma~\ref{lem:gauss}~(i), $Z_q(\chi,u)=\chi(u)\eps(\bchi)q^{-1/2}$ for $(u,q)=1$, which gives \eqref{eq:HN}. Equivalently, \eqref{eq:HNkeyid} is Corollary~\ref{cor:keyidqQ} for $M=1$, $\Lambda=R$ and $\Phi_\infty=W$.
\end{proof}

The identity \eqref{eq:HNkeyid} has a transparent meaning. Its left-hand side is the integral of the function $x\mapsto\chi(x)e(n\bar x/q)$ with respect to the probability Haar measure of $\Z/q\Z$, while $\frac1R\sum_rW(r/R)\delta_r$ is, up to $O(R^{-B})$, a probability measure on $\Z$ whose image in $\Z/q\Z$ approximates the Haar measure; the difference is governed by the Fourier coefficients $\widehat W(h/H')$ of this measure at the nonzero frequencies. The terms with $q\mid h$, $h\ne0$, are negligible, since then $|h|/H'\ge R$. In contrast to the $t$-aspect, where the archimedean integral is related to the phase $n^{-iT}$ only through stationary phase, the $q$-adic integral equals $\chi(n)$ times a constant exactly, so that no further analysis is needed to pass from \eqref{eq:HNkeyid} to \eqref{eq:HN}. What the discretization explains is the shape of the identity: the sampling variable is $\bar r$ rather than $r$ because of the inversion $u\mapsto\bar u$; this produces the phases $e(n\bar r/q)$, whose reciprocity law lowers the conductor from $q$ to $r$; and the two terms of \eqref{eq:HN} are the Riemann sum and its oscillation around the exact value. The number $R$ of sample points plays the role of the inverse mesh $Np/T$ of the Riemann sums in the $t$-aspect (Lemma~\ref{lem:Schkeyid}).

\begin{lemma}[(The amplified key identity) {\cite[(3.6)--(3.7)]{HN18}}]\label{lem:HNamp}
Let $(\beta_\ell)$ and $(\gamma_p)$ be complex numbers supported on the primes $\ell\in[L,2L]$ and $p\in[P,2P]$, with $[P,2P]\cap[L,2L]=\emptyset$ and $2P,2L<q$, such that $\sum_\ell\beta_\ell\bchi(\ell)=\sum_p\gamma_p\chi(p)=1$. Then for every $n\in\Z$
\[
Z_q(\chi,n)=\sum_{\ell,p}\beta_\ell\gamma_p\left[\frac1R\sum_{r\in\Z}W\Big(\frac rR\Big)\chi(r)\,e\Big(\frac{pn\,\overline{r\ell}}{q}\Big)-\frac1q\sum_{h\ne0}\widehat W\Big(\frac h{H'}\Big)S_\chi(h,pn\bar\ell;q)\right].
\]
\end{lemma}

\begin{proof}
By Lemma~\ref{lem:gauss}~(i), $Z_q(\chi,pn\bar\ell)=\chi(p)\bchi(\ell)Z_q(\chi,n)$, hence
\[
\sum_{\ell,p}\beta_\ell\gamma_p\,Z_q(\chi,pn\bar\ell)=Z_q(\chi,n).
\]
Applying \eqref{eq:HNkeyid} with $pn\bar\ell$ in place of $n$ and using $\bar\ell\bar r=\overline{r\ell}$ gives the claim.
\end{proof}

For instance $\beta_\ell:=\chi(\ell)/\#\{\ell\}$ and $\gamma_p:=\bchi(p)/\#\{p\}$, which is the amplifier of \S\ref{sec:qaspQ} with $(\beta_\ell,\gamma_p)=(c_l,b_k)$; then $\beta_\ell\ll q^\eps L^{-1}$ and $\gamma_p\ll q^\eps P^{-1}$ by the prime number theorem \cite[\S3.3]{HN18}. The substitution $n\mapsto pn\bar\ell$ corresponds to the multiplicative translation $u\mapsto up\bar\ell$ of the integration variable, that is, to the action of the torus $(\Z/q\Z)^\times$ on the local data at $q$ (Remark~\ref{rem:torus}); after the discretization, the translates produce the products $r\ell$ as denominators, which enter the Cauchy--Schwarz argument of \cite[\S4.4]{HN18}.

\subsection{The sums of Holowinsky and Nelson}

Inserting Lemma~\ref{lem:HNamp} into \eqref{eq:SNone} and using $Z_q(\chi)=\eps(\bchi)q^{-1/2}$, we obtain
\begin{equation}\label{eq:HNdecomp}
S(N)=N^{1/2}\,Z_q(\chi)\big(\sF^{\mathrm{HN}}-\eps(\bchi)^{-1}\sO^{\mathrm{HN}}\big),
\end{equation}
where $\sF^{\mathrm{HN}}$ and $\sO^{\mathrm{HN}}$ are the sums $\mathcal F$ and $\mathcal O$ of \cite[\S3.4]{HN18} with $V:=w$, $s:=\ell$ and $t:=p$:
\begin{align*}
\sF^{\mathrm{HN}}&:=q^{1/2}\sum_{r,\ell,p}\alpha_r\beta_\ell\gamma_p\sum_{n\ge1}\frac{w(n/N)}N\,a(1,n)\,e\Big(\frac{pn\,\overline{r\ell}}{q}\Big),\qquad\alpha_r:=\frac{W(r/R)\chi(r)}{\eps(\bchi)R},\\
\sO^{\mathrm{HN}}&:=\sum_{n\ge1}\frac{w(n/N)}N\,a(1,n)\sum_{\ell,p}\beta_\ell\gamma_p\sum_{h\ne0}\widehat W\Big(\frac h{H'}\Big)\frac{S_\chi(h,pn\bar\ell;q)}{\sqrt q}.
\end{align*}

\begin{proposition}[(Comparison with Holowinsky--Nelson)]\label{prop:HN}
Let $\sF$ and $\sO$ be the sums of Proposition~\ref{prop:decompqQ} for $M=1$, formed with $\Phi_\infty=W$, $\Lambda=R$ and the coefficients $(b_k,c_l):=(\gamma_p,\beta_\ell)$; the proof of Proposition~\ref{prop:decompqQ} uses only $\sum_kb_k\chi(k)=\sum_lc_l\bchi(l)=1$. Then
\[
\sF=N^{1/2}Z_q(\chi)\,\sF^{\mathrm{HN}},\qquad\sO=N^{1/2}Z_q(\chi)\,\eps(\bchi)^{-1}\sO^{\mathrm{HN}}.
\]
In particular the decomposition $S_f(Y)=\sF-\sO$ of Proposition~\ref{prop:decompqQ} is the decomposition \eqref{eq:HNdecomp}, which is that of \cite[\S3.4]{HN18}.
\end{proposition}

\begin{proof}
For $M=1$ we have $c_M=1$ and only $d=1$ occurs in \eqref{eq:OqQ}. By \eqref{eq:FqQ}, with $(r,\ell,p)=(\beta,l,k)$, we have $\sF=(R\sqrt N)^{-1}X$ with
\[
X:=\sum_{k,l}b_kc_l\sum_\beta W\Big(\frac\beta R\Big)\chi(\beta)\sum_na(1,n)\,w\Big(\frac nN\Big)e\Big(\frac{kn\overline{l\beta}}q\Big),
\]
while $\sF^{\mathrm{HN}}=q^{1/2}\eps(\bchi)^{-1}(RN)^{-1}X$; hence
\[
\sF=N^{1/2}q^{-1/2}\eps(\bchi)\,\sF^{\mathrm{HN}}=N^{1/2}Z_q(\chi)\,\sF^{\mathrm{HN}}.
\]
By \eqref{eq:OqQ}, $\sO=q^{-1}N^{-1/2}X'$ and $\sO^{\mathrm{HN}}=q^{-1/2}N^{-1}X'$ with the same sum $X'$, since $\widehat W(h/H')=\widehat W(hR/q)$; hence
\[
\sO=N^{1/2}q^{-1/2}\,\sO^{\mathrm{HN}}=N^{1/2}Z_q(\chi)\eps(\bchi)^{-1}\,\sO^{\mathrm{HN}}.
\]
\end{proof}

\subsection{The estimates of Holowinsky and Nelson and the proof of Theorem~\ref{thm:qaspone}}

By Proposition~\ref{prop:HN}, Theorem~\ref{thm:estqQ} for $M=1$ gives the following bounds in the normalization of \cite{HN18}.

\begin{corollary}[(Holowinsky--Nelson) {\cite[Propositions 1 and 2]{HN18}}]\label{cor:HN}
Suppose that $q^{13/9}\le N\ll q^{3/2+\eps}$ and $q^\eps\ll R,L,P\ll q^{1-\eps}$, as in \cite[(3.2)--(3.3)]{HN18}, with $4L\le P\le R$. If $qRL\ge q^{\eps}PN$, then
\[
|\sF^{\mathrm{HN}}|^2\ll q^\eps\,\frac{q(RL)^3}{N^2}\Big(\frac1{LP}+\frac N{R^{5/2}L^2}\Big),
\]
and if $LP\le q^{-2\eps}R$, then $|\sO^{\mathrm{HN}}|^2\ll q^\eps\,H'/(LP)$.
\end{corollary}

\begin{proof}
By Proposition~\ref{prop:HN} and $|Z_q(\chi)|=q^{-1/2}$ we have
\[
|\sF^{\mathrm{HN}}|^2=\frac qN\,|\sF|^2,\qquad|\sO^{\mathrm{HN}}|^2=\frac qN\,|\sO|^2,
\]
and Theorem~\ref{thm:estqQ} with $(\Lambda,L,K)=(R,L,P)$ gives the bounds $(q/N)(L^2R^3/(PN)+LR^{1/2})$ and $(q/N)\cdot N/(RPL)=H'/(LP)$, up to factors $q^{O(\eps)}$.
\end{proof}

In \cite[Proposition 1]{HN18} the bound for $|\sF^{\mathrm{HN}}|^2$ contains the two further terms $\frac qN(\frac{qRL}{PN})^3$ and $\frac{q(RL)^3}{N^2}\cdot\frac1{R^{1/2}L}$; the first is harmless for the choice of parameters below, since it is $\ll q^{O(\eps)}q/N$ when $qRL\asymp q^\eps PN$, and the second is removed by the exact evaluation (C2) of the zero frequency in Lemma~\ref{lem:corrsums}.

\begin{proof}[Proof of Theorem~\ref{thm:qaspone}]
We set $\kappa:=\frac1{18}-\eps$ and, as in \cite[\S3.6]{HN18},
\[
L:=q^{1/9},\qquad P:=q^{5/18},\qquad R:=q^\eps\,\frac{PN}{qL}.
\]
Then $N\in[q^{3/2-\kappa}/2,2q^{3/2+\eps}]\subset[q^{13/9},q^{3/2+2\eps}]$ for $q$ large, $qRL=q^\eps PN$, and $LP=q^{7/18}\le q^{-2\eps}R$ since $R\ge q^{11/18}$; thus Corollary~\ref{cor:HN} applies. By \eqref{eq:HNdecomp} and $|Z_q(\chi)|=q^{-1/2}$,
\[
|S(N)|^2\le\frac{2N}q\big(|\sF^{\mathrm{HN}}|^2+|\sO^{\mathrm{HN}}|^2\big)\ll q^{O(\eps)}\Big(\frac{P^2N^2}{q^3L}+\frac{(PLN)^{1/2}}{q^{1/2}}+\frac q{P^2}\Big),
\]
where the three terms come, in this order, from the two terms of the bound for $\sF^{\mathrm{HN}}$ and from $\sO^{\mathrm{HN}}$. Using \eqref{eq:AFEqQ} with $S_f(Y)=S(N)$, we conclude that
\[
Z(\varphi,\chi,\tfrac12)\ll q^{O(\eps)}\sup_{q^{13/9}\le N\le q^{3/2+2\eps}}|S(N)|+q^{1/4-\kappa/2+\eps},
\]
and hence
\[
Z(\varphi,\chi,\tfrac12)\ll q^{O(\eps)}\Big(\frac P{L^{1/2}}+q^{1/8}(PL)^{1/4}+\frac{q^{1/2}}P\Big)+q^{1/4-\kappa/2+\eps}.
\]
With the above choices each of the three terms and $q^{1/4-\kappa/2}$ is $q^{2/9}$ up to factors $q^{O(\eps)}$, so that $Z(\varphi,\chi,\frac12)\ll q^{2/9+O(\eps)}=q^{1/4-1/36+O(\eps)}$. In this calculation we used that the bound for $S(N)=S_f(Y)$ is uniform in $f\in\{h_1,h_2,h_3\}$ and in $Y$. The rest follows from Lemma~\ref{lem:localqQ}, as in the proof of Theorem~\ref{thm:qaspQ}.
\end{proof}

\begin{remark}[(The identity of Holowinsky--Nelson as a degenerate hybrid identity)]\label{rem:HNhybrid}
Lin's hybrid identity (Lemma~\ref{lem:Linkeyid}) starts from the sum $\sum_r\chi(r)r^{-iT}e(-n\bar q/r)V(r/R_0)$ with $R_0=N/(qT)$. By the reciprocity law, $e(-n\bar q/r)=e(n\bar r/q)e(-n/(qr))$, so that its summand is the product of the $q$-adic integrand $\chi(r)e(n\bar r/q)$ of \eqref{eq:invertedone} and the archimedean integrand $r^{-iT}e(-n/(qr))V(r/R_0)$ of the $t$-aspect, both evaluated at the integer $r$. For bounded $T$ the archimedean factor does not oscillate, the mesh becomes a free parameter, and \eqref{eq:Linkeyid-general} becomes \eqref{eq:HNkeyid}. In all aspects the key identity is the Poisson summation formula for the lattice $\Z\subset\R\times\Z_q$, and the reciprocity law is the product formula; Table~\ref{tab:aspects} summarizes the comparison.
\end{remark}

\begin{remark}[(A heuristic reading of the sum $\sF^{\mathrm{HN}}$)]\label{rem:horocycleone}
After the reciprocity step of \cite[\S4.1]{HN18}, the inner sums of $\sF^{\mathrm{HN}}$ become additively twisted sums $\sum_na(1,n)w_{r,\ell,p}(n/N)e(-pn\bar q/(r\ell))$ with modified smooth weights $w_{r,\ell,p}$ and modulus $r\ell\asymp RL=q^{\eps-1}PN\le q^{7/9+2\eps}$, where $\bar q$ is an inverse of $q$ modulo $r\ell$. By Lemma~\ref{lem:horocycleQ} and Remark~\ref{rem:conductorQ}, such sums are, up to a weight in the height, the periods of $\varphi_1$ along the horocycle through the rational point $-p\bar q/(r\ell)$. Thus the discretization of the $q$-adic integral replaces the average over the $q$-adic torus by an average of $\varphi_1$ over rational points of a horocycle with denominators of size up to $q^{7/9}$, a sparse horocycle sum in the spirit of \cite[\S3.1]{Ven10}.
\end{remark}
\section{\texorpdfstring{$\GL_3(\R)$}{GL3(R)}: the \texorpdfstring{$t$}{t}-aspect}\label{sec:taspect}

In this section $\pi$ is of level one and there is no character: we consider $L(\frac12+iT,\pi)$ as $T\to\infty$. Lin's bound in the $t$-aspect \cite{Lin21}, re-proved by integral representations in \cite{Sch22},
\[
L(\tfrac12+iT,\pi)\ll_{\pi,\eps}T^{3/4-1/36+\eps},
\]
is the case $M=1$ of Theorem~\ref{thm:taspectM} and the case $q=1$ of \S\ref{sec:hybridone}. We present the construction of \cite{Sch22} on $\GL_3(\R)$ in its original form, since it is the archimedean prototype of all the constructions of this paper: the test vector is a right translate of a non-oscillating vector, its local zeta integral is evaluated by stationary phase, and the key identity is the Poisson summation formula applied to the Riemann sums of the archimedean local integrals of the Fourier terms.

\begin{theorem}[(Bounds for the global and the local zeta integrals on $\GL_3(\R)$) {\cite[Theorem 1]{Sch22}}]\label{thm:taspect}
Let $\varphi\in\pi$ be the vector of \S\ref{sec:choiceT} and $\varphi_1$ its first projection. Then
\[
Z(\varphi,\tfrac12+iT)=\int_{\R^\times/\Z^\times}\varphi_1\big(a(y)\big)\,y^{iT-1/2}\dx y\ll_{\pi,\eps}T^{1/4-1/36+\eps}
\]
and
\begin{gather*}
Z(W_\varphi,\tfrac12+iT)=\int_{\R^\times}W_\varphi\big(a(y)\big)|y|^{iT-1/2}\dx y=C_T\,T^{-1/2}+O\big(T^{-3/2}\big),\\
C_T:=(2\pi)^{1-iT}e^{-\pi i/4}\,T^{3iT/2}\,e\Big(-\frac T{2\pi}\Big)V_0\Big(\frac1{2\pi}\Big),
\end{gather*}
as $T\to\infty$. Consequently $L(\frac12+iT,\pi)\ll T^{3/4-1/36+\eps}$.
\end{theorem}

The saving $\frac1{36}$ is not the best known: Munshi \cite{Mun15a} obtained the exponent $\frac34-\frac1{16}$ and Aggarwal \cite{Agg21} the exponent $\frac34-\frac3{40}$.

\subsection{Definitions and basic facts on \texorpdfstring{$\GL_3(\R)$}{GL3(R)}}

As in \S\ref{sec:hybridone}, the level one form $\varphi\in\pi$ is determined by its restriction to $\GL_3(\R)$, a cusp form on $\GL_3(\Z)\backslash\GL_3(\R)$. We write
\[
a(y):=\begin{pmatrix}y&0&0\\0&1&0\\0&0&1\end{pmatrix}\in\GL_3(\R),
\]
which is $a_1(y)$ for $y\in\R^\times\subset\A^\times$, and $\R^\times/\Z^\times=\R^\times/\{\pm1\}\cong\Rp$. The following definitions are the restrictions to $\GL_3(\R)$ of Definitions~\ref{def:whittaker}, \ref{def:firstproj} and~\ref{def:zeta} for $M=1$ and $\omega=|\cdot|^{iT}$.

\begin{definition}[(The Whittaker function and the first projection on $\GL_3(\R)$) {\cite[pp.~180--181]{JPSS79a}}, {\cite[(3)]{Sch22}}]\label{def:WT}
For $g\in\GL_3(\R)$ we put
\begin{gather*}
W_\varphi(g):=\int_0^1\!\!\int_0^1\!\!\int_0^1\varphi\left(\begin{pmatrix}1&x&z\\0&1&y\\0&0&1\end{pmatrix}g\right)e(-x-y)\,dx\,dy\,dz,\\
\varphi_1(g):=\int_0^1\!\!\int_0^1\varphi\left(\begin{pmatrix}1&0&u\\0&1&v\\0&0&1\end{pmatrix}g\right)e(-v)\,du\,dv.
\end{gather*}
Then $W_\varphi$ is the archimedean component of the Whittaker function of Definition~\ref{def:whittaker}, normalized by $W_\fin=1$ on $\GL_3(\widehat\Z)$, and the first projection has the Fourier--Whittaker expansion
\begin{equation}\label{eq:FWT}
\varphi_1\big(a(y)\big)=\sum_{n\ne0}\frac{a(1,|n|)}{|n|}\,W_\varphi\big(a(ny)\big)\qquad(y\in\R^\times),
\end{equation}
by \eqref{eq:FW} and \eqref{eq:Wfin}, where $L(s,\pi)=\sum_{n\ge1}a(1,n)n^{-s}$.
\end{definition}

\begin{definition}[(The global and the local zeta integrals for $\GL_3(\R)$) {\cite[Definitions 7 and 8]{Sch22}}]\label{def:zetaT}
For $s\in\C$ we put
\[
Z(\varphi,s):=\int_{\R^\times/\Z^\times}\varphi_1\big(a(y)\big)|y|^{s-1}\dx y,\qquad Z(W_\varphi,s):=\int_{\R^\times}W_\varphi\big(a(y)\big)|y|^{s-1}\dx y.
\]
\end{definition}

By \eqref{eq:pointvalue}, $Z(\varphi,\frac12+iT)$ is the global zeta integral $Z(\varphi,|\cdot|^{iT},\frac12)$ of Definition~\ref{def:zeta}, and $Z(W_\varphi,\frac12+iT)=Z_\infty(W_\varphi,|\cdot|^{iT},\frac12)$.

\begin{theorem}[(The relation between $Z(\varphi,s)$ and $Z(W_\varphi,s)$) {\cite[(13.4.2)]{JPSS79b}}, {\cite[Theorem 10]{Sch22}}]\label{thm:unfoldT}
In the region of absolute convergence of the right-hand side, $Z(\varphi,s)=L(s,\pi)\,Z(W_\varphi,s)$.
\end{theorem}

\begin{proof}
This is Theorem~\ref{thm:unfold} for $F=\Q$, $M=1$ and $\omega=1$, where the local zeta integrals at the primes are the local $L$-factors by Theorem~\ref{thm:shintani}. Classically, by \eqref{eq:FWT},
\[
Z(\varphi,s)=\int_{\R^\times/\Z^\times}\sum_{n\ne0}\frac{a(1,|n|)}{|n|}W_\varphi\big(a(ny)\big)|y|^{s-1}\dx y.
\]
Since the terms $\pm n$ combine to an integral over $\R^\times$, the right-hand side equals
\[
\sum_{n\ge1}\frac{a(1,n)}n\int_{\R^\times}W_\varphi\big(a(ny)\big)|y|^{s-1}\dx y=\sum_{n\ge1}\frac{a(1,n)}{n^s}\,Z(W_\varphi,s).\qedhere
\]
\end{proof}

The functional equation of $L(s,\pi)$ (Theorem~\ref{thm:FE} with $M=1$) involves the gamma factor $\gamma(\pi,s)=\eps_\infty(\pi,s)L_\infty(\tpi,1-s)/L_\infty(\pi,s)$; for a Hecke--Maass form with Langlands parameters $\alpha_1,\alpha_2,\alpha_3$, which satisfy $|\mathrm{Re}(\alpha_j)|<\frac12$ \cite{JS81},
\[
\gamma(\pi,s)=\pi^{3s-3/2}\prod_{j=1}^3\frac{\Gamma\big(\frac{1-s+\alpha_j}2\big)}{\Gamma\big(\frac{s-\alpha_j}2\big)},
\]
which has no poles for $\mathrm{Re}(s)\le\frac12$. In \cite{Sch22} the reflection step is carried out with the local functional equation $Z(\widetilde W_\varphi,1-s)=\gamma(\pi,s)Z(W_\varphi,s)$ \cite[Theorem 11]{Sch22} and the $\GL_3(\R)$ projection identity \cite[Theorem 6]{Sch22}, \cite[(13.3.1)]{JPSS79b} for the dual form $\tilde\varphi(g)=\varphi({}^tg^{-1})$; in Theorem~\ref{thm:AFEhyb} it is carried out with the global functional equation, which gives the same result.

\subsection{Choice of the suitable Whittaker function}\label{sec:choiceT}

In this section we fix a nonnegative function $V_0\in C_c^\infty(\Rp)$ with support in $[\frac1{4\pi},\frac1\pi]$ and $V_0(\frac1{2\pi})>0$, which here replaces the function $V_0$ of \S\ref{sec:choice}, and a function $V_1\in C_c^\infty(\Rp)$ with $V_1(1)=1$. Let $\phi_T:\GL_2(\R)\to\C$ be defined by
\[
\phi_T\left(\begin{pmatrix}y&x\\0&1\end{pmatrix}k\begin{pmatrix}z&0\\0&z\end{pmatrix}\right):=T^{3/4}\,V_0\Big(\frac y{T^{3/2}}\Big)e\Big(-\frac y{\sqrt T}\Big)V_1(z)\,\psi_\infty(x)
\]
for $y,z>0$, $x\in\R$ and $k\in\SO_2(\R)$,
and $\phi_T(g):=0$ if $\det g<0$. Then $\phi_T$ is smooth, compactly supported modulo $U_2(\R)$, and transforms by $\psi_\infty$ under $U_2(\R)$, so that by Theorem~\ref{thm:kirillov} there is a unique Whittaker function $W_\varphi\in\mathcal W(\pi_\infty,\psi_\infty)$ with $W_\varphi(\diag(g,1))=\phi_T(g)$ for all $g\in\GL_2(\R)$. Therefore
\begin{equation}\label{eq:testvectorT}
W_\varphi\left[\begin{pmatrix}\begin{pmatrix}y&x\\0&1\end{pmatrix}k\begin{pmatrix}z&0\\0&z\end{pmatrix}&0\\0&1\end{pmatrix}\right]=T^{3/4}\,V_0\Big(\frac y{T^{3/2}}\Big)e\Big(-\frac y{\sqrt T}\Big)V_1(z)\,\psi_\infty(x),
\end{equation}
and in particular $W_\varphi(a(y))=T^{3/4}V_0(y/T^{3/2})e(-y/\sqrt T)$ for $y>0$ and $W_\varphi(a(y))=0$ for $y<0$. We let $\varphi\in\pi$ be the corresponding vector, with the spherical vectors at all primes.

\begin{remark}\label{rem:choiceT}
(a) Let $H=T^{3/2}$, $c=T/H=T^{-1/2}$ and $\varphi^\circ:=\pi(u_{12}(c))\varphi$ with $u_{12}(c)\in\GL_3(\R)$, and let $W^\circ_\varphi$ be the Whittaker function of $\varphi^\circ$. Then $W_\varphi(g)=W^\circ_\varphi(g\,u_{12}(-c))$ is the right translate of $W^\circ_\varphi$ by $u_{12}(-T^{-1/2})$, and $W^\circ_\varphi(a(y))=T^{3/4}V_0(y/T^{3/2})$, since $a(y)u_{12}(c)=u_{12}(cy)a(y)$ and $\psi_\infty(cy)=e(y/\sqrt T)$: the vector $\varphi^\circ$ does not oscillate along the torus. Along the torus, which is all that enters the local zeta integral and the periods, $W_\varphi$ and $W^\circ_\varphi$ agree with the Whittaker functions of the hybrid vector and of the non-oscillating vector of \S\ref{sec:choicehyb} and \S\ref{sec:choiceQ} for $F=\Q$, $M=1$ and $q=1$. The vectors themselves differ: by \eqref{eq:testvectorT} it is $W_\varphi$ whose restriction to $\GL_2(\R)$ is right invariant under $\SO_2(\R)$, whereas there it is $W^\circ_\infty$. This is the archimedean counterpart of the $q$-adic translations $u_{12}([-u/q]_q)$ of \S\ref{sec:qaspone}.

(b) The choice is exactly analogous to the $\GL_2(\R)$ case of \cite[Lemma 5.1.4]{MV10}, where $W(a(y))=e(-y)W_0(y/T)$ with a fixed bump $W_0$; the motivation is the stationary phase analysis of Lemma~\ref{lem:localT}: by the interaction between the additive character $e(-y/\sqrt T)$ and the multiplicative character $y^{iT}$, $|Z(W_\varphi,\frac12+iT)|\asymp T^{-1/2}$.

(c) In \cite[\S3.1]{Sch22} the function $V_0$ is supported in $[\frac1{8\pi},\frac{1+C_1}{2\pi}]$; this change is immaterial.
\end{remark}

\subsection{The local zeta integral and its truncation}

\begin{lemma}[(The local zeta integral and its truncation) {\cite[Lemma 14]{Sch22}}]\label{lem:localT}
Let $W_\varphi$ be the Whittaker function \eqref{eq:testvectorT}. Then the following hold.
\begin{enumerate}
\item[(i)] For $s\in\C$ with $|\mathrm{Re}(s)|\le\frac12$,
\[
Z(W_\varphi,\tfrac12+iT+s)=T^{3s/2}\,T^{3iT/2}\int_{\Rp}V_0(z)\,e(-Tz)\,z^{iT+s-1/2}\dx z.
\]
Moreover, for every $A\ge0$,
\[
Z(W_\varphi,\tfrac12+iT+s)\ll\begin{cases}T^{3\mathrm{Re}(s)/2-1/2}&\text{if }-\frac34T\le\mathrm{Im}(s)\le2T,\\ T^{3\mathrm{Re}(s)/2}(T+|s|)^{-A}&\text{otherwise}.\end{cases}
\]
\item[(ii)] $Z(W_\varphi,\frac12+iT)=C_T\,T^{-1/2}+O(T^{-3/2})$.
\item[(iii)] For every smooth function $\mathsf F$ on $\Rp$, with
\[
\|\mathsf F\|_T:=\sum_{i\le4}\ \sup_{T^{3/2}/(4\pi)\le y\le T^{3/2}/\pi}\big|(y\partial_y)^i\mathsf F(y)\big|,
\]
we have
\[
\int_{\Rp}W_\varphi\big(a(y)\big)\mathsf F(y)\,y^{iT-1/2}\dx y=C_T\,T^{-1/2}\,\mathsf F\Big(\frac{T^{3/2}}{2\pi}\Big)+O\big(T^{-3/2}\|\mathsf F\|_T\big).
\]
In particular, for a smooth $f$ with $y^jf^{(j)}(y)\ll_j1$, a fixed $u\in C_c^\infty(\Rp)$, $n\ge1$ and $Y>0$,
\[
\int_{\Rp}W_\varphi\big(a(y)\big)f\Big(\frac yn\Big)u\Big(\frac y{nY}\Big)y^{iT-1/2}\dx y=C_T\,T^{-1/2}f\Big(\frac{T^{3/2}}{2\pi n}\Big)u\Big(\frac{T^{3/2}}{2\pi nY}\Big)+O\big(T^{-3/2}\big),
\]
uniformly in $n\ge1$ and $Y>0$.
\end{enumerate}
\end{lemma}

\begin{proof}
(i) The formula follows from \eqref{eq:testvectorT} by the substitution $y=T^{3/2}z$. Let $t:=\mathrm{Im}(s)$. The phase of the integrand is $\phi(z)=-2\pi Tz+(T+t)\log z$, with $\phi'(z)=-2\pi T+(T+t)/z$ and $\phi''(z)=-(T+t)/z^2$, and the amplitude $V_0(z)z^{\mathrm{Re}(s)-3/2}$ is smooth with support in $[\frac1{4\pi},\frac1\pi]$. If $-\frac34T\le t\le2T$, then $|\phi''(z)|\ge\pi^2T/4$ on the support, and the second derivative test, Lemma~\ref{lem:vdC}, gives the bound $T^{-1/2}$. If $t>2T$, then $\phi'(z)\ge\pi(T+t)-2\pi T\ge\frac\pi2t$; if $-T\le t<-\frac34T$, then $\phi'(z)\le-2\pi T+4\pi\cdot\frac T4=-\pi T$; and if $t<-T$, then $|\phi'(z)|\ge2\pi T+\pi|T+t|$. In all three cases $|\phi'(z)|\gg T+|t|$ on the support, and repeated integration by parts (Lemma~\ref{lem:ibp}) gives the bound $(T+|s|)^{-A}$.

(iii) With $y=T^{3/2}z$, the left-hand side is $T^{3iT/2}J_T[\mathsf f](T^{3/2})$ with $\mathsf f=\mathsf F$ in the notation of Proposition~\ref{prop:SP} for $F=\Q$, where $d=r_1=1$, $z_\infty=\frac1{2\pi}$ and $c_T=2\pi e^{-\pi i/4}(2\pi e)^{-iT}V_0(\frac1{2\pi})$, so that $T^{3iT/2}c_T=C_T$, since $e^{-iT}=e(-T/(2\pi))$. Proposition~\ref{prop:SP} with $A=2$ gives the main term $C_TT^{-1/2}(\cT_2\mathsf F)(T^{3/2}/(2\pi))$, and $\cT_2\mathsf F=\mathsf F+T^{-1}\cD_1\mathsf F$, where $\cD_1$ is a differential operator of order at most $2$ in $y\partial_y$; this gives (iii). For the special case, the derivatives $(y\partial_y)^i$ of $y\mapsto f(y/n)u(y/(nY))$ are bounded uniformly in $n$ and $Y$, since $y\partial_y$ commutes with dilations. (ii) is (iii) with $\mathsf F=1$.
\end{proof}

Explicitly, the leading term is the stationary phase evaluation at the critical point $z_0=\frac1{2\pi}$ of $\log z-2\pi z$: there $\phi''(z_0)=-4\pi^2T$ and $\phi(z_0)=-T\log(2\pi)-T$, and
\[
T^{3iT/2}\,V_0(z_0)\,z_0^{-3/2}\,e^{i\phi(z_0)}\sqrt{\frac{2\pi}{4\pi^2T}}\,e^{-\pi i/4}=(2\pi)^{1-iT}e^{-\pi i/4}\,T^{3iT/2}\,e\Big(-\frac T{2\pi}\Big)V_0\Big(\frac1{2\pi}\Big)T^{-1/2},
\]
which is $C_T\,T^{-1/2}$.

Let $h\in C_c^\infty(\R)$ be the even cut-off function fixed in \S\ref{sec:truncation}, with values in $[0,1]$, identically $1$ on $[-1,1]$ and vanishing outside $(-2,2)$.

\begin{theorem}[(The geometric approximate functional equation for $\GL_3(\R)$) {\cite[Theorem 13]{Sch22}}]\label{thm:gafeT}
Fix $\kappa\ge0$. Then
\[
Z(\varphi,\tfrac12+iT)=\int_{\Rp}\varphi_1\big(a(y)\big)\Big(h\Big(\frac y{T^\kappa}\Big)-h\Big(\frac y{T^{-\kappa}}\Big)\Big)y^{iT-1/2}\dx y+O\big(T^{1/4-\kappa/2+\eps}\big).
\]
\end{theorem}

\begin{proof}
The proof is essentially identical to that of \cite[Lemma 5.1.4, pp.~254--256]{MV10}, and it is Theorem~\ref{thm:gafehyb} for $q=1$; we record it for completeness. We write $\int_{\Rp}\varphi_1(a(y))y^{iT-1/2}\dx y$ as the integral in the claim plus
\[
I_+:=\int_{\Rp}\varphi_1\big(a(y)\big)y^{iT-1/2}\Big(1-h\Big(\frac y{T^\kappa}\Big)\Big)\dx y,\qquad I_-:=\int_{\Rp}\varphi_1\big(a(y)\big)y^{iT-1/2}h\Big(\frac y{T^{-\kappa}}\Big)\dx y.
\]
Let $\mathsf H(w):=\int_0^\infty h(y)y^w\dx y$ for $\mathrm{Re}(w)>0$ and $\mathsf H_-(w):=\int_0^\infty(1-h(y))y^w\dx y$ for $\mathrm{Re}(w)<0$; both are holomorphic in their half planes and decay rapidly in vertical strips there, by repeated integration by parts. By Mellin inversion, for $c>0$,
\[
h\Big(\frac y{T^{-\kappa}}\Big)=\frac1{2\pi i}\int_{(c)}\mathsf H(w)\,T^{-\kappa w}y^{-w}\,dw,\qquad1-h\Big(\frac y{T^\kappa}\Big)=\frac1{2\pi i}\int_{(-c)}\mathsf H_-(w)\,T^{\kappa w}y^{-w}\,dw.
\]
Inserting these into $I_\mp$, interchanging the integrations and using Theorem~\ref{thm:unfoldT}, we obtain
\[
I_-=\frac1{2\pi i}\int_{(c)}\mathsf H(w)\,T^{-\kappa w}\,L(\tfrac12+iT-w,\pi)\,Z(W_\varphi,\tfrac12+iT-w)\,dw,
\]
and the same expression with $\mathsf H_-(w)T^{\kappa w}$ and the line $(-c)$ for $I_+$. Since $Z(\varphi,s)$ is entire, we may move the lines to $\mathrm{Re}(w)=\frac12$ and $\mathrm{Re}(w)=-\frac12$, respectively, where $|T^{\mp\kappa w}|=T^{-\kappa/2}$. On $\mathrm{Re}(w)=\frac12$ the convexity bound $L(it,\pi)\ll(1+|t|)^{3/2+\eps}$ \cite[Chapter 5]{IK04} and Lemma~\ref{lem:localT}~(i) with $\mathrm{Re}(s)=-\frac12$ give $L(\frac12+iT-w,\pi)Z(W_\varphi,\frac12+iT-w)\ll T^{3/2+\eps}T^{-5/4}=T^{1/4+\eps}$ in the range $-\frac34T\le-\mathrm{Im}(w)\le2T$, and rapid decay outside it; on $\mathrm{Re}(w)=-\frac12$ we have $L(1+it,\pi)\ll(1+|t|)^\eps$ and $Z(W_\varphi,\frac12+iT-w)\ll T^{3/4-1/2}$ in the same range. Hence $I_\pm\ll T^{1/4-\kappa/2+\eps}$. Since $Z(\varphi,\frac12+iT)=\int_{\Rp}\varphi_1(a(y))y^{iT-1/2}\dx y$, the claim follows.
\end{proof}

\begin{lemma}[(Integral to sum transformation) {\cite[Lemma 15]{Sch22}}]\label{lem:int2sumT}
Let $f$ be smooth on $\Rp$ with $y^jf^{(j)}(y)\ll_j1$, let $g\in C_c^\infty([1,2])$ be fixed, and let $T^{-\eps}/2\le Y\le2T^\kappa$. Put
\[
S_f(Y):=\int_{\Rp}\varphi_1\big(a(y)\big)f(y)\,g\Big(\frac yY\Big)y^{iT-1/2}\dx y.
\]
Then
\[
S_f(Y)=C_T\,T^{-1/2}\sum_{n\ge1}\frac{a(1,n)}{n^{1/2+iT}}\,f\Big(\frac{T^{3/2}}{2\pi n}\Big)g\Big(\frac{T^{3/2}}{2\pi nY}\Big)+O\big(T^{-3/4+3\eps}\big).
\]
\end{lemma}

\begin{proof}
By \eqref{eq:FWT} and the vanishing of $W_\varphi(a(y))$ for $y<0$, and after the substitution $y\mapsto y/n$,
\[
S_f(Y)=\sum_{n\ge1}\frac{a(1,n)}{n^{1/2+iT}}\int_{\Rp}W_\varphi\big(a(y)\big)f\Big(\frac yn\Big)g\Big(\frac y{nY}\Big)y^{iT-1/2}\dx y.
\]
The integral vanishes unless $n\asymp T^{3/2}/Y$. Lemma~\ref{lem:localT}~(iii) and the Rankin--Selberg bound $\sum_{n\le X}|a(1,n)|\ll X^{1+\eps}$ (Lemma~\ref{lem:RS}) give the claim, with the error $T^{-3/2}(T^{3/2}/Y)^{1/2+\eps}\ll T^{-3/4+3\eps}$.
\end{proof}

\begin{theorem}[(An approximate functional equation for $Z(\varphi,\frac12+iT)$) {\cite[Theorem 16]{Sch22}}]\label{thm:AFET}
Let $0<\eps<\kappa$, put
\begin{gather*}
h_0(y):=h\Big(\frac y{T^{-\eps}}\Big)-h\Big(\frac y{T^{-\kappa}}\Big),\qquad h_1(y):=h\Big(\frac y{T^\kappa}\Big)-h\Big(\frac y{T^{-\eps}}\Big),\\
\widetilde h_0(w):=\int_{\Rp}h_0(y)\,y^w\dx y,
\end{gather*}
and let
\[
G_T(x):=\frac1{2\pi i}\int_{(c)}\widetilde h_0(-s)\,\gamma_\infty(\tfrac12+iT+s)\Big(\frac{T^3}{4\pi^2x}\Big)^s\,ds\qquad(x>0,\ c\le0),
\]
where $\gamma_\infty(s)=L(1-s,\tpi_\infty)/L(s,\pi_\infty)$. Let $A\ge10$, let $\cT_A$ and $\cT_A^-$ be the operators of Proposition~\ref{prop:SP} and Theorem~\ref{thm:AFEhyb} for $F=\Q$, and put $\Phi:=\overline{\cT_A^-G_T}$ and $\Psi:=\sum_{k<A}(\mathrm{id}-\cT_A)^k\Phi$. Then $G_T$ does not depend on $c\le0$, $(x\partial_x)^jG_T(x)\ll_{j,B}(64\pi^2xT^{-\eps})^B\log T$ for all $x>0$ and $j,B\ge0$, and
\[
\Big|\int_{\Rp}\varphi_1\big(a(y)\big)\,h_0(y)\,y^{iT-1/2}\dx y\Big|\le\Big|\int_{\Rp}\varphi_1\big(a(y)\big)\,\Psi(y)\,y^{iT-1/2}\dx y\Big|+O\big(T^{-8}\big).
\]
Consequently, with $S_f(Y)$ as in Lemma~\ref{lem:int2sumT},
\[
Z(\varphi,\tfrac12+iT)\ll\log T\sum_{f\in\{h_1,\Psi\}}\ \sup_{T^{-\eps}/2\le Y\le2T^\kappa}|S_f(Y)|+O\big(T^{1/4-\kappa/2+\eps}\big).
\]
\end{theorem}

\begin{proof}
This is Lemma~\ref{lem:dualweighthyb} and Theorem~\ref{thm:AFEhyb} for $F=\Q$, $q=1$, $\cC=1$ and $\cQ=T$, as in Proposition~\ref{prop:q1}~(c) for $M=1$: here $T^{3d}/(\cC(2\pi)^{2d}x)=T^3/(4\pi^2x)$ and $C_{F,\pi}=2^{3d+1}(2\pi)^{2d}\cC=64\pi^2$, the torus period is the point value $\varphi_1(a(y))$ by \eqref{eq:pointvalue}, and the error term of the reflection step is $T^{3/2-A}\le T^{-8}$.
\end{proof}

In \cite[Theorem 16]{Sch22} the dual functions are $h_2=\mathrm{Re}(G_T)$ and $h_3=\mathrm{Im}(G_T)$, with the dual weight $G_T$ of Theorem~\ref{thm:AFET}, in which $\widetilde h_0(-s)$ is written $\mathsf F(-s)$ and $\gamma_\infty(\frac12+iT+s)$ is written $\gamma(\pi,\frac12+s+iT)$; the factor $(T^3/(4\pi^2x))^s$ comes from the stationary point $y=T^{3/2}/(2\pi n)$ of Lemma~\ref{lem:int2sumT}. Since the error term $O(T^{-3/4+3\eps})$ of Lemma~\ref{lem:int2sumT} is admissible for $q=1$, the leading term of the stationary phase expansion suffices there; in the hybrid aspect $T$ may be as small as $q^\delta$, and the full expansion of Proposition~\ref{prop:SP} is used in Theorem~\ref{thm:AFEhyb}. Taking the supremum over the full range $T^{-\kappa}\le Y\le T^\kappa$, without the reflection step, also gives a subconvex bound, with the saving $\frac1{60}$ \cite[Remark 17]{Sch22}; compare Remark~\ref{rem:reflect}.

\subsection{The analysis of the periods and the key identity}

Let $f\in\{h_1,\Psi\}$, $T^{-\eps}/2\le Y\le2T^\kappa$ and $N:=T^{3/2}/Y$. By \eqref{eq:FWT} and \eqref{eq:testvectorT}, after the change of variables $y\mapsto Yy$,
\[
S_f(Y)=\frac{T^{3/4}}{Y^{1/2-iT}}\sum_{n\ge1}\frac{a(1,n)}n\int_0^\infty e\Big(-\frac{nYy}{\sqrt T}\Big)y^{iT}\,V_0\Big(\frac{nYy}{T^{3/2}}\Big)g(y)\,\frac{f(Yy)}{\sqrt y}\dx y.
\]
Since $T^{3/4}Y^{-1/2}=N^{1/2}$ and $Y/\sqrt T=T/N$, the further change of variables $y=1/x$ gives
\begin{equation}\label{eq:SNT}
S_f(Y)=N^{1/2}\,Y^{iT}\sum_{n\ge1}\frac{a(1,n)}n\,\cM_n,\qquad\cM_n:=\int_{\Rp}x^{-iT}e\Big(-\frac{nT}{Nx}\Big)V_n(x)\,dx,
\end{equation}
with $V_n(x):=V_0(n/(Nx))\,g(1/x)\,f(Y/x)\,x^{-1/2}$.
This is Lemma~\ref{lem:xformQ} for $q=1$ and $M=1$, with $\psi_n(x)=x^{-iT}e(-nT/(Nx))V_n(x)$. We have therefore to study the main integral $\cM_n$, which is exactly the integral appearing in the proof of Lin's key identity \cite[pp.~1908--1909]{Lin21}. This key observation tells us that Lin's key identity can be understood as replacing $\cM_n$ by the corresponding Riemann sum plus its oscillations around the exact value of the integral; it explains why there are two terms, $\sF$ and $\sO$, in the method. In \cite[(8)]{Sch22} the weight $V_n$ is replaced, by stationary phase, by $w_0(n/N)V(x)$ with $V(x)=V_0(1/x)f(Y/x)x^{-1/2}$ up to $O(T^{-3/2})$; this step is not needed here, since the estimates of \S\ref{sec:linQ} are proved for the weights $V_n$ directly.

\begin{lemma}[(Another form of Lin's key identity) {\cite[Lemma 18]{Sch22}}, {\cite{Lin21}}]\label{lem:Schkeyid}
For every $n\ge1$ and every $p\in\N$,
\[
\cM_n=\Big(\frac T{Np}\Big)^{1-iT}\sum_{r=1}^\infty r^{-iT}e\Big(-\frac{np}r\Big)V_n\Big(\frac{rT}{Np}\Big)-\sum_{r\ne0}J_{iT}\Big(n,\frac{rNp}T\Big),
\]
where $J_{iT}(n,\xi):=\int_{\Rp}x^{-iT}e(-nT/(Nx))V_n(x)\,e(-\xi x)\,dx$.
\end{lemma}

\begin{proof}
The function $z\mapsto z^{-iT}e(-np/z)V_n(zT/(Np))$ is smooth with compact support in $\Rp$. By the Poisson summation formula,
\[
\sum_{r=1}^\infty r^{-iT}e\Big(-\frac{np}r\Big)V_n\Big(\frac{rT}{Np}\Big)=\sum_{r\in\Z}\int_{\Rp}z^{-iT}e\Big(-\frac{np}z\Big)V_n\Big(\frac{zT}{Np}\Big)e(-rz)\,dz.
\]
The change of variables $z=(Np/T)x$, under which $np/z=nT/(Nx)$, turns the right-hand side into $(Np/T)^{1-iT}\sum_{r\in\Z}J_{iT}(n,rNp/T)$, and $J_{iT}(n,0)=\cM_n$. Solving for $\cM_n$ gives the claim.
\end{proof}

The mesh $T/(Np)$ is forced: the sample at $x=rT/(Np)$ has the archimedean phase $e(-nT/(Nx))=e(-np/r)$, an additive character of modulus $r$, for all $n$, if and only if the mesh is $T/(Np)$ with $p\in\N$ (Remark~\ref{rem:meshone}). This shows that it is not just the phase $n^{-iT}$ for which the key identity is a substitute, as in \cite{Lin21}, but the whole integral $\cM_n$. Lemma~\ref{lem:Schkeyid} is the case $q=1$, $M=1$, $k=p$, $l=1$ of Corollaries~\ref{cor:keyidM} and~\ref{cor:forcedQ}: for $\Lambda=pN/T$ the sample at $\beta$ carries the phase $\bpsi_\infty(Tn\Lambda/(N\beta))=e(-np/\beta)$.

For the amplification we use, as in \S\ref{sec:ampQ}, primes $k\in[K,2K]$ and $l\in[L,2L]$ with $[K,2K]\cap[L,2L]=\emptyset$, the weights $c_{k,l}=C_0k/l$ with $\sum c_{k,l}=1$, and the meshes $\Lambda_{k,l}^{-1}=lT/(kN)$.

\begin{lemma}[(The amplified key identity) {\cite[(12)]{Lin21}}, {\cite[Lemma 19]{Sch22}}]\label{lem:ampT}
For every $n\ge1$,
\[
\cM_n=\sum_{k,l}c_{k,l}\left[\Big(\frac{lT}{kN}\Big)^{1-iT}\sum_{r=1}^\infty r^{-iT}e\Big(-\frac{kn}{lr}\Big)V_n\Big(\frac{rlT}{kN}\Big)-\sum_{h\ne0}J_{iT}\Big(n,\frac{hkN}{lT}\Big)\right].
\]
\end{lemma}

\begin{proof}
For every $\Lambda>0$ the Poisson summation formula gives
\[
\cM_n=\frac1\Lambda\sum_{r\ge1}\psi_n\Big(\frac r\Lambda\Big)-\sum_{h\ne0}\widehat{\psi_n}(h\Lambda),
\]
with $\psi_n$ as in \eqref{eq:SNT}. For $\Lambda=\Lambda_{k,l}=kN/(lT)$ the phase of $\psi_n(r/\Lambda)$ is $e(-nT\Lambda/(Nr))=e(-kn/(lr))$. Averaging with the weights $c_{k,l}$, $\sum c_{k,l}=1$, gives the claim.
\end{proof}

The phase $e(-kn/(lr))$ is an additive character of modulus $lr$, and the amplifier acts at the real place by rescaling the meshes; in \cite[Lemma 19]{Sch22} the identity of Lemma~\ref{lem:Schkeyid} is averaged over the primes $p\sim P$, with the normalization of \cite{Lin21}, and the form with the moduli $lr$ is that of \cite[(12)]{Lin21}. Inserting Lemma~\ref{lem:ampT} into \eqref{eq:SNT} gives the exact decomposition $S_f(Y)=\sF-\sO$ of Proposition~\ref{prop:q1}~(b) for $M=1$:
\[
\sF=\sum_{k,l}c_{k,l}\sum_{\beta\ge1}\frac1\beta\,\rho_Y(t_\beta)\,t_\beta^{iT}\,\varphi^\circ_1\Big(u_{12}\Big(-\frac k{l\beta}\Big)a(t_\beta)\Big),\qquad t_\beta=\frac{T^{1/2}k}{l\beta},
\]
a sum of values of the non-oscillating form $\varphi^\circ_1$ at the rational horocycle points $-k/(l\beta)$, at heights tied to their denominators, and $\sO=N^{1/2}Y^{iT}\sum_{k,l}c_{k,l}\sum_{h\ne0}\sum_n\frac{a(1,n)}n\widehat{\psi_n}(h\Lambda_{k,l})$.

\subsection{The final bound for \texorpdfstring{$L(\frac12+iT,\pi)$}{L(1/2+iT,pi)}}

\begin{proof}[Proof of Theorem~\ref{thm:taspect}]
We set $\kappa:=\frac1{18}-2\eps$ and, as in \cite{Lin21},
\[
K:=T^{5/18},\qquad L:=T^{1/9}.
\]
By Theorem~\ref{thm:linQ} for $q=1$ and $M=1$, with $\cQ=T$ and $T^{3/2-\kappa}/2\le N\le2T^{3/2+\eps}$,
\[
|S_f(Y)|\le|\sF|+|\sO|\ll T^{O(\eps)}\Big(\frac K{L^{1/2}}+T^{1/8}(KL)^{1/4}+\frac{T^{1/2}}K+\frac{T^{1/4+\kappa/2}L}K\Big),
\]
uniformly in $f\in\{h_1,\Psi\}$ and $Y$. With the above choices the first three terms are $T^{2/9}$ and the last one is $T^{1/9}$. By Theorem~\ref{thm:AFET},
\[
Z(\varphi,\tfrac12+iT)\ll T^{O(\eps)}\sup_{T^{3/2-\kappa}/2\le N\le2T^{3/2+\eps}}|S_f(Y)|+T^{1/4-\kappa/2+\eps}\ll T^{2/9+O(\eps)}=T^{1/4-1/36+O(\eps)}.
\]
The evaluation of $Z(W_\varphi,\frac12+iT)$ is Lemma~\ref{lem:localT}~(ii), and by Theorem~\ref{thm:unfoldT}
\[
L(\tfrac12+iT,\pi)=\frac{Z(\varphi,\frac12+iT)}{Z(W_\varphi,\frac12+iT)}\ll T^{1/2}\,|Z(\varphi,\tfrac12+iT)|\ll T^{3/4-1/36+\eps}.\qedhere
\]
\end{proof}

\begin{remark}[(The archimedean prototype)]\label{rem:prototype}
Every construction of this paper is obtained from the one of this section by moving the oscillation to other places. In the $q$-aspect (\S\S\ref{sec:qaspF}, \ref{sec:qaspQ}, \ref{sec:qaspone}) the archimedean translation $u_{12}(-T^{-1/2})$ is replaced by the $q$-adic translations $u_{12}([-u/\alpha]_\fq)$, averaged against $\omega_\fq(u)$; the stationary phase evaluation of Lemma~\ref{lem:localT} becomes the Gauss sum of Lemma~\ref{lem:gauss}; the inversion $y\mapsto1/x$ becomes $u\mapsto\bar u$; and the forced meshes $T/(Np)$ become the free box $\Lambda$, because the leftover archimedean phase does not oscillate. In the hybrid aspect (\S\S\ref{sec:hybrid}, \ref{sec:hybridQ}, \ref{sec:hybridone}) both translations are present, and the product formula forces the box. Over a number field the lattice $\Z\subset\R$ of Lemma~\ref{lem:Schkeyid} becomes $\OF\subset F_\infty\times\cO_\fq$, the dual lattice becomes $\fq^{-1}\fd^{-1}\fr^{-1}$ with the M\"obius factors at the level, the reciprocity law is the product formula for $F\subset\A_F$, and the amplifier acts by global elements at all places. For general archimedean twists (\S\ref{sec:general}) the archimedean vector carries the twist itself, $(|y|_v/H_v)^{-iT_v}(y/|y|)^{-m_v}$, and the archimedean conductor reappears after the Voronoi summation formula as the size of the dual boxes. In each case the key identity is the Poisson summation formula applied to the Riemann sums of the local zeta integrals of the Fourier terms of the test vector, as for $\GL_2$ in \cite{MV10}.
\end{remark}

\section{Overview of the Whittaker functions and the geometric approximate functional equations}\label{sec:overview}

Table~\ref{tab:overview} lists every local Whittaker function and every geometric approximate functional equation of the paper, with the statements in which they are proved. Part A contains the finite places, where the vectors are the same in all sections; Part B contains, for each setting, the archimedean Whittaker function, its local zeta integral, the truncation of the global zeta integral, the dual weight and the reflection.

Throughout, $h\in C_c^\infty(\R)$ is the fixed even function with $h=1$ on $[-1,1]$ and $h=0$ outside $(-2,2)$, and, for $0<\eps<\kappa$,
\[
h_0(y)=h\Big(\frac y{\cQ^{-\eps}}\Big)-h\Big(\frac y{\cQ^{-\kappa}}\Big),\qquad h_1(y)=h\Big(\frac y{\cQ^{\kappa}}\Big)-h\Big(\frac y{\cQ^{-\eps}}\Big),\qquad\widetilde h_0(w)=\int_{\Rp}h_0(y)\,y^w\dx y,
\]
with the analytic parameter $\cQ$ of the respective setting; $h_2+ih_3$ is the dual weight, $J_m$ and $I_m$ denote the truncated periods of $h_m$, and $\gamma_\infty(s)=L_\infty(1-s,\tpi_\infty\otimes\bom_\infty)/L_\infty(s,\pi_\infty\otimes\omega_\infty)$ is the archimedean gamma factor of Theorem~\ref{thm:FE}, for the character $\omega$ of the respective setting; in the rows where it is evaluated at $\frac12+iT+s$, $\omega$ is the character $\chi$ of finite order. In the hybrid settings $\cT_A$ and $\cT_A^-$ are the stationary phase operators of Proposition~\ref{prop:SP} and Theorem~\ref{thm:AFEhyb}, and $\Psi=\sum_{k<A}(\mathrm{id}-\cT_A)^k\,\overline{\cT_A^-G}$. The implied constants depend at most on $F$, $\pi$, the fixed functions and the parameters $\eps$, $\kappa$, $\delta$ and $A$. A reflection marked \emph{exact} holds without error term.

\begin{landscape}
\small
\renewcommand{\arraystretch}{1.15}
\begin{longtable}{@{}L{4.1cm}L{7.2cm}L{10.4cm}@{}}
\caption{The local Whittaker functions and the geometric approximate functional equations of the paper.}\label{tab:overview}\\
\toprule
Setting and statements & Whittaker function & Local zeta integral, geometric approximate functional equation, dual weight and reflection\\
\midrule
\endfirsthead
\multicolumn{3}{@{}l}{\itshape Table~\ref{tab:overview}, continued}\\
\toprule
Setting and statements & Whittaker function & Local zeta integral, geometric approximate functional equation, dual weight and reflection\\
\midrule
\endhead
\midrule
\multicolumn{3}{@{}r}{\itshape continued on the next page}\\
\endfoot
\bottomrule
\endlastfoot
\multicolumn{3}{@{}l}{\textbf{A. The finite places}}\\
\addlinespace
$v\nmid C(\pi)\fq\fd$, spherical vector; Thm.~\ref{thm:shintani}, Def.~\ref{def:newform}
& $W_v^\circ(t_\lambda)=\mathsf q^{-(\lambda_1-\lambda_3)}s_\lambda(\alpha)$ for $t_\lambda=\diag(\varpi^{\lambda_1},\varpi^{\lambda_2},\varpi^{\lambda_3})$ with $\lambda_1\ge\lambda_2\ge\lambda_3$, and $0$ otherwise;\newline $W_v(a_1(\varpi^m))=\mathsf q^{-m}a(1,\fp_v^m)$, $a(1,\fp_v^m)=h_m(\alpha_v)$
& $Z_v(W_v,\eta,s)=L(s,\pi_v\otimes\eta)$ for unramified $\eta$ (Lem.~\ref{lem:localfinite}~(i))\\
\addlinespace
$v\mid C(\pi)$, new-vector; Thm.~\ref{thm:newform}
& $W_v^\circ(t_\lambda)=\mathsf q^{-\lambda_1}s_{(\lambda_1,\lambda_2)}(\beta_1,\beta_2)$ for $t_\lambda=\diag(\varpi^{\lambda_1},\varpi^{\lambda_2},1)$ with $\lambda_1\ge\lambda_2\ge0$, and $0$ otherwise; right invariant under $K_1(\fp_v^{c(\pi_v)})$
& $Z_v(W_v,\eta,s)=L(s,\pi_v\otimes\eta)$ for unramified $\eta$ (Lem.~\ref{lem:localfinite}~(i))\\
\addlinespace
$v\mid\fd$, places dividing the different; Def.~\ref{def:newform}, Rem.~\ref{rem:different}
& $W_v(g)=W_v^\circ(\mathbf t_vg\mathbf t_v^{-1})$, $\mathbf t_v=\diag(\varpi_v^{2d_v},\varpi_v^{d_v},1)$; then $W_v\in\mathcal W(\pi_v,\psi_v)$ and $W_v(a_1(y))=W_v^\circ(a_1(y))$
& $Z_v(W_v,\eta,s)=L(s,\pi_v\otimes\eta)$; along $\mathbf t_v^{-1}a_1(y)$ these are the values of the vector of \cite[Remark 2.2]{Ber26}\\
\addlinespace
$v=\fq$, twisted vector; Def.~\ref{def:Zq}, Lem.~\ref{lem:gauss}
& $W_\fq^\omega(g)=\int_{\cO_\fq}\omega_\fq(u)\,W_\fq(g\,u_{12}(-u/\alpha))\,du$;\newline $W_\fq^\omega(a_1(y))=\frac{\tau(\omega_\fq)}Q\,\bom_\fq(y)\,\mathbf 1_{\cO_\fq^\times}(y)$
& $Z_\fq(W_\fq^\omega,\omega_\fq,s)=Z_\fq(\omega)=\tau(\omega_\fq)/Q$ for all $s$, and $|Z_\fq(\omega)|=Q^{-1/2}$ (Lem.~\ref{lem:localfinite}~(ii))\\
\addlinespace
$F=\Q$, $q\mid M$; Prop.~\ref{prop:qM}
& the new-vector $W_q$ of $\pi_q$, averaged as in Def.~\ref{def:Zq}
& $Z_q(W_q^\chi,\chi_q,s)=Z_q(\chi)$ for all $s$ (Lem.~\ref{lem:localfinite}~(iii));\newline $\varphi_1^\chi(a_1(t))=Z_q(\chi)\sum_{n\ge1}\chi(n)\frac{a(1,n)}n\,W_\infty(a_1(nt))$,\newline $Z(\varphi,\chi,s)=Z_q(\chi)\,L^{(q)}(s,\pi\otimes\chi)\,Z_\infty(W_\infty,\chi_\infty,s)$\\
\addlinespace
Fourier--Whittaker coefficients; Def.~\ref{def:newform}, \eqref{eq:Wfin}
& $W_\fin(a_1(y))=a(1,\fn)/\Nm\fn$ if the ideal $\fn$ of $y$ is integral, and $0$ otherwise;\newline $a(1,\fn)=\Nm\fn\prod_{v<\infty}W_v(a_1(\varpi_v^{v(\fn)}))$, $a(\fn,1)=\overline{a(1,\fn)}$
& $L(s,\pi)=\sum_\fn a(1,\fn)\Nm\fn^{-s}$ and $L(s,\tpi)=\sum_\fn a(\fn,1)\Nm\fn^{-s}$\\
\midrule
\multicolumn{3}{@{}l}{\textbf{B. The archimedean places and the geometric approximate functional equations}}\\
\addlinespace
$F$, Hecke character $\omega$ of conductor $\fq$; \S\S\ref{sec:gafe}, \ref{sec:general}; Def.~\ref{def:twistedvector}, Lem.~\ref{lem:local}, Thms.~\ref{thm:gafe} and~\ref{thm:reflect}
& Twisted vector, $\cQ=Q\cX(\omega)$, $H=\cQ^{3/2}$, $H_v=H^{n_v/d}$:\newline $W_v^\omega(a_1(y))=H_v^{1/2}V_0\big(\frac{|y|_v}{H_v}\big)\big(\frac{|y|_v}{H_v}\big)^{-iT_v}\eta_v^{-1}(y)$
& \textit{Local:} $Z_\fq(\omega)Z_\infty(W_\infty,\omega_\infty,\frac12+s)=c_\infty\hw\,\frac{\tau(\omega_\fq)}Q\,H^s\,\Ut_\infty(s)$\\*
& \multicolumn{2}{L{17.5cm}@{}}{\textit{Truncation:} $Z(\varphi,\omega,\frac12)=\int_{\Rp}\Psi_\omega(t)\big(h(\frac t{\cQ^\kappa})-h(\frac t{\cQ^{-\kappa}})\big)t^{-1/2}\dx t+O(Q^{-1/2}\cQ^{3/4-\kappa/2+\eps})$\newline
\textit{Dual weight:} $G^\flat(x)=\frac1{2\pi i}\int_{(c)}\widetilde h_0(-s)\,\gamma_\infty(\frac12+s)\,(\cC x/\cX^3)^{-s}ds$, $c\le0$\newline
\textit{Reflection (exact):} $\int_{\Rp}\Psi_\omega(t)h_0(t)t^{-1/2}\dx t=\theta\,\overline{\int_{\Rp}\Psi_\omega(t)\overline{G^\flat(t)}t^{-1/2}\dx t}$,\newline
$\theta=\eps(\pi\otimes\omega)\,Z_\fq(\omega)\overline{Z_\fq(\omega)}^{-1}\hw^2$}\\
\addlinespace
$F$, exact approximate functional equation at any height $H>0$; Prop.~\ref{prop:exactAFE}
& Twisted vector at the height $H$; $h_\natural$ smooth, $1$ near $0$ and $0$ near $\infty$
& \textit{Exact approximate functional equation:}\\*
& \multicolumn{2}{L{17.5cm}@{}}{$\Ut_\infty(0)L(\frac12,\pi\otimes\omega)=\sum_\fn\frac{a(1,\fn)\omega(\fn)}{\Nm\fn^{1/2}}\mathsf A(\Nm\fn)+\eps(\pi\otimes\omega)\sum_\fn\frac{a(\fn,1)\bom(\fn)}{\Nm\fn^{1/2}}\mathsf B(\Nm\fn)$,\newline
$\mathsf A(n)=\int_{\Rp}U_\infty(z)\big(1-h_\natural(\frac{Hz}n)\big)\dx z$,\newline
$\mathsf B(n)=\frac1{2\pi i}\int_{(c)}\widetilde h_\natural(-s)\,\gamma_\infty(\frac12+s)\,\Ut_\infty(s)\big(\frac{nH}{\cC Q^3}\big)^sds$, $c<0$}\\
\addlinespace
$F$, hybrid aspect, $\chi$ of finite order, $T\ge Q^\delta$; \S\ref{sec:hybrid}; Thms.~\ref{thm:hybridreduction}, \ref{thm:gafehyb} and~\ref{thm:AFEhyb}, Lem.~\ref{lem:dualweighthyb}
& Hybrid vector, $\cQ=QT^d$, $H=\cQ^{3/2}$, $c=TH^{-1/d}$:\newline $W_v(g)=W_v^\circ(g\,u_{12}(-c))$,\newline $W_\infty(a_1(y))=H^{1/2}\prod_vV_{0,v}\big(\frac{|y_v|_v}{H_v}\big)\bpsi_\infty(cy)$
& \textit{Local:} $Z_\fq(\chi)Z_\infty(W_\infty,\chi_\infty,\frac12+iT)=\frac{\tau(\chi_\fq)}QH^{iT}\big(c_TT^{-d/2}+O(T^{-d/2-1})\big)$\\*
& \multicolumn{2}{L{17.5cm}@{}}{\textit{Truncation:} $Z(\varphi,\chi,\frac12+iT)=\int_{\Rp}\Psi_\chi(t)\big(h(\frac t{\cQ^\kappa})-h(\frac t{\cQ^{-\kappa}})\big)t^{iT-1/2}\dx t+O(\cQ^{1/4-\kappa/2+\eps})$\newline
\textit{Dual weight:} $G(x)=\frac1{2\pi i}\int_{(c)}\widetilde h_0(-s)\,\gamma_\infty(\frac12+iT+s)\big(\frac{T^{3d}}{\mathcal C(2\pi)^{2d}x}\big)^sds$, $c\le0$\newline
\textit{Reflection:} $\big|\int_{\Rp}\Psi_\chi(t)h_0(t)t^{iT-1/2}\dx t\big|\le\big|\int_{\Rp}\Psi_\chi(t)\Psi(t)t^{iT-1/2}\dx t\big|+O(\cQ^{-8})$,\newline
$A\ge10(d+1/\delta)+2$}\\
\addlinespace
$F$, small $T$, $\omega=\chi|\cdot|^{iT}$, $(1+T)^d\le Q$; \S\ref{sec:smallTF}, Lems.~\ref{lem:localTF}, \ref{lem:gafeTF} and~\ref{lem:reflectTF}
& Twisted vector for $\chi|\cdot|^{iT}$, $\cQ=Q(1+T)^d$, $H=\cQ^{3/2}$:\newline $W_v^T(a_1(y))=H_v^{1/2}V_0\big(\frac{|y|_v}{H_v}\big)\big(\frac{|y|_v}{H_v}\big)^{-iT}$
& \textit{Local:} $Z_\infty(W_\infty^T,\chi_\infty,\frac12+iT+s)=c_\infty H^{s+iT}\Ut_\infty(s)$, independent of $T$\\*
& \multicolumn{2}{L{17.5cm}@{}}{\textit{Truncation:} $Z(\varphi^T,\chi,\frac12+iT)=\int_{\Rp}\Psi^T_\chi(t)\big(h(\frac t{\cQ^\kappa})-h(\frac t{\cQ^{-\kappa}})\big)t^{iT-1/2}\dx t+O(Q^{-1/2}\cQ^{3/4-\kappa/2+\eps})$\newline
\textit{Dual weight:} $G^\flat(x)=\frac1{2\pi i}\int_{(c)}\widetilde h_0(-s)\,\gamma_\infty(\frac12+iT+s)\big(\frac{\cC x}{(1+T)^{3d}}\big)^{-s}ds$, $c\le0$\newline
\textit{Reflection (exact):} $\int_{\Rp}\Psi^T_\chi(t)h_0(t)t^{iT-1/2}\dx t=\theta\,\overline{\int_{\Rp}\Psi^T_\chi(t)\overline{G^\flat(t)}t^{iT-1/2}\dx t}$,\newline
$\theta=\eps(\pi\otimes\chi)Z_\fq(\chi)\overline{Z_\fq(\chi)}^{-1}(\cC Q^3)^{-iT}H^{2iT}$}\\
\addlinespace
$F$, $\fq$-aspect, $\chi$ of finite order; \S\ref{sec:qaspF}, Thm.~\ref{thm:gafeqF}
& Symmetric vector, $H=Q^{3/2}$:\newline $W_v(a_1(y))=H_v^{1/2}V_0\big(\frac{|y|_v}{H_v}\big)$, $V_0(z)=z^{1/2}U(z)$, $U(1/z)=U(z)$
& \textit{Local:} $Z(\varphi,\chi,\frac12+s)=c_\infty\frac{\tau(\chi_\fq)}QQ^{3s/2}\Ut_\infty(s)L(\frac12+s,\pi\otimes\chi)$\\*
& \multicolumn{2}{L{17.5cm}@{}}{\textit{Truncation:} $Z(\varphi,\chi,\frac12)=\int_{\Rp}\Psi_\chi(t)\big(h(\frac t{Q^\kappa})-h(\frac t{Q^{-\kappa}})\big)t^{-1/2}\dx t+O(Q^{1/4-\kappa/2+\eps})$\newline
\textit{Dual weight:} $G^\flat(x)=\frac1{2\pi i}\int_{(c)}\widetilde h_0(-s)\,\gamma_\infty(\frac12+s)\,(\cC x)^{-s}ds$, $c\le0$\newline
\textit{Reflection (exact):} $J_0=\eps(\pi\otimes\chi)Z_\fq(\chi)\overline{Z_\fq(\chi)}^{-1}(\overline{J_2}+i\overline{J_3})$, $J_m=\int_{\Rp}\Psi_\chi(t)h_m(t)t^{-1/2}\dx t$}\\
\addlinespace
$\Q$, $\omega=\chi|\cdot|^{iT}$, level $M$, any $T$; \S\ref{sec:Qgeneral}, Lem.~\ref{lem:twistedQ}, Cor.~\ref{cor:exactAFEQ}
& Twisted vector, $X=1+|T|$, $\cQ=qX$, $H=\cQ^{3/2}$:\newline $W^T_\infty(a_1(y))=H^{1/2}V_0\big(\frac yH\big)\big(\frac yH\big)^{-iT}$ for $y>0$, and $0$ for $y<0$
& \textit{Local:} $Z_\infty(W^T_\infty,\chi_\infty,\frac12+iT+s)=H^{s+iT}\Ut(s)$, independent of the sign $a$ of $\chi_\infty$\\*
& \multicolumn{2}{L{17.5cm}@{}}{\textit{Truncation:} $Z(\varphi^T,\chi,\frac12+iT)=\int_{\Rp}\varphi_1^\chi(a_1(t))\big(h(\frac t{\cQ^\kappa})-h(\frac t{\cQ^{-\kappa}})\big)t^{iT-1/2}\dx t+O(q^{-1/2}\cQ^{3/4-\kappa/2+\eps})$\newline
\textit{Dual weight:} $G^\flat(x)=\frac1{2\pi i}\int_{(c)}\widetilde h_0(-s)\,\gamma_\infty(\frac12+iT+s)\big(\frac{X^3}{Mx}\big)^sds$, $c\le0$\newline
\textit{Reflection (exact):} $\int_{\Rp}\varphi_1^\chi(a_1(t))h_0(t)t^{iT-1/2}\dx t=\theta\,\overline{\int_{\Rp}\varphi_1^\chi(a_1(t))\overline{G^\flat(t)}t^{iT-1/2}\dx t}$,\newline
$\theta=\eps(\pi\otimes\chi)Z_q(\chi)\overline{Z_q(\chi)}^{-1}(Mq^3)^{-iT}H^{2iT}$\newline
\textit{Exact form:} $\Ut(0)L(\frac12+iT,\pi\otimes\chi)=\sum_n\frac{a(1,n)\chi(n)}{n^{1/2+iT}}\mathsf A(n)+\eps(\pi\otimes\chi)(Mq^3)^{-iT}\sum_n\frac{a(n,1)\bchi(n)}{n^{1/2-iT}}\mathsf B(n)$}\\
\addlinespace
$\Q$, hybrid aspect, level $M$, $T\ge q^\delta$; \S\ref{sec:hybridQ}, \S\ref{sec:choiceQ}; Thm.~\ref{thm:gafeQ}
& Hybrid vector, $\cQ=qT$, $H=\cQ^{3/2}$, $c=T/H$:\newline $W_\infty(a_1(y))=H^{1/2}V_0\big(\frac yH\big)e(-cy)$ for $y>0$, and $0$ for $y<0$
& \textit{Local:} $Z_q(\chi)Z_\infty(W_\infty,\chi_\infty,\frac12+iT)=\frac{\tau(\bchi)}qH^{iT}\big(c_TT^{-1/2}+O(T^{-3/2})\big)$,\newline
$c_T=2\pi e^{-\pi i/4}(2\pi e)^{-iT}V_0(\frac1{2\pi})$\\*
& \multicolumn{2}{L{17.5cm}@{}}{\textit{Truncation:} $Z(\varphi,\chi,\frac12+iT)=\int_{\Rp}\varphi_1^\chi(a_1(t))\big(h(\frac t{\cQ^\kappa})-h(\frac t{\cQ^{-\kappa}})\big)t^{iT-1/2}\dx t+O(\cQ^{1/4-\kappa/2+\eps})$\newline
\textit{Dual weight:} $G(x)=\frac1{2\pi i}\int_{(c)}\widetilde h_0(-s)\,\gamma_\infty(\frac12+iT+s)\big(\frac{T^3}{4\pi^2Mx}\big)^sds$, $c\le0$\newline
\textit{Reflection:} $\big|\int_{\Rp}\varphi_1^\chi(a_1(t))h_0(t)t^{iT-1/2}\dx t\big|\le\big|\int_{\Rp}\varphi_1^\chi(a_1(t))\Psi(t)t^{iT-1/2}\dx t\big|+O(\cQ^{-8})$,\newline
$A\ge10(1+1/\delta)+2$}\\
\addlinespace
$\Q$, $q=1$, $t$-aspect at level $M$; \S\ref{sec:q1}, Prop.~\ref{prop:q1}
& $H=T^{3/2}$, $c=T^{-1/2}$:\newline $W_\infty(a_1(y))=T^{3/4}V_0\big(\frac y{T^{3/2}}\big)e\big(-\frac y{\sqrt T}\big)$ for $y>0$
& \textit{Local:} $|Z_\infty(W_\infty,\frac12+iT)|=2\pi V_0(\frac1{2\pi})T^{-1/2}(1+O(T^{-1}))$\\*
& \multicolumn{2}{L{17.5cm}@{}}{\textit{Truncation:} $Z(\varphi,\frac12+iT)=\int_{\Rp}\varphi_1(a_1(t))\big(h(\frac t{T^\kappa})-h(\frac t{T^{-\kappa}})\big)t^{iT-1/2}\dx t+O(T^{1/4-\kappa/2+\eps})$\newline
\textit{Dual weight:} $G(x)=\frac1{2\pi i}\int_{(c)}\widetilde h_0(-s)\,\gamma_\infty(\frac12+iT+s)\big(\frac{T^3}{4\pi^2Mx}\big)^sds$, $c\le0$\newline
\textit{Reflection:} $\big|\int_{\Rp}\varphi_1(a_1(t))h_0(t)t^{iT-1/2}\dx t\big|\le\big|\int_{\Rp}\varphi_1(a_1(t))\Psi(t)t^{iT-1/2}\dx t\big|+O(T^{-8})$, $A\ge10$}\\
\addlinespace
$\Q$, $q$-aspect, level $M$; \S\ref{sec:qaspQ}, \S\ref{sec:choiceqQ}; Thm.~\ref{thm:gafeqQ}
& Symmetric vector, $H=q^{3/2}$:\newline $W_\infty(a_1(y))=q^{3/4}V_0\big(\frac y{q^{3/2}}\big)$ for $y>0$, and $0$ for $y<0$
& \textit{Local:} $Z(\varphi,\chi,\frac12+s)=\frac{\tau(\bchi)}q\,q^{3s/2}\,\Ut(s)\,L(\frac12+s,\pi\otimes\chi)$\\*
& \multicolumn{2}{L{17.5cm}@{}}{\textit{Truncation:} $Z(\varphi,\chi,\frac12)=\int_{\Rp}\varphi_1^\chi(a_1(t))\big(h(\frac t{q^\kappa})-h(\frac t{q^{-\kappa}})\big)t^{-1/2}\dx t+O(q^{1/4-\kappa/2+\eps})$\newline
\textit{Dual weight:} $G^\flat(x)=\frac1{2\pi i}\int_{(c)}\widetilde h_0(-s)\,\gamma_\infty(\frac12+s)\,(Mx)^{-s}ds$, $c\le0$\newline
\textit{Reflection (exact):} $J_0=\eps(\pi\otimes\chi)Z_q(\chi)\overline{Z_q(\chi)}^{-1}(\overline{J_2}+i\overline{J_3})$, $J_m=\int_{\Rp}\varphi_1^\chi(a_1(t))h_m(t)t^{-1/2}\dx t$}\\
\addlinespace
$\Q$, level one, hybrid aspect, $T\ge q^\delta$; \S\ref{sec:hybridone}, \eqref{eq:testvectorone}, Thm.~\ref{thm:gafeone}
& $\cQ=qT$:\newline $W_\infty(a_1(y))=\cQ^{3/4}V_0\big(\frac y{\cQ^{3/2}}\big)e\big(-\frac y{q^{3/2}T^{1/2}}\big)$ for $y>0$
& \textit{Local:} $Z_q(\chi)Z_\infty(W_\infty,\chi_\infty,\frac12+iT)=\frac{\tau(\bchi)}q\cQ^{3iT/2}\big(c_TT^{-1/2}+O(T^{-3/2})\big)$\\*
& \multicolumn{2}{L{17.5cm}@{}}{\textit{Truncation:} $Z(\varphi,\chi,\frac12+iT)=\int_{\Rp}\varphi_1^\chi(a_1(t))\big(h(\frac t{\cQ^\kappa})-h(\frac t{\cQ^{-\kappa}})\big)t^{iT-1/2}\dx t+O(\cQ^{1/4-\kappa/2+\eps})$\newline
\textit{Dual weight:} $G(x)=\frac1{2\pi i}\int_{(c)}\widetilde h_0(-s)\,\gamma_\infty(\frac12+iT+s)\big(\frac{T^3}{4\pi^2x}\big)^sds$, $c\le0$\newline
\textit{Reflection:} $I_0=K\sum_{n\ge1}\frac{a(n,1)\bchi(n)}{n^{1/2-iT}}(\cT_A^-G)\big(\frac{\cQ^{3/2}}{2\pi n}\big)+O(\cQ T^{-A})$,\newline
$K=Z_q(\chi)\eps(\pi\otimes\chi)q^{-3iT}\cQ^{3iT/2}c_TT^{-1/2}$, and\newline
$|I_0|\le\big|\int_{\Rp}\varphi_1^\chi(a_1(t))\Psi(t)t^{iT-1/2}\dx t\big|+O(\cQ^{-9})$ for $A\ge11(1+\delta)/\delta$}\\
\addlinespace
$\Q$, level one, $q$-aspect; \S\ref{sec:qaspone}, Thm.~\ref{thm:gafeqone}
& $W_\infty(a_1(y))=q^{3/4}V_0\big(\frac y{q^{3/2}}\big)$ for $y>0$;\newline $\varphi_1^\chi(a_1(t))=\frac1q\sum_u\bchi(u)\varphi_1(u_{12}(\frac uq)a_1(t))$, $u\bmod q$
& \textit{Local:} $Z_q(\chi)=\frac{\tau(\bchi)}q=\frac{\eps(\bchi)}{q^{1/2}}$ and $Z_\infty(W_\infty,\chi_\infty,\frac12+s)=q^{3s/2}\Ut(s)$\\*
& \multicolumn{2}{L{17.5cm}@{}}{\textit{Truncation:} $Z(\varphi,\chi,\frac12)=\int_{\Rp}\varphi_1^\chi(a_1(t))\big(h(\frac t{q^\kappa})-h(\frac t{q^{-\kappa}})\big)t^{-1/2}\dx t+O(q^{1/4-\kappa/2+\eps})$\newline
\textit{Dual weight:} $G^\flat(x)=\frac1{2\pi i}\int_{(c)}\widetilde h_0(-s)\,\gamma_\infty(\frac12+s)\,x^{-s}ds$, $c\le0$\newline
\textit{Reflection (exact):} $I_0=\eps(\pi\otimes\chi)\,\eps(\bchi)^2\,(\overline{I_2}+i\overline{I_3})$, $I_m=\int_{\Rp}\varphi_1^\chi(a_1(t))h_m(t)t^{-1/2}\dx t$}\\
\addlinespace
$\GL_3(\R)$, $t$-aspect, level one; \S\ref{sec:taspect}, \eqref{eq:testvectorT}, Lem.~\ref{lem:localT}, Thms.~\ref{thm:gafeT} and~\ref{thm:AFET}
& Schumacher's vector \cite[\S3.1]{Sch22}:\newline $W_\varphi(a(y))=T^{3/4}V_0\big(\frac y{T^{3/2}}\big)e\big(-\frac y{\sqrt T}\big)$ for $y>0$, and $0$ for $y<0$
& \textit{Local:} $Z(W_\varphi,\frac12+iT)=C_TT^{-1/2}+O(T^{-3/2})$\\*
& \multicolumn{2}{L{17.5cm}@{}}{\textit{Truncation:} $Z(\varphi,\frac12+iT)=\int_{\Rp}\varphi_1(a(y))\big(h(\frac y{T^\kappa})-h(\frac y{T^{-\kappa}})\big)y^{iT-1/2}\dx y+O(T^{1/4-\kappa/2+\eps})$\newline
\textit{Dual weight:} $G_T(x)=\frac1{2\pi i}\int_{(c)}\widetilde h_0(-s)\,\gamma_\infty(\frac12+iT+s)\big(\frac{T^3}{4\pi^2x}\big)^sds$, $c\le0$\newline
\textit{Reflection:} $\big|\int_{\Rp}\varphi_1(a(y))h_0(y)y^{iT-1/2}\dx y\big|\le\big|\int_{\Rp}\varphi_1(a(y))\Psi(y)y^{iT-1/2}\dx y\big|+O(T^{-8})$, $A\ge10$}\\
\end{longtable}
\end{landscape}

\section*{Acknowledgments}

This paper was prepared with substantial use of the large language models Claude Opus and Claude Fable (Anthropic), and the author wishes to record what is due to whom. The problem and the scope of the paper are due to the author, and so is the method, which is that of \cite{Sch22}: there Lin's key identity in the $t$-aspect was shown to be the discretization of an archimedean local zeta integral of a suitably chosen test vector, and here this point of view is carried out at all places of an arbitrary number field. Within this frame Claude Opus worked out the proofs and drafted the text, under the author's direction. The finished manuscript was proofread first by Claude Opus and then by Claude Fable. The author thanks both models for this work. He takes full responsibility for the content of the paper.


\begin{thebibliography}{99}

\bibitem{Agg21}
K.~Aggarwal, \emph{A new subconvex bound for $\GL(3)$ $L$-functions in the $t$-aspect}, Int.\ J.\ Number Theory \textbf{17} (2021), 1111--1138.

\bibitem{Ber26}
F.~Berta, \emph{Subconvexity problem on $\GL_3$ over number fields: the twist aspect}, arXiv:2602.20095 (2026).

\bibitem{Blo12}
V.~Blomer, \emph{Subconvexity for twisted $L$-functions on $\GL(3)$}, Amer.\ J.\ Math.\ \textbf{134} (2012), 1385--1421.

\bibitem{BB11}
V.~Blomer and F.~Brumley, \emph{On the Ramanujan conjecture over number fields}, Ann.\ of Math.\ (2) \textbf{174} (2011), 581--605.

\bibitem{BKY13}
V.~Blomer, R.~Khan and M.~Young, \emph{Distribution of mass of holomorphic cusp forms}, Duke Math.\ J.\ \textbf{162} (2013), 2609--2644.

\bibitem{CS80}
W.~Casselman and J.~Shalika, \emph{The unramified principal series of $p$-adic groups II. The Whittaker function}, Compositio Math.\ \textbf{41} (1980), 207--231.

\bibitem{Cog04}
J.~W.~Cogdell, \emph{Lectures on $L$-functions, converse theorems, and functoriality for $\GL_n$}, in: Lectures on Automorphic $L$-functions, Fields Inst.\ Monogr.\ 20, Amer.\ Math.\ Soc., Providence, RI, 2004, 1--96.

\bibitem{Cor18}
A.~Corbett, \emph{Vorono\"{\i} summation for $\GL_n$: collusion between level and modulus}, Amer.\ J.\ Math.\ \textbf{143} (2021), 1361--1395.

\bibitem{GHLN26}
S.~Ganguly, P.~Humphries, Y.~Lin and R.~Nunes, \emph{Strong hybrid subconvexity for twisted selfdual $\GL_3$ $L$-functions}, Math.\ Ann.\ \textbf{395} (2026), no.~3, Paper No.~61, doi:10.1007/s00208-026-03447-z; arXiv:2408.00596.

\bibitem{GJ72}
R.~Godement and H.~Jacquet, \emph{Zeta Functions of Simple Algebras}, Lecture Notes in Mathematics 260, Springer, Berlin, 1972.

\bibitem{Gol06}
D.~Goldfeld, \emph{Automorphic Forms and $L$-Functions for the Group $\GL(n,\R)$}, Cambridge Studies in Advanced Mathematics 99, Cambridge University Press, Cambridge, 2006.

\bibitem{HN18}
R.~Holowinsky and P.~D.~Nelson, \emph{Subconvex bounds on $\GL_3$ via degeneration to frequency zero}, Math.\ Ann.\ \textbf{372} (2018), 299--319.

\bibitem{Hor90}
L.~H{\"o}rmander, \emph{The Analysis of Linear Partial Differential Operators I. Distribution Theory and Fourier Analysis}, 2nd ed., Grundlehren der mathematischen Wissenschaften 256, Springer, Berlin, 1990.

\bibitem{IT13}
A.~Ichino and N.~Templier, \emph{On the Vorono\u{\i} formula for $\GL(n)$}, Amer.\ J.\ Math.\ \textbf{135} (2013), 65--101.

\bibitem{IK04}
H.~Iwaniec and E.~Kowalski, \emph{Analytic Number Theory}, American Mathematical Society Colloquium Publications 53, American Mathematical Society, Providence, RI, 2004.

\bibitem{Jac10}
H.~Jacquet, \emph{Distinction by the quasi-split unitary group}, Israel J.\ Math.\ \textbf{178} (2010), 269--324.

\bibitem{JPSS79a}
H.~Jacquet, I.~I.~Piatetski-Shapiro and J.~Shalika, \emph{Automorphic forms on $\GL(3)$ I}, Ann.\ of Math.\ (2) \textbf{109} (1979), 169--212.

\bibitem{JPSS79b}
H.~Jacquet, I.~I.~Piatetski-Shapiro and J.~Shalika, \emph{Automorphic forms on $\GL(3)$ II}, Ann.\ of Math.\ (2) \textbf{109} (1979), 213--258.

\bibitem{JPSS81}
H.~Jacquet, I.~I.~Piatetski-Shapiro and J.~Shalika, \emph{Conducteur des repr\'esentations du groupe lin\'eaire}, Math.\ Ann.\ \textbf{256} (1981), 199--214.

\bibitem{JPSS83}
H.~Jacquet, I.~I.~Piatetski-Shapiro and J.~A.~Shalika, \emph{Rankin--Selberg convolutions}, Amer.\ J.\ Math.\ \textbf{105} (1983), 367--464.

\bibitem{JS81}
H.~Jacquet and J.~A.~Shalika, \emph{On Euler products and the classification of automorphic representations I}, Amer.\ J.\ Math.\ \textbf{103} (1981), 499--558.

\bibitem{Kem15}
A.~Kemarsky, \emph{A note on the Kirillov model for representations of $\GL_n(\C)$}, C.\ R.\ Math.\ Acad.\ Sci.\ Paris \textbf{353} (2015), 579--582.

\bibitem{Lan94}
S.~Lang, \emph{Algebraic Number Theory}, 2nd ed., Graduate Texts in Mathematics 110, Springer, New York, 1994.

\bibitem{Lin21}
Y.~Lin, \emph{Bounds for twists of $\GL(3)$ $L$-functions}, J.\ Eur.\ Math.\ Soc.\ \textbf{23} (2021), 1899--1924.

\bibitem{Mat13}
N.~Matringe, \emph{Essential Whittaker functions for $\GL(n)$}, Doc.\ Math.\ \textbf{18} (2013), 1191--1214.

\bibitem{MV10}
P.~Michel and A.~Venkatesh, \emph{The subconvexity problem for $\GL_2$}, Publ.\ Math.\ Inst.\ Hautes \'Etudes Sci.\ \textbf{111} (2010), 171--271.

\bibitem{MS06}
S.~D.~Miller and W.~Schmid, \emph{Automorphic distributions, $L$-functions, and Voronoi summation for $\GL(3)$}, Ann.\ of Math.\ (2) \textbf{164} (2006), 423--488.

\bibitem{Miy14}
M.~Miyauchi, \emph{Whittaker functions associated to newforms for $\GL(n)$ over $p$-adic fields}, J.\ Math.\ Soc.\ Japan \textbf{66} (2014), 17--24.

\bibitem{Mun15a}
R.~Munshi, \emph{The circle method and bounds for $L$-functions---III: $t$-aspect subconvexity for $\GL(3)$ $L$-functions}, J.\ Amer.\ Math.\ Soc.\ \textbf{28} (2015), 913--938.

\bibitem{Mun15b}
R.~Munshi, \emph{The circle method and bounds for $L$-functions---IV: Subconvexity for twists of $\GL(3)$ $L$-functions}, Ann.\ of Math.\ (2) \textbf{182} (2015), 617--672.

\bibitem{Nel21}
P.~D.~Nelson, \emph{Bounds for standard $L$-functions}, arXiv:2109.15230 (2021).

\bibitem{Neu99}
J.~Neukirch, \emph{Algebraic Number Theory}, Grundlehren der Mathematischen Wissenschaften 322, Springer, Berlin, 1999.

\bibitem{Qi20}
Z.~Qi, \emph{Theory of fundamental Bessel functions of high rank}, Mem.\ Amer.\ Math.\ Soc.\ \textbf{267} (2020), no.~1303.

\bibitem{Qi24}
Z.~Qi, \emph{Subconvexity for $L$-functions on $\GL(3)$ over number fields}, J.\ Eur.\ Math.\ Soc.\ \textbf{26} (2024), 1113--1192.

\bibitem{Sch22}
R.~Schumacher, \emph{Subconvexity for $\GL_3(\R)$ $L$-functions: the key identity via integral representations}, J.\ Number Theory \textbf{234} (2022), 259--284.

\bibitem{Shi76}
T.~Shintani, \emph{On an explicit formula for class-$1$ ``Whittaker functions'' on $\GL_n$ over $\mathfrak P$-adic fields}, Proc.\ Japan Acad.\ \textbf{52} (1976), 180--182.

\bibitem{Ste93}
E.~M.~Stein, \emph{Harmonic Analysis: Real-Variable Methods, Orthogonality, and Oscillatory Integrals}, Princeton Mathematical Series 43, Princeton University Press, Princeton, NJ, 1993.

\bibitem{Tat67}
J.~T.~Tate, \emph{Fourier analysis in number fields, and Hecke's zeta-functions}, in: J.~W.~S.~Cassels and A.~Fr\"ohlich (eds.), Algebraic Number Theory, Academic Press, London, 1967, 305--347.

\bibitem{Ven10}
A.~Venkatesh, \emph{Sparse equidistribution problems, period bounds and subconvexity}, Ann.\ of Math.\ (2) \textbf{172} (2010), 989--1094.

\bibitem{Wat44}
G.~N.~Watson, \emph{A Treatise on the Theory of Bessel Functions}, 2nd ed., Cambridge University Press, Cambridge, 1944.

\bibitem{Zho18}
F.~Zhou, \emph{The Voronoi formula on $\GL(3)$ with ramification}, arXiv:1806.10786 (2018).

\end{thebibliography}
\end{document}